\documentclass[11pt,a4paper]{amsart}
\usepackage[utf8]{inputenc}
\usepackage{graphicx}
\usepackage{float}
\usepackage{caption}
\usepackage[left=2.5cm, right=2.5cm, top=3.00cm, bottom=3.00cm]{geometry}
\usepackage{amssymb}
\usepackage{commath}
\usepackage[mathscr]{euscript}
\usepackage[justification=centering]{caption}
\usepackage{subfig}

\usepackage{comment}

\usepackage{imakeidx}
\makeindex

\usepackage{fancyvrb}

\usepackage[utf8]{inputenc}
\usepackage{tikz}
\usetikzlibrary{matrix,arrows,decorations.pathmorphing}
\usepackage{tikz-cd}
\usepackage{braket}
\usepackage{calrsfs}
\DeclareMathAlphabet{\pazocal}{OMS}{zplm}{m}{n}

\usepackage{enumerate}
\usepackage{amsmath}

\usepackage{mathtools}
\usepackage{amsthm}
\usepackage{euscript}
\usepackage{xcolor}
\usepackage{graphicx}
\usepackage{amscd}
\usepackage{commath}
\usepackage{tikz}
\usepackage[colorlinks=true,linktocpage=true,pagebackref=false, citecolor=red,linkcolor=blue]{hyperref}
\usepackage[shortlabels]{enumitem}
\usepackage{faktor}

\makeatletter
\newcommand{\hlabel}[1]{%
   \protected@write \@auxout {}%
         {\string \newlabel {#1}{{\theteorema}{\thepage}{}{#1}{}} }%
   \hypertarget{#1}{}
}
\newcommand{\elabel}[1]{%
   \protected@write \@auxout {}%
         {\string \newlabel {#1}{{\theequation}{\thepage}{}{#1}{}} }%
   \hypertarget{#1}{}
}

\makeatother

\DeclareFontFamily{U}{matha}{\hyphenchar\font45}
\DeclareFontShape{U}{matha}{m}{n}{
<5>matha5<6>matha6<7>matha7<8>matha8<9>matha9
<10><10.95>matha10
<12><14.4><17.28><20.74><24.88>matha12
}{}
\DeclareSymbolFont{matha}{U}{matha}{m}{n}
\DeclareFontSubstitution{U}{matha}{m}{n}
\DeclareMathSymbol{\ovoid}{\mathbin}{matha}{"6C}

\newtheorem{teorema}{Theorem}[section]
\newtheorem{definicion}[teorema]{Definition}
\newtheorem{definiciones}[teorema]{Definitions}
\newtheorem{prop}[teorema]{Proposition}

\newtheorem{lema}[teorema]{Lemma}
\newtheorem{obs}[teorema]{Remark}

\newtheorem{cor}[teorema]{Corollary}

\newtheorem{ejem}[teorema]{Example}

\newtheorem{question}[teorema]{Question}

\newtheorem*{prop*}{Proposition}
\newtheorem*{teorema*}{Theorem}

\newcommand{\Z}{\mathbb{Z}}
\newcommand{\R}{\mathbb{R}}

\newcommand{\C}{\mathbb{C}}

\newcommand{\id}{\text{id}}
\newcommand{\Aut}{\text{Aut}}

\newcommand{\Ad}{\text{Ad}}
\newcommand{\relpos}{\text{relpos}}
\newcommand{\ad}{\text{ad}}
\newcommand{\Hom}{\text{Hom}}
\newcommand{\End}{\text{End}}
\newcommand{\Lie}{\text{Lie}}
\newcommand{\rk}{\text{rk}}

\newcommand{\im}{\text{im }}

\newcommand{\xddots}{%
  \raise 4pt \hbox {.}
  \mkern 6mu
  \raise 1pt \hbox {.}
  \mkern 6mu
  \raise -2pt \hbox {.}
}

\renewenvironment{proof}%
{\noindent{\em Proof. }\nopagebreak}%
{\hfill\linebreak[2]\hspace*{\fill}$\Box$\\[6pt]}

\numberwithin{equation}{section}

\author[Oscar Garc\'{\i}a-Prada]{Oscar Garc\'{\i}a-Prada}
\address{Instituto de Ciencias Matem\'aticas (CSIC-UAM-UC3M-UCM)\\ Nicol\'as Cabrera 13--15, Cantoblanco\\ 28049 Madrid, Spain}
\email{oscar.garcia-prada@icmat.es}

\author[Diego Ruiz-Cases]{Diego Ruiz-Cases}
\address{Instituto de Ciencias Matem\'aticas (CSIC-UAM-UC3M-UCM)\\ Nicol\'as Cabrera 13--15, Cantoblanco\\ 28049 Madrid, Spain and Departamento de
  \'Algebra, Geometr\'ia y Topolog\'ia, Facultad de Ciencias Matem\'aticas, Universidad Complutense de Madrid, Plaza Ciencias 3, 28040 Madrid, Spain}
\email{diego.ruiz@icmat.es}

\title[Non-reductive structure group and Hitchin--Kobayashi correspondence]{Bundles with non-reductive structure group and Hitchin--Kobayashi correspondence}

\date{\today}

\begin{document}

\begin{abstract}

We propose a gauge-theoretical approach to the moduli problem of classifying holomorphic principal bundles with a connected complex non-reductive structure group over a compact Kähler manifold and prove a Hitchin--Kobayashi correspondence when the structure group is a parabolic subgroup of a connected reductive group. To do this, we first study holomorphic structures on bundles with a connected complex non-reductive structure group and use this to generalize the Chern--Singer correspondence to this setting. We then consider three different generalizations of the Hermitian Yang--Mills equation, one of which is a particular instance of a general equation introduced by Mundet i Riera. These generalized equations admit novel moment map interpretations, including a symplectic reduction in a non-central orbit and an infinite-dimensional version of the $\Omega$-moment maps for non-reductive group actions introduced by Bérczi--Kirwan, and are shown to be equivalent when the structure group of the bundles is a parabolic subgroup of a connected complex reductive group. Using this equivalence, some natural stability conditions are proposed and a Hitchin--Kobayashi correspondence is established by appealing to results of Mundet i Riera and Lübke--Teleman.

\end{abstract}

\maketitle

\tableofcontents

\section{Introduction}

Let $\pazocal{E}\xrightarrow{}X$ be a holomorphic vector bundle over a compact $n$-dimensional Kähler manifold $X$ with Kähler form $\omega$, which we can identify with the pair $(E,\overline{\partial}_E)$ given by its underlying smooth (i.e., $C^{\infty}$) vector bundle and the integrable Dolbeault operator $\overline{\partial}_E$ induced by the holomorphic structure. A seminal result in complex differential and algebraic geometry, proved by Donaldson \cite{DonaldsonASD,DonaldsonInfiniteDet} and Uhlenbeck--Yau \cite{UhlenbeckYau,UhlenbeckYauII}, asserts that there exists a Hermitian metric $h$ in $E\xrightarrow{}X$ solving the \textit{Hermitian Yang--Mills equation}
\begin{equation}\label{Eq:OriginalHEequation}
    \Lambda_{\omega}F_h=\lambda\mathbf{I}_E
\end{equation}
if and only if the holomorphic vector bundle determined by the pair $(E,\overline{\partial}_E)$ is \textit{slope polystable} (or polystable in the sense of Mumford--Takemoto \cite{Takemoto}). Here $F_h$ is the curvature of the Chern connection determined by $h$ and $\overline{\partial}_E$, $\Lambda_{\omega}:\Omega^{\bullet}(X,E)\xrightarrow{}\Omega^{\bullet-2}(X,E)$ (denoted in the sequel simply by $\Lambda$) is the adjoint operator of the map given by taking the wedge product with the Kähler form $\omega$, $\lambda\in i\R$ is a constant (which is fixed by the topology of the bundle) and $\mathbf{I}_E\in\End(E)$ is the identity endomorphism. More precisely, the proof that a holomorphic vector bundle admitting a Hermitian Yang--Mills metric is slope polystable (sometimes referred to as the `simple' or `easy' direction in the correspondence) predates the work of Donaldson and Uhlenbeck--Yau, and is due to Kobayashi \cite{KobayashiCurvature} and Lübke \cite{Lubke}. The fundamental contribution of Donaldson, Uhlenbeck and Yau was to establish that the converse holds.

If we fix a metric $h$ and interpret \eqref{Eq:OriginalHEequation} as an equation for a connection on $E$ compatible with $h$, then the Hermitian Yang--Mills equation admits a unique solution up to unitary gauge transformation within the set of connections which induce in $E$ a holomorphic structure isomorphic to $\overline{\partial}_E$. As a consequence, there is a bijection between the spaces of solutions to the Hermitian Yang--Mills equation modulo unitary gauge transformation and isomorphism classes of slope polystable holomorphic vector bundles with underlying smooth bundle $E$.

The equivalence between the existence of solutions to the Hermitian Yang--Mills equation and the condition of slope polystability as well as the ensuing bijection between gauge-equivalence and isomorphism classes are customarily referred to as the \textit{Hitchin--Kobayashi correspondence}, as they were conjectured independently by both N.J. Hitchin \cite{HitchinCorrespondence} and S. Kobayashi \cite{KobayashiOGHermitianEinstein,KobayashiCurvature}. When $\dim_{\C}(X)=1$, the Hitchin--Kobayashi correspondence is equivalent to a well-known theorem of Narasimhan--Seshadri \cite{NarasimhanSeshadri}, which asserts that stable holomorphic vector bundles over a compact Riemann surface $X$ correspond to irreducible projective unitary representations of the fundamental group of $X$ (see also \cite{AtiyahBott,DonaldsonNewProofNS}). Moreover, if $\dim_{\C}(X)=2$ (i.e., when $X$ is a real four-manifold), the Hermitian Yang--Mills condition is equivalent to the connection being projectively anti-self-dual --- cf. \cite{Itoh,DonaldsonASD}. Even if $\omega$ is only assumed to be Gauduchon (i.e., such that $\partial\overline{\partial}(\omega^{n-1})=0$) the Hitchin--Kobayashi correspondence is still true, as was proved by Buchdahl for compact complex surfaces \cite{Buchdahl} and Li and Yau \cite{LiYau} for arbitrary compact complex manifolds. Note that the condition that $\omega$ be Gauduchon does not restrict the choice of $X$, since there exists a Gauduchon metric in any conformal class of a Hermitian metric for any given compact complex manifold $X$ (see \cite{Gauduchon,LubkeTelemanBook}).

The Hitchin--Kobayashi correspondence has also inspired various direct generalizations, in particular to principal bundles with a connected complex reductive structure group $G$. In this direction, Ramanathan \cite{Ramanathan} first generalized the theorem of Narasimhan--Seshadri to principal $G$-bundles over a compact Riemann surface, and later Ramanathan--Subramanian \cite{RamanathanSubramanian} generalized the Hitchin--Kobayashi correspondence to principal $G$-bundles over a complex projective manifold. Since then, a wealth of Hitchin--Kobayashi-type correspondences encompassing an ever-increasing amount of related situations as particular examples (such as Higgs bundles and various types of Higgs pairs) have appeared in the literature, see for instance \cite{HitchinSelfDuality,SimpsonVariations,BradlowVortices,BradlowNonAbelVortices,GarciaPradaInvariantVortices,GarciaPradaDimRedStablePairs,Banfield,MundetiRiera,BradlowGarciaPradaMundetiRiera,LubkeTeleman,GarciaPradaGothenMundetiRiera}. These Hitchin--Kobayashi correspondences typically involve a holomorphic principal bundle with a reductive structure group $G$ together with some additional data, such as sections of an associated bundle.

In light of the previous discussion, it is natural to consider the following.

\begin{question}\em\label{Question:WhatAboutNonReductives}
    Is there a meaningful generalization of the Hitchin--Kobayashi correspondence to holomorphic principal bundles with a complex linear algebraic structure group which is not necessarily reductive?
\end{question}

While the study of principal bundles with a non-reductive structure group may be considered of interest in its own right, there is some additional motivation to study Question \ref{Question:WhatAboutNonReductives} even when the problems one is considering do not a priori involve non-reductive groups. Here we provide two such examples:

One motivation lies in its application to the study of the topology of the moduli space of Higgs bundles with a reductive (or even semisimple) structure group $G$ (see \cite{BiquardCollierGarciaPradaToledo} for details). The moduli space of $G$-Higgs bundles $\pazocal{M}(G)$ (this is, the set of isomorphism classes of polystable $G$-Higgs bundles) is a quasi-projective variety endowed with the $\C^{\times}$-action given by scaling the Higgs field. One interesting feature of this $\C^{\times}$-action is that the topology of the whole moduli space $\pazocal{M}(G)$ is determined, roughly speaking, by the subvariety of $\C^{\times}$-fixed points (see \cite{HitchinSelfDuality,GarciaPradaHeinlothSchmitt,GarciaPradaHeinloth,Gothen}). Furthermore, $\pazocal{M}(G)^{\C^{\times}}$ is identified with the moduli space of twisted Higgs bundles associated to a prehomogeneous vector space $(G_0,\mathfrak{g}_1)$ (see \cite[Lemma 4.1]{Simpson} and \cite[Proposition 4.15]{BiquardCollierGarciaPradaToledo}). When the prehomogeneous vector space is regular and the Toledo invariant attains its maximal value, there is an isomorphism between $\pazocal{M}(G)^{\C^{\times}}$ and the moduli space of polystable bundles of degree $0$ with structure group the reductive group $G_0^e$ \cite[Theorem 6.2]{BiquardCollierGarciaPradaToledo} --- where $G_0^e$ is the stabilizer of any element $e$ in the open orbit of $\mathfrak{g}_1$. In the non-regular case, it is expected that (after an appropriate choice of stability conditions) there should be a natural identification between the moduli space $\pazocal{M}(G)^{\C^{\times}}$ with maximal Toledo invariant and a suitable moduli space of holomorphic $G_0^e$-bundles, where $G_0^e$ is now a non-reductive group. A positive answer to Question \ref{Question:WhatAboutNonReductives} would give a way to construct such a moduli space, and thus make the previous identification precise.

Another motivation to study Question \ref{Question:WhatAboutNonReductives} is related to dimensional reduction of gauge equations. Dimensional reductions of the Hermitian Yang--Mills equation for vector bundles over compact Kähler manifolds have been studied, in increasing generality, in \cite{GarciaPradaInvariantVortices,GarciaPradaDimRedStablePairs,AlvarezConsulGarciaPrada,AlvarezConsulGarciaPradaQuiverBundles}. In this series of papers, it was realised that invariant solutions to a certain modified Hermitian Yang--Mills equation for an equivariant holomorphic vector bundle over $X\times G/P$ (or, more properly, for a naturally induced equivariant filtration of vector bundles over $X\times G/P$) are in correspondence with solutions to a gauge equation on a quiver bundle over $X$, where $G$ is a complex semisimple Lie group and $P$ is a parabolic subgroup. The modified Hermitian Yang--Mills equation for filtrations that is considered in the papers above is a particular instance of the \textit{non-central Hermitian Yang--Mills equation} to be introduced below in this introduction. The natural generalization of the dimensional reduction in \cite{AlvarezConsulGarciaPradaQuiverBundles} to principal bundles remains open, and given its relation to our setup we expect that even a partial answer to Question \ref{Question:WhatAboutNonReductives} will shed some light on this problem (see, nevertheless, \cite{AlvarezConsulBiswasGarciaPrada} for an alternative Tannakian approach).

In this paper we provide an affirmative answer to Question \ref{Question:WhatAboutNonReductives} when the structure group is taken to be a parabolic subgroup of any connected complex reductive group $G$. Nevertheless, much of our discussion remains valid for arbitrary connected complex non-reductive linear algebraic groups.

An example where an answer to Question \ref{Question:WhatAboutNonReductives} is known for a genuinely non-reductive structure group is that of \textit{extensions of vector bundles}. These are short exact sequences of holomorphic vector bundles 
\begin{equation*}
0\longrightarrow\pazocal{E}_1\longrightarrow\pazocal{E}\longrightarrow\pazocal{E}_2\longrightarrow 0
\end{equation*}
over a compact complex manifold $X$, which we assume to be Kähler. Note that the frame bundle of $\pazocal{E}$, which is by definition a principal $GL_r(\C)$-bundle with $r:=\rk(\pazocal{E})$, admits a reduction of its structure group to the maximal parabolic subgroup $P\leq GL_r(\C)$ defined by linear automorphisms of $\C^r$ preserving a $\rk(\pazocal{E}_1)$-dimensional subspace --- as a consequence of the existence of the holomorphic subbundle $\pazocal{E}_1\xhookrightarrow{}\pazocal{E}$. Thus, studying principal bundles with structure group $P$ reduces to studying extensions of vector bundles. A Hitchin--Kobayashi correspondence for extensions of vector bundles was established by Bradlow and the first author in \cite{SteveOscar} and Daskalopoulos--Uhlenbeck--Wentworth in \cite{DUWExtensions}. In this situation, the slope stability condition is replaced by a notion of stability depending on a real parameter $\alpha$ (which is assumed to be positive), and the Hermitian Yang--Mills equation is replaced by more general equations depending on real parameters --- which, unlike in the vector bundle case, are not fixed by the topology of the bundles. Later, Álvarez--Cónsul and the first author extended in \cite{AlvarezConsulGarciaPrada} this Hitchin--Kobayashi correspondence for filtrations of vector bundles, which correspond to holomorphic principal $P$-bundles where $P$ now stands for an arbitrary parabolic subgroup of $GL_r(\C)$ --- again imposing a positivity condition on a family of real parameters on which the stability condition depends.

To deal with the general situation, a first step is to understand holomorphic structures on a smooth principal bundle $E_H\xrightarrow{}X$ with an arbitrary connected linear algebraic structure group $H$ over a general compact complex manifold $X$. After choosing a Levi subgroup $L$ of $H$, by the algebraic Levi decomposition we can write $H=L\ltimes U$, where $U\trianglelefteq H$ is the unipotent radical of $H$. Let $\mathcal{C}_H$ and $\mathcal{C}_L$ be the sets of almost holomorphic structures on $E_H$ and $E_L$ respectively, and let $\mathcal{C}_H^{\text{int}}$ and $\mathcal{C}_L^{\text{int}}$ be the corresponding subsets of holomorphic structures respectively. We can always find a smooth $L$-reduction $E_L\subseteq E_H$, and there is a natural surjective map between the sets of almost holomorphic structures on $E_H$ and $E_L$ 
\begin{equation*}
\mathcal{C}_H\xrightarrow{}\mathcal{C}_L,
\end{equation*}
which restricts to a surjective map between holomorphic structures
\begin{equation*}    \Lambda:\mathcal{C}_H^{\text{int}}\xrightarrow{}\mathcal{C}_L^{\text{int}}.
\end{equation*}

The fibre of $\Lambda$ over any given $\hat{J}\in \mathcal{C}_L^{\text{int}}$ is identified with the forms in $\Omega^{0,1}(X,E_L(\mathfrak{u}))$ which satisfy a coupled Maurer--Cartan equation (Theorem \ref{Thm:IdentificationOfHoloStrs}), where $E_L(\mathfrak{u}):=E_L\times_{\Ad}\mathfrak{u}$ is the associated vector bundle by the adjoint representation of $L$ on the Lie algebra $\mathfrak{u}$ of $U$. This, together with the Chern--Singer correspondence for principal bundles with a reductive structure group, yields the following generalization of the Chern--Singer correspondence.

\begin{prop*}[{Corollary \ref{Cor:ChernSingerNonReductive}}]
    There is a one-to-one correspondence between $\mathcal{C}_H^{\text{int}}$ and the set of pairs $(A,\Phi)$ --- called Chern--Singer pairs --- satisfying the conditions
    \begin{equation*}
        \left\{\begin{array}{rr}
          F_A^{0,2} = 0
          \\ \\
          \overline{\partial}_{A}\Phi-\dfrac{1}{2}[\Phi,\Phi]=0,
    \end{array}\right.
    \end{equation*}
    where $A$ is the Chern--Singer connection associated to the induced holomorphic structure on $E_L$ and $\Phi\in\Omega^{0,1}(X,E_L(\mathfrak{u}))$ is of type $(0,1)$ with respect to the same induced holomorphic structure.
\end{prop*}

Additionally, the gauge group of $E_H$ can be written as a semidirect product (Proposition \ref{Prop:GaugeGroupIsASemidirectProduct})
\begin{equation*}
    \mathcal{G}_H\cong \mathcal{G}_L\ltimes \Gamma(E_L(U)),
\end{equation*}
where $\mathcal{G}_H$ and $\mathcal{G}_L$ are the gauge groups of $E_H$ and $E_L$ respectively and $\Gamma(E_L(U))$ is the space of smooth sections of the associated bundle $E_L(U):=E_L\times_{\Ad}U$. The corresponding induced map on gauge-equivalence classes of holomorphic structures
\begin{equation*}
    \Lambda_{\mathcal{G}}:\faktor{\mathcal{C}_H^{\text{int}}}{\mathcal{G}_H}\xrightarrow{}\faktor{\mathcal{C}^{\text{int}}_L}{\mathcal{G}_L}.
\end{equation*}
admits an interpretation in terms of non-abelian cohomology (Section \ref{SectionNonAbelianCohomology}).

Assume now that $H$ is a closed complex subgroup of a connected complex reductive group $G$ --- which always exists by virtue of $H$ being a linear algebraic group. Given a holomorphic principal $H$-bundle $E_H\xrightarrow{}X$ we can define a holomorphic $G$-bundle $E_G:=E_H\times_H G$ by extension of the structure group. Let $\xi\in \Gamma(E_G/H)$ be the section associated to $E_H$ as a $H$-reduction of $E_G$, which is holomorphic with respect to the induced holomorphic structure on $E_G$. Then the previous assignment, together with the usual Chern--Singer correspondence, establishes a one-to-one correspondence between the space $\mathcal{C}_H^{\text{int}}$ and a subspace of the space of pairs $(B,\check{\xi})$ (where $B$ is a $K$-unitary connection on $E_G$ associated to any fixed smooth reduction of the structure group of $E_G$ to a maximal compact subgroup $K$ of $G$ and $\check{\xi}\in \Gamma(E_G/H)$) such that $F_B^{0,2}=0$ and $\overline{\partial}_B\check{\xi}=0$, for $\overline{\partial}_B$ a certain Dolbeault operator induced by $B$ (Proposition  \ref{Prop:EmbeddingOfModulis}) --- this correspondence can be considered as yet another generalization of the usual Chern--Singer correspondence.

Once we have learned how to encode holomorphic structures on $E_H$ in terms of connections and sections of associated bundles --- i.e., data that can play the role of the unknowns in a gauge equation ---, we can consider generalizations of the Hermitian Yang--Mills equation to the non-reductive setting. We assume that $X$ is a compact and connected Kähler manifold with Kähler form $\omega$ from this point onwards, although some of the results that follow hold even when $(X,\omega)$ is assumed to be Gauduchon and non-Kähler. Furthermore, some of the results that follow are only valid when $H$ is a parabolic subgroup of a connected complex reductive group $G$, in which case we change the notation to $P$ to avoid confusion. 

Assume that $G$ is a complex connected reductive group such that $H\leq G$ --- such a $G$ always exists, since $H$ is a linear algebraic group. Let $K$ be a maximal compact subgroup of $G$ and $Q$ a maximal compact subgroup of $P$ such that $Q=K\cap H=K\cap L$ (so $Q$ is also a maximal compact subgroup of $L$) and $E_K\subset E_G$ a smooth $K$-reduction of the $G$-bundle $E_G$ obtained by extending the structure group of $E_P$. The first generalization of the Hermitian Yang--Mills equation that we consider is an equation for a connection $B$ on $E_K$, which satisfies the additional constraints that $F_B^{0,2}=0$ and $\overline{\partial}_B\xi=0$. Given $c$ in the centre of the Lie algebra $\mathfrak{q}$ of $Q$ (which embeds into $\Omega^0(X,E_Q(\mathfrak{q}))$ as constant maps), we say that $B$ is a solution to the \textit{non-central Hermitian Yang--Mills equation} (Definition \ref{Def:DeformedHYMeqGeneral}) if
\begin{equation}\label{Eq:INTROnoncentralHermitianYangMills}
    \Lambda F_B=c_{\xi},
\end{equation}
where $c_{\xi}$ is the image of $c$ under the inclusion $\Omega^0(X,E_Q(\mathfrak{q}))\subseteq\Omega^0(X,E_K(\mathfrak{k}))$ induced by $\xi$. We may equivalently fix a holomorphic structure of the bundle $E_G$ and consider the non-central Hermitian Yang--Mills equation as an equation for a smooth $K$-reduction (this is, a metric) $h_K\in\Gamma(E_G/K)$. Unlike in the case of the usual Hermitian Yang--Mills equation, when $H=P$ is a parabolic subgroup of $G$ the topology of $E_G$ does not fix the value of the constant $c$ unless $P=G$ (Proposition \ref{Prop:ncHYMrestrictionsonparameters}).

Perhaps the most striking feature of the non-central Hermitian Yang--Mills \eqref{Eq:INTROnoncentralHermitianYangMills} equation comes from its symplectic interpretation. From the work of Atiyah and Bott \cite{AtiyahBott} on the Yang--Mills equations on Riemann surfaces, later extended by Donaldson \cite{DonaldsonASD,DonaldsonInfiniteDet} to the higher dimensional case, it is known that the assignment $\mu_{\mathcal{A}}:B\mapsto\Lambda F_B$ is a moment map for the natural action of the gauge group of a principal $K$-bundle on its space of connections. As a consequence, the moduli space of solutions to the Hermitian Yang--Mills equation can be viewed as an infinite-dimensional symplectic quotient. In this sense, the Hitchin--Kobayashi correspondence can be thought of as an infinite-dimensional analogue of the Kempf--Ness theorem \cite{KempfNess} --- a feature that is common to most Hitchin--Kobayashi-type correspondences for bundles over Kähler manifolds. In the case of the non-central Hermitian Yang--Mills equation \eqref{Eq:INTROnoncentralHermitianYangMills}, the moduli space of solutions is a subset of the symplectic quotient (Proposition \ref{Prop:SymplecticInterpncHYM})
\begin{equation*}
    \faktor{\mu_{\mathcal{A}}^{-1}(c_{\xi})}{\mathcal{G}_Q},
\end{equation*}
which is a symplectic reduction in a \textit{non-central orbit} (the symplectic quotient $\mu_{\mathcal{A}}^{-1}(c_{\xi})/\mathcal{G}_Q$ itself also has a modular interpretation, see Section \ref{Section:GeneralnoncentralHYM}). Examples of symplectic reductions in a non-central orbit appearing in the context of gauge theory are scarce, which further justifies the interest in the non-central Hermitian Yang--Mills equation.

The second generalization of the Hermitian Yang--Mills equation that we consider is an equation for a connection $B$ on $E_K$ and a holomorphic section $\xi$ associated to the $P$-reduction $E_P\subseteq E_G$ for $P\leq G$ a parabolic subgroup, and it is a particular instance of very general Yang--Mills--Higgs equation introduced by Mundet i Riera in \cite{MundetiRiera}. The key observation that allows us to use the framework in \cite{MundetiRiera} is that $K$ acts transitively on the flag variety $G/P\cong K/Q$, and that, as is well known, $K$-invariant Kähler structures in $G/P$ are parametrized by a tuple of real positive parameters (Lemma \ref{Lemma:KahlerformsonG/P}). Moreover, given one such $K$-invariant Kähler form $\omega_{\eta}$ the $K$-action on $(G/P,\omega_{\eta})$ is Hamiltonian with moment map $\mu_{\eta}$. Extending the moment map $\mu_{\eta}$ fibrewise, we say that the pair $(B,\xi)$ is a solution to the \textit{Hermitian Yang--Mills--Higgs equation}\footnote{Although we will not consider \eqref{Eq:INTROHermitianYangMillsHiggs} in this generality, the Hermitian Yang--Mills--Higgs equation makes sense for a general complex connected non-reductive group $H\leq G$ as long as $G/H$ is Kähler and the action of $K $ on $G/H$ is Hamiltonian.} (Definition \ref{Def:DefinitionSolsYangMillsHiggs}) if
\begin{equation}\label{Eq:INTROHermitianYangMillsHiggs}
\Lambda F_B+\mu_{\eta}(\xi)=\hat{c},
\end{equation}
where $\hat{c}$ is a constant in the centre $\mathfrak{z}(\mathfrak{k})$ of the Lie algebra of $K$. The value of the constant $\hat{c}$ is fixed by the topology of $E_G$ (Proposition \ref{Prop:HYMHrestrictionsonparameters}) (recall, nonetheless, that we still have the freedom to choose the Kähler form $\omega_{\eta}$ in $G/P$). Furthermore, the Hermitian Yang--Mills--Higgs equation \eqref{Eq:INTROHermitianYangMillsHiggs} admits a natural moment map interpretation \cite[Section 4.3]{MundetiRiera}. Most importantly, we have the following.

\begin{prop*}[{Proposition \ref{Props:EquivalenceExistenceQuestionNCHYMandHYMH}}]
    Under some positivity conditions on the free parameters, the existence and uniqueness of solutions up to unitary gauge transformation to the non-central Hermitian Yang--Mills equation \eqref{Eq:INTROHermitianYangMillsHiggs} (in the sense of Question \ref{Question:HKquestiononDefHYM} and Definition \ref{Def:InvarianceandUniquenessOfDefHYMconnection}) is equivalent to the existence and uniqueness of solutions up to unitary gauge transformation to the Hermitian Yang--Mills--Higgs equation \eqref{Eq:INTROHermitianYangMillsHiggs} (in the sense of Question \ref{Question:ExistenceIgnasiHYMH} and Definition \ref{Def:InvarianceandUniquenessOfHYMHPairs}).
\end{prop*}

As usual, we can fix the holomorphic structure on $E_G$ to be the one induced by $E_P$ and consider equations \eqref{Eq:INTROnoncentralHermitianYangMills} and \eqref{Eq:INTROHermitianYangMillsHiggs} as equations for a metric (i.e., $K$-reduction) $h_K\in\Gamma(E_G/K)$ instead of a connection. 

The third and final generalization of the Hermitian Yang--Mills equation that we consider is a coupled system of equations for a Chern--Singer pair $(A,\Phi)$. A Chern--Singer pair $(A,\Phi)$ is said to be a solution to the \textit{coupled Hermitian Yang--Mills--Hodge equations} (Definition \ref{Def:HYMHequations}) if 
\begin{equation}\label{Eq:INTROCoupledHYMHequations}
        \left\{\begin{array}{ll}
          \Lambda\left(F_A+\pi_{\mathfrak{l}}[\Phi,\tau(\Phi)]\right)=c
          \\ \\
          \overline{\partial}^*_A\Phi+i\Lambda\pi_{\mathfrak{u}}[\Phi,\tau(\Phi)]=0,
    \end{array}\right.
\end{equation}
where $c\in\mathfrak{z}(\mathfrak{q})$ is a constant, $\pi_{\mathfrak{l}}$ and $\pi_{\mathfrak{u}}$ denote the projections from $\mathfrak{h}$ onto $\mathfrak{l}$ and $\mathfrak{u}$ respectively and $\tau$ is the antilinear involution associated to the compact real form $\mathfrak{k}$ of $\mathfrak{g}$. If $H=P$ is parabolic and the unipotent radical $U$ is abelian --- as in the case of maximal parabolic subgroups of $GL_r(\C)$ ---, then the second summand in the second equation of \eqref{Eq:INTROCoupledHYMHequations} vanishes and the second equation is then equivalent to the condition that $\Phi$ be harmonic with respect to the induced $\overline{\partial}$-operator (Corollary \ref{Cor:ReductionToHarmonicityIfUabelian}). Again by Chern--Weil theory, when $H=P$ the topology of $E_P$ restricts the possible values of the parameter $c$ but it does not fix it (Proposition \ref{Prop:ConstantscHYMHformConvexSet}), so --- as in the case of the non-central Hermitian Yang--Mills equation \eqref{Eq:INTROHermitianYangMillsHiggs} --- we have free parameters in the equation. Moreover, we prove the following.

\begin{prop*}[{Proposition \ref{Prop:EquivalencencHYMandcHYMH}} and Corollary \ref{Cor:EquivalenceOfQuestionsncHYMcHYMH}]
    Assume $H=P$ is a parabolic subgroup of $G$. The existence and uniqueness of solutions up to unitary gauge transformation to the non-central Hermitian Yang--Mills equation \eqref{Eq:INTROnoncentralHermitianYangMills} (in the sense of Question \ref{Question:HKquestiononDefHYM} and Definition \ref{Def:InvarianceandUniquenessOfDefHYMconnection}) is equivalent to the existence and uniqueness of solutions up to unitary gauge transformation to the coupled Hermitian Yang--Mills--Hodge equation \eqref{Eq:INTROCoupledHYMHequations} (in the sense of Question \ref{Question:ExistenceProblemcHYMH} and Definition \ref{Def:UniquenesCoupledHYMH}).
\end{prop*}

As a consequence of this and the previous proposition, when $H=P$ is a parabolic subgroup of $G$ the existence and uniqueness of solutions up to unitary gauge transformation is equivalent for all three equations --- under the positivity assumptions that we require in the statement of the Hermitian Yang--Mills--Higgs equation.

\begin{obs}\em\label{Rmk:CoupledHYMHforAdditiveGroup}
For a general connected complex linear algebraic group $H\leq G$, the existence and uniqueness problem is no longer equivalent for all three equations. To see this, it suffices to consider the equations for a trivial bundle with structure group $(\C,+)$ --- i.e., $\C$ with its usual additive structure --- and $G=GL_2(\C)$. It can be checked that the system \eqref{Eq:INTROCoupledHYMHequations} reduces in this case to the usual harmonicity condition in Hodge theory for $\Phi$ (hence it admits a unique solution for any initial datum), while \eqref{Eq:INTROnoncentralHermitianYangMills} only admits the trivial solution (corresponding to the orbit of $\Phi=0$).
\end{obs}

Regarding the moment map interpretation of \eqref{Eq:INTROCoupledHYMHequations}, it does not seem possible to realise the coupled Hermitian Yang--Mills--Hodge equations as a moment map equation --- even in simple cases, such as the case of extensions \cite[Section 2.5]{SteveOscar}. The best we can achieve with the usual notion of moment map is to interpret just the first equation of \eqref{Eq:INTROCoupledHYMHequations} as a moment map equation for the action of $\mathcal{G}_Q$ (the gauge group of the smooth $Q$-reduction $E_Q\subset E_H$) on the space of Chern--Singer pairs (cf. \cite[Lemma 2.13]{SteveOscar}). However, even in the finite-dimensional case the usual notion of moment map is unsatisfactory when dealing with actions of non-reductive groups. In \cite{BercziKirwan}, Bérczi and Kirwan introduce a generalization of the usual moment map (called \textit{$\Omega$-moment map}) which is tailored to the non-reductive situation, and they use it to prove an analogue of the Kempf--Ness theorem for actions of non-reductive groups under some technical assumptions \cite[Theorem 1.1]{BercziKirwan} (see also \cite[Section 6.4]{Hoskins}). This suggests that the natural moment map interpretation of \eqref{Eq:INTROCoupledHYMHequations} should involve an infinite-dimensional version of the $\Omega$-moment map of Bérczi--Kirwan instead, a fact further supported by the striking analogy between the description of the gauge group of $E_H$ as a semidirect product $\mathcal{G}_H\cong \mathcal{G}_L\ltimes \Gamma(E_L(U))$ and the usual algebraic Levi decomposition $P=L\ltimes U$. Indeed, we have the following result.

\begin{teorema*}[{Theorem \ref{Theorem:CHYMHareOmegaMomentMap}}]
    The coupled Hermitian Yang--Mills--Hodge equations \eqref{Eq:INTROCoupledHYMHequations} are $\Omega$-moment map equations for the holomorphic action of $\mathcal{G}_H\cong \mathcal{G}_L\ltimes \Gamma(E_L(U))$ on the space of Chern--Singer pairs.
\end{teorema*}

To the best of our knowledge, this is the first instance of the notion of $\Omega$-moment map appearing both in an infinite-dimensional setting and in the context of gauge theory. The previous theorem is the natural generalization of the Atiyah--Bott--Donaldson moment map interpretation of the Hermitian Yang--Mills equation to the non-reductive setting.

After introducing and establishing some basic facts about our three generalizations, we finally turn to answering Question \ref{Question:WhatAboutNonReductives} for all three generalizations when $H=P$ is a parabolic subgroup of $G$. We introduce three sets of stability conditions (respectively, semistability and polystability) adapted to the objects that are parametrized by each of our three equations (Definitions \ref{Def:NonReductiveStability}, \ref{Def:LubkeTelemanStabilityForPairs} and \ref{Def:cStabilityForPairs}). For the pairs $(\check{J},\xi)$ given by a holomorphic structure on the $G$-extension of $E_P$ and the corresponding section of $E_G/P$ the stability conditions that we consider are a particular instance of the general stability conditions introduced by Lübke and Teleman \cite[Definitions 3.2.12 and 3.2.17]{LubkeTeleman} --- which include also the stability condition for simple pairs first introduced by Mundet i Riera \cite[Definition 2.16]{MundetiRiera}. We then show that, under the correspondence between the objects, all three sets of stability (respectively, semistability and polystability) conditions are equivalent. From the equivalence between the stability conditions and the equations, and invoking Mundet i Riera's \cite[Theorem 2.19]{MundetiRiera}) and Lübke and Teleman's \cite{LubkeTeleman} Hitchin--Kobayashi correspondence, we arrive at the central result of the paper.

\begin{teorema*}[{Theorems \ref{Thm:HitchinKobayashincHermitianYangMills}}, \ref{Thm:HitchinKobayashiHermitianYangMillsHiggs} and \ref{Thm:HitchinKobayashiCoupledHermitianYangMillsHodge}]

Under certain positivity conditions on the free parameters, there are Hitchin--Kobayashi correspondences between the existence of solutions to the equations \eqref{Eq:INTROnoncentralHermitianYangMills}, \eqref{Eq:INTROHermitianYangMillsHiggs} and \eqref{Eq:INTROCoupledHYMHequations} within a fixed gauge-equivalence class and the polystability conditions introduced in Definitions \ref{Def:NonReductiveStability}, \ref{Def:LubkeTelemanStabilityForPairs} and \ref{Def:cStabilityForPairs} respectively. Moreover, the solutions are unique up to unitary gauge transformation within the fixed gauge-equivalence class.
\end{teorema*}

As a straightforward consequence of the previous theorem, it follows that the moduli space of solutions to each of the equations up to unitary gauge transformation is in bijection with the corresponding moduli spaces of polystable objects.

Regarding these moduli spaces, an important question that we do not address in this work is their algebro-geometric construction. Moduli spaces of vector and principal bundles are typically constructed using Geometric Invariant Theory (GIT for short), see for instance \cite{SchmittBook,Schmitt}. Although classical GIT may still allow us to construct the moduli spaces that arise when considering Question \ref{Question:WhatAboutNonReductives} in some particular instances (cf. \cite[Section 5]{DUWExtensions} and \cite[Section 7]{BradlowGomez}), it is not expected to work in general. In the past two decades, a framework known as \textit{non-reductive GIT} has been developed to extend GIT to problems involving actions of non-reductive groups, in particular moduli problems --- a brief up-to-date account of non-reductive GIT is available at \cite{Hoskins}. We expect non-reductive GIT to provide an algebraic counterpart to our gauge-theoretical approach to the moduli problem of classifying principal bundles with a non-reductive structure group when the base space $X$ is a smooth projective variety.

The paper is organized as follows: Section \ref{SectionExtensions} is devoted to the study of extensions of vector bundles, since this example provides adequate motivation and intuition for the rest of the paper. This section is based on \cite{SteveOscar,DUWExtensions} and includes no new material, but we emphasize the aspects which will play a role in the coming sections. In Section \ref{Section:HolomorphicStructures} we study holomorphic structures on smooth bundles with an arbitrary connected complex linear algebraic group in terms of its smooth reduction to a Levi subgroup. In Section \ref{SectionConnectionsHoloStrs} we use the characterization of holomorphic structures in the previous section to provide two different generalizations of the Chern--Singer correspondence. Section \ref{SectionNoncentralHYM} introduces the non-central Hermitian Yang--Mills equation. We study some of its basic properties and establish the moment map interpretation. In Section \ref{Section:HermitianYangMillsHiggs} we study the Hermitian Yang--Mills--Higgs equation and establish its equivalence with the non-central Hermitian Yang--Mills equation. In Section \ref{Section:CoupledHYMHodge} we introduce the coupled Hermitian Yang--Mills--Hodge system of equations. We prove the equivalence with the non-central Hermitian Yang--Mills equation and the section ends with the proof that the coupled Hermitian Yang--Mills--Hodge equations are a system of $\Omega$-moment map equations. Finally, in Section \ref{Section:StabilityAndHKcorrespondence} we introduce the stability conditions for the different set of objects that we consider in this paper and prove Hitchin--Kobayashi correspondences between polystable objects and the three equations that we have introduced. For the convenience of the reader, Section \ref{Appendix} consists of an appendix that gathers some background material on Lie theory and parabolic subgroups that is referenced throughout the text.
\\ 

\noindent\textbf{Acknowledgements.} 
We warmly thank Miguel González, Jochen Heinloth and Gergely Bérczi for useful discussions and shared insights, especially with regards to Section \ref{Section:StabilityAndHKcorrespondence}. The main results of this paper were announced during talks given by the second author at the ICTS program `Geometric Structures and Stability', held in Bengaluru in February 2026, and at the `Conference on Algebraic and Differential Geometry — Shanghai 2026', held in Shanghai in June 2026. The second author gratefully acknowledges the organizing committees of both events and the fellow participants for their insightful questions and comments, as well as ICTS Bengaluru, Feishu and ShanghaiTech University for their hospitality. This research has been partially supported by grants PID2022-141387NB-C21, i-Link25127 (CSIC) and grant CEX2023-001347-S funded by MICIU/AEI/10.13039/501100011033. The second author is supported by grant CEX2019-000904-S-20-2 funded by MCIN/AEI/10.13039/501100011033. 
\\ 

\noindent\textbf{AI disclosure.}
All the mathematical ideas, arguments, proofs and writing in the paper were carried out without the aid of AI tools. The freely available versions of GPT-6 and Gemini 3 (as integrated in the Google browser) were used sporadically for the purpose of reference searching.

\section{Extensions of vector bundles}\label{SectionExtensions}

For convenience, we let $X$ be a compact $n$-dimensional Kähler manifold with Kähler form $\omega$ such that the volume of $X$ is normalized to $2\pi$ throughout this section. In the context of extensions of vector bundles it is natural to introduce the equations as equations for Hermitian metrics instead of equations for connections, hence we will follow this approach in this section. 

\subsection{Holomorphic structures and connections}\label{Section:HoloStrsForExtensions}

Let $\pazocal{E}\xrightarrow{}X$ be a holomorphic vector bundle over $X$, and assume that there is a holomorphic subbundle $\pazocal{E}_1\subset \pazocal{E}$. Defining the (holomorphic) quotient vector bundle $\pazocal{E}_2:=\pazocal{E}/\pazocal{E}_1$, we have a short exact sequence
\begin{equation}\label{Eq:ExtensionForEquations}
0\longrightarrow\pazocal{E}_1\longrightarrow\pazocal{E}\longrightarrow\pazocal{E}_2\longrightarrow 0,
\end{equation}
i.e., an \textit{extension of $\pazocal{E}_2$ by $\pazocal{E}_1$}, or simply an \textit{extension of holomorphic vector bundles}.

We denote by $E$ the smooth bundle underlying the holomorphic bundle $\pazocal{E}$, and $\overline{\partial}_E$ the Dolbeault operator in $E$ inducing the holomorphic structure given by $\pazocal{E}$ --- and similarly for the rest of the bundles.

Consider a smooth splitting $E\cong E_1\oplus E_2$ of the sequence \eqref{Eq:ExtensionForEquations} (this always exists, e.g., by choosing a Hermitian metric $h$ in $E$), which we fix for the rest of the section. With respect to this splitting, the holomorphic structure on $\pazocal{E}$ can be written as

\begin{equation}\label{Eq:OG_splitting}
    \overline{\partial}_E=\begin{pmatrix}
        \overline{\partial}_{E_1} & \Phi\\
        0 & \overline{\partial}_{E_2}
    \end{pmatrix},
\end{equation}
where $\overline{\partial}_{E_1}$ and $\overline{\partial}_{E_2}$ are the holomorphic structures on $E_1$ and $E_2$ respectively, and 
\begin{equation*}
    \Phi\in \Omega^{0,1}(X,\text{Hom}(E_2,E_1))
\end{equation*}
can be identified with the second fundamental form of $\pazocal{E}_1$ inside $\pazocal{E}$ (see \cite[Section 1.6]{KobVectBund}).

Let $h$ be a Hermitian metric in $E$ such that the splitting $E\cong E_1\oplus E_2$ above and the splitting induced by the metric $h$ coincide. The Chern connection induced by $h$ and the holomorphic structure on \eqref{Eq:OG_splitting} is 
\begin{equation}\label{Eq:ChernConnectionForExtensions}
    D_h=\begin{pmatrix}
        D_{h_1} & \Phi\\
        -\Phi^* & D_{h_2}
    \end{pmatrix}.
\end{equation}

It is apparent from the expression above that the Chern connection $D_h$ is completely specified by $D_{h_1}$, $D_{h_2}$ and $\Phi$ (in fact, the Hermitian metric $h$ is also completely specified by the induced metrics $h_1$ and $h_2$ and a choice of splitting $E\cong E_1\oplus E_2$). Moreover, the Dolbeault operator associated to $D_h$ is integrable if and only if both $D_{h_1}$ and $D_{h_2}$ have associated integrable Doulbeault operators and $\Phi$ satisfies 
\begin{equation}\label{Eq:CocycleConditionForPhi}
    \overline{\partial}_{\Hom(E_2,E_1)}\Phi=0.
\end{equation}

We can think of this equivalence as the analogue of the Chern correspondence for extensions.

\begin{obs}[Principal bundle interpretation]\label{Rmk:PplbundleInterpretationExtensions}\em
    The frame bundle of $\pazocal{E}$ admits a reduction of structure group to a principal $P$-bundle $E_P$, where $P$ is the maximal parabolic subgroup of $GL_r(\C)$ given by
\begin{equation*}
    P:=\left\{\begin{pmatrix}
        L_1 & W\\
        0 & L_2
    \end{pmatrix}:L_1\in GL_{r_1}(\C),L_2\in GL_{r-r_1}(\C)\right\}\subset GL_r(\C)
\end{equation*}
--- where $r:=\text{rank}(E)$ and $r_1:=\text{rank}(E_1)$.

The unipotent radical

\begin{equation*}
    U=\left\{\begin{pmatrix}
        \mathbf{I}_{r_1} & W\\
        0 & \mathbf{I}_{r-r_1}
    \end{pmatrix}:W\in \text{Mat}_{r_1,(r-r_1)}(\C)\right\},
\end{equation*}
is an abelian, complex, connected and normal subgroup of $P$, and the \textit{Levi subgroup}
\begin{equation}\label{Eq:LeviSubgroupForExtensions}
    L=\left\{\begin{pmatrix}
        L_1 & 0\\
        0 & L_2
    \end{pmatrix}:L_1\in GL_{r_1}(\C),L_2\in GL_{r-r_1}(\C)\right\} 
\end{equation}
is a connected complex subgroup of $P$ such that $P=L\ltimes U$.

It can be checked that
\begin{equation}\label{Eq:PhiExtensionsLivesInRightPlace}
    \Omega^{0,1}\left(X,E_L(\mathfrak{u})\right)\cong \Omega^{0,1}(X,\text{Hom}(E_2,E_1))
\end{equation}
--- where $E_L(\mathfrak{u}):=E_L\times_{\Ad}\mathfrak{u}$ is the associated vector bundle by the adjoint representation of $L$ on $\mathfrak{u}$ --- and, furthermore, $\overline{\partial}_E$ and $\overline{\partial}_{E_1}\oplus\overline{\partial}_{E_2}$ endow $E_P$ and $E_L$ respectively with holomorphic structures.
\end{obs}

Let $\mathcal{G}_E$ be the (complex) gauge group of $E$ or \textit{group of gauge transformations} --- this is, the group of smooth bundle automorphisms of $E$ ---, and denote similarly $\mathcal{G}_{E_1}$ and $\mathcal{G}_{E_2}$ the gaugue groups of $E_1$ and $E_2$ respectively. Given the splitting $E\cong E_1\oplus E_2$, we consider the subgroup $\mathcal{G}_P\subset \mathcal{G}_E$ given by 
\begin{equation}\label{Eq:GaugeTransformations}
    \mathcal{G}_{P}:=\left\{g=\begin{pmatrix}
        g_1 & \alpha\\
        0 & g_2
    \end{pmatrix}\in\mathcal{G}_E  : g_1\in\mathcal{G}_{E_1},g_2\in\mathcal{G}_{E_2}\text{  and  } \alpha\in\Omega^0(X,\Hom(E_2,E_1))\right\}.
\end{equation}

The subgroup $\mathcal{G}_P$ can be identified with the semidirect product
\begin{equation*}
    \mathcal{G}_P=\left(\mathcal{G}_{E_1}\times \mathcal{G}_{E_2}\right)\ltimes \Omega^{0}(X,\Hom(E_2,E_1)),
\end{equation*}
with the identification 
\begin{equation}\label{Eq:IndentificationUnipotentGaugeRadical}
    \Omega^{0}(X,\Hom(E_2,E_1))\cong \left\{\begin{pmatrix}
        \mathbf{I}_{1} & \alpha\\
        0 & \mathbf{I}_{2}
    \end{pmatrix}\in \mathcal{G}_P : \alpha\in\Omega^0(X,\Hom(E_2,E_1))\right\}.
\end{equation}

Let $\text{Ext}(E_1,E_2)$ the set of holomorphic structures on $E$ that arise from an extension such as \eqref{Eq:ExtensionForEquations} --- i.e., the holomorphic structures $\overline{\partial}_E$ on $E$ which are written as in \eqref{Eq:OG_splitting} ---, where $\pazocal{E}_1$ and $\pazocal{E}_2$ have fixed underlying bundles $E_1$ and $E_2$ respectively; and $\text{Ext}(\pazocal{E}_1,\pazocal{E}_2)$ the set of holomorphic structures on $E$ that arise as extensions such as \eqref{Eq:ExtensionForEquations}, with the holomorphic structures on the bundles $\pazocal{E}_1$ and $\pazocal{E}_2$ fixed. Note that the groups $\mathcal{G}_P$ and $\Omega^{0}(X,\Hom(E_2,E_1))$ --- with the identification given in \eqref{Eq:IndentificationUnipotentGaugeRadical} --- act on $\text{Ext}(E_1,E_2)$ and $\text{Ext}(\pazocal{E}_1,\pazocal{E}_2)$ respectively by the restriction of the usual action of $\mathcal{G}_{E}$ on the space of pairs $(E,\overline{\partial}_E)$. In particular,
\begin{equation}\label{Eq:GaugeLActionOnExtensions}
    \begin{pmatrix}
        g_1 & 0\\
        0 & g_2
    \end{pmatrix}\cdot \begin{pmatrix}
        \overline{\partial}_{E_1} & \Phi\\
        0 & \overline{\partial}_{E_2}
    \end{pmatrix}=\begin{pmatrix}
        g_1\overline{\partial}_{E_1}g_1^{-1} & g_1\Phi g_2^{-1}\\
        0 & g_2\overline{\partial}_{E_2}g_2^{-1}
    \end{pmatrix}
\end{equation}
and
\begin{equation}\label{Eq:GaugeUnipotentActionOnExtensions}
    \alpha\cdot \begin{pmatrix}
        \overline{\partial}_{E_1} & \Phi\\
        0 & \overline{\partial}_{E_2}
    \end{pmatrix}=\begin{pmatrix}
        \overline{\partial}_{E_1} & \Phi-\overline{\partial}_{\Hom(E_2,E_1)}\alpha\\
        0 & \overline{\partial}_{E_2}
    \end{pmatrix}.
\end{equation}

\begin{obs}\em\label{Rmk:WeakEquivalenceExtensions}
    In \cite{SteveOscar}, the following equivalence relation in $\text{Ext}(E_1,E_2)$ is introduced (see \cite[Definition/Lemma 4.2]{SteveOscar}): Let $\pazocal{E}$ and $\pazocal{E}'$ be two holomorphic vector bundles which are extensions belonging to $\text{Ext}(E_1,E_2)$. The extensions are said to be \textit{weakly equivalent} (and denoted $\pazocal{E}\sim\pazocal{E}'$) if there is a commutative diagram
    \begin{center}
    \begin{tikzcd}
    0\arrow{r}{}
    &\pazocal{E}_1\arrow{r}{}\arrow{d}{g_1}
    &\pazocal{E}\arrow{r}{}\arrow{d}{g}
    &\pazocal{E}_2\arrow{r}{}\arrow{d}{g_2}
    &0\\
    0 \arrow{r}{}
    &\pazocal{E}_1'\arrow{r}{}
    &\pazocal{E}'\arrow{r}{}
    &\pazocal{E}_2'\arrow{r}{}
    &0,
    \end{tikzcd}
    \end{center}
    where $g_1$, $g$ and $g_2$ are gauge transformations of the corresponding underlying smooth complex vector bundles. It is apparent that two extensions in $\text{Ext}(E_1,E_2)$ are weakly equivalent if and only if they lie in the same $\mathcal{G}_P$-orbit.
\end{obs}

Let $\mathcal{C}_{E_1}$ and $\mathcal{C}_{E_2}$ be the spaces of holomorphic structures on $E_1$ and $E_2$ respectively. There is a natural map
\begin{equation}\label{Eq:InducedHoloStrsExtensions}
    \Lambda:\text{Ext}(E_1,E_2)\xrightarrow{}\mathcal{C}_{E_1}\times \mathcal{C}_{E_2}
\end{equation}
given by sending a holomorphic structure $\overline{\partial}_E$ in $E$ to the pair of holomorphic structures $(\overline{\partial}_{E_1},\overline{\partial}_{E_2})$ induced by $\overline{\partial}_E$ once it is written as \eqref{Eq:OG_splitting} --- note that, if $\pazocal{E}_1=(E_1,\overline{\partial}_{E_1})$ and $\pazocal{E}_2=(E_2,\overline{\partial}_{E_2})$, then $\text{Ext}(\pazocal{E}_1,\pazocal{E}_2)=\Lambda^{-1}(\overline{\partial}_{E_1},\overline{\partial}_{E_2})$. As a consequence of \eqref{Eq:GaugeLActionOnExtensions} and \eqref{Eq:GaugeUnipotentActionOnExtensions}, the map $\Lambda$ descends to a map
\begin{equation}\label{Eq:InducedGaugedHoloStrsExtenions}
    \Lambda_{\mathcal{G}}:\faktor{\text{Ext}(E_1,E_2)}{\mathcal{G}_P}\xrightarrow{}\faktor{\mathcal{C}_{E_1}\times \mathcal{C}_{E_2}}{\mathcal{G}_{E_1}\times \mathcal{G}_{E_2}},
\end{equation}
where the action of $\mathcal{G}_{E_1}\times \mathcal{G}_{E_2}$ on $\mathcal{C}_{E_1}\times \mathcal{C}_{E_2}$ is the diagonal action.

From the previous discussion, together with condition \eqref{Eq:CocycleConditionForPhi}, we can prove the following (see also \cite[Section 4.1]{SteveOscar}).

\begin{prop}\label{Prop:ExtensionsFibreCohomology}
    Let $\overline{\partial}_E\in \emph{\text{Ext}}(\pazocal{E}_1,\pazocal{E}_2)$. The map $\overline{\partial}_E\mapsto \Phi$ induces one-to-one correspondences
    \begin{equation*}
        \faktor{\emph{\text{Ext}}(\pazocal{E}_1,\pazocal{E}_2)}{\Omega^0(X,\emph{\Hom}(E_2,E_1))}\cong H^{0,1}(X,\emph{\Hom}(E_2,E_1))
    \end{equation*}
    and 
    \begin{equation*}
        \Lambda_{\mathcal{G}}^{-1}(\mathcal{G}_{E_1}\cdot \overline{\partial}_{E_1},\mathcal{G}_{E_2}\cdot \overline{\partial}_{E_2})\cong \faktor{H^{0,1}(X,\emph{\Hom}(E_2,E_1))}{\mathcal{G}_{E_1}\times \mathcal{G}_{E_2}},
    \end{equation*}
    where $H^{0,1}(X,\emph{\Hom}(E_2,E_1))$ is the first Dolbeault cohomology group for $(0,i)$ forms.
\end{prop}

Note that the action of $\mathcal{G}_{E_1}\times \mathcal{G}_{E_2}$ on $H^{0,1}(X,{\Hom}(E_2,E_1))$ is induced by the action $(g_1,g_2)\cdot \Phi:=g_1\Phi g_2^{-1}$ of $\mathcal{G}_{E_1}\times \mathcal{G}_{E_2}$ on $\Omega^{0,1}(X,{\Hom}(E_2,E_1))$.

\subsection{Metric equations}

A natural analogue of the Hermitian Yang--Mills equation for extensions of vector bundles, introduced in \cite{SteveOscar}, is the equation for a Hermitian metric $h$ given by
 
\begin{equation}\label{Eq:BadOmegaMomentMapEquationExtensions}
    \Lambda F_h=\begin{pmatrix}
        -i\tau_1\mathbf{I}_1 & 0\\
        0 & -i\tau_2\mathbf{I}_2
    \end{pmatrix}
\end{equation}
for some real constants $\tau_1,\tau_2\in\R$ (where $\mathbf{I}_1$ and $\mathbf{I}_2$ denote the identities in $\text{End}(E_1)$ and $\text{End}(E_2)$ respectively). We refer to \eqref{Eq:BadOmegaMomentMapEquationExtensions} as the \textit{non-central Hermitian Yang--Mills equation}. 

Note that the right-hand side of \eqref{Eq:BadOmegaMomentMapEquationExtensions} depends on the splitting $E\cong E_1\oplus E_2$, and (as stated above) we require this splitting to be the compatible with the one induced by the metric $h$ itself. More precisely, let $\pi_h:E\xrightarrow{}E$ the map that projects $E$ onto $E_1$ induced by the metric $h$, and let $\pi_h^{\perp}:=(\mathbf{I}-\pi_h)$ the corresponding projection of $E$ onto $E_2$ --- where $\mathbf{I}$ denotes the identity map $E\xrightarrow{}E$. Then the non-central Hermitian Yang--Mills equation \eqref{Eq:BadOmegaMomentMapEquationExtensions} can be rewritten as
\begin{equation}\label{Eq:DefHEintermsofprojections}
    \left\{\begin{array}{ll}
          \Lambda F_{h} = -i\tau_1\pi_h-i\tau_2\pi_h^{\perp}
          \\ \\
          \pi_h^{\perp} \overline{\partial}_E\pi_h=0.
    \end{array}\right.
\end{equation}

\begin{obs}\em
The second equation in \eqref{Eq:DefHEintermsofprojections} is equivalent to the condition that the inclusion $\pazocal{E}_1\subset \pazocal{E}$ be a holomorphic map, or alternatively, that $\pazocal{E}$ be a holomorphic extension of $\pazocal{E}_2$ by $\pazocal{E}_1$ as defined in \eqref{Eq:ExtensionForEquations} --- which, of course, was implicitly assumed when formulating \eqref{Eq:BadOmegaMomentMapEquationExtensions}. In terms of principal bundles, this means that the $P$-bundle $E_P$ that is obtained as a reduction of the structure group of the frame bundle of $\pazocal{E}$ from $GL_n(\C)$ to $P$ has a holomorphic structure such that the reduction itself is holomorphic (see Section \ref{SectionConnectionsHoloStrs} for the general formulation).
\end{obs}

Daskalopoulos, Uhlenbeck and Wentworth also consider the non-central Hermitian Yang--Mills equation, as written in \eqref{Eq:DefHEintermsofprojections} (see \cite[Equation (1.4)]{DUWExtensions}). Recall that the degree of $E$ with respect to $\omega$ is defined as
\begin{equation}\label{Eq:DegreeForVectorBundles}
    \deg(E):=\int_Xc_1(E,h)\wedge\omega^{[n-1]},
\end{equation}
where $\omega^{[k]}:=\omega^k/k!$ for any positive integer $k$ --- and since $\omega$ is Kähler, by Chern--Weil theory $\deg(E)$ is independent of the metric $h$. Using the fact that $\pi_h+\pi_h^{\perp}=\mathbf{I}$, together with the identity
\begin{equation*}
    \rk(E_1)\tau_1+\rk(E_2)\tau_2=\deg(E)
\end{equation*}
--- which follows from taking the trace and integrating over $X$ in either \eqref{Eq:BadOmegaMomentMapEquationExtensions} or the first equation in \eqref{Eq:DefHEintermsofprojections} --- they rewrite \eqref{Eq:DefHEintermsofprojections} as 

\begin{equation}\label{Eq:NEWDefHEintermsofprojections}
    \left\{\begin{array}{cc}
          \Lambda F_{h}-i\alpha\pi_h = -i\left(\dfrac{\rk(E_1)}{\rk(E)}\alpha+\mu\right)\mathbf{I}
          \\ \\
          \pi_h^{\perp} \overline{\partial}_E\pi_h=0,
    \end{array}\right.
\end{equation}
where $\alpha:=\tau_2-\tau_1$ and $\mu:=\deg(E)/\rk(E)$ (\cite[Equations (1.10)]{DUWExtensions}). Observe that the value of $\mu$ (the slope of the bundle) is a topological invariant of the bundle, whereas $\alpha$ is a free parameter.

Finally, writing the Chern connection on $\pazocal{E}$ in terms of the splitting $E\cong E_1\oplus E_2$ explicitly (as in \eqref{Eq:ChernConnectionForExtensions}) the equations \eqref{Eq:BadOmegaMomentMapEquationExtensions} and \eqref{Eq:NEWDefHEintermsofprojections} are equivalent to the system
\begin{equation}\label{Eq:GoodOmegaMomentMapEquations}
    \left\{\begin{array}{cc}
          \Lambda(F_{h_1}-\Phi\wedge \Phi^*) = -i\tau_1\mathbf{I}_1
          \\ \\
          \Lambda(F_{h_2}-\Phi^*\wedge \Phi) = -i\tau_2\mathbf{I}_2
          \\ \\ \overline{\partial}_{\Hom(E_2,E_1)}^{*,(h_1,h_
          2)}\Phi= 0,
    \end{array}\right.
\end{equation}
where the unknowns are a pair of Hermitian metrics $h_1$ and $h_2$ on $E_1$ and $E_2$ --- respectively --- and the $(0,1)$ Higgs field $\Phi$ (see \cite[Proposition 4.13]{SteveOscar} and \cite[Proposition 1.5]{DUWExtensions}).

Observe that the system above can be understood as a system that couples the usual Hermitian Yang--Mills terms in $\pazocal{E}_1$ and $\pazocal{E}_2$ respectively with the harmonicity equation for $\Phi$, where the coupling terms are given by $\Phi\wedge\Phi^*$ and $\Phi^*\wedge\Phi$. The set of equations \eqref{Eq:GoodOmegaMomentMapEquations} are obtained, roughly speaking, by projecting equation \eqref{Eq:BadOmegaMomentMapEquationExtensions} onto the Lie algebra of $\mathcal{G}_P$ --- and noting that the extra equation lost upon projecting is redundant. 

Additionally, \cite{DUWExtensions} and \cite{SteveOscar} offer symplectic interpretations of \eqref{Eq:NEWDefHEintermsofprojections} and \eqref{Eq:GoodOmegaMomentMapEquations} respectively, whereby the left-hand side of the first equation in \eqref{Eq:NEWDefHEintermsofprojections} and the first two equations in \eqref{Eq:GoodOmegaMomentMapEquations} are identified with moment maps (see \cite[Section 1.3]{DUWExtensions} and \cite[Section 2.5]{SteveOscar}).

\subsection{Stability and Hitchin--Kobayashi correspondence}

As in the vector bundle case, the existence of solutions to the equations above is related to a certain notion of stability. In the case of extensions, the appropriate stability condition depends on a real parameter $\alpha$.

Given two short exact sequences of coherent sheaves (or \textit{extensions of coherent sheaves})
\begin{equation}\label{Eq:ModelExtension}
0\longrightarrow\pazocal{E}_1\longrightarrow\pazocal{E}\longrightarrow\pazocal{E}_2\longrightarrow0
\end{equation}
and 
\begin{equation*}
0\longrightarrow\pazocal{E}'_1\longrightarrow\pazocal{E}'\longrightarrow\pazocal{E}'_2\longrightarrow0,
\end{equation*}
a \textit{morphism} between them is defined by three sheaf morphisms $(f_1,F,f_2)$ that make the diagram
\begin{center}
    \begin{tikzcd}
    0\arrow{r}{}
    &\pazocal{E}_1\arrow{r}{}
    &\pazocal{E}\arrow{r}{}
    &\pazocal{E}_2\arrow{r}{}
    &0\\
    0 \arrow{r}{}
    &\pazocal{E}_1'\arrow{r}{}\arrow{u}{f_1}
    &\pazocal{E}'\arrow{r}{}\arrow{u}{F}
    &\pazocal{E}_2'\arrow{r}{}\arrow{u}{f_2}
    &0
    \end{tikzcd}
\end{center}
commute. If the three morphisms are injective, we say the the extension below is a \textit{subextension} of the extension above. Even if the extension above is an extension of holomorphic vector bundles --- identified with locally-free coherent sheaves ---, it is convenient to consider as subextensions all short exact sequences of coherent sheaves with an injective morphism as above.

\begin{definiciones}\label{Defs:AlphaStability}\em Let $e$ be an extension of holomorphic vector bundles as in \eqref{Eq:ModelExtension}.
\begin{itemize}
    \item For every $\alpha\in\R$, the \textit{$\alpha$-slope} of $e$ is 
    \begin{equation*}
        \mu_{\alpha}(e):=\mu(\pazocal{E})-\alpha\frac{\rk(\pazocal{E}_2)}{\rk(\pazocal{E})}.
    \end{equation*}

    \item The extension $e$ is said to be \textit{$\alpha$-stable} (respectively, \textit{$\alpha$-semistable}) if for every subextension $e'$ of $e$,
    \begin{equation*}
        \mu_{\alpha}(e')<\mu_{\alpha}(e) \quad \text{(respectively, $\mu_{\alpha}(e')\leq\mu_{\alpha}(e)$)}.
    \end{equation*}
    
    The extension $e$ is said to be \textit{$\alpha$-polystable} if it splits as a direct sum of $\alpha$-stable extensions of holomorphic vector bundles, all with the same $\alpha$-slope.
\end{itemize}
\end{definiciones}

Taking the value of the parameter $\alpha=\tau_2-\tau_1$ and assuming that $\alpha>0$, both \cite{SteveOscar} and \cite{DUWExtensions} prove a \textit{Hitchin--Kobayashi correspondence} for extensions. This is, they prove that a given extension admits a solution to \eqref{Eq:BadOmegaMomentMapEquationExtensions}, \eqref{Eq:NEWDefHEintermsofprojections} or \eqref{Eq:GoodOmegaMomentMapEquations} if and only if the extension is $\alpha$-polystable (see \cite[Proposition 3.8 and Theorem 3.9]{SteveOscar} and \cite[Theorem 3.1]{DUWExtensions}).

\section{Holomorphic structures and reductions to a Levi subgroup}\label{Section:HolomorphicStructures}

Let $H$ be a connected complex linear algebraic group, not necessarily reductive. We let $U\trianglelefteq H$ be the unipotent radical of $H$ and choose a Levi subgroup $L\subseteq H$ (which always exists, as a result of the algebraic Levi decomposition \cite[Theorem VI.4]{OnishchikVinberg}), hence $H=L\ltimes U$. Although the focus of subsequent sections will be on parabolic subgroups, the results of this section work for a general connected complex linear algebraic group $H$ which is not necessarily reductive, hence we work in this greater generality\footnote{In fact, although we will not use this here, for the results in this section it is enough to assume that $H$ is a connected complex Lie group with a connected subgroup $L\subseteq H$ and a connected normal subgroup $U\trianglelefteq H$ diffeomorphic to $\C^n\cong \R^{2n}$ for some positive integer $n$ such that $H=L\ltimes U$ and $U$. For instance, for any connected complex Lie group $H$, since we can trivially write $H=\left\{1\right\}\ltimes H$, we can use the result of this sections to study the holomorphic structures on trivial smooth $H$-bundles over a complex manifold (see e.g. \cite{Laubinger} for a discussion of this topic from a perspective similar to ours).}.

\subsection{Reduction to a Levi subgroup and the gauge group}

Consider a smooth principal $H$-bundle $E_H\xrightarrow{}X$ --- where, throughout this section, it is enough to consider that $X$ is a smooth manifold. The unipotent radical $U$ is isomorphic to its Lie algebra $\mathfrak{u}$ (as affine algebraic varieties) via the exponential map (\cite[Theorem 3.3.6.7]{OnishchikVinberg}), so in particular $U$ is diffeomorphic to $\C^n\cong \R^{2n}$ for some positive integer $n$. As a consequence of this and \cite[Theorem I.5.7]{KobayashiNomizu}, there exists a smooth section of the bundle $E_H/L\xrightarrow{}X$ (note that there is a diffeomorphism $H/L\cong U$); this is, by \cite[Proposition I.5.6]{KobayashiNomizu}), a smooth reduction of structure group $\sigma_L:E_L\subseteq E_H$ of $E_H$ to $L$ --- which we fix for the remainder of this section.

\begin{lema}\label{Lemma:PbundleIsUtrivial}
    The total space $E_H$ of the smooth $H$-bundle $E_H\xrightarrow{}X$ is diffeomorphic (as a smooth manifold) to $E_L\times U$. 
\end{lema}
\begin{proof}
    By \cite[Proposition I.5.5]{KobayashiNomizu}, there is a smooth bundle isomorphism (of $L$-bundles) $E_H/U\cong E_L$. The quotient map $E_H\xrightarrow{}E_H/U$ defines $E_H$ as a $U$-bundle with base manifold $E_H/U$, so after composing with the previous isomorphism we see that $E_H$ is a smooth $U$-bundle with base space $E_L$. The reduction $\sigma_L:E_L\subseteq E_H$ is a global section of this bundle, hence by \cite[I.8.3]{Steenrod} the $U$-bundle $E_H\xrightarrow{}E_L$ is trivial. In particular, this means that there is a diffeomorphism $E_L\times U\cong E_H$.
\end{proof}

Let $\pi_L$ be the projection $\pi_L:E_L\xrightarrow{}X$ --- i.e., the projection that defines $E_L$ as a principal bundle. We can endow $E_L\times U$ with the structure of a principal $L\ltimes U$-bundle over $X$. Indeed, we define a projection $\pi:E_L\times U\xrightarrow{}X$ by $\pi(e,u)=\pi_L(e)$ for all $(e,u)\in E_L\times U$; as well as a right $L\ltimes U$-action on $E_L\times U$
\begin{equation}\label{Eq:DefinitionOfAction}
    (e,u)\cdot (l,v):=(e\cdot l,l^{-1}ulv)
\end{equation}
for all $(e,u)\in E_L\times U$ and $(l,v)\in L\ltimes U$. It is straightforward to check that this gives a well-defined action which is furthermore free and fibre-wise transitive, and that the projection is invariant under this action. Moreover, using the fact that $E_L$ is a principal bundle over $X$ --- concretely, the fact that $E_L$ admits $L$-equivariant local trivializations --- , we can build $L\ltimes U$-equivariant local trivializations for $E_L\times U$. This proves that $E_L\times U\xrightarrow{\pi}X$ is a smooth principal $L\ltimes U$-bundle --- and, moreover, that $E_L\subseteq E_L\times U$ is an $L$-reduction of this bundle.

\begin{cor}\label{Cor:PbundleasLUbundle}
    The smooth $L\ltimes U$-bundle $E_L\times U\xrightarrow{\pi}X$ defined above is isomorphic (as a smooth $L\ltimes U$-bundle) to $E_H$.
\end{cor}

\begin{proof}
    A simple proof follows by comparing the transition functions in a common local trivialization. Alternatively, note that (with the projection and the $L\ltimes U$-action on $E_L\times U$ defined above) the diffeomorphism $E_H\cong E_L\times U$ given in Lemma \ref{Lemma:PbundleIsUtrivial} is $L\ltimes U$-equivariant and commutes with the projections onto $X$ defining the principal bundle structure, so by \cite[Theorem 4.3.2]{Husemoller} it is an $L\ltimes U$-bundle isomorphism.
\end{proof}

We can use the description of $E_H\xrightarrow{}X$ given by Corollary \ref{Cor:PbundleasLUbundle} to obtain a description of its gauge group in terms of the gauge group of the reduction $E_L$. Let $\mathcal{G}_H$ and $\mathcal{G}_L$ be the gauge groups of $E_H$ and $E_L$ respectively, and $\Gamma(E_L(U))$ the set of smooth sections of the associated bundle $E_L(U):=E_L\times_{\Ad}U$ by the adjoint action of $L$ on $U$. Recall that $\Gamma(E_L(U))$ is in one-to-one correspondence with the set of smooth maps from $E_L$ to $U$ which are right $L$-equivariant, which we denote again by $\Gamma(E_L(U))$ abusing notation.

\begin{prop}\label{Prop:GaugeGroupIsASemidirectProduct}
    Let $\gamma$ be the right action of $\mathcal{G}_L$ on $\Gamma(E_L(U))$ given by precomposing the corresponding map from $E_L$ to $U$ with an element of the gauge group of $E_L$. Then
    \begin{equation*}
        \mathcal{G}_H\cong \mathcal{G}_L\prescript{}{\gamma}{\ltimes} \Gamma(E_L(U))
    \end{equation*}
\end{prop}

\begin{proof}
We identify, using Corollary \ref{Cor:PbundleasLUbundle}, $\mathcal{G}_H$ with the gauge group of $E_L\times U\xrightarrow{\pi}X$; this is, the group of $L\ltimes U$-equivariant bundle automorphisms of $E_L\times U\xrightarrow{\pi}X$. Hence, given any $g\in\mathcal{G}_H$, this gauge transformation is identified with a map
\begin{equation*}
    \begin{aligned}
    g:E_{L}\times U & \longrightarrow E_{L}\times U \\
      (e,u)         & \longmapsto g(e,u)=(g_1(e,u),g_2(e,u)),
    \end{aligned}
\end{equation*}
where $g_1$ and $g_2$ denote the projections of $g$ onto $E_L$ and $U$ respectively.

Let $g\in\mathcal{G}_H$ as above. Since $g$ is $L\ltimes U$-equivariant, in particular it is $U$ and $L$-equivariant (with respect to the restricted actions), hence by $U$-equivariance, 
\begin{equation}\label{Eq:UequivarianceGaugeTransformation}
    g(e,u)=g((e,1)\cdot u)=g(e,1)\cdot u=(g_1(e,1),g_2(e,1) u).
\end{equation}

Defining $\hat{g}:E_L\xrightarrow{}E_L$ and $f:E_L\xrightarrow{}U$ by
\begin{equation*}
    \hat{g}(e):=g_1(e,1)\quad \text{and}\quad f(e):=g_2(e,1)
\end{equation*}
it follows from \eqref{Eq:UequivarianceGaugeTransformation} that $g(e,u)=(\hat{g}(e),f(e) u)$ for all $e\in E_L$ and $u\in U$. Furthermore, imposing $L$-equivariance, it follows that
\begin{equation*}
    g(e,u)\cdot l=(\hat{g}(e)\cdot l,l^{-1}f(e)ul)
\end{equation*}
must be equal to
\begin{equation*}
    g((e,u)\cdot l)=g(e\cdot l,l^{-1}ul)=(\hat{g}(e\cdot l),f(e\cdot l)l^{-1}ul),
\end{equation*}
which happens if and only if $\hat{g}(e\cdot l)=\hat{g}(e)\cdot l$ (this is, $\hat{g}$ is $L$-equivariant) and $f(e\cdot l)=l^{-1}f(e)l$ (this is, $f\in \Gamma(E_L(U))$) for all $e\in E_L$, $l\in L$ and $u\in U$. It is straightforward to check that once $U$-equivariance and $L$-equivariance of $g$ have been imposed, $L\ltimes U$-equivariance follows. Finally, let $g,g'\in \mathcal{G}_H$ with $g(e,u)=(\hat{g}(e),f(e)u)$ and $g'(e,u)=(\hat{g}'(e),f'(e)u)$ for all $e\in E_L$ and $u\in U$. Then
\begin{equation}\label{Eq:ProductInTheGaugeGroup}
    g g'(e,u)=(\hat{g}\hat{g}'(e), f(\hat{g}'(e))f'(e)u).
\end{equation}

This proves that $\hat{g}\in \mathcal{G}_L$ and that, for the right-action
\begin{equation*}
    \begin{aligned}
    \gamma:\mathcal{G}_L & \longrightarrow \text{Aut}(\Gamma(E_L(U))) \\
      \hat{g}         & \longmapsto [f\mapsto f\circ\hat{g}],
    \end{aligned}
\end{equation*}
we have $\mathcal{G}_H=\mathcal{G}_L \prescript{}{\gamma}{\ltimes} \Gamma(E_L(U))$, as we wanted to prove.
\end{proof}

\subsection{Holomorphic structures}
Let $X$ be a complex manifold, $H$ a connected complex linear algebraic group and $E_H\xrightarrow{}X$ be a smooth principal $H$-bundle.

Let us recall the differential-geometric definition of an \textit{(almost) holomorphic structure} on a principal bundle (see, e.g. \cite{Sandon,LubkeTeleman,Teleman}).

\begin{definicion}\label{Def:HoloStructure}\em
An \textit{almost holomorphic structure} on a smooth principal $H$-bundle $E_H\xrightarrow{}X$ --- where $H$ stands for a complex Lie group --- is an almost complex structure $J$ on $E_H$ --- viewed as a smooth manifold --- which makes the $H$-action $E_H\times H\xrightarrow{}E_H$ and the projection $E_H\xrightarrow{}X$ almost holomorphic. A \textit{holomorphic structure} on $E_H\xrightarrow{}X$ is an almost holomorphic structure which is integrable.
\end{definicion}

The existence (and choice) of a holomorphic structure on the smooth principal bundle $E_H\xrightarrow{}X$ is equivalent to the existence (and choice) of a holomorphic $H$-bundle over $X$ --- in the usual sense of having holomorphic transition functions --- with $E_H\xrightarrow{}X$ as its underlying smooth principal bundle. The set of all almost holomorphic structure on the $H$-bundle $E_H$ will be denoted $\mathcal{C}_H$, while the set of holomorphic structure will be denoted by $\mathcal{C}_H^{\text{int}}$.

\begin{obs}\em\label{Rmk:HolomorphicFibrations}
    More generally, given a smooth fibration $f:F\xrightarrow{}X$ over $X$ with complex fibres, an (almost) \textit{holomorphic structure} is an (almost) complex structure on the total space $F$ which makes $f$ holomorphic and which is compatible with the complex structure on the fibres. Clearly, a smooth fibration over $X$ with complex fibres together with a holomorphic structure defines a holomorphic fibration in the usual sense, and viceversa. 
\end{obs}

Given a smooth $L$-reduction $E_L\subseteq E_H$, the isomorphism $E_L\cong E_H/U$ in Lemma \ref{Lemma:PbundleIsUtrivial} defines a map
\begin{equation}\label{Eq:ProjectionOfHolomorphicStructures}
    \Lambda:\mathcal{C}_H^{\text{int}}\xrightarrow{}\mathcal{C}_L^{\text{int}}.
\end{equation}

We are interested in classifying the almost holomorphic structures on a given smooth $H$-bundle $E_H\xrightarrow{}X$ in terms of the induced almost holomorphic structure on $E_L$, which amounts to studying the generic fibre of the map $\Lambda$ in \eqref{Eq:ProjectionOfHolomorphicStructures}. To do so, we will make use of the bundle isomorphism between $E_H$ and $E_L\times U\xrightarrow{\pi}X$ given in Corollary \ref{Cor:PbundleasLUbundle}. Under this isomorphism, an almost holomorphic structure on $E_H$ is given by a family of maps
\begin{equation}
    J_{(e,u)}:T_eE_L\oplus T_uU\xrightarrow{}T_eE_L\oplus T_uU,
\end{equation}
which can thus be identified with a matrix operator
\begin{equation}\label{Eq:FirstMatrixFormOfJ}
    J_{(e,u)}=\begin{pmatrix}
        \hat{J}_e && \tilde{j}_{(e,u)} \\
        j_{(e,u)} && I_{u}
    \end{pmatrix}
\end{equation}
for all $(e,u)\in E_L\times U$ --- where $\hat{J_e}:T_eE_L\xrightarrow{}T_eE_L$, $\tilde{j}_{(e,u)}:T_uU\xrightarrow{}T_eE_L$, $j_{(e,u)}:T_eE_L\xrightarrow{}T_uU$ and $I_u:T_uU\xrightarrow{}T_uU$.

\begin{lema}
    Let $J$ be an almost holomorphic structure on $E_{H}$, with matrix representation given as in \eqref{Eq:FirstMatrixFormOfJ}. For any given $e\in E_L$ and $u\in U$ as above, $\tilde{j}_{(e,u)}=0$.
\end{lema}

\begin{proof}
    It is enough to prove that the image of $J_{(e,u)}|_{T_uU}$ is contained in $T_uU$ for any $e\in E_L$ and $u\in U$. Consider --- for any given $e\in E_L$ and $u\in U$ --- the map 
    \begin{equation*}
        R^{(e,u)}:U\xrightarrow{}E_{L\ltimes U};v\mapsto (e,uv).
    \end{equation*}

    Note that $R^{(e,u)}=(c_e,\ell_u)$, where $c_e:U\xrightarrow{}E_L$ is the constant map with value $e$ and $\ell_u:U\xrightarrow{}U$ is the left translation in $U$ by $u$. As such, the image of the differential $(R^{(e,u)})_{*,v}$ is precisely $\{0\}\oplus T_{uv}U\subset T_eE_L\oplus T_{uv}U$ for any $v\in U$. Since $R^{(e,u)}$ is the restriction of the $L\ltimes U$ action on $E_L\times U$, the almost-holomorphicity of the action means
    \begin{equation*}
        J_{(e,u)}\circ (R^{(e,1)})_{*,u}(B)=(R^{(e,1)})_{*,u}\circ J_{U,u}(B)\subset \{0\}\oplus T_uU
    \end{equation*}
    for any $B\in T_1U$, and so $J_{(e,u)}(T_uU)\subseteq T_uU$ for all $e\in E_L$ and $u\in U$.
\end{proof}

As a consequence of the previous lemma, we can rewrite \eqref{Eq:FirstMatrixFormOfJ} as
\begin{equation}\label{Eq:MatrixFormOfJIsLowerTriang}
    J_{(e,u)}=\begin{pmatrix}
        \hat{J}_e && 0 \\
        j_{(e,u)} && I_{u}.
    \end{pmatrix}
\end{equation}
for all $(e,u)\in E_L\times U$.

\begin{prop}\label{Prop:ClassificationAlmostHoloStr}
    Let $E_H\xrightarrow{}X$ be a smooth $H$-bundle, and let $E_L\subseteq E_H$ be a fixed smooth $L$-reduction. Then, under the isomorphism in Corollary \ref{Cor:PbundleasLUbundle}, any almost holomorphic structure $J\in \mathcal{C}_H$ is given by
    \begin{equation}\label{Eq:RewrittenJForIntegrability}
    J_{(e,u)}=\begin{pmatrix}
        \hat{J}_e && 0 \\
        -2J_{U,u}(r_{u})_{*,1}\Phi_e && J_{U,u}
    \end{pmatrix},
    \end{equation}
    where $\hat{J}$ is the induced almost holomorphic structure on $E_L$ under the diffeomorphism in Lemma \ref{Lemma:PbundleIsUtrivial}, $J_U$ is the natural complex structure in the unipotent radical $U$, $r_u$ denotes the right-multiplication by $u$ in $U$ and $\Phi\in\Omega^{0,1}(X,E_L(\mathfrak{u}))$ --- where $E_L(\mathfrak{u}):=E_L\times_{\Ad}\mathfrak{u}$.
\end{prop}

\begin{proof}
    To prove Proposition \ref{Prop:ClassificationAlmostHoloStr}, it suffices to impose the conditions that define an almost holomorphic structure (see Definition \ref{Def:HoloStructure}) to the family of maps given in \eqref{Eq:MatrixFormOfJIsLowerTriang}.

    By hypothesis we may assume that the value of $J_{(e,u)}$ varies smoothly over $(e,u)\in E_L\times U$ --- hence also the value of the maps in each of the entries of the matrix \eqref{Eq:MatrixFormOfJIsLowerTriang}. To prove that this defines an almost complex structure it suffices to impose that $J^2=-\id_{TE_H}$, which is readily seen to be equivalent to the conditions $\hat{J}^2=-\id_{TE_L}$, $I^2=-\id_{TU}$ and 
    \begin{equation}\label{Eq:ACSConstraintOnj}
    j_{(e,u)}\circ \hat{J}_{e}+I_u\circ j_{(e,u)}=0
    \end{equation}
    for all $e\in E_L$ and $u\in U$. In particular, $\hat{J}$ defines an almost complex structure on $E_L$ and $I$ an almost complex structure on $U$. It is again straightforward to see that the condition that the projection $\pi:E_L\times U\xrightarrow{}X$ be almost holomorphic is equivalent to the condition that projection $\pi_L:E_L\xrightarrow{}X$ be almost holomorphic once we endow $E_L$ with the almost holomorphic structure $\hat{J}$.

    It remains only to impose the condition that the action $R:(E_L\times U)\times (L\ltimes U)\xrightarrow{}E_L\times U$ be almost holomorphic. For every $(e,u,l,v)\in (E_L\times U)\times(L\ltimes U)$ the differential of the action, which is a map $R_{*,(e,u,l,v)}: T_eE_L\oplus T_uU\oplus T_lL\oplus T_vU\xrightarrow{} T_{el}E_L\oplus T_{l^{-1}ulv}U$, can be written in matrix notation as
    \begin{equation}\label{Eq:Matrix_rep_R*}
    R_{*,(e,u,l,v)}=\begin{pmatrix}
        (\hat{R}_{l})_{*,e} & 0 & (\hat{R}^{e})_{*,l} & 0\\
        0 & (r_v\circ \Ad_{l^{-1}})_{*,u} & 0 & (\ell_{l^{-1}ul})_{*,v}
    \end{pmatrix}
    \end{equation}
    --- as a consequence of the definition of the action \eqref{Eq:DefinitionOfAction} and Leibniz's formula for the differential of a map defined in a product manifold (see for instance \cite[Proposition I.1.4]{KobayashiNomizu}) ---, where we have used the following notation:
    \begin{itemize}
    \item $\hat{R}_l:E_L\xrightarrow{}E_L$ is given by $\hat{R}_l(e):=el$ --- right multiplication of an element in $E_L$ by a fixed element in $L$ ---,

    \item $\hat{R}^e:L\xrightarrow{}E_L$ is $\hat{R}^e(l):=el$ --- the action of any element of $L$ on a fixed element in $E_L$ ---, 

    \item $r_v:U\xrightarrow{}U$, with $r_v(u):=uv$ --- right translation by $v\in U$ in $U$ ---,

    \item $\ell_v:U\xrightarrow{}U$, with $\ell_v(u):=vu$ --- left translation by $v\in U$ in $U$ ---, and

    \item $\Ad_l:U\xrightarrow{}U$, with $\Ad_l(u):=lul^{-1}$ --- the adjoint action (on the left) of $l$ on $U$,
    \end{itemize}
    for any $e\in E_L$, $u,v\in U$ and $l\in L$. 

    Using \eqref{Eq:Matrix_rep_R*}, we deduce that the condition that the action be almost holomophic is equivalent to the equations
    \begin{equation}\label{Eq:PseudoholomorphicityJhat1}
\hat{J}_{el}\circ (\hat{R}_l)_{*,e}=(\hat{R}_l)_{*,e}\circ \hat{J}_e
\end{equation}

\begin{equation}\label{Eq:PseudoholomorphicityJhat2}
    \hat{J}_{el}\circ (\hat{R}^e)_{*,l}=(\hat{R}^e)_{*,l}\circ J_{L,l}
\end{equation}

\begin{equation}\label{Eq:PseudoAdtensoriality}
    j_{(el,l^{-1}ulv)}\circ (\hat{R}_l)_{*^,e}=(r_v\circ \Ad_{l^{-1}})_{*,u}\circ j_{(e,u)}
\end{equation}

\begin{equation}\label{Eq:ClinearityofAd}
    I_{l^{-1}ulv}\circ (r_v\circ \Ad_{l^{-1}})_{*,u}=(r_v\circ \Ad_{l^{-1}})_{*,u}\circ I_u   
\end{equation}

\begin{equation}\label{Eq:Horizontalityofphi}
    j_{(el,l^{-1}ulv)}\circ (\hat{R}^e)_{*,l}=0
\end{equation}

\begin{equation}\label{Eq:DefinitionI}
    I_{l^{-1}ulv}\circ (\ell_{l^{-1}ul})_{*,v}=(\ell_{l^{-1}ul})_{*,v}\circ J_{U,v}
\end{equation}
for all $e\in E_L$, $u,v\in U$ and $l\in L$, where $J_L$ and $J_U$ are the complex structures in the complex Lie groups $L$ and $U$ respectively. 

Again by Leibniz's formula, the equations \eqref{Eq:PseudoholomorphicityJhat1} and \eqref{Eq:PseudoholomorphicityJhat2} are equivalent to the condition that the right action of $L$ on $(E_L,\hat{J})$ be almost holomorphic. This, together with the conditions derived above, shows that $\hat{J}$ is an almost holomorphic structure on $E_L$; in fact, from \eqref{Eq:MatrixFormOfJIsLowerTriang} we deduce that $\hat{J}$ is equal to the almost holomorphic structure induced by $J$ on $E_L$ by the diffeomorphism $E_L\cong E_H/U$. 

Regarding equation \eqref{Eq:DefinitionI}, taking $v=1$ shows that $I=J_U$; this is, the complex structure $I$ on $U$ is just the natural complex structure $J_U$ that it carries as a subgroup of $H$. Once we have shown this, equations \eqref{Eq:DefinitionI} and \eqref{Eq:ClinearityofAd} are equivalent to the left and right translations in $U$ and the adjoint action of $L$ on $U$ being holomorphic maps --- but this is trivially true, by definition, once we know that $I=J_U$.

As for equation \eqref{Eq:PseudoAdtensoriality}, let us first consider the case where $l=1\in L$. In that case, \eqref{Eq:PseudoAdtensoriality} becomes
\begin{equation}
    j_{(e,uv)}=(r_v)_{*,u}\circ j_{(e,u)}
\end{equation}
for all $u,v\in U$ and $e\in E_L$. In particular, this means that $j_{(e,u)}=(r_u)_{*,1}\circ j_{(e,1)}$; thus it suffices to know $j_{(e,1)}$ for all $e\in E_L$ to know the whole family $j_{(e,u)}$. We can define a $1$-form $\phi\in\Omega^1(E_L,\mathfrak{u})$ by $\phi_e:=j_{(e,1)}$ for all $e\in E_L$. Equation \eqref{Eq:PseudoAdtensoriality} for $u=v=1\in U$ is now rewritten as
\begin{equation}\label{Eq:PseudoAdForvisuis1}
    \phi_{el}\circ(\hat{R}_l)_{*,e}=(\Ad_{l^{-1}})_{*,1}\circ \phi_e
\end{equation}
for all $e\in E_L$ and $l\in L$, or equivalently $(\hat{R}_l)^*\phi=\Ad_{l^{-1}}\cdot \phi$, which is the exactly condition that $\phi\in \Omega^1(E_L,\mathfrak{u})$ be right-equivariant with respect to the adjoint representation of $L$ on $\mathfrak{u}$. A further application of the chain rule shows that \eqref{Eq:PseudoAdtensoriality} for generic values of $e\in E_L$, $u,v\in U$ and $l\in L$ is equivalent to \eqref{Eq:PseudoAdForvisuis1} and $j_{(e,u)}=(r_u)_{*,1}\circ j_{(e,1)}$, hence \eqref{Eq:PseudoAdForvisuis1} imposes no further constraints.

Considering equation \eqref{Eq:Horizontalityofphi}, if we substitute $u=v=1\in U$ and $l=1\in L$ in \eqref{Eq:Horizontalityofphi}, we have
\begin{equation}\label{Eq:HorizontalityEquation}
    \phi_e\circ (\hat{R}^e)_{*,1}=0
\end{equation}
for all $e\in E_L$. Observe that $(\hat{R}^e)_{*,1}$ is an isomorphism from $\mathfrak{l}:=T_1L$ onto the vertical subspace of $E_L$ at $e\in E_L$ (see for example \cite[Proposition 27.18]{Tu}). Since \eqref{Eq:HorizontalityEquation} is valid for all $e\in E_L$, this means that $\phi$ vanishes on all vertical vectors; this is, that $\phi$ is a horizontal $\mathfrak{u}$-valued $1$-form. Again, a standard computation using the chain rule shows that \eqref{Eq:Horizontalityofphi} imposes no further conditions.

Finally, the only condition left to impose is \eqref{Eq:ACSConstraintOnj}. When $u=1\in U$, this condition reads $\phi_e\circ\hat{J}_e=-i\phi_e$ for all $e\in E_l$. This means that $\phi$ is $\C$-antilinear with respect to the almost holomorphic structure $\hat{J}$. Consequently, $\phi$ belongs to the space of right-equivariant horizontal forms in $\Omega^{0,1}(E_L,\mathfrak{u})$, denoted $\Omega^{0,1}_{\Ad}(E_L,\mathfrak{u})$, which is canonically isomorphic to $\Omega^{0,1}(X,E_L(\mathfrak{u}))$ (see for instance \cite[Theorem 31.9]{Tu}). Once again, equation \eqref{Eq:ACSConstraintOnj} can be seen to impose no further restrictions.

Defining (for later convenience) the form $\Phi\in \Omega^{0,1}_{\Ad}(E_L,\mathfrak{u})$ as the rescaling of $\phi$ given by $\phi=-2i\Phi$, the result follows.
\end{proof}

Let $M$ be a smooth manifold and $G$ be a Lie group with Lie algebra $\mathfrak{g}$. We define a bracket in the space $\Omega^1(M,\mathfrak{g})$ of $1$-forms with values in the Lie algebra $\mathfrak{g}$, 
\begin{equation*}
    [\cdot,\cdot]:\Omega^1(M,\mathfrak{g})\times \Omega^1(M,\mathfrak{g})\xrightarrow{}\Omega^2(M,\mathfrak{g}),
\end{equation*}
by
\begin{equation}\label{Eq:BracketOnForms}
        [\alpha,\beta](X,Y)=[\alpha(X),\beta(Y)]-[\alpha(Y),\beta(X)]
\end{equation}
for all $\alpha,\beta\in\Omega^1(M,\mathfrak{g})$ and any pair of vector fields $X,Y$ in $M$. 

Moreover, if $\Phi\in \Omega^{0,1}(X,E_L(\mathfrak{u}))$, using the almost holomorphic structure $\hat{J}$ we can define $\overline{\partial}_{\hat{J}}\Phi\in\Omega^{0,2}(X,E_L(\mathfrak{u}))$ as the projection onto the $(0,2)$ part of $d\Phi$ --- where $d$ here is the usual exterior derivative on forms. 

\begin{teorema}\label{Thm:IdentificationOfHoloStrs}
    Under the same conditions of Proposition \ref{Prop:ClassificationAlmostHoloStr}, the almost holomorphic structure $J\in\mathcal{C}_H$ is integrable if and only if $\hat{J}\in\mathcal{C}_L$ is integrable and 
    \begin{equation}\label{Eq:MaurerCartanForPhi}
        \overline{\partial}_{\hat{J}}\Phi-\frac{1}{2}[\Phi,\Phi]=0.
    \end{equation}
\end{teorema}

\begin{proof}
    As a preliminary observation, note that since the almost holomorphic structure $\hat{J}$ on $E_L$ coincides (under the smooth isomorphism $E_L\cong E_H/U$ in Lemma \ref{Lemma:PbundleIsUtrivial}) with the one induced by $J$ on $E_H/U$, it follows that the integrability of $\hat{J}$ is a necessary condition for the integrability of $J$.
    
    We will prove Theorem \ref{Thm:IdentificationOfHoloStrs} by showing that the Nijenhuis tensor of $J$, $N_J$, vanishes if and only if $\hat{J}$ is integrable and \eqref{Eq:MaurerCartanForPhi} is satisfied\footnote{Recall that, by the Newlander--Nirenberg theorem \cite{NewlanderNirenberg} (see \cite[Theorem IX.2.5]{KobayashiNomizuII}), an almost complex structure $J$ on a smooth manifold $M$ is integrable if and only if its \textit{Nijenhuis tensor} $N_J$ --- defined as
    \begin{equation*}
        N_J(X_1,X_2):=[X_1,X_2]-[JX_1,JX_2]+J[JX_1,X_2]+J[X_1,JX_2]
    \end{equation*}
    for all vector fields $X_1$ and $X_2$ in $M$ --- is everywhere vanishing.}. To do so, first observe that, given any two smooth manifolds $M$ and $N$, any vector field in the product manifold $M\times N$ is locally given by a linear combination of elements of the form $(X_1,X_2)$, where $X_1$ is a vector field in $M$ and $X_2$ is a vector field in $N$; moreover, the bracket of vector fields for pairs as above is given by
    \begin{equation}\label{Eq:BracketOnPairs}
        [(X_1,Y_1),(X_1,Y_2)]:=([X_1,X_2],[Y_1,Y_2])
    \end{equation}
    for all $X_1,X_2$ vector fields in $M$ and $Y_1,Y_2$ vector fields in $N$. Secondly, if $H$ is a Lie group and $\mathfrak{h}$ is its Lie algebra (identified with $T_1H$), then there is a bundle isomorphism $H\times \mathfrak{h}\cong TH$ given by sending each pair $(h,A)$ (for any $h\in H$ and $A\in\mathfrak{h}$) to $(r_h)_{*,1}(A)$. This means that right-invariant vector fields in $H$ span the set of all vector fields in $H$.

    Let us identify the total space of $E_H$ with $E_L\times U$ (following the identification in Corollary \ref{Cor:PbundleasLUbundle}). By the previous remarks, in order to show that the Nijenhuis tensor $N_J$ vanishes it is enough to show that
    \begin{equation}\label{Eq:NijenhuisVanishingCondition}
    N_J((\hat{X},(r_{\bullet})_{*,1}A),(\hat{Y},(r_{\bullet})_{*,1}B))=0
    \end{equation}
    for all pairs of vector fields $\hat{X},\hat{Y}$ on $E_L$, and pairs of elements $A,B\in \mathfrak{u}$ --- where $(r_{\bullet})_{*,1}A$ (respectively, $(r_{\bullet})_{*,1}B$) denotes the right-invariant vector field in $U$ whose value at the identity is $A$ (respectively, $B$). 

    During the computations, we will need the following lemma, whose proof is standard (cf. \cite[Exercise 8-24]{Lee} and \cite[Exercise 3.16]{Warner}).

    \begin{lema}\label{Lemma:RightInvariantBracket}
    Let $H$ be a Lie group, with Lie algebra $\mathfrak{h}$. We denote by $r_h:H\to H$ the right-translation in $H$ by $h\in H$; and given an element $A\in \mathfrak{h}$, we denote the corresponding right-invariant vector field in $H$ by $(r_{\bullet})_{*,1}A$. Then
    \begin{equation*}
        (r_{\bullet})_{*,1}[A,B]=-[(r_{\bullet})_{*,1}A,(r_{\bullet})_{*,1}B]
    \end{equation*}
    for all $A,B\in\mathfrak{h}$.
    \end{lema}

    After a lengthy, but straightforward, computation (using \eqref{Eq:RewrittenJForIntegrability}, \eqref{Eq:BracketOnPairs} and Lemma \ref{Lemma:RightInvariantBracket}), we have
    \begin{align*}
    N_J((\hat{X},(r_{\bullet})&_{*,1}A),(\hat{Y},(r_{\bullet})_{*,1}B))=\\
    &\left(N_{\hat{J}}(\hat{X},\hat{Y}),(r_{\bullet})_{*,1}\left(-4[\Phi(\hat{X}),\Phi(\hat{Y})]-2i\Phi([\hat{J}\hat{X},\hat{Y}])-2i\Phi([\hat{X},\hat{J}\hat{Y}])\right)\right),
    \end{align*}
    where we have used that (by hypothesis) the complex structure $J_U$ is integrable. Furthermore, we observed at the beginning of the proof that the integrability of $\hat{J}$ is a necessary condition for the integrability of $J$ --- which also follows from the previous equality. Thus, we may also assume henceforth that $N_{\hat{J}}=0$. 
    
    From \eqref{Eq:BracketOnForms}, we deduce that $-4[\Phi(\hat{X}),\Phi(\hat{Y})]=-2[\Phi,\Phi](\hat{X},\hat{Y})$. Using that $\overline{\partial}_{\hat{J}}\Phi$ is a $(0,2)$ form --- thus, $\mathbb{C}$-antilinear on both entries --- and the identity $\overline{\partial}_{\hat{J}}\Phi(\hat{X},\hat{Y})=-\Phi(\hat{X},\hat{Y})$ (see e.g. \cite[Appendix A.3]{Laubinger}), it follows that
    \begin{equation*}
    -2i\Phi([\hat{J}\hat{X},\hat{Y}])=2i\overline{\partial}_{\hat{J}}\Phi(\hat{J}\hat{X},\hat{Y})=2\overline{\partial}_{\hat{J}}\Phi(\hat{X},\hat{Y})
    \end{equation*}
    and
    \begin{equation*}
    -2i\Phi([\hat{X},\hat{J}\hat{Y}])=2i\overline{\partial}_{\hat{J}}\Phi(\hat{X},\hat{J}\hat{Y})=2\overline{\partial}_{\hat{J}}\Phi(\hat{X},\hat{Y}).
    \end{equation*}

    Gathering all the previous results and assumptions, we have
    \begin{equation}\label{Eq:FinalNJExpression}
    N_J((\hat{X},(r_{\bullet})_{*,1}A),(\hat{Y},(r_{\bullet})_{*,1}B))=\left(0,\frac{1}{4}(r_{\bullet})_{*,1}\left(\overline{\partial}_{\hat{J}}\Phi-\frac{1}{2}[\Phi,\Phi]\right)(\hat{X},\hat{Y})\right),
    \end{equation}
    and since a right-invariant vector field in a Lie group vanishes if and only if it vanishes at the identity, \eqref{Eq:FinalNJExpression} proves that $N_J=0$ if and only if $N_{\hat{J}}=0$ and \eqref{Eq:MaurerCartanForPhi} holds. 
\end{proof}

Theorem \ref{Thm:IdentificationOfHoloStrs} solves the problem of identifying the fibre of the map $\Lambda:\mathcal{C}_H^{\text{int}}\xrightarrow{}\mathcal{C}_L^{\text{int}}$ introduced in \eqref{Eq:ProjectionOfHolomorphicStructures}. As seen above, $\Lambda$ send every $J\in\mathcal{C}_H^{\text{int}}$ to $\hat{J}$; and for every $\hat{J}\in\mathcal{C}_L^{\text{int}}$ the fibre $\Lambda^{-1}(\hat{J})$ is identified with $Z^{0,1}(X,E_L(\mathfrak{u}))$, where
\begin{equation}\label{Eq:FibreOfTheProjectionOfHoloStrs}
        Z^{0,1}(X,E_L(\mathfrak{u})):=\left\{\Phi\in \Omega^{0,1}(X,E_L(\mathfrak{u})):\overline{\partial}_{\hat{J}}\Phi-\frac{1}{2}[\Phi,\Phi]=0 \right\}.
\end{equation}

Again, there is a natural isomorphism between $Z^{0,1}(X,E_L(\mathfrak{u}))$ and the subset $Z^{0,1}_{{\Ad}}(E_L,\mathfrak{u})\subset \Omega^{0,1}_{{\Ad}}(E_L,\mathfrak{u})$ of forms solving the corresponding Maurer--Cartan equation.

\begin{obs}\em

Given an almost complex manifold $(M,J)$, small deformations of its almost complex structure are in one-to-one correspondence with $(0,1)$-forms $s$ with values in $TM_{J}^{1,0}$, i.e. $s\in\Omega^{0,1}(M,TM^{1,0}_{\hat{J}})$. Moreover, if the original almost holomorphic structure $J$ is integrable, the integrability of the deformation is equivalent to $s$ being a solution to a certain Maurer--Cartan equation (see for example \cite[Section 6.1]{Huybrechts} or \cite[Section 14.1]{GrossHuybrechtsJoyce}). 

The theory of deformations of complex structures provides an interesting interpretation of Proposition \ref{Prop:ClassificationAlmostHoloStr} and Theorem \ref{Thm:IdentificationOfHoloStrs}. Given an almost holomorphic structure $J\in\mathcal{C}_H$, Proposition \ref{Prop:ClassificationAlmostHoloStr} implies that $J$ is a small deformation (in the sense above) of the almost complex structure $\hat{J}\oplus J_U$ in $E_L\times U$, where the corresponding $(0,1)$ form is given (up to a small abuse of notation) by $(r_{\bullet})_{*,1}\Phi$. If we assume that $\hat{J}$ is integrable, the integrability of $J$ is equivalent (as mentioned above) to $(r_{\bullet})_{*,1}\Phi$ being a solution to a certain Maurer--Cartan equation, which (using Lemma \ref{Lemma:RightInvariantBracket}) is proved to be equivalent to \eqref{Eq:MaurerCartanForPhi} --- this provides an alternative proof of Theorem \ref{Thm:IdentificationOfHoloStrs}. Hence, all holomorphic structures on $\mathcal{C}_H^{\text{int}}$ which have the same image $\hat{J}\in\mathcal{C}_L^{\text{int}}$ under the map $\Lambda$ introduced in \eqref{Eq:ProjectionOfHolomorphicStructures} can be understood as small deformations of the complex structure $\hat{J}\oplus J_U$ in $E_L\times U$. Furthermore, if the unipotent radical $U$ is abelian (hence $[\Phi,\Phi]=0$), the deformation can be interpreted as a first-order or infinitesimal deformation (see \cite{Huybrechts}) and in this case the corresponding $(0,1)$ form $(r_{\bullet})_{*,1}\Phi$ is a representative of the Kodaira--Spencer class of the deformation (in the sense of \cite[Definition 6.1.3]{Huybrechts}).

\end{obs}

\subsection{Action of the gauge group on holomorphic structures}

As usual, the gauge group $\mathcal{G}_H$ acts on $\mathcal{C}_H$ by conjugation. This is, given $g\in\mathcal{G}_H$ and $J\in\mathcal{C}_H$, we define a complex structure $g\cdot J$ on $E_H$ given by
\begin{equation}\label{Eq:ActionOnAHS}
    (g\cdot J)_{(e,u)}:=g_{*,g^{-1}(e,u)}\circ J_{g^{-1}(e,u)}\circ (g_{*,g^{-1}(e,u)})^{-1}
\end{equation}
for all $(e,u)\in E_{L\ltimes U}$. Since gauge transformations are equivariant bundle automorphism, it is clear that $g\cdot J\in\mathcal{C}_H$ --- i.e., $g\cdot J$ is an almost holomorphic structure ---; hence \eqref{Eq:ActionOnAHS} defines an action of  $\mathcal{G}_H$ on $\mathcal{C}_H$. Moreover, the Nijenhuis tensor of $g\cdot J$ is given by $N_{g\cdot J}=g_{*}(g^{-1})^{*}N_J$, thus the action of $\mathcal{G}_H$ on $\mathcal{C}_H$ given in \eqref{Eq:ActionOnAHS} descends to an action $\mathcal{G}_H$ on $\mathcal{C}^{\text{int}}_H$.

\begin{definicion}\label{Def:LogarithmicDerivative}\em
    Let $f\in C^{\infty}(M,G)$, where $M$ is a smooth manifold and $G$ is a Lie group. The (right) \textit{logarithmic derivative of $f$} is defined as the $1$-form $\delta(f)\in \Omega^1(M,\mathfrak{g})$ with values in the Lie algebra $\mathfrak{g}$ of $G$ given by
    \begin{equation*}
        \delta(f)_x:=(r_{f(x)^{-1}})_{*,f(x)}\circ f_{*,x}
    \end{equation*}
    for all $x\in G$. Moreover, if $M$ is an almost complex manifold, we define the \textit{holomorphic logarithmic derivative} of $f$, $\bar{\delta}(f)\in \Omega^{0,1}(M,\mathfrak{g})$, as the $(0,1)$ projection of $\delta(f)$. 
\end{definicion}

Given any function $f\in C^{\infty}(M,G)$, the right logarithmic derivative $\delta(f)$ is a solution of 
     \begin{equation*}
         d(\delta(f))-\frac{1}{2}[\delta(f),\delta(f)]=0
     \end{equation*}
(see \cite[Theorem 4.1.]{OnishchikCohomology}). If, furthermore, $M$ is almost complex, projecting the previous equality onto $\Omega^{0,1}(M,\mathfrak{g})$ it follows that
    \begin{equation*}
         \overline{\partial}(\overline{\delta}(f))-\frac{1}{2}[\overline{\delta}(f),\overline{\delta}(f)]=0.
     \end{equation*}

\begin{prop}\label{Prop:InducedActions}

Let the action of $\mathcal{G}_H$ on $\mathcal{C}_H$ be defined as in \eqref{Eq:ActionOnAHS}.
\begin{enumerate}
    \item The induced action of $\mathcal{G}_H$ on $\mathcal{C}_L$ is given by
    \begin{equation*}
        g\cdot \hat{J}:=\hat{g}\cdot \hat{J}
    \end{equation*}
    for all $g\in\mathcal{G}_H$ and $\hat{J}\in \mathcal{C}_L$ (respectively, $\mathcal{C}_L^{\text{int}}$), where $\hat{g}\in\mathcal{G}_L$ is image $g$ under the projection $\mathcal{G}_H\xrightarrow{}\mathcal{G}_L$ and $\hat{g}\cdot \hat{J}$ is defined by the same formula given in \eqref{Eq:ActionOnAHS}.

    \item The induced action of $\mathcal{G}_H$ on $\Omega^{0,1}_{\emph{\Ad}}(E_L,\mathfrak{u})$ is given by
    \begin{equation}
        (g\cdot \Phi)_{\hat{g}(e)}:=\bar{\delta}(f)_e(\hat{g}_{*,e})^{-1}+\emph{\Ad}_{f(e)}\cdot \Phi_e(\hat{g}_{*,e})^{-1}.
    \end{equation}
    for all $g\in\mathcal{G}_H$ and $\Phi\in\Omega^{0,1}(X,E_L(\mathfrak{u}))$, where $(\hat{g},f)\in \mathcal{G}_L{\ltimes} \Gamma(E_L(U))$ is the pair corresponding to $g\in\mathcal{G}_H$ under the isomorphism in Proposition \ref{Prop:GaugeGroupIsASemidirectProduct}.
\end{enumerate}
\end{prop}

\begin{proof}
    As a consequence of Proposition \ref{Prop:ClassificationAlmostHoloStr} (and Theorem \ref{Thm:IdentificationOfHoloStrs}), the induced actions are defined by requiring that
    \begin{equation}\label{Eq:DescendingOfActions}
    (g\cdot J)_{g(e,u)}=\begin{pmatrix}
        (g\cdot \hat{J})_{\hat{g}(e)} & 0\\
        -2I_{f(e)u}(r_u)_{*,1}(g\cdot \Phi)_{\hat{g}} & (g\cdot J_U)_{f(e)u}
        \end{pmatrix}.
    \end{equation}
    for all $g\in\mathcal{G}_H$, $J\in\mathcal{C}_H$ and $(e,u)\in E_L\times U\cong E_H$ --- where we have computed the value of $g\cdot J$ at $g(e,u)$ instead of $(e,u)$ to ease notation. To obtain an explicit formula for the actions is enough to compute the right-hand side of \eqref{Eq:ActionOnAHS} using the decomposition of $J$ given in Proposition \ref{Prop:ClassificationAlmostHoloStr} and compare it with \eqref{Eq:DescendingOfActions}.

    Using the chain rule and Leibniz's formula, we can write the differential of $g$ as the matrix
    \begin{equation}\label{Eq:DifferentialOfGaugeTransformation}
    g_{*,(e,u)}=\begin{pmatrix}
        \hat{g}_{*,e} & 0\\
        (r_u)_{*,f(e)}\circ f_{*,e} & (\ell_{f(e)})_{*,u}
    \end{pmatrix},
    \end{equation}
    whose inverse is given by   \begin{equation}\label{Eq:InvesrseOfDifferentialOfGaugeTransformation}
    (g_{*,(e,u)})^{-1}=\begin{pmatrix}
        (\hat{g}_{*,e})^{-1} & 0\\
        -(\ell_{f(e)^{-1}})_{f(e)u}\circ(r_u)_{*,f(e)}\circ f_{*,e}\circ (\hat{g}_{*,e})^{-1} & (\ell_{f(e)^{-1}})_{*,f(e)u}
    \end{pmatrix}
    \end{equation}
    for all $(e,u)\in E_L\times U$.

    After substituting in \eqref{Eq:ActionOnAHS} and doing standard simplifications, we have 
    \begin{equation}\label{Eq:FirstComputationInducedAction}
    (g\cdot J)_{g(e,u)}=\begin{pmatrix}
        \hat{g}_{*,e}\circ \hat{J}_e\circ (\hat{g}_{*,e})^{-1} & 0\\
        \beta_{(e,u)} & {J}_{U,f(e)u}
        \end{pmatrix},
    \end{equation}
    where the off-diagonal-term is given by
    \begin{align*}  
    &\beta_{(e,u)}=\\
    &(r_u)_{*,f(e)}f_{*,e}\hat{J}_e(\hat{g}_{*,e})^{-1}-2J_{U,f(e)u}(\ell_{f(e)})_{*,u}(r_u)_{*,1}\Phi_e(\hat{g}_{*,e})^{-1}-J_{U,f(e)u}(r_u)_{*,f(e)}f_{*,e}(\hat{g}_{*,e})^{-1}.
    \end{align*}

    Comparing \eqref{Eq:DescendingOfActions} and \eqref{Eq:FirstComputationInducedAction}, we immediately deduce the expression for the action of $\mathcal{G}_H$ on $\mathcal{C}_L$ (respectively, $\mathcal{C}_L^{\text{int}}$) --- and, moreover, that the induced action of $\mathcal{G}_H$ on the space of complex structures in $U$ is trivial, as expected. The expression for the action of $\mathcal{G}_H$ on $\Omega^{0,1}_{\Ad}(E_L,\mathfrak{u})$ also follows by comparing \eqref{Eq:DescendingOfActions} and \eqref{Eq:FirstComputationInducedAction} --- after some tedious, but standard, simplifications of the term $\beta_{(e,u)}$ using the chain rule of the differential of a composition and the identity $\delta(f)_e\hat{J}_e=i\delta^{1,0}(f)_e-i\bar{\delta}(f)_e$ for all $e\in E_L$.
\end{proof}

Since the action of $\mathcal{G}_H$ on $\mathcal{C}_H$ preserves the subset of holomorphic structures $\mathcal{C}_H^{\text{int}}$, the induced actions of $\mathcal{G}_H$ on $\mathcal{C}_L$ and $\Omega^{0,1}(X,E_L(\mathfrak{u}))$ given by Proposition \ref{Prop:InducedActions} preserve $\mathcal{C}^{\text{int}}_L$ and $Z^{0,1}(X,E_L(\mathfrak{u}))$ respectively.

\begin{obs}\label{Rmk:SemidirectProdAction}\em
    Due to the semidirect product structure of the gauge group $\mathcal{G}_H$ (Proposition \ref{Prop:GaugeGroupIsASemidirectProduct}), the action of $\mathcal{G}_H$ on $\Omega^{0,1}_{\Ad}(E_L,\mathfrak{u})$ induces two other actions (both of which preserve $Z^{0,1}_{\Ad}(E_L,\mathfrak{u})$):

    \begin{itemize}
        \item An action of $\mathcal{G}_L$ on $\Omega^{0,1}_{\Ad}(E_L,\mathfrak{u})$ given by 
        \begin{equation*}
            (\hat{g}\cdot \Phi)_{\hat{g}(e)}:= \Phi_e(\hat{g}_{*,e})^{-1}
        \end{equation*}
        for all $\hat{g}\in\mathcal{G}_L$ and $e\in E_L$.

        \item And an action of $\Gamma(E_L(U))$ on $\Omega^{0,1}_{\Ad}(E_L,\mathfrak{u})$
        \begin{equation*}
            (f\cdot \Phi)_{e}:=\bar{\delta}(f)_e+\Ad_{f(e)}\cdot \Phi_e,
        \end{equation*}
        for all $f\in \Gamma(E_L(U))$ and $e\in E_L$.
    \end{itemize}

    One can readily check that, as expected, the original action of $\mathcal{G}_H$ on $\Omega^{0,1}_{\Ad}(E_L,\mathfrak{u})$ is just the composition of the two actions above, meaning that for any $g\in \mathcal{G}_H$ such that $g(e,u)=(\hat{g}(e),f(e)u)$ for all $e\in E_L$ and $u\in U$ --- as in the proof of Proposition \ref{Prop:GaugeGroupIsASemidirectProduct} ---, we have
    \begin{equation*}
        (g\cdot \Phi)_{\hat{g}(e)}=(\hat{g}\cdot (f\cdot \Phi))_{\hat{g}(e)}.
    \end{equation*}
\end{obs}

Whenever $U$ is abelian, the induced action of $\Gamma(E_L(U))$ on $\Omega^{0,1}_{\Ad}(E_L,\mathfrak{u})$ is considerably simplified. This is a consequence of the fact that the exponential map $\exp:\mathfrak{u}\xrightarrow{}U$ is a group isomorphism if $U$ is abelian (see e.g.\cite[Section 3.2.2 Theorem 2]{OnishchikVinberg}) --- where we are considering $\mathfrak{u}$ as a group with addition. The exponential induces an isomorphism $\Gamma(E_L(U))\cong \Omega^0_{\Ad}(E_L,\mathfrak{u})$; explicitly, to every $f\in \Gamma(E_L(U))$ we assign the $\mathfrak{u}$-valued map $\alpha_f$ closing the diagram
\begin{center}
\begin{tikzcd}
{}
&\mathfrak{u}\arrow{d}{\text{exp}}\\
E_L\arrow{r}{f}\arrow{ur}{\alpha_f}
&U
\end{tikzcd}
\end{center}
--- hence $f=\exp\circ \alpha_f$.

\begin{lema}\label{Lemma:AbelianLogDerivativeIsDerivative}
    Let $f\in \Gamma(E_L(U))$ as above and $U$ be abelian. Then 
    \begin{equation*}
    \overline{\delta}(f)=\overline{\partial}_{\hat{J}}\alpha_f.
    \end{equation*}
\end{lema}

\begin{proof}
    Taking the differential of both sides of the identity $f=\exp\circ \alpha_f$ and using the chain rule, we prove (after some simplifications) that $\delta(f)=d\alpha_f$. Projecting onto the $(0,1)$ component in this equality yields the result.
\end{proof}

Noting, furthermore, that the adjoint action of $U$ onto itself is trivial whenever $U$ is abelian, we get the following simplification of Proposition \ref{Prop:InducedActions}.

\begin{cor}\label{Cor:InducedABELIANAction}
    Assume that $U$ is abelian. The action of $\Gamma(E_L(U))$ on $\Omega^{0,1}_{\Ad}(E_L,\mathfrak{u})$ induced by the action of $\mathcal{G}_H$ on $\mathcal{C}_H$ by conjugation \eqref{Eq:ActionOnAHS} is given by
    \begin{equation}
        f\cdot \Phi=\overline{\partial}_{\hat{J}}\alpha_f+\Phi
    \end{equation}
    for all $f\in \Gamma(E_L(U))$.
\end{cor}

The induced action of $\mathcal{G}_L$ on $\Omega^{0,1}_{\Ad}(E_L,\mathfrak{u})$ remains the same. Hence, by Remark \ref{Rmk:SemidirectProdAction}, Corollary \ref{Cor:InducedABELIANAction} is enough to recover the full action of $\mathcal{G}_H$ on $\Omega^{0,1}_{\Ad}(E_L,\mathfrak{u})$.

\subsection{Relation with non-abelian cohomology}\label{SectionNonAbelianCohomology}

Consider the map $\Lambda:\mathcal{C}^{\text{int}}_H\xrightarrow{}\mathcal{C}_L^{\text{int}}$ defined in \eqref{Eq:ProjectionOfHolomorphicStructures}. As a consequence of Proposition \ref{Prop:InducedActions}, gauge-equivalent holomorphic structures on $E_H$ are mapped to gauge-equivalent holomorphic structures on $E_L$; thus, $\Lambda$ descends to a map
\begin{equation}\label{Eq:InducedGaugeEqHoloStrs}
    \Lambda_{\mathcal{G}}:\faktor{\mathcal{C}_H^{\text{int}}}{\mathcal{G}_H}\xrightarrow{}\faktor{\mathcal{C}^{\text{int}}_L}{\mathcal{G}_L}.
\end{equation}

Given $\hat{J}\in \mathcal{C}^{\text{int}}_L$, and using the fact that the fibre $\Lambda^{-1}(\hat{J})\cong Z^{0,1}(X,E_L(\mathfrak{u}))$ (see \eqref{Eq:FibreOfTheProjectionOfHoloStrs}), from Proposition \ref{Prop:InducedActions} it also follows that there is an identification
\begin{equation}\label{Eq:FibreOfGaugedMap}
    \Lambda_{\mathcal{G}}^{-1}(\mathcal{G}_L\cdot \hat{J})\cong \faktor{Z^{0,1}(X,E_L(\mathfrak{u}))}{\mathcal{G}_H}=\faktor{(Z^{0,1}(X,E_L(\mathfrak{u}))/\Gamma(E_L(U)))}{\mathcal{G}_L}.
\end{equation}

\begin{obs}\em
    The maps $\Lambda$ and $\Lambda_{\mathcal{G}}$ above correspond to the maps (denoted by the same symbols) defined in \eqref{Eq:InducedHoloStrsExtensions} and \eqref{Eq:InducedGaugeEqHoloStrs} for extensions. For extensions, Proposition \ref{Prop:ExtensionsFibreCohomology} gives an interpretation of the fibre of $\Lambda_{\mathcal{G}}$ in terms of Dolbeault cohomology.
\end{obs}

If the unipotent radical $U$ is abelian, the interpretation of the fibre of $\Lambda_{\mathcal{G}}$ in terms of Dolbeault cohomology is straightforward. As a consequence of Corollary \ref{Cor:InducedABELIANAction}, 
    \begin{equation*}
        H^{0,1}(X,E_L(\mathfrak{u}))\cong \faktor{Z^{0,1}(X,E_L(\mathfrak{u}))}{\Gamma(E_L(U))},
    \end{equation*}
and the fibre of $\Lambda_{\mathcal{G}}$ is then obtained as the quotient of the Dolbeault cohomology group $H^{0,1}(X,E_L(\mathfrak{u}))$ under the induced $\mathcal{G}_L$-action --- see Remark \ref{Rmk:SemidirectProdAction}.

The fibre of $\Lambda_{\mathcal{G}}$ (and indeed the map itself) admits an interpretation in terms of cohomology even when the unipotent radical $U$ is not abelian. In our setting, the most convenient non-abelian cohomology theory was introduced by Onishchik in \cite{OnishchikCohomology}, which we briefly discuss. We refer to \cite{OnishchikCohomology} and \cite{OnishchikCohomologyAndSupermanifolds} for further details and proofs.

Let $\Gamma$ be a group. A group $G$ is a \textit{$\Gamma$-group} if there is a an action $\sigma:\Gamma\xrightarrow{}\Aut(G)$ by group automorphism of $G$. A \textit{crossed homomorphism} of $\Gamma$ into a $\Gamma$-group $G$ is a map $\varphi:\Gamma\xrightarrow{}G$ such that
    \begin{equation*}
        \varphi(ab)=\varphi(a)\cdot\sigma_a(\varphi(b))
    \end{equation*}
for all $a,b\in \Gamma$. Given a crossed homomorphism $\varphi:\Gamma\xrightarrow{}G$, we can define another action of $\Gamma$ on $G$ (by bijections of $G$ viewed as a set)
\begin{equation}\label{Eq:RhoActionByCrossedHomo}
    \rho_a(\gamma):=\varphi(a)\cdot\sigma_a(\gamma)
\end{equation}
for all $a\in\Gamma$ and $\gamma\in G$.

\begin{definicion}\em\label{Definition:CochainComplex}
    A \textit{(non-abelian) cochain complex} is a triplet $K=\{K^0,K^1,K^2\}$ such that $K^0$ and $K^1$ are groups and $K^2$ is a set with a distinguished point $e\in K^2$, $K^0$ acts on both $K^1$ and $K^2$ by automorphisms ($\sigma_1$ and $\sigma_2$ respectively), there are two maps (\textit{coboundary operators}) $\delta_0:K^0\xrightarrow{}K^1$ and $\delta_1:K^1\xrightarrow{}K^2$ such that $\delta_0$ is a crossed homomorphism (considering $K^1$ as a $K^0$-group) and $\delta_1$ is a homomorphism of sets of distinguished points and moreover
        \begin{equation}\label{Eq:EquivarianceCoboundaries}
            \delta_1\circ \rho_a=(\sigma_2)_a\circ \delta_1
        \end{equation}
        for all $a\in K^0$, where $\rho$ is the action of $K^0$ on $K^1$ induced by $\delta_0$ as in \eqref{Eq:RhoActionByCrossedHomo}. 
\end{definicion}

The elements in $K^p$ (for $p=0,1,2$) are called \textit{$p$-cochains}, whereas elements in $Z^p(K):=\ker\delta_p$ are referred to as \textit{$p$-cocycles} (for $p=0,1$). Observe that $\delta_1\circ\delta_0:K^0\xrightarrow{}K^2$ maps all the elements of $K^0$ to the distinguished point in $K^2$, hence $\im\delta_0\subseteq Z^1(K)$. 

Given a cochain complex $K=\{K^0,K^1,K^2\}$, we define
\begin{equation*}
    H^1(K):=Z^0(K)\quad \text{and} \quad H^1(K):=\faktor{Z^1(K)}{\rho(K^0)},
\end{equation*}
respectively the \textit{zeroth cohomology group} and the \textit{first cohomology set} of $K$. Note that $H^1(K)$ is a set with a distinguished point given by the orbit of the distinguished point of $K^1$ under $\rho$.

We can define \textit{cochain complexes of sheaves} (or \textit{cochain sheaves}) over a topological space $X$ by extending Definition \ref{Definition:CochainComplex} in the natural way. From the cochain sheaf $\pazocal{K}=\{\pazocal{K}^0,\pazocal{K}^1,\pazocal{K}^2\}$ we can construct the cochain complex of its global sections,
\begin{equation*}
    \Gamma(X,\pazocal{K}):=\{\Gamma(X,\pazocal{K}^0),\Gamma(X,\pazocal{K}^1),\Gamma(X,\pazocal{K}^2)\}.
\end{equation*}

A cochain complex of sheaves $\pazocal{R}=\{\pazocal{R}^0,\pazocal{R}^1,\pazocal{R}^2\}$ on $X$ is said to be a \textit{resolution of the sheaf of groups $\pazocal{F}$} if $\pazocal{F}$ is a subsheaf of $\pazocal{R}^0$ and the sequence of sheaves
    \begin{equation*}
        1\xrightarrow{}\pazocal{F}\xhookrightarrow{i}\pazocal{R}^0\xrightarrow{\delta_0}\pazocal{R}^1\xrightarrow{\delta_1}\pazocal{R}^2
    \end{equation*}
is exact.

Let $X$ be a complex manifold and $H$ be a complex Lie group. We can construct a resolution of the sheaf $\pazocal{O}_H$ of germs of holomorphic $H$-valued maps in $X$ and an associated cochain complex using differential forms, modelled in the classical (abelian) Dolbeault resolution and complex. Consider $\pazocal{C}^{\infty}_{H}$ the sheaf of germs of smooth (i.e., $C^{\infty}$) $H$-valued maps in $X$, as well as the sheaves of smooth $\mathfrak{h}$-valued forms $\Omega^{0,1}_X(\mathfrak{h})$ and $\Omega^{0,2}_X(\mathfrak{h})$. The triple $\pazocal{R}_H:=\{\pazocal{C}^{\infty}_{H},\Omega^{0,1}_X(\mathfrak{h}),\Omega^{0,2}_X(\mathfrak{h})\}$, together with the morphisms\footnote{The operator $\overline{\delta}$ denotes the (right) logarithmic derivative introduced in Definition \ref{Def:LogarithmicDerivative}.}
\begin{equation*}
      (\sigma_p)_f(\beta):=\Ad_f(\beta),\quad \delta_0(f):=\overline{\delta}(f)\quad \text{and}\quad \delta_1(\alpha):=\overline{\partial}\alpha-\frac{1}{2}[\alpha,\alpha]
\end{equation*}
(for all $\beta\in \Omega_X^{0,p}(\mathfrak{h})$, $p=1,2$; $f\in \pazocal{C}^{\infty}_{H}$ and $\alpha\in \Omega_X^{0,1}(\mathfrak{h})$) is a cochain complex of sheaves. Furthermore, that the induced action of $\pazocal{C}^{\infty}_{H}$ on $\Omega_X^{0,1}(\mathfrak{h})$ is given by 
\begin{equation}\label{Eq:RhoActionDolbeaultComplex}
    \rho_f(\alpha)=\overline{\delta}(f)+\Ad_f(\alpha)
\end{equation}
for all $f\in \pazocal{C}^{\infty}_{H}$ and $\alpha\in \Omega_X^{0,1}(\mathfrak{h})$.

The cochain complex of sheaves $\pazocal{R}_H$ is a resolution of $\pazocal{O}_H$, called the (non-abelian) \textit{Dolbeault resolution} \cite[Theorem 6.1]{OnishchikCohomology}, and the associated complex of global sections $\Gamma(X,\pazocal{R}_H)$ is called the (non-abelian) \textit{Dolbeault complex} of $X$ associated to the complex Lie group $H$. The Dolbeault resolution allows us to study the cohomology set $H^1(X,\pazocal{O}_H)$, defined as the direct limit on first Čech cohomology sets for increasingly refined open covers of $X$ \cite[Section 5.1]{GrothendieckNonAbelianCohomo}, which is in bijection with the set of isomorphism classes of holomorphic principal $H$-bundles.

To relate $H^1(X,\pazocal{O}_H)$ and the Dolbeault complex to our problem, we need to introduce \textit{twisted complexes} (see \cite[Section 2.2]{OnishchikCohomology} and \cite[Section 1.5]{OnishchikCohomologyAndSupermanifolds}). Let $E_H\xrightarrow{}X$ be a holomorphic $H$-bundle over $X$ and $[E_H]\in H^1(X,\pazocal{O}_H)$ the corresponding cohomology class. We fix a Čech cocycle $z$ defining the class $[E_H]$ --- i.e., $z$ is given by the transition functions of $E_H$ with respect to some trivializing open cover. Then the twisted sheaf $\pazocal{O}_H^z$ is given by the sheaf of holomorphic sections of the bundle $E_H(H):=E_H\times_{\Ad}H$, as shown in \cite[Section 6]{OnishchikCohomology} and \cite[Section 2.2]{OnishchikCohomologyAndSupermanifolds}. The corresponding twisted resolution is given by 
\begin{equation*}
    \pazocal{R}_{E_H(H)}:=\{\Gamma_X(E_H(H)),\Omega_X^{0,1}(E_H(\mathfrak{h})),\Omega^{0,2}_X(E_H(\mathfrak{h}))\},
\end{equation*}
where $\Gamma_X(E_H(H))$ is the sheaf of smooth sections of $E_H(H)$, and $\Omega_X^{0,1}(E_H(\mathfrak{h}))$ and $\Omega_X^{0,2}(E_H(\mathfrak{h}))$ are the corresponding sheaves of smooth forms with values in the associated vector bundle $E_H(\mathfrak{h}):=E_H\times_{\Ad}\mathfrak{h}$. 

\begin{lema}\label{Lemma:CohomologicalInterpretationHolomorphicStructures}
    Let $H$ be a complex Lie group and $E_H\xrightarrow{}X$ a smooth principal $H$-bundle over the complex manifold $X$ which admits a holomorphic structure. There is a bijection
    \begin{equation*}
        \faktor{\mathcal{C}_H^{\text{int}}}{\mathcal{G}_H}\cong H^1(\Gamma(X,\pazocal{R}_{E_H(H)})).
    \end{equation*}
\end{lema}

\begin{proof}
    Let $i_1^*:H^1(X,\pazocal{O}_H)\xrightarrow{}H^1(X,\pazocal{C}_H^{\infty})$ be the induced map on cohomology by the inclusion $i:\pazocal{O}_H\subseteq \pazocal{C}^{\infty}_H$, and note that $H^1(X,\pazocal{C}_H^{\infty})$ is in bijection with the set of isomorphism classes of all smooth principal $H$-bundles over $X$.
    
    Endow $E_H$ with any holomorphic structure. Then the set $(i_1^*)^{-1}(i_1^*[E_H])\subseteq H^1(X,\pazocal{O}_H)$ is the set of all holomorphic $H$-bundles over $X$ isomorphic to $E_H$ as smooth bundles; or equivalently $\mathcal{C}_H^{\text{int}}/\mathcal{G}_H$ --- the set of holomorphic structures on the smooth bundle $E_H$ up to gauge transformation. Applying \cite[Theorem 6.4]{OnishchikCohomology}, we have a further bijection 
    \begin{equation*}
        H^1(\Gamma(X,\pazocal{R}_{E_H(H)}))\cong (i_1^*)^{-1}(i_1^*[E_H])\subseteq H^1(X,\pazocal{O}_H),
    \end{equation*}
    which together with the previous one yields the result.
\end{proof}

We go back to the general setting of this section. Applying Lemma \ref{Lemma:CohomologicalInterpretationHolomorphicStructures} to both the smooth bundle $E_H$ and its $L$-reduction $E_L$, the map $\Lambda_{\mathcal{G}}$ can be interpreted as a map between the first cohomology sets of the corresponding Dolbeault complexes, i.e.
\begin{equation*}
    \Lambda_{\mathcal{G}}:H^1(\Gamma(X,\pazocal{R}_{E_H(H)}))\xrightarrow{}H^1(\Gamma(X,\pazocal{R}_{E_L(L)})).
\end{equation*}

Since $H=L\ltimes U$, we can consider the sheaf of holomorphic sections of $E_L(U):=E_L\times_{\Ad}U$ (the bundle associated to $E_L$ by the adjoint action of $L$ on $U$) and the corresponding resolution
\begin{equation*}
    \pazocal{R}_{E_L(U)}:=\{\Gamma_X(E_L(U)),\Omega_X^{0,1}(E_L(\mathfrak{u})),\Omega^{0,2}_X(E_L(\mathfrak{u}))\}.
\end{equation*}

\begin{prop}\label{Prop:FibreFromCohomology}
    Under the conditions above, let $H\xrightarrow{p}L$ be the projection of $H$ onto $L$. The induced map $p_1^*:H^1(\Gamma(X,\pazocal{R}_{E_H(H)}))\xrightarrow{}H^1(\Gamma(X,\pazocal{R}_{E_L(L)}))$ coincides with $\Lambda_{\mathcal{G}}$ and there is a bijection
    \begin{equation*}
        \Lambda_{\mathcal{G}}^{-1}(\mathcal{G}_L\cdot \hat{J})\cong \faktor{H^1(\Gamma(X,\pazocal{R}_{E_L(U)}))}{H^0(\Gamma(X,\pazocal{R}_{E_L(L)}))}
    \end{equation*}
    for any element $\mathcal{G}_L\cdot \hat{J}\in H^1(\Gamma(X,\pazocal{R}_{E_L(L)}))$. 
\end{prop}

\begin{proof}
    To prove the first part, it is enought to notice that, if $z$ is a Čech cocycle defining $E_H$, then the projection of $z$ via $p$ is a Čech cocycle defining $E_L$. The second statement is a consequence of \cite[Theorem 2.4]{OnishchikCohomologyAndSupermanifolds}.
\end{proof}

It remains to check that both the computations of the fibre of $\Lambda_{\mathcal{G}}$ in \eqref{Eq:FibreOfGaugedMap} and Corollary \ref{Prop:FibreFromCohomology} agree. To do this, note that the cochain complex of global sections of $\pazocal{R}_{E_L(U)}$ is given by
\begin{equation}\label{Eq:TwistedUDolbeaultComplex}
    \Gamma(X,\pazocal{R}_{E_L(U)}):=\{\Gamma(E_L(U)),\Omega^{0,1}(X,E_L(\mathfrak{u})),\Omega^{0,2}(X,E_L(\mathfrak{u}))\},
\end{equation}
hence
\begin{equation*}
    H^1(\Gamma(X,\pazocal{R}_{E_L(U)}))=\faktor{Z^{0,1}(X,E_L(\mathfrak{u}))}{\Gamma(E_L(U))},
\end{equation*}
since the corresponding actions agree (compare Remark \ref{Rmk:SemidirectProdAction} and \eqref{Eq:RhoActionDolbeaultComplex}). 

Furthermore, $H^0(\Gamma(X,\pazocal{R}_{E_L(L)}))=\Gamma(X,E_L(L))$ --- the set of smooth sections of the bundle $E_L(L):=E_L\times_{\Ad}L$. But recall that $\Gamma(X,E_L(L))$ is isomorphic to the group of gauge transformations $\mathcal{G}_L$. Hence 
\begin{equation*}
    \faktor{H^1(\Gamma(X,\pazocal{R}_{E_L(U)}))}{H^0(\Gamma(X,\pazocal{R}_{E_L(L)}))}\cong \faktor{(Z^{0,1}(X,E_L(\mathfrak{u}))/\Gamma(E_L(U)))}{\mathcal{G}_L},
\end{equation*}
and thus both computations of the fibre of $\Lambda_{\mathcal{G}}$ agree.

\begin{obs}\em
    Note that the nonlinear first $\overline{\partial}$-cohomology set introduced in \cite[Remark 4.1]{GomezPresas} for filtrations of holomorphic vector bundles is a particular instance of the first cohomology set of the complex \eqref{Eq:TwistedUDolbeaultComplex} --- in particular, they are equivalent if $H$ is a parabolic subgroup of $GL_n(\C)$ for some positive integer $n$. This first $\overline{\partial}$-cohomology set reduces to the usual Dolbeault cohomology group $H^{0,1}(X,\Hom(E_2,E_1))$ for extensions (i.e., one-step filtrations), and similarly the complex \eqref{Eq:TwistedUDolbeaultComplex} reduces to the usual (abelian) Dolbeault complex whenever $U$ is abelian --- as proved in Lemma \ref{Lemma:AbelianLogDerivativeIsDerivative} and Corollary \ref{Cor:InducedABELIANAction}.
\end{obs}

A similar computation follows from Grothendieck's theory of non-abelian (Čech) cohomology \cite{GrothendieckNonAbelianCohomo}. For any non-reductive group $H=L\ltimes U$ there is a short exact sequence of sheaves of germs of holomorphic functions
\begin{equation*}    1\xrightarrow{}\pazocal{O}_U\xrightarrow{}\pazocal{O}_H\xrightarrow{}\pazocal{O}_L\xrightarrow{}1.
\end{equation*}

To the previous short-exact sequence of sheaves we can associate a (twisted) long-exact sequence in cohomology, whose last step is a surjective map
\begin{equation*}
    \Pi:H^{1}(X,\pazocal{O}_H)\xrightarrow{}H^1(X,\pazocal{O}_L)
\end{equation*}
(see \cite[Proposition 5.6.2]{GrothendieckNonAbelianCohomo}). Let $(E_L,\hat{J})$ be a holomorphic $L$-bundle over $X$, and $[(E_L,\hat{J})]\in H^1(X,\pazocal{O}_L)$ the corresponding class. Then \cite[Proposition 5.6.2]{GrothendieckNonAbelianCohomo} and the corollary that follows imply that the fibre is given by
\begin{equation*}
    \Pi^{-1}[(E_L,\hat{J})]\cong \faktor{H^1(X,E_L(U))}{H^0(X,E_L(L))}.
\end{equation*}

\begin{prop}\label{Prop:GrothendiecksAndOnishchiksFibres Agree}
    Let $E_H$ be a smooth $H$-bundle whose smooth $L$-reduction is given by $E_L$. There is a bijection
    \begin{equation*}
        \Lambda_{\mathcal{G}}^{-1}(\mathcal{G}_L\cdot \hat{J})\cong \Pi^{-1}[(E_L,\hat{J})]
    \end{equation*}
    for all $\hat{J}\in \mathcal{C}_L^{\emph{\text{int}}}$.
\end{prop}

\begin{proof}
    Identifying the sets of holomorphic structures on $E_H$ and $E_L$ with the sets of holomorphic bundles whose underlying smooth bundles are given (up to smooth bundle isomorphism) by $E_H$ and $E_L$ respectively, the fact that $\Lambda_{\mathcal{G}}^{-1}(\mathcal{G}_L\cdot \hat{J})\subseteq \Pi^{-1}[(E_L,\hat{J})]$ is clear from the definition of $\Pi$. 
    
    To have the other inclusion, we need to prove that all holomorphic $H$-bundles which are mapped by $\Pi$ to (the class of) $(E_L,\hat{J})$ are isomorphic as smooth $H$-bundles. But this is a consequence of Corollary \ref{Cor:PbundleasLUbundle}. 
\end{proof}

\section{Connections and holomorphic structures}\label{SectionConnectionsHoloStrs}

\subsection{The Chern--Singer correspondence}

\begin{definicion}\em
    Let $M$ be a smooth manifold and $G$ a Lie group. A \textit{connection} $A$ on a smooth principal $G$-bundle $E_G\xrightarrow{}M$ is a smooth $\mathfrak{g}$-valued $1$-form in $E_G$ (where $\mathfrak{g}$ denotes the Lie algebra of $G$) such that
\begin{itemize}
    \item as a map 
        \begin{equation*}
            A:TE_G\xrightarrow{}E_G\times \mathfrak{g}
        \end{equation*}
        it is $G$-equivariant --- with respect to the $G$-action on $TE_G$ induced by the action of $G$ on $E_G$ and the adjoint action of $G$ on $\mathfrak{g}$, and
    \item when restricted to vertical subspaces --- defined by $V_eE_G:=\ker\pi_{*,e}$ --- it is equal to the usual identification $V_eE_G\cong \mathfrak{g}$ for all $e\in E_G$ given by the differential of the map $R^e:G\xrightarrow{}E_G$ sending $g\mapsto e\cdot g$ --- for all $e\in E_G$ and $g\in G$.
\end{itemize}

The set of all connections on the bundle $E_G$ will be denoted by $\mathcal{A}_G$.
\end{definicion}

Alternatively, we can define a connection on $\pi:E_G\xrightarrow{}M$ as a $G$-invariant horizontal distribution $HE_G\subset TE_G$ --- where by \textit{horizontal} we mean that $TE_G=VE_G\oplus HE_G$. 

Let $X$ be a complex manifold, $G$ a connected complex reductive Lie group, and $E_G\xrightarrow{}X$ a smooth $G$-bundle over $X$. Fix a maximal compact subgroup $K$ as well as a smooth $K$-reduction $E_K\subset E_G$ of the $G$-bundle $E_G$. In this context, we have the following correspondence (due to I.M. Singer \cite{Singer}) between holomorphic structures and connections.

\begin{teorema}[Chern--Singer correspondence\footnote{This result is customarily referred to as the \emph{Chern correspondence for principal bundles} in the literature.}]\label{Thm:ChernSingerCorr}
    There is a one-to-one correspondence between $\mathcal{C}_G$ and $\mathcal{A}_K$, which furthermore restricts to a bijection between $\mathcal{C}_G^{\text{int}}$ and
    \begin{equation*}
        \mathcal{A}^{1,1}_K:=\{A\in\mathcal{A}_K: F_A^{0,2}=0\},
    \end{equation*}
    where $F_A$ is the curvature of $A$ --- equivalently, $\mathcal{A}^{1,1}_K$ is the space of those connections whose curvature is a $(1,1)$ form.
\end{teorema}

Schematically, we have a commutative diagram
\begin{center}
    \begin{tikzcd}
    \mathcal{A}_K\arrow[r,leftrightarrow]
    &\mathcal{C}_G\\
    \mathcal{A}^{1,1}_K\arrow[r,leftrightarrow]\arrow[u,hook]
    &\mathcal{C}_G^{\text{int}}\arrow[u,hook].
    \end{tikzcd}
\end{center}

The bijection in Theorem \ref{Thm:ChernSingerCorr} is as follows: given an almost holomorphic structure $J\in \mathcal{C}_G$, we consider the distribution $TE_K\cap J(TE_K)\subset TE_K$. This distribution is a horizontal distribution, hence defines a connection on $E_K$. Conversely, given a connection on $E_K$, we consider the pushforward connection on $E_G$ and the associated splitting $TE_G=VE_G\oplus HE_G$. $VE_G$ has a natural complex structure given by its fibrewise identification with $\mathfrak{g}$, and the pullback of the complex structure in $TX$ defines a complex structure on $HE_G$. The almost holomorphic structure on $E_G$ is given by the sum of the complex structures on $VE_G$ and $HE_G$ above. The integrability follows from the classical theorem of Newlander--Nirenberg \cite{NewlanderNirenberg}. 

When $G=GL_n(\C)$ and $K=U(n)$, the choice of a reduction $E_K\subset E_G$ is equivalent to the choice of a Hermitian metric on the associated vector bundle. Hence, Theorem \ref{Thm:ChernSingerCorr} reduces in this case to the classical Chern correspondence --- due to Chern \cite{Chern} and Nakano \cite{Nakano} --- for Hermitian complex vector bundles.

\begin{definicion}\em
    Let $E_G\xrightarrow{}X$ be a holomorphic $G$-bundle with a smooth $K$-reduction $E_K\subset E_G$ (with $G$ and $K$ as above). We refer to the connection induced by Theorem \ref{Thm:ChernSingerCorr} as the \textit{Chern--Singer connection}.
\end{definicion}

We can embed $\mathcal{A}_K\subset\mathcal{A}_G$ by identifying connections in $\mathcal{A}_K$ with their pushforward connections in $E_G$. We refer to connections in $\mathcal{A}_G$ which arise as pushforwards of connections in $\mathcal{A}_K$ as \textit{$K$-unitary connections}.

A connection $A$ in $E_G$ is a form of type $(1,0)$ with respect to the almost complex structure on $E_G$ defined by itself via the map described above. Thus, every Chern--Singer connection (understood as a connection on $E_G$ via pushforward) is a form of type $(1,0)$ with respect to its corresponding almost complex structure --- in fact, it is the unique $K$-unitary connection on $E_G$ with this property, see for instance \cite[Theorem IX.10.1']{KobayashiNomizuII}.

We close this section with the following standard lemma, the proof of which follows from the observations above.

\begin{lema}\label{Lemma:RelationVectBundCovariantDerivatives}
    Let $E_G\xrightarrow{}X$ be a holomorphic principal $G$-bundle as above with holomorphic structure $J$, and let $V$ be a complex vector space on which $G$ acts holomorphically. Denote the associated holomorphic vector bundle $E_G(V):= E_G\times_GV$, and consider the integrable Dolbeault operator $\overline{\partial}_{J}$ associated to its holomorphic structure. Then, if $d_A$ denotes the covariant derivative in $E_G(V)$ induced by the Chern--Singer connection $A$,
    \begin{equation*}
        \overline{\partial}_J=d_A^{0,1}.
    \end{equation*}
\end{lema}

\subsection{Extension of structure group}

Let $X$ be a complex manifold with complex structure $J_X$, $H$ a connected complex linear algebraic group and $G$ a connected complex reductive group such that $H$ is a closed complex subgroup of $G$. We fix a smooth $H$-bundle $E_H\xrightarrow{\pi}X$, and let $\mathcal{C}^{\text{int}}_H$ be the space of holomorphic structures on $E_H$ as above.

We can canonically assign to every $H$-bundle $E_H$ the $G$-bundle $E_G:=E_H\times_HG$ given by extension of its structure group. By definition, $E_H$ is an $H$-reduction of $E_G$, and recall that the set of $H$-reductions of $E_G$ is in one-to-one correspondence with the space of smooth sections $\Gamma(E_G/H)$. The section $\xi\in \Gamma(E_G/H)$ associated to $\iota:E_H\subset E_G$ is defined so that the diagram
\begin{center}
\begin{tikzcd}
E_H\arrow[r,hook,"\iota"]\arrow{d}{\pi}
&E_G\arrow[r,two heads,"p"]
&E_G/H\\
X\arrow{urr}{\xi}
&{}
&{}
\end{tikzcd}
\end{center}
commutes.

Assume now that the canonical $G$-extension $E_G$ is endowed with a holomorphic (or almost holomorphic) structure $\check{J}$. This (almost) holomorphic structure commutes with the $G$-action by definition, so in particular it commutes with the $H$-action on $E_G$ given by restriction. Hence, $\check{J}$ induces an (almost) holomorphic structure $\check{J}_{H}$ on the quotient bundle $E_G/H$ --- in the sense of Remark \ref{Rmk:HolomorphicFibrations}.

\begin{definicion}\em\label{Def:DolbeaultOperatorInducedByHolo}
    Let $\xi\in\Gamma(E_G/H)$ be a smooth section of the bundle $E_G/H\xrightarrow{}X$, and let $\check{J}_H$ be the induced holomorphic structure on $E_G/H\xrightarrow{}X$. We define the \textit{Dolbeault operator on $\Gamma(E_G/H)$ induced by the holomorphic structure} $\check{J}$ as   \begin{equation}\label{Eq:DolbeaultOperatorAssocToJ}
        \overline{\partial}_{\check{J}}\xi:=\frac{1}{2}\left(\xi_*+\check{J}_H\circ \xi_*\circ J_X\right)\in\Omega^{0,1} (X,T(E_G/H)).
    \end{equation}
\end{definicion}

The condition that $\xi\in\Gamma(E_G/H)$ be (almost) holomorphic is
\begin{equation*}
    \check{J}_H\circ \xi_*=\xi_*\circ J_X,
\end{equation*}
which is equivalent to $\overline{\partial}_{\check{J}}\xi=0$. 

\begin{prop}\label{Prop:HoloStrOnCanonicalGextension}
    There is a well-defined map
    \begin{equation}\label{Eq:MappingHoloStrOnCanonicalGextension}
        \mathcal{C}_H^{\text{int}}\xrightarrow{}\{(\check{J},\check{\xi})\in\mathcal{C}_G^{\text{int}}\times \Gamma(E_G/H):\overline{\partial}_{\check{J}}\check{\xi}=0\}.
    \end{equation}
\end{prop}

\begin{proof}
    The first step to define the map \eqref{Eq:MappingHoloStrOnCanonicalGextension} is to associate to any given holomorphic structure $J$ in $E_H$ a holomorphic structure $\check{J}$ in the canonical $G$-extension $E_G$.

    The right $H$-action on $E_H\times G$ which is used to define its $G$-extension $E_G$ induces a right $H$-action on $TE_H\oplus TG$. The tangent bundle $TE_G$ can consequently be written (abusing notation) as
    \begin{equation}\label{Eq:ExpressionOfTangentBundle}
        TE_G=\faktor{(TE_H\oplus TG)}{H},
    \end{equation}
    where the quotient is taken with respect to this induced $H$-action. Explicitly, a vector is given by the equivalence class $[(X_e,B_g)]\in T_{[(e,g)]}E_G$ (determined by the pair $(X_e,B_g)\in T_eE_H\oplus T_gG$, for $(e,g)\in E_H\times G$), where
    \begin{equation}
        [(X_e,B_g)]=\left\{((R_h)_{*,e}(X_e),(\ell_{h^{-1}})_{*,g})(B_g)\in T_{eh}E_G\oplus T_{h^{-1}g}G:h\in H\right\}.
    \end{equation}

    The holomorphic structure $J$ in $E_H\xrightarrow{}X$ is, in particular, a complex structure on the total space $E_H$ of the bundle. Since $G$ is also a complex manifold (with complex structure $J_G$), the product $E_H\times G$ inherits a complex structure given by
    \begin{equation*}
        J\oplus J_G:TE_H\oplus TG\xrightarrow{}TE_H\oplus TG.
    \end{equation*}

    Note that, given $(X_e,B_g)\in T_eE_H\oplus T_gG$ --- for $(e,g)\in E_H\times G$ ---, we have
    \begin{align*}
        (J\oplus J_G)((R_h)_{*,e}(X_e),(\ell_{h^{-1}})_{*,g}(B_g))&=\left(J_{ep}(R_h)_{*,e}(X_e),J_{G,p^{-1}g}(\ell_{h^{-1}})_{*,g}(B_g)\right)\\
        &=\left((R_h)_{*,e}(J_eX_e),(\ell_{h^{-1}})_{*,g}(J_{G,g}B_g)\right),
    \end{align*}
    hence the map $J\oplus J_G$ respects the equivalence relation defined in \eqref{Eq:ExpressionOfTangentBundle}. This means that $J\oplus J_G$ induces a map $\check{J}:TE_G\xrightarrow{}TE_G$ such that the diagram
    \begin{center}
    \begin{tikzcd}
    TE_H\oplus TG\arrow{r}{J\oplus J_G}\arrow[d,two heads]
    &TE_H\oplus TG\arrow[d,two heads]\\
    TE_G\arrow{r}{\check{J}}
    &TE_G
    \end{tikzcd}
    \end{center}
    commutes. Observe that:
    \begin{itemize}
        \item $\check{J}$ is an \textit{almost complex structure} in the total space $E_G$.
        \item $\check{J}$ is \textit{integrable}, since the complex structure $J\oplus J_G$ that induces it is integrable.
        \item The $G$-action on $E_G$ is \textit{holomorphic}, since the $G$-action on itself is holomorphic.
        \item The embedding $\iota:E_H\subset E_G$ satisfies
        \begin{equation*}
            \check{J}_{\iota(e)}\circ \iota_{*,e}(X_e)=\check{J}_e\left([X_e,0]\right)=[(J_eX_e,0)]=\iota_{*,e}\circ J_e(X_e)
        \end{equation*}
        for all $e\in E_P$ and $X_e\in T_eE_H$. Thus $\iota:(E_H,J)\subset (E_G,\check{J})$ is \textit{holomorphic}.
        \item The projection $\pi_G:E_G\xrightarrow{}X$ is holomorphic, since
        \begin{align*}
            (\pi_G)_{*,[(e,g)]}\circ \check{J}_{[(e,g)]}\left([(X_e,B_g)]\right)&=(\pi_G)_{*,[(e,g)]}\left([J_eX_e,J_{G,g}B_g]\right)\\
            &=\pi_{*,e}(J_eX_e)=J_{X,\pi(e)}\circ \pi_{*,e}(X_e)\\
            &=J_{X,\pi_G([e,g])}\circ(\pi_G)_{*,[e,g]}\left([(X_e,B_g)]\right)
        \end{align*}
        for all $(e,g)\in E_H\times G$ and $(X_e,B_g)\in T_eE_H\oplus T_gG$.
    \end{itemize}

    As a consequence, $\check{J}$ is a holomorphic structure on the bundle $E_G\xrightarrow{}X$. Moreover, recall that the projection $\pi:E_H\xrightarrow{}X$ is a submersion, so given $x\in X$ and $Y_x\in T_xX$, there exists $e\in E_H$ and $X_e\in T_eE_H$ such that $\pi(e)=x$ and $\pi_{*,e}(X_e)=Y_x$. For such a choice, 
    \begin{align*}
        \check{J}_{H,\xi(x)}\circ\xi_{*,x}(Y_x)&=\check{J}_{H,\xi(x)}\left(p_{*,\iota(e)}\circ \iota_{*,e}(X_e)\right)=p_{*,\iota(e)}\circ \check{J}_{\iota(e)}\circ\iota_{*,e}(X_e)\\
        &=\left(p_{*,\iota(e)}\circ\iota_{*,e}\right)(J_eX_e)=\xi_{*,\pi(e)}\circ\pi_{*,e}(J_eX_e)=\xi_{*,x}\circ J_{X,x}(Y_x),
    \end{align*}
    and since $x\in X$ and $Y_x\in T_xX$ are arbitrary, it follows that $\xi$ is holomorphic with respect to $\check{J}$. 
    
    As a consequence, the map
    \begin{equation*}
       \begin{aligned}
        \mathcal{C}_H^{\text{int}} & \longrightarrow \left\{(\check{J},\check{\xi})\in\mathcal{C}_G^{\text{int}}\times \Gamma(E_G/H):\overline{\partial}_{\check{J}}\check{\xi}=0\right\} \\ J         & \longmapsto (\check{J},\xi)
        \end{aligned} 
    \end{equation*}
    is well-defined.
\end{proof}

As a consequence of the proof above, the image of $\mathcal{C}_H^{\text{int}}$ under the map \eqref{Eq:MappingHoloStrOnCanonicalGextension} is given by the subset
\begin{equation*}
    \{(\check{J},\xi):\check{J}\in\mathcal{C}_G^{\text{int}}\text{ and }\overline{\partial}_{\check{J}}\xi=0\}\subseteq\{(\check{J},\check{\xi})\in\mathcal{C}_G^{\text{int}}\times \Gamma(E_G/H):\overline{\partial}_{\check{J}}\check{\xi}=0\}.
\end{equation*}

Moreover, since the section $\xi\in \Gamma(E_G/H)$ associated to the canonical $G$-extension of $E_H$ depends only on $E_H$ (as a smooth bundle), there is an obvious one-to-one correspondence
\begin{equation}\label{Eq:OneToOneMapnrHYMdataandHYMH}
    \{(\check{J},\xi):\check{J}\in\mathcal{C}_G^{\text{int}}\text{ and }\overline{\partial}_{\check{J}}\xi=0\}\xleftrightarrow{}\{\check{J}\in\mathcal{C}_G^{\text{int}}:\overline{\partial}_{\check{J}}\xi=0\}.
\end{equation}

\begin{prop}\label{Prop:OneToOneMapping}
    There exists a bijection
    \begin{equation}\label{Eq:OneToOneMap}
        \mathcal{C}_H^{\text{int}}\xleftrightarrow{}\{\check{J}\in\mathcal{C}_G^{\text{int}}:\overline{\partial}_{\check{J}}\xi=0\}.
    \end{equation}
\end{prop}

\begin{proof}
    Proposition \ref{Prop:HoloStrOnCanonicalGextension} together with \eqref{Eq:OneToOneMapnrHYMdataandHYMH} show that the map
    \begin{equation*}
       \begin{aligned}
        \mathcal{C}_H^{\text{int}} & \longrightarrow \{\check{J}\in\mathcal{C}_G^{\text{int}}:\overline{\partial}_{\check{J}}\xi=0\} \\ J         & \longmapsto \check{J}
        \end{aligned} 
    \end{equation*}
    is well-defined. To prove that this map gives the desired bijection \eqref{Eq:OneToOneMap} it is enough to define an inverse.

    Let $\check{J}$ be a holomorphic structure on the canonical $G$-extension $E_G$ of $E_H$, and assume that $\xi$ is holomorphic with respect to $\check{J}$. A natural candidate for a holomorphic structure on $E_H$ is given by the restriction of $\check{J}$, i.e. $\check{J}|_{TE_H}=\check{J}\circ\iota_*$. For this to define an almost complex structure on $E_H$, the necessary and sufficient condition is that
    \begin{equation*}
        (\check{J}\circ\iota_*)_e(X_e)=\check{J}_{\iota(e)}\circ\iota_{*,e}(X_e)\in T_eE_H
    \end{equation*}
    for all $e\in E_H$ and $X_e\in T_eE_H$.

    From the definition of the section $\xi\in\Gamma(E_G/H)$, we see that $E_H=p^{-1}(\xi(X))$, or equivalently (after identifying $E_H$ with its image inside $E_G$ under $\iota$), given any $u\in E_G$, 
    \begin{equation}\label{Eq:ConditionToBelongInEP}
        u\in E_H\iff p(u)=(\xi\circ\pi_G)(u)
    \end{equation}
    (cf. the proof of \cite[Proposition I.5.6]{KobayashiNomizu}). Differentiating the condition \eqref{Eq:ConditionToBelongInEP}, we see that for $u\in E_H\subset E_G$,
    \begin{equation}\label{Eq:DifferentiatedConditionToBelongInEP}
        X_u\in T_uE_H\iff p_{*,u}(X_u)=(\xi\circ\pi_G)_{*,u}(X_u).
    \end{equation}

    Note that
    \begin{align*}
        p_{*,\iota(e)}\left( \check{J}_{\iota(e)}\circ\iota_{*,e}(X_e)\right)&=(\check{J}_H)_{*,[\iota(e)]}\circ p_{*,\iota(e)}\circ\iota_{*,e}(X_e)=(\check{J}_H)_{*,[\iota(e)]}\circ\xi_{*,\pi(e)}\circ \pi_{*,e}(X_e)\\
        &=(\check{J}_H)_{*,[\iota(e)]}\circ\xi_{*,\pi_G(\iota(e))}\circ (\pi_G)_{*,\iota(e)}(\iota_{*,e}X_e)\\
        &=\xi_{*,\pi_G(\iota(e))}\circ J_{X,\pi_G(\iota(e))}\circ (\pi_G)_{*,\iota(e)}(\iota_{*,e}X_e)\\
        &=\xi_{*,\pi_G(\iota(e))}\circ (\pi_G)_{*,\iota(e)}\left(\check{J}_{\iota(e)}\circ\iota_{*,e}(X_e)\right)\\
        &=(\xi\circ\pi_G)_{*,\iota(e)}\left(\check{J}_{\iota(e)}\circ\iota_{*,e}(X_e)\right),
    \end{align*}
    where we have the holomorphicity of $p$, $\pi_G$ and of $\xi$ with respect to $\check{J}$. 
    
    Using \eqref{Eq:DifferentiatedConditionToBelongInEP}, the previous computation shows that $(\check{J}\circ\iota_*)_e(X_e)\in T_eE_H$ for all $e\in E_H$ and $X_e\in T_eE_H$, hence $J:=\check{J}|_{TE_H}$ gives a well-defined almost complex structure on the total space $E_H$. A straightforward consequence of this definition is that $(E_H,J)$ is an almost complex submanifold of the complex manifold $(E_G,\check{J})$, with $\iota$ an almost complex embedding; thus by \cite[Lemma IX.8]{KobayashiNomizu} $J$ is integrable. The projection $\pi:E_H\xrightarrow{}X$ and the $H$-action on $E_H$ are the restriction of the projection $\pi_G:E_G\xrightarrow{}X$ and the $G$-action on $E_G$, and since the latter are holomorphic by assumption, the projection and $H$-action on $E_H$ are also holomorphic. This proves that $J$ is a holomorphic structure on $E_H$, hence $\check{J}\mapsto J:=\check{J}|_{TE_H}$ gives the desired inverse map.
\end{proof}

A corollary of Proposition \ref{Prop:OneToOneMapping} and \eqref{Eq:OneToOneMapnrHYMdataandHYMH} is that the map defined in Proposition \ref{Prop:HoloStrOnCanonicalGextension} is actually injective, hence  
\begin{equation*}
    \mathcal{C}_H^{\text{int}}\subseteq \{(\check{J},\check{\xi})\in\mathcal{C}_G^{\text{int}}\times \Gamma(E_G/H):\overline{\partial}_{\check{J}}\check{\xi}=0\}.
\end{equation*}

Let $\mathcal{G}_H$ be the gauge group of the smooth bundle $E_H\xrightarrow{}X$. The gauge group $\mathcal{G}_H$ acts on $\mathcal{C}_H^{\text{int}}$ by conjugation (as in \eqref{Eq:ActionOnAHS}), and similarly for the action of the gauge group $\mathcal{G}_G$ --- of the canonical $G$-extension of $E_H$, $E_G$ --- on $\mathcal{C}_{G}^{\text{int}}$.

The gauge group $\mathcal{G}_G$ also acts on $\Gamma(E_G/H)$. To describe this action we use the following technical lemma. 

\begin{lema}\label{Lemma:StabilizarAndGaugeSubgroup}
    Let $R$ and $S$ be Lie groups such that $S$ is a closed subgroup of $R$. Let $E_R\xrightarrow{}M$ be a smooth principal $R$-bundle over a smooth manifold $M$ and $E_S\xrightarrow{}M$ be the $S$-bundle defined as the $S$-reduction of $E_R$ corresponding to the section $\sigma_S\in \Gamma(E_R/S)$. There is a one-to-one correspondence between the gauge group $\mathcal{G}_S$ of $E_S$ and the stabilizer at $\sigma_S$ for the natural action of $\mathcal{G}_R$ on $\Gamma(E_R/S)$. 
\end{lema}

\begin{proof}
    First of all, given a reduction of structure group $\sigma_{S}:E_S\subset E_R$, we can view the gauge group $\mathcal{G}_S$ as a subgroup of the gauge group $\mathcal{G}_R$ of $E_R$ by identifying the elements in $\mathcal{G}_S$ with the subgroup
    \begin{equation*}
        \left\{g\in\mathcal{G}_R:g(E_S)\subseteq E_S\right\}\leq \mathcal{G}_R.
    \end{equation*} 
    
    Let $g\in\mathcal{G}_R$ be a gauge transformation of $E_R$. Since $S$ is a subgroup of $R$, by equivariance, $g$ induces a map
    \begin{equation*}
        [g]:\faktor{E_R}{S}\xrightarrow{}\faktor{E_R}{S}.
    \end{equation*}

    We now consider the subgroup of $\mathcal{G}_R$ defined by
    \begin{equation*}
        \mathcal{S}:=\left\{g\in\mathcal{G}_R:[g]=\id_{\faktor{E_R}{S}}\right\}.
    \end{equation*}

    Let $g\in\mathcal{G}_S$ be a gauge transformation of $E_S$ --- viewed as an element in $E_R$ that preserves $E_S$. The composition 
    \begin{equation*}
        E_S\xhookrightarrow{\sigma_{S}} E_R\xrightarrow{p_S}\faktor{E_R}{S}
    \end{equation*}
    is constant on each fibre of $E_S$, hence $[g]=\id_{\faktor{E_R}{S}}$. 
    
    Conversely, let $g\in\mathcal{S}$. We need to prove that $g(E_S)\subseteq E_S$. By construction of the induced map, 
    \begin{center}
    \begin{tikzcd}
    E_R\arrow{r}{g}\arrow{d}{p_S}
    &E_R\arrow{d}{p_S}\\
    \faktor{E_R}{S}\arrow{r}{[g]}
    &\faktor{E_R}{S}
    \end{tikzcd}
    \end{center}
    is a commutative diagram. Given that any gauge transformation $g$ is fibre-preserving, for any $e\in E_S$,
    \begin{equation*}
        p_S(g(e))=[g](p_S(e))=p_S(e),
    \end{equation*}
    since $g\in\mathcal{S}$. Hence, by definition of the quotient, $g(e)$ and $e$ lie in the same $S$-orbit inside $E_R$, but since $e\in E_S$, this $S$-orbit lies inside $E_S$. Therefore, $g(e)\in E_S$, and we have proved that there exists a one-to-one correspondence between $\mathcal{G}_S$ and $\mathcal{S}$.

    The natural action of $\mathcal{G}_R$ on the space of sections of $E_R/S\xrightarrow{}M$ is defined by
    \begin{equation}\label{Eq:InducedActionOnSections}
        g\cdot\gamma:=[g]\circ \gamma,
    \end{equation}
    for any $g\in \mathcal{G}_R$ and $\gamma\in \Gamma(E_R/S)$. It is clear that $g\cdot \sigma_S=\sigma_S$ if and only if $[g]=\id_{\faktor{E_R}{S}}$, hence there is a one-to-one correspondence between $\text{Stab}_{\mathcal{G}_R}(\sigma_S)$ and $\mathcal{S}$. Composing with the one-to-one correspondences between $\mathcal{G}_S$ and $\mathcal{S}$ we get the desired bijection.
\end{proof}

As explained in the proof above, the gauge group $\mathcal{G}_G$ acts on $\Gamma(E_G/H)$ by
\begin{equation}\label{Eq:GaugeGroupActiononSections}
       \begin{aligned}
        \mathcal{G}_G\times \Gamma(E_G/H) & \longrightarrow \Gamma(E_G/H) \\ (g,\xi)         & \longmapsto g\cdot \xi:=[g]\circ \xi.
        \end{aligned} 
\end{equation}

\begin{obs}\label{Rmk:PRedVariosActions}\em
It is convenient to express the action of $\mathcal{G}_G$ on $H$-reductions in the following equivalent way. Let $E_G$ the canonical $G$-extension of $E_H$ as above, and consider the set of $H$-reductions
\begin{equation}\label{Eq:SpaceofP-reds}
    \mathsf{HRed}(E_G):=\{\Tilde{E}_H:\Tilde{E}_H\text{ is a smooth $H$-reduction of }E_G\}.
\end{equation}

The gauge group $\mathcal{G}_G$ acts on $\mathsf{HRed}(E_G)$ by $g\cdot \Tilde{E}_H:=g(\Tilde{E}_H)$. The commutativity of the diagram
\begin{center}
\begin{tikzcd}
\Tilde{E}_H\arrow[r,hook,"\iota"]\arrow{d}{g}
&E_G\arrow[r,two heads,"p"]\arrow{d}{g}
&E_G/H\arrow{d}{[g]}\\
g(\Tilde{E}_H)\arrow[r,hook,"\iota"]
&E_G\arrow[r,two heads,"p"]
&E_G/H
\end{tikzcd}
\end{center}
means that the $\mathcal{G}_G$-actions defined above are compatible with the bijection between $\mathsf{HRed}(E_G)$ and $\Gamma(E_G/H)$.
\end{obs}

A straightforward application of Lemma \ref{Lemma:StabilizarAndGaugeSubgroup} gives the following.

\begin{cor}\label{Cor:GPisstabilizerofxi}
    \begin{equation*}
        \mathcal{G}_H\cong \emph{\text{Stab}}_{\mathcal{G}_G}(\xi)\leq \mathcal{G}_G.
    \end{equation*}
\end{cor}

We now turn to the question of whether the maps defined in Propositions \ref{Prop:HoloStrOnCanonicalGextension} and \ref{Prop:OneToOneMapping} are equivariant under the action of the corresponding gauge groups defined above.

The action of $\mathcal{G}_H$ on $\{\check{J}\in\mathcal{C}_G^{\text{int}}:\overline{\partial}_{\check{J}}\xi=0\}$ is given by the action of $\mathcal{G}_H$ (viewed as a subgroup of $\mathcal{G}_G$) on $\mathcal{C}_G^{\text{int}}$. To see that this action is well-defined, it suffices to check that, for any given $g\in \mathcal{G}_H$, if $\xi$ is holomorphic with respect to $\check{J}$, then it is also holomorphic with respect to $g\cdot\check{J}$. But\footnote{The induced action of $\mathcal{G}_G$ on a complex structure $\check{J}_H$ in $E_G/H$ induced by holomorphic structures $\check{J}$ in $E_G$ is given by $g\cdot \check{J}_H:=[g_{*}]\circ \check{J}_H\circ [g]_*^{-1}$ --- the proof of this is a consequence of the commutativity of the diagram in Remark \ref{Rmk:PRedVariosActions}.}
    \begin{equation}\label{Eq:HolomorphicAfterGauge}
        ([g]_*\circ \check{J}_H\circ [g]_{*}^{-1})\circ [g]_*\circ \xi_*=[g]_*\circ \check{J}_H\circ \xi_*=[g]_*\circ\xi_*\circ J_X=\xi_*\circ J_X,
    \end{equation}
where in the last step we have used the fact that $g\in \mathcal{G}_H$ and Corollary \ref{Cor:GPisstabilizerofxi}. Hence $\xi$ is holomorphic with respect to $g\cdot \check{J}$, and thus the $\mathcal{G}_H$-action on $\{\check{J}\in\mathcal{C}_G^{\text{int}}:\overline{\partial}_{\check{J}}\xi=0\}$ is well-defined. 
    
In fact, \eqref{Eq:HolomorphicAfterGauge} also shows that if $\xi$ is holomorphic with respect to $\check{J}$, then $g\cdot \xi$ is holomorphic with respect to $g\cdot\check{J}$ for all $g\in \mathcal{G}_G$. Hence the diagonal action of $\mathcal{G}_G$ on $\mathcal{G}_G\times \Gamma(E_G/H)$ gives naturally an action of $\mathcal{G}_G$ on $\{(\check{J},\check{\xi})\in\mathcal{C}_G^{\text{int}}\times \Gamma(E_G/H):\overline{\partial}_{\check{J}}\check{\xi}=0\}$.

\begin{prop}\label{Prop:GaugedOneToOne}
    The bijection in Proposition \ref{Prop:OneToOneMapping} induces a one-to-one correpondence
    \begin{equation*}
        \faktor{\mathcal{C}_H^{\text{int}}}{\mathcal{G}_H}\xleftrightarrow{}\faktor{\{\check{J}\in\mathcal{C}_G^{\text{int}}:\overline{\partial}_{\check{J}}\xi=0\}}{\mathcal{G}_H}.
    \end{equation*}
\end{prop}

\begin{proof}
    To avoid ambiguities, given a gauge transformation $g\in\mathcal{G}_H$, we will denote throughout the proof by $g_G\in\mathcal{G}_G$ the gauge transformation viewed as an element in $\mathcal{G}_G$. Given a gauge transformation $g\in\mathcal{G}_H$, $g_G\in\mathcal{G}_G$ is determined from $g$ by $G$-equivariance. Explicitly, 
    \begin{align*}
        g_G\left([(e,\Tilde{g})]\right)=g_G\left([(e,1)]\cdot \Tilde{g}\right)=g_G\left([(e,1)]\right)\cdot \Tilde{g}=g_G(\iota(e))\cdot\Tilde{g}=\iota(g(e))\cdot\Tilde{g}=[(g(e),\Tilde{g})],
    \end{align*}
    hence the following diagram
    \begin{center}
    \begin{tikzcd}
    E_H\arrow[r,hook]\arrow{d}{g}
    &E_H\times G\arrow[r,two heads]\arrow{d}{g\times\id}
    &E_G\arrow{d}{g_G}\\
    E_H\arrow[r,hook]
    &E_H\times G\arrow[r,two heads]
    &E_G
    \end{tikzcd}
    \end{center}
    is commutative.

    From this, it follows that under the map in Proposition \ref{Prop:OneToOneMapping}, if $J\in\mathcal{C}_H^{\text{int}}$ is mapped to $\check{J}\in\mathcal{C}_G^{\text{int}}$ then $g\cdot J$ is mapped to $g\cdot \check{J}$ for all $g\in \mathcal{G}_H$: indeed, the image of $g\cdot J$ under the map should be the holomorphic structure on $E_G$ induced by $(g\cdot J)\oplus J_G$, but this is $g_G\cdot \check{J}$ by the commutativity of the diagram.

    Conversely, if $\check{J}\in\mathcal{C}_G^{\text{int}}$ is such that $\xi$ is holomorphic, then $J:=\check{J}|_{TE_H}$ is the corresponding element in $\mathcal{C}_H^{\text{int}}$. Given that $(g_{*}\circ J\circ g_*^{-1})|_{TE_H}=g_*\circ (J|_{TE_H})\circ g_*^{-1}$ for all $g\in\mathcal{G}_H$, it follows that $g\cdot \check{J}$ is mapped to $g\cdot J$ for all $g\in\mathcal{G}_H$. This proves that the bijection in Proposition \ref{Prop:OneToOneMapping} induces a bijection between gauge-equivalence classes, as we wanted to show.
\end{proof}

Let $\mathcal{G}_G\cdot \xi$ be the orbit of $\xi$ under the action of $\mathcal{G}_G$ on $\Gamma(E_G/H)$ defined in \eqref{Eq:InducedActionOnSections}. 

\begin{lema}\label{Lemma:GaugednrHYMandHYMHdata}
    There is a one-to-one map
\begin{equation*}
        \faktor{\{\check{J}\in\mathcal{C}_G^{\text{int}}:\overline{\partial}_{\check{J}}\xi=0\}}{\mathcal{G}_H}\xleftrightarrow{}\faktor{\{(\check{J},\check{\xi})\in\mathcal{C}_G^{\text{int}}\times \mathcal{G}_G\cdot\xi:\overline{\partial}_{\check{J}}\check{\xi}=0\}}{\mathcal{G}_G}.
\end{equation*}
\end{lema}

\begin{proof}
    Since the stabilizer of $\xi$ under the $\mathcal{G}_G$ action on $\Gamma(E_G/H)$ is $\mathcal{G}_H$ (Corollary \ref{Cor:GPisstabilizerofxi}), the map from left to right is well-defined. 
    
    To define the inverse, note that in each $\mathcal{G}_G$-orbit of $(\check{J},\check{\xi})$ as above there exists elements in this orbit of the form $(\check{J}',\xi)$; in fact, once we find one such element it is easy to see (again by Corollary \ref{Cor:GPisstabilizerofxi}) that the subset of all elements in this $\mathcal{G}_G$-orbit whose second entry is given by $\xi$ are given by $(\mathcal{G}_H\cdot \check{J}',\xi)$. Hence the inverse map is given by the assignment $\mathcal{G}_G\cdot(\check{J},\check{\xi})\mapsto \mathcal{G}_H\cdot\check{J}'$.
\end{proof}

\begin{prop}\label{Prop:EmbeddingOfModulis}
    The injective map in Proposition \ref{Prop:HoloStrOnCanonicalGextension} induces an injective map
    \begin{equation}\label{Eq:InjectionOfModulis}
    \faktor{\mathcal{C}_H^{\text{int}}}{\mathcal{G}_H}\xhookrightarrow{} \faktor{\{(\check{J},\check{\xi})\in\mathcal{C}_G^{\text{int}}\times \Gamma(E_G/H):\overline{\partial}_{\check{J}}\check{\xi}=0\}}{\mathcal{G}_G}
    \end{equation}
    on gauge-equivalence classes. Moreover, the image under this injection is given by pairs $(\check{J},\check{\xi})\in\mathcal{C}_G^{\text{int}}\times \Gamma(E_G/H)$ with the property that the $P$-reduction corresponding to $\check{\xi}$ has the same topological type as $E_H$.
\end{prop}

\begin{proof}
    The first part follows by combining
    \begin{equation*}
        \faktor{\{(\check{J},\check{\xi})\in\mathcal{C}_G^{\text{int}}\times \mathcal{G}_G\cdot\xi:\overline{\partial}_{\check{J}}\check{\xi}=0\}}{\mathcal{G}_G}\subseteq \faktor{\{(\check{J},\check{\xi})\in\mathcal{C}_G^{\text{int}}\times \Gamma(E_G/H):\overline{\partial}_{\check{J}}\check{\xi}=0\}}{\mathcal{G}_G}.
    \end{equation*}
    with Proposition \ref{Prop:GaugedOneToOne} and Lemma \ref{Lemma:GaugednrHYMandHYMHdata}.

    To characterize the image of $\mathcal{C}_H^{\text{int}}/\mathcal{G}_H$ under the injection \eqref{Eq:InjectionOfModulis}, let $\Tilde{E}_H\subseteq E_G$ be another $H$-reduction of $E_G$ with the same topological type as $E_H$. This means that there is a continuous isomorphism of $H$-bundles $f:E_H\xrightarrow{}\Tilde{E}_H$. The main theorem of \cite{MullerWockel} shows that this implies that there exists a smooth isomorphism of $H$-bundles $\tilde{f}:E_H\xrightarrow{}\Tilde{E}_H$, and by equivariance the map $\Tilde{f}$ extends uniquely to a gauge transformation $g$ of $E_G$. In particular, this means that $\Tilde{E}_H=g(E_H)$, so by Remark \ref{Rmk:PRedVariosActions} it follows that the $H$-reduction $\Tilde{E}_H$ belongs to $\mathcal{G}_G\cdot\xi$. We have thus proved that any $H$-reduction of $E_G$ with the same topological type as $E_H$ belongs to $\mathcal{G}_G\cdot\xi$, the converse being obviously true (again as a consequence of Remark \ref{Rmk:PRedVariosActions}). 
\end{proof}

\begin{ejem}\em
    Extensions of vector bundles give a very explicit example of the correspondences between the different spaces of holomorphic structures introduced above, as they can be understood as principal $P$-bundles for $P$ a maximal parabolic subgroup of $GL_r(\C)$ (Remark \ref{Rmk:PplbundleInterpretationExtensions}). This allows us to reinterpret many results of Section \ref{Section:HoloStrsForExtensions} in this more general setting.
    
    As an example, consider the action of $\mathcal{G}_P$ on $\mathcal{C}_P^{\text{int}}$. From the point of view of principal bundles, two extensions $\pazocal{E},\pazocal{E}'\in \text{Ext}(E_1,E_2)$ are weakly equivalent if and only if there is a morphism between them that defines a gauge transformation of the $P$-reduction $E_P\subset \text{Fr}(E)$ of the frame bundle of $E=E_1\oplus E_2$ (see Remark \ref{Rmk:WeakEquivalenceExtensions}). Hence, a gauge transformation in $E$ induces a gauge transformation in $E_P$ if and only if $g(E_1)=E_1$ and $g(E_2)=E_2$ (we define $g_1:=g|_{E_1}$ and $g_2:=g|_{E_2}$ in this case), so in particular it defines a map 
    \begin{equation*}
        \text{Ext}(E_1,E_2)\xrightarrow{}\text{Ext}(E_1,E_2).
    \end{equation*}
    Using the fact that there is a bijection between $\text{Ext}(E_1,E_2)$ and $\mathcal{C}_P^{\text{int}}$, this map corresponds to the action of the gauge transformation $g\in\mathcal{G}_P$ on $\mathcal{C}_P^{\text{int}}$ (compare with Remark \ref{Rmk:PRedVariosActions}). 
    
    Arguing similarly we obtain a ``dictionary'' between the results in this section and the analogous results for extensions, which can often be verified very explicitly.
\end{ejem}

\subsection{Extension of structure group and Chern--Singer correspondence} 

Let $X$ be a complex manifold (with complex structure $J_X$) and $E_H\xrightarrow{}X$ be a holomorphic principal $H$-bundle as above. If $H$ is non-reductive, it is not possible to use Theorem \ref{Thm:ChernSingerCorr} directly to obtain a relation between holomorphic structures on $E_H$ and connections. One way to get around this difficulty is to assume that $H$ is a closed complex subgroup of the connected complex reductive group $G$ and apply the results in the previous sections to get a relation between holomorphic structures in $E_H$ and holomorphic structures in its $G$-extension $E_G$.

Let $Q\subset H$ be a maximal compact subgroup of $H$, and let $K\subset G$ be the  maximal compact subgroup of $G$ containing $Q$. We fix a smooth $K$-reduction $h_K:E_K\subset E_G$ of the structure group of $E_G$, and let $B$ be the Chern--Singer connection corresponding to the holomorphic structure $\check{J}$ in $E_G$. We can define a covariant derivative induced by $B$ on sections of the bundle $E_G/H\xrightarrow{}X$ (in fact, by any connection on $E_G$) following \cite{MundetiRiera}. Denote by $V(E_G/H)$ the kernel of the projection $E_G/H\xrightarrow{}X$, and let
    \begin{equation*}
        \beta:T\left(E_G/H\right)\xrightarrow{}V\left(E_G/H\right)
    \end{equation*}
    be the map induced by $B$ --- viewed as a map $TE_G\xrightarrow{}VE_G$. 

\begin{obs}\em
    Note that the projection $\beta$ above defines a generalized connection on the fibre bundle $E_G/H\xrightarrow{}X$ (cf. \cite[Section 4.7]{Marathe}). This means that we can define a horizontal subspace $H(E_G/H):=\ker\beta\subset T(E_G/H)$ such that the tangent bundle is written as the direct sum $T(E_G/H)=V(E_G/H)\oplus H(E_G/H)$.
    \begin{equation}\label{Eq:HorizontalSplittingAssocBundl}
        T(E_G/H)=V(E_G/H)\oplus H(E_G/H).
    \end{equation}
\end{obs}

\begin{definiciones}\label{Def:CovDevandDolbeaultOpAssocToB}\em\hfill
\begin{enumerate}
    \item The \textit{covariant derivative of $\xi\in\Gamma(E_G/H)$ induced by the connection $B$} is the (unique) map that makes the diagram
    \begin{center}
    \begin{tikzcd}
    TX\arrow{r}{\xi_*}\arrow{dr}{d_B\xi}
    &\xi^*T\left(E_G/H\right)\arrow{d}{\beta}\\
    {}
    &\xi^*V\left(E_G/H\right)
    \end{tikzcd}
    \end{center}
    commute; i.e., $d_B\xi:=\beta(\xi_*)\in\Omega^1(X,\xi^*V(E_G/H))$ (cf. \cite[Definition 7.1]{MundetiRiera}).

    \item The \textit{Dolbeault operator in $\Gamma(E_G/H)$ induced by the connection $B$ in $E_G$} is the map
   \begin{equation*}
       \overline{\partial}_B\xi:=\pi_{J_X}^{0,1}d_B\xi\in\Omega^{0,1}(X,\xi^*V(E_G/H)),
   \end{equation*}
   where $\xi\in\Gamma(E_G/H)$ and $\pi^{0,1}$ denotes the projection onto the $(0,1)$ part --- with respect to the complex structure in $X$.
\end{enumerate}
\end{definiciones}

The Dolbeault opearators induced by the holomorphic structure $\check{J}$ (as in Definition \ref{Def:DolbeaultOperatorInducedByHolo}) and its Chern--Singer connection $B$ are related as follows (compare with Lemma \ref{Lemma:RelationVectBundCovariantDerivatives}).

\begin{lema}\label{Lemma:NonLinearCovariantDerivatives}
Let $E_G\xrightarrow{}X$ be a holomorphic principal $G$-bundle with holomorphic structure $\check{J}$. For a given choice of a smooth $K$-reduction of $E_G$ as above, where $K$ is a maximal compact subgroup of $G$, let $B$ be the corresponding Chern--Singer connection. For any $\xi\in\Gamma(E_G/H)$,
\begin{equation*}
    \overline{\partial}_{\check{J}}\xi=\overline{\partial}_B\xi.
\end{equation*}

In particular, a section $\xi\in\Gamma(E_G/H)$ is holomorphic if and only if $\overline{\partial}_B\xi=0$.
\end{lema}

\begin{proof}
Using the direct sum decomposition \eqref{Eq:HorizontalSplittingAssocBundl} associated to the induced generalized connection $\beta$, we have a decomposition of $\xi_*$,
\begin{equation*}
    \xi_*=h\xi_*+\beta\xi_*
\end{equation*}
into its horizontal and vertical components respectively. From the proof of the Chern--Singer correspondence, it follows that $\check{J}_H\circ h\xi_*=h\xi_*\circ J_X$ --- since the restriction of the holomorphic structure $\check{J}$ of $E_G$ to the horizontal subspace is precisely the one induced by $J_X$. Thus, 
\begin{equation*}
     \overline{\partial}_{\check{J}}\xi=\frac{1}{2}\left(\beta\xi_*+\check{J}_H\circ \beta\xi_*\circ J_X\right)=\frac{1}{2}\left(\beta\xi_*+iJ_X( \beta\xi_*)\right)=\pi^{0,1}_{J_X}(\beta\xi_*)=\overline{\partial}_B\xi,
\end{equation*}
where we have used --- in the second equality --- that on the vertical subbundle $V(E_G/H)$ the complex structure $\check{J}$ coincides (fibrewise) with the complex structure $i$ in $\mathfrak{g}/\mathfrak{h}$ and that, for any $1$-form $\alpha$ in $X$ with values in any given vector bundle, we can define $J_X\alpha$ to be the $1$-form given by $\alpha\circ J_X$.
    
\end{proof}

The previous lemma, together with the Chern--Singer correspondence \ref{Thm:ChernSingerCorr}, allows us to restate Proposition \ref{Prop:OneToOneMapping} in the following way.

\begin{prop}\label{Prop:FirstGenChernSinger}
    Let $E_H\xrightarrow{}X$ be a smooth principal $H$-bundle over the complex manifold $X$, and let $E_G\xrightarrow{}X$ be its canonical $G$-extension. There is a one-to-one correspondence
    \begin{equation*}
        \mathcal{C}^{\text{int}}_H\longleftrightarrow \mathcal{A}_K^{1,1}(\xi):=\{B\in\mathcal{A}_K^{1,1}:\overline{\partial}_{B}\xi=0\}\subseteq \mathcal{A}_K^{1,1},
    \end{equation*}
    where $\xi\in\Gamma(E_G/H)$ is the smooth section corresponding to the smooth reduction of structure group $E_H\subset E_G$.
\end{prop}

Proposition \ref{Prop:FirstGenChernSinger} is one possible generalization of the Chern--Singer correspondence for principal bundles with an arbitrary connected complex linear algebraic group $H$, since for all such groups $H$ we can find a connected complex reductive subgroup $G$ such that $H$ is a closed complex subgroup of $G$ --- namely $GL_N(\C)$ for $N$ large enough.

\subsection{Reduction to a Levi subgroup and Chern--Singer pairs}

Using the results in Section \ref{Section:HolomorphicStructures} we can find another generalization of the Chern--Singer correspondence that avoids the introduction of an ambient reductive group. 

Given a connected complex linear algebraic group $H$ with unipotent radical $U\trianglelefteq H$, the quotient $H/U$ is a reductive group naturally associated to $H$, isomorphic to any Levi subgroup. Let $L\subseteq H$ be a Levi subgroup and $\sigma_L:E_L\subseteq E_H$ a smooth $L$-reduction. We choose a maximal compact subgroup $Q$ of $L$ --- which will, furthermore, be a maximal compact subgroup of $H$ --- and a smooth $Q$-reduction $h_Q:E_Q\subset E_L$. 

As a consequence of Proposition \ref{Prop:ClassificationAlmostHoloStr}, Theorem \ref{Thm:IdentificationOfHoloStrs} and the Chern--Singer correspondence \ref{Thm:ChernSingerCorr} applied to the induced holomorphic structure on $E_L$ (together with Lemma \ref{Lemma:RelationVectBundCovariantDerivatives}) we have the following.

\begin{cor}\label{Cor:ChernSingerNonReductive}
    There is a bijection between $\mathcal{C}_H$ and the set of pairs $(A,\Phi)$ where $A\in\mathcal{A}_Q$ and $\Phi\in\Omega^{0,1}_{\emph{\Ad}}(E_L,\mathfrak{u})$ --- where the $(0,1)$ projection is taken with respect to the almost holomophic structure on $E_L$ determined by $A$ via Theorem \ref{Thm:ChernSingerCorr}. Moreover, under this bijection integrable almost holomorphic structures correspond to pairs satisfying
    \begin{equation}\label{Eq:IntegrabilityChernSingerPair}
        \left\{\begin{array}{rr}
          F_A^{0,2} = 0
          \\ \\
          \overline{\partial}_{A}\Phi-\dfrac{1}{2}[\Phi,\Phi]=0;
    \end{array}\right.
    \end{equation}
    this is, pairs such that $A\in\mathcal{A}^{1,1}_Q$ and $\Phi\in Z^{0,1}_{\emph{\Ad}}(E_L,\mathfrak{u})$.
\end{cor}

Corollary \ref{Cor:ChernSingerNonReductive} can be thought of as yet another generalization of the Chern--Singer correspondence, valid for holomorphic bundles with a non-reductive structure group. 

\begin{definicion}\em\label{Def:ChernSingerPairs}
    Given an almost holomorphic structure $J\in\mathcal{C}_H$, we will refer to the pair $(A,\Phi)$ given by the bijection above as the \textit{Chern--Singer pair} associated to $J$. If the corresponding $J$ is integrable we will say that the associated Chern-Singer pair is \textit{integrable}. 
\end{definicion}

We denote the space of Chern--Singer pairs by $\mathcal{A}_Q\Omega$, and the set of integrable Chern--Singer pairs  by $\mathcal{A}_Q^{1,1}Z$. 

Schematically, Corollary \ref{Cor:ChernSingerNonReductive} gives a commutative diagram
\begin{center}
    \begin{tikzcd}
    \mathcal{A}_Q\Omega\arrow[r,leftrightarrow]
    &\mathcal{C}_H\\
    \mathcal{A}_Q^{1,1}Z\arrow[r,leftrightarrow]\arrow[u,hook]
    &\mathcal{C}_H^{\text{int}}\arrow[u,hook].
    \end{tikzcd}
\end{center}

It is clear that there is a bijection between the spaces corresponding to $\mathcal{C}_H^{\text{int}}$ in both generalizations of the Chern--Singer correspondence, Proposition \ref{Prop:FirstGenChernSinger} and Corollary \ref{Cor:ChernSingerNonReductive}. For later convenience, we write this correspondence explicitly.

Let $G$ be a connected complex reductive group such that $H$ is a closed complex subgroup of $G$, and let $K\subset G$ be a maximal compact subgroup of $G$ such that $Q=K\cap L$. Let $\sigma_{\xi}:E_H\subseteq E_G$ be the canonical $G$-extension of $E_H$ and $\xi\in \Gamma(E_G/H)$ the corresponding section. The previous data, together with the $Q$-reduction $h_Q:E_Q\subset E_L$ induces a smooth $K$-reduction $h_K:E_K\subset E_G$ which we fix from now on.  

\begin{prop}\label{Prop:RelationBetweenConnections}
    Let $J\in\mathcal{C}_H^{\text{int}}$, and let $B\in\mathcal{A}_K^{1,1}(\xi)$ and $(A,\Phi)\in \mathcal{A}_Q^{1,1}Z$ the objects corresponding to $J$ under the bijections in Proposition \ref{Prop:FirstGenChernSinger} and \ref{Cor:ChernSingerNonReductive} respectively. Then
    \begin{equation}\label{Eq:BrelatedtoAandPhi}
    \left\{\begin{array}{ll}
        A=\pi_{\mathfrak{l}}(\iota^*B)
          \\ \\
        \Phi=-(\iota^*B)^{0,1},
    \end{array}\right.
    \end{equation}
    where $\pi_{\mathfrak{l}}:\mathfrak{g}\xrightarrow{}\mathfrak{l}$ denotes the projection onto the Lie algebra of $L$ and $\iota:=\sigma_{\xi}\circ\sigma_L:E_L\subseteq E_{G}$ is the reduction of the structure group from $G$ to $L$.
\end{prop}

\begin{proof}
Let $\iota_c:E_Q\subseteq E_K$ be the $Q$-reduction of $E_K$ induced by the reductions above, and note that $Q$ is a closed subgroup of $K$. Choosing a $K$-invariant inner product in $\mathfrak{k}$ we have a direct sum decomposition
\begin{equation*}
    \mathfrak{k}=\mathfrak{q}\oplus\mathfrak{m}
\end{equation*}
with $\mathfrak{m}:=\mathfrak{q}^{\perp}$. A straightforward consequence of the definition of $\mathfrak{m}$ is that $\Ad(Q)(\mathfrak{m})=\mathfrak{m}$, hence by \cite[Proposition II.6.4]{KobayashiNomizu} $\pi_{\mathfrak{q}}(\iota_c^*B)\in\Omega^1(E_Q,\mathfrak{q})$ defines a connection on $E_Q$. 

The pushforward connection of $\pi_{\mathfrak{q}}(\iota_c^*B)$ on $E_L$ under the inclusion $h_Q:E_Q\subset E_L$ is given by $\pi_{\mathfrak{l}}(\iota^*B)\in\Omega^1(E_L,\mathfrak{l})$ --- where here $B$ is interpreted as the corresponding pushforward connection on $E_G$. Moreover, for any $e\in E_L$ and $\hat{X}_e\in T_eE_L$,
\begin{equation}\label{Eq:RestrictedConnectionsIs10}
    \pi_{\mathfrak{l}}(\iota^*B)_e(\hat{J}_e\hat{X}_e)=\pi_{\mathfrak{l}}B_{\iota(e)}(\iota_{*,e}\hat{J}_e\hat{X}_e)=\pi_{\mathfrak{l}}B_{\iota(e)}(\check{J}_e\iota_{*,e}\hat{X}_e)=i\pi_{\mathfrak{l}}(\iota^*B)_e(\hat{X}_e),
\end{equation}
where we have used that $B$ is a $(1,0)$-form, that $\sigma_{\xi}$ is a holomorphic reduction and that $(\sigma_{L})_{*,e}\hat{J}_e\hat{X}_e=J_{\sigma_L(e)}(\sigma_{L})_{*,e}\hat{X}_e$ --- which follows from \eqref{Eq:RewrittenJForIntegrability}. Thus we have proved that the connection $\pi_{\mathfrak{l}}(\iota^*B)\in\Omega^1(E_L,\mathfrak{l})$ is $Q$-unitary and, by \eqref{Eq:RestrictedConnectionsIs10}, of type $(1,0)$ with respect to the holomorphic structure $\hat{J}\in\mathcal{C}_L^{\text{int}}$ induced by $J$ on $E_L$. By uniqueness of the Chern--Singer connection $A$, we have $A=\pi_{\mathfrak{l}}(\iota^*B)$.

To prove the second equation in \eqref{Eq:BrelatedtoAandPhi}, observe that (using the expression for $J$ in \eqref{Eq:RewrittenJForIntegrability}) 
\begin{equation*}
    J_{(e,1)}(\sigma_{L})_{*,e}\hat{X}_e=\hat{J}_e\hat{X}_e-2i\Phi_e(\hat{X}_e)
\end{equation*}
for all $e\in E_L$ and $\hat{X}_e\in T_eE_L$. Consequently\footnote{Recall that in a real vector space $V$ endowed with a complex structure $J$, $v^{0,1}:=(v+iJ)/2\in V^{0,1}_J\subset V_{\C}$ for all $v\in V$ --- where $V_{\C}:=V\otimes_{\R}\C$.},
\begin{equation}\label{Eq:EqualityComples01vectors}
    \left((\sigma_{L})_{*,e}\hat{X}_e\right)^{0,1}_J=(\hat{X}_e)^{0,1}_{\hat{J}}+\Phi_e(\hat{X}_e).
\end{equation}

Let us consider the vertical projection of \eqref{Eq:EqualityComples01vectors}. Since both sides of the equation belong to $TE_H^{\C}$ (and $\sigma_{\xi,*}(VE_H)\subseteq VE_G$), applying $\sigma_{\xi}^*B$ gives the projection operator. On the left hand side of \eqref{Eq:EqualityComples01vectors},
\begin{equation*}
    (\sigma_{\xi}^*B)_{\sigma_{L}(e)}\left((\sigma_{L})_{*,e}\hat{X}_e\right)^{0,1}_J=(\sigma_{\xi}^*B)^{0,1}_{\sigma_{L}(e)}\left((\sigma_{L})_{*,e}\hat{X}_e\right)=0,
\end{equation*}
since $B$ is a $(1,0)$-form with respect to its corresponding holomorphic structure $\check{J}\in\mathcal{C}_G^{\text{int}}$ and $J=\sigma_{\xi}^*\check{J}$ --- i.e, $J$ is the restriction of $\check{J}$ to $TE_H$ under the embedding $\sigma_{\xi}$. On the other hand, $\Phi_e(\hat{X}_e)$ is already a vertical vector, and the vertical projection of $(\hat{X}_e)^{0,1}_{\hat{J}}$ is given by $(\iota^*B)^{0,1}(\hat{X}_e)$ --- note that here the $(0,1)$ part is taken with respect to the holomorphic structure $\hat{J}\in\mathcal{C}_L^{\text{int}}$. Substituting in \eqref{Eq:EqualityComples01vectors}, we get $0=(\iota^*B)^{0,1}+\Phi$, thus proving the result.
   
\end{proof}

Abusing notation, we denote by $\tau$ the involution in $\Omega^1(E_G,\mathfrak{g})$ obtained by combining the antilinear involution $\tau$ in $\mathfrak{g}$ associated to $\mathfrak{k}$ with conjugation in the form component. 

\begin{cor}\label{Cor:RelationBAPhi}
    Under the same hypotheses as Proposition  \ref{Prop:RelationBetweenConnections}, we have
    \begin{equation*}
        \iota^*B=A-\tau(\Phi)-\Phi.
    \end{equation*}
\end{cor}

\begin{proof}
    Observe that $(\iota^*B-A)$ descends to an element in $\Omega^1(E_Q,\mathfrak{k})$; as a consequence, $(\iota^*B-A)$ must be invariant by $\tau$. Since $(\iota^*B-A)^{0,1}=(\iota^*B)^{0,1}=-\Phi$ by Proposition \ref{Prop:RelationBetweenConnections}, it follows that
    \begin{equation*}
        (\iota^*B-A)^{1,0}=\tau\left((\iota^*B-A)^{0,1}\right)=-\tau(\Phi),
    \end{equation*}
    hence
    \begin{equation*}
        \iota^*B-A= (\iota^*B-A)^{1,0}+(\iota^*B-A)^{0,1}=-\tau(\Phi)-\Phi.
    \end{equation*}
\end{proof}

For extensions of vector bundles, the $(0,1)$ form $\Phi$ in $\Omega^{0,1}(X,E_L(\mathfrak{u}))$ obtained from \eqref{Eq:OG_splitting}-\eqref{Eq:PhiExtensionsLivesInRightPlace} and the corresponding $(0,1)$-form $\Phi$ given by Corollary \ref{Cor:ChernSingerNonReductive} (applied to the frame bundle) are equal \textit{up to a minus sign}. This follows from a comparison of \eqref{Eq:OG_splitting} and Proposition \ref{Prop:RelationBetweenConnections}.

\section{Non-central Hermitian Yang--Mills connections}\label{SectionNoncentralHYM} 

The first equation we want to consider is a generalization of the non-central Hermitian Yang--Mills equation for extensions \eqref{Eq:BadOmegaMomentMapEquationExtensions}. 

Throughout this section we let $H\leq G$ be a possibly non-reductive algebraic subgroup of a connected complex reductive group $G$ (which we will sometimes assume to be a parabolic subgroup $P$), $L$ a Levi subgroup of $H$ and $K$ and $Q=H\cap K=L\cap K$ be maximal compact subgroups of $G$ and $L$ respectively. Furthermore, we let $E_G\xrightarrow{}X$ be a holomorphic $G$-bundle over a compact complex $n$-dimensional manifold $X$, with an $H$-reduction of structure group $\xi\in \Gamma(E_G/H)$ (or equivalently $\sigma_{\xi}:E_H\subseteq E_G$). We also assume that we have fixed smooth reductions $h_K:E_K\subset E_G$ and $h_Q:E_Q\subset E_L$, which together with $\xi$ induce a further smooth reduction $\Tilde{\sigma}_{\xi}:E_Q\subseteq E_K$. We also assume that $X$ is a Kähler manifold with Kähler form $\omega$ (cf. Remark \ref{Rmk:NonKahlerSettingNCHYM}).

\subsection{The non-central Hermitian Yang--Mills equation}

Since the adjoint action of $Q$ on $\mathfrak{z}(\mathfrak{q})$ is trivial, $E_Q(\mathfrak{z}(\mathfrak{q})):=E_Q\times_{\Ad}\mathfrak{z}(\mathfrak{q})\cong X\times \mathfrak{z}(\mathfrak{q})$. Consequently, the set of smooth maps $c:X\xrightarrow{}\mathfrak{z}(\mathfrak{q})$ is a subset of $\Omega^0(X,E_Q(\mathfrak{q}))$ (where $E_Q(\mathfrak{q}):=E_Q\times_{\Ad}\mathfrak{q}$); in particular, an element $c\in \mathfrak{z}(\mathfrak{q})$ can be interpreted as a constant map, hence an element in $\Omega^0(X,E_Q(\mathfrak{q}))$.

Note that $E_Q(\mathfrak{q})$ is a vector subbundle of $E_K(\mathfrak{k}):=E_K\times_{\Ad}\mathfrak{k}$. Thus, there is an inclusion $\Omega^0(X,E_Q(\mathfrak{q}))\subseteq \Omega^0(X,E_K(\mathfrak{k}))$, and we let $c_{\xi}\in \Omega^0(X,E_K(\mathfrak{k}))$ be the image of $c$ --- since it depends on $\xi$ via the induced reduction $\Tilde{\sigma}_{\xi}$. 

\begin{definicion}\em\label{Def:DeformedHYMeqGeneral}
    Let $B\in\mathcal{A}_K^{1,1}$ be the $K$-unitary Chern--Singer connection determined by the holomorphic structure on $E_H$ as in Proposition \ref{Prop:FirstGenChernSinger}. The connection $B$ is said to be a solution of the \textit{non-central Hermitian Yang--Mills equation} with constant $c\in\mathfrak{z}(\mathfrak{q})$ if
    \begin{equation}\label{Eq:DeformedHYMeqGeneral}
        \Lambda F_B=c_{\xi}.
    \end{equation}
\end{definicion}

Note that the non-central Hermitian Yang--Mills equation \eqref{Eq:DeformedHYMeqGeneral} depends on the $H$-reduction only through the induced $L$-reduction. As such, the space of solutions to \eqref{Eq:DeformedHYMeqGeneral} includes solutions that correspond to holomorphic structures in $E_H$, but these need not be the only solutions.

The solutions $B\in\mathcal{A}_K^{1,1}$ to \eqref{Eq:DeformedHYMeqGeneral} that corresponds to a holomorphic structure in $E_H$ are, by Proposition \ref{Prop:FirstGenChernSinger}, those which satisfy $\overline{\partial}_B\xi=0$ (i.e., those such that $B\in\mathcal{A}_K^{1,1}(\xi)$). Thus, we say that a $K$-unitary connection $B$ in $E_G$ is a solution of the \textit{non-central Hermitian Yang--Mills compatible with $\xi$} equation if and only if --- for a given reduction of structure group $\xi\in \Gamma(E_G/H)$ and constant $c\in\mathfrak{z}(\mathfrak{q})$ --- the connection $B$ is a solution of the system

\begin{equation}\label{Eq:DefHYMsystem}
    \left\{\begin{array}{cc}
          \Lambda F_B = c_{\xi}
          \\ \\
          \overline{\partial}_B\xi=0
          \\ \\ 
          F^{0,2}_B=0.
    \end{array}\right.
\end{equation}

We want to study the existence problem for solutions of \eqref{Eq:DeformedHYMeqGeneral} compatible with $\xi$. More precisely, the question we want to address is the following.

\begin{question}\em\label{Question:HKquestiononDefHYM}
    For which $K$-unitary connections $B$ in $E_G$ satisfying $F^{0,2}_B=0$ and $\overline{\partial}_B\xi=0$ (i.e., such that $B\in\mathcal{A}_K^{1,1}(\xi)$) is there a gauge transformation $g\in\mathcal{G}_P$ (viewed as a subset of $\mathcal{G}_G$) such that $g\cdot B$ is a solution to \eqref{Eq:DeformedHYMeqGeneral}? 
\end{question}

Recall that gauge transformations act on connections by pullback, and that --- for $K$-unitary connections --- this action is compatible with the gauge group action on (almost) holomorphic structures via the Chern--Singer correspondence \ref{Thm:ChernSingerCorr}.

The equations $F_B^{0,2}=0$ and $\overline{\partial}_B\xi=0$ are invariant under $\mathcal{G}_H$, hence if the original connection $B$ satisfies them, then any other in its $\mathcal{G}_H$-orbit satisfy them as well. Regarding equation \eqref{Eq:DeformedHYMeqGeneral}, one can readily check that this equation is invariant under $\mathcal{G}_Q$ --- viewed as a subgroup of $\mathcal{G}_H$ ---, owing to the fact that for any $q\in \mathcal{G}_Q$, $q\cdot \xi=\xi$ and that $c_{\xi}$ is induced by an element in the centre $\mathfrak{z}(\mathfrak{q})$ (and thus, invariant under the adjoint action of $Q$). A consequence of this is that if there exists a gauge transformation $g\in \mathcal{G}_H$ such that $g\cdot B$ solves \eqref{Eq:DeformedHYMeqGeneral}, then so does $(qg)\cdot B$ for any $q\in \mathcal{G}_Q$. This motivates the following. 

\begin{definicion}\label{Def:InvarianceandUniquenessOfDefHYMconnection}\em
Given a connection $B\in\mathcal{A}_K^{1,1}(\xi)$, the existence problem in Question \ref{Question:HKquestiononDefHYM} is said to admit a \textit{unique solution up to unitary gauge transformation for $B$} if for any two gauge transformations $g_1,g_2\in\mathcal{G}_H$ such that $g_1\cdot B$ and $g_2\cdot B$ solve \eqref{Eq:DeformedHYMeqGeneral}, then there exists a gauge transformation $q\in\mathcal{G}_Q$ such that $g_1=q g_2$.
\end{definicion}

Assume that $P:=H$ is a parabolic subgroup of $G$. The existence of solutions to the non-central Hermitian Yang--Mills equation \eqref{Eq:DeformedHYMeqGeneral} with constant $c\in\mathfrak{z}(\mathfrak{q})$ imposes certain restrictions on the possible values of the constant $c$ via Chern--Weil theory, as the following proposition shows.

\begin{prop}\label{Prop:ncHYMrestrictionsonparameters}
    Let $c\in\mathfrak{z}(\mathfrak{q})$ and $\hat{c}$ be the projection of $c$ onto $\mathfrak{z}(\mathfrak{k})$ under the direct sum decomposition $\mathfrak{z}(\mathfrak{q})=\mathfrak{z}(\mathfrak{k})\oplus\mathfrak{c}(\mathfrak{q})$ (see Corollary \ref{Cor:SplittingTheCentre}). Then there is a unique value of $\hat{c}$ for which the non-central Hermitian Yang--Mills equation \eqref{Eq:DeformedHYMeqGeneral} admits solutions with constant $c$.
\end{prop}

\begin{proof}
    Let $\{s_1,\dots,s_{l}\}$ and $\{t_1,\dots,t_r\}$ be a choice bases for $\mathfrak{z}(\mathfrak{k})$ and $\mathfrak{c}(\mathfrak{q})$ respectively, where $l:=\dim \mathfrak{z}(\mathfrak{k})$ and $r:=\dim\mathfrak{c}(\mathfrak{q})$, and let us consider the the basis of $\mathfrak{z}(\mathfrak{q})$ given by juxtaposing the previous two. In this basis, we can write $c$ as
    \begin{equation*}       c=\gamma_1s_1+\dots+\gamma_{l}s_l+\mu_1t_1+\dots+\mu_rt_r
    \end{equation*}
    for some real parameters $\gamma_1,\dots,\gamma_l,\mu_1,\dots,\mu_r\in \R$. Using $\Omega^0(X,E_Q(\mathfrak{q}))\subseteq \Omega^0(X,E_K(\mathfrak{k}))$, this yields 
    \begin{equation*}       c_{\xi}=\gamma_1\hat{s}_1+\dots+\gamma_{l}\hat{s}_l+\mu_1\hat{t}^{\xi}_1+\dots+\mu_r\hat{t}^{\xi}_r
    \end{equation*}
    where $\hat{s}_1,\dots,\hat{s}_l,\hat{t}^{\xi}_1,\dots,\hat{t}^{\xi}_r\in\Omega^0(X,E_K(\mathfrak{k}))$. Note that, since the $s_i$ already take values in $\mathfrak{z}(\mathfrak{k})$, the extensions $\hat{s}_i$ are independent of $\xi$ for all $i=1,\dots,l$.
    
    Recall that a \textit{degree one $K$-invariant polynomial in $\mathfrak{k}$} is a linear form $\mathfrak{k}\xrightarrow{}\R$ which factors through the quotient $\mathfrak{k}/[\mathfrak{k},\mathfrak{k}]$ (see \cite[Chapter XII]{KobayashiNomizuII}), hence the space of such degree one $K$-invariant polynomials in $\mathfrak{k}$ is given by $(\mathfrak{k}/[\mathfrak{k,\mathfrak{k}}])^*\cong \mathfrak{z}(\mathfrak{k})^*$ (see Remark \ref{Rmk:DirectSumofkincentre}). Let $\{p_1,\dots,p_l\}\subset \mathfrak{z}(\mathfrak{k})^*$ be the dual basis to $\{s_1,\dots,s_{l}\}$. Since $\mathfrak{c}(\mathfrak{q})\subseteq [\mathfrak{k},\mathfrak{k}]$ and $K$ acts on $[\mathfrak{k},\mathfrak{k}]$ via the adjoint action, $p_i(\hat{t}_j^{\xi})=0$ for all $i=1,\dots,l$ and $j=1,\dots,r$. Acting on both sides of \eqref{Eq:DeformedHYMeqGeneral} with $p_i$ and integrating over $X$, it follows that
    \begin{equation*}
        \gamma_i\mathrm{vol}_{\omega}(X)=\int_Xp_i(\pi_{\mathfrak{z}(\mathfrak{k})}\Lambda F_B)\omega^{[n]}=\int_Xp_i(\pi_{\mathfrak{z}(\mathfrak{k})}F_B)\wedge\omega^{[n-1]},
    \end{equation*}
    where $\omega^{[k]}:=\omega^k/k!$ for all positive integers $k$, $\mathrm{vol}_{\omega}(X)=\int_X\omega^{[n]}$ and $\pi_{\mathfrak{z}(\mathfrak{k})}$ denotes the projection onto $\mathfrak{z}(\mathfrak{k})$. Since we have assumed that $(X,\omega)$ is Kähler, i.e. $d\omega=0$, by Stoke's theorem the previous equality depends on $B$ only through the cohomology class $[p_i(\pi_{\mathfrak{z}(\mathfrak{k})}F_B)]$. Using the natural pairing between cohomology and homology, we can write
    \begin{equation}\label{Eq:FixingValuesOfCoordinates}
        \gamma_i=\frac{1}{\mathrm{vol}_{\omega}(X)}\langle[p_i(\pi_{\mathfrak{z}(\mathfrak{k})}F_B)]\smile[\omega^{[n-1]}],[X]\rangle \quad \text{for all $i=1,\dots,l$;}
    \end{equation}
    where $[X]$ is the fundamental class of $X$ and $\smile$ denotes the cup product in cohomology.

    By Chern--Weil theory (see \cite[Theorem XII.1.1]{KobayashiNomizuII}) the element $[p_i(\pi_{\mathfrak{z}(\mathfrak{k})}F_B)]\in H^2(X,\R)$ is independent of the connection $B$ --- it only depends on the topology of $E_G$ --- hence the values of the coordinates $\gamma_i$ are fixed by \eqref{Eq:FixingValuesOfCoordinates} for all $i=1,\dots,l$. Since $\hat{c}=\gamma_1s_1+\dots+\gamma_ls_l$, the result follows.

\end{proof}

As a consequence of Proposition \ref{Prop:ncHYMrestrictionsonparameters}, the space of parameters or admissible values of the constant $c\in\mathfrak{z}(\mathfrak{q})$ in \eqref{Eq:DeformedHYMeqGeneral} --- i.e., those values of $c$ for which the non-central Hermitian Yang--Mills equation \eqref{Eq:DeformedHYMeqGeneral} may admit solutions --- is a subset of a real vector space of dimension $\dim\mathfrak{z}(\mathfrak{q})-\dim\mathfrak{z}(\mathfrak{k})$.

\begin{obs}\em\label{Rmk:NonKahlerSettingNCHYM}

With the exception of Proposition \ref{Prop:ncHYMrestrictionsonparameters}, the discussion up to this point is still valid when the metric $\omega$ in $X$ is an arbitrary Hermitian metric. In fact, for Proposition \ref{Prop:ncHYMrestrictionsonparameters} to be true it is enough for $\omega$ to be balanced; i.e. $d(\omega^{n-1})=0$ (also known as \textit{semi-Kähler}). 
\end{obs}

\subsection{Moment map interpretation}\label{SubsectionMomentMapncHYM}

Following a classical result of Atiyah and Bott \cite{AtiyahBott} (for Riemann surfaces) and Donaldson \cite{DonaldsonASD,DonaldsonInfiniteDet} (for the higher dimensional case) we can give a symplectic interpretation of the Hermitian Yang--Mills equation --- i.e., equation \eqref{Eq:DeformedHYMeqGeneral} for $H=G$. We first review this classical case, and later discuss the consequences for a general non-reductive subgroup $H$ of $G$. 

As above, fix a smooth $K$-reduction $h_K:E_K\subset E_G$ and let $\mathcal{A}_{K}$ be the space of connections on $E_K$. The space $\mathcal{A}_{K}$ is an infinite dimensional affine space modelled on $\Omega^1(X,E_K(\mathfrak{k}))$. After fixing a $K$-invariant inner product on $\mathfrak{k}$, the form
\begin{equation}\label{Eq:SymplecticStructureKconnections}
    \omega_{\mathcal{A}}(a,b):=\int_X\Lambda \left(\langle a\wedge b\rangle\right)\omega^{[n]},
\end{equation}
--- where $B\in \mathcal{A}_{K}$ and $a,b\in T_B\mathcal{A}_{K}=\Omega^1(X,E_K(\mathfrak{k}))$ --- defines a symplectic structure on $\mathcal{A}_{K}$ (see, for instance, \cite{AtiyahBott,DonaldsonASD,DonaldsonInfiniteDet,DonaldsonMomentMap}). Note that in \eqref{Eq:SymplecticStructureKconnections} the map
\begin{equation*}
    \langle \cdot\wedge \cdot\rangle:\Omega^1(X,E_K(\mathfrak{k}))\times \Omega^1(X,E_K(\mathfrak{k}))\xrightarrow{}\Omega^2(X)
\end{equation*}
is defined (locally) by the combination of the usual wedge product on the form part together with the $K$-invariant inner product on $\mathfrak{k}$.

Since for any $B\in\mathcal{A}_{K}$
\begin{equation*}
T_B\mathcal{A}_{K}=\Omega^1(X,E_K(\mathfrak{k}))=\Omega^0(X,T^*X\otimes E_K(\mathfrak{k})),
\end{equation*}
we can define the complex structure $J_{\mathcal{A}}:=-J_X^*\otimes \id$ on $\mathcal{A}_{K}$ --- where $J_X^*$ is the complex structure on $T^*X$ induced by the complex structure $J_X$ on $X$. This complex structure is integrable and compatible with the symplectic form $\omega_{\mathcal{A}}$ (see \cite[Section 4.1.1]{MundetiRiera}), hence $\mathcal{A}_{K}$ has the structure of an infinite-dimensional Kähler manifold.

The pair $(\omega_{\mathcal{A}},J_{\mathcal{A}})$ induces a Kähler structure in the subspace $\mathcal{A}^{1,1}_{K}$ of integrable connections. Moreover, we have an embedding 
\begin{equation*}
    \text{Lie}(\mathcal{G}_K)=\Omega^0(X,E_K(\mathfrak{k}))\subseteq (\text{Lie} (\mathcal{G}_K))^*
\end{equation*}
given by integrating over $X$ the usual pairing between dual vector spaces. Once we endow $\mathcal{A}^{1,1}_{K}$ with this extra structure, the action of the gauge group $\mathcal{G}_K$ on $\mathcal{A}^{1,1}_{K}$ is Hamiltonian, with a moment map given by
    \begin{equation}\label{Eq:ABDmomentmap}
    \begin{aligned}
    \mu_{\mathcal{A}}:\mathcal{A}^{1,1}_{K} & \longrightarrow \Omega^0(X,E_K(\mathfrak{k})) \\
      B         & \longmapsto \Lambda F_B
    \end{aligned}
    \end{equation} 
--- a fact first noted by Atiyah and Bott \cite{AtiyahBott} in the case where $X$ is a compact Riemann surface, later extended to a arbitrary compact Kähler manifolds by Donaldson \cite{DonaldsonASD,DonaldsonInfiniteDet}. 

Using \eqref{Eq:ABDmomentmap}, we may (formally) identify the moduli space of solutions to the Hermitian Yang--Mills equations (modulo gauge transformation) with the symplectic quotient
\begin{equation*}
    \faktor{\mu_{\mathcal{A}}^{-1}(c)}{\mathcal{G}_K},
\end{equation*}
where now $c\in \Omega^0(X,E_K(\mathfrak{k}))$ is a constant in the centre of the Lie algebra $\mathfrak{k}$ --- since $K=Q$ for $H=G$. As a consequence, the (smooth locus of the) moduli space of solution to the Hermitian Yang--Mills equation is endowed with a symplectic (in fact, Kähler) structure.

Let now $H$ be a general non-reductive algebraic subgroup of $G$, with the bundles defined as in the introduction of this section. Recall, from Proposition \ref{Prop:FirstGenChernSinger}, that the space $\mathcal{A}_K^{1,1}(\xi)$ is in one-to-one correspondence with the space $\mathcal{C}_H^{\text{int}}$ of holomorphic structures on $E_H\xrightarrow{}X$. Moreover, it is a complex subspace of $\mathcal{A}_{K}^{1,1}$ (with the restricted complex structure) and so it inherits a Kähler structure from $\mathcal{A}_{K}^{1,1}$. Hence, $\mathcal{A}_{K}^{1,1}(\xi)$ is an infinite-dimensional Kähler manifold --- as long as it is not empty.

By \eqref{Eq:ABDmomentmap}, a connection $B\in \mathcal{A}_{K}^{1,1}(\xi)$ is a solution of the non-central Hermitian Yang--Mills equation \eqref{Eq:DeformedHYMeqGeneral} with constant $c\in\mathfrak{z}(\mathfrak{q})$ if and only if $B\in\mu_{\mathcal{A}}^{-1}(c_{\xi})\cap \mathcal{A}_{K}^{1,1}(\xi)$. Since the non-central Hermitian Yang--Mills equation is invariant under $\mathcal{G}_Q$, if $B$ is a solution of the non-central Hermitian Yang--Mills equation then every element in its $\mathcal{G}_Q$-orbit is also a solution. We thus have the following.

\begin{prop}\label{Prop:SymplecticInterpncHYM}
    There is a bijection between the moduli space of solutions to the non-central Hermitian Yang--Mills equation \eqref{Eq:DefHYMsystem} compatible with $\xi$ with constant $c\in\mathfrak{z}(\mathfrak{q})$ (or equivalently the system \eqref{Eq:DefHYMsystem}) and 
    \begin{equation}\label{Eq:SymplecticRedNoncentralOrbit}
        \faktor{\left(\mu_{\mathcal{A}}^{-1}(c_{\xi})\cap \mathcal{A}_{K}^{1,1}(\xi)\right)}{\mathcal{G}_Q}.
    \end{equation}
\end{prop}

\subsection{General solutions to the non-central Hermitian Yang--Mills equation}\label{Section:GeneralnoncentralHYM}

As a consequence of Proposition \ref{Prop:SymplecticInterpncHYM}, the moduli space of solutions to the non-central Hermitian Yang--Mills equation \eqref{Eq:DeformedHYMeqGeneral} compatible with $\xi$ is a subset of the symplectic reduction 
\begin{equation}\label{Eq:SympRedNonCentralOrbit}
    \faktor{\mu_{\mathcal{A}}^{-1}(c_{\xi})}{\mathcal{G}_Q},
\end{equation}
where we note that $\mathcal{G}_Q$ is the stabilizer of $c_{\xi}$ under the action of $\mathcal{G}_K$ on $\Omega^0(X,E_K(\mathfrak{k}))$. 

The symplectic quotient \eqref{Eq:SymplecticRedNoncentralOrbit} is, itself, the moduli space of all solutions to the non-central Hermitian Yang--Mills equation \eqref{Eq:DeformedHYMeqGeneral} not necessarily compatible with $\xi$. Thus, we have the following immediate consequence.

\begin{cor}\label{Cor:SymplecticReductionAtNonCentral}
    The moduli space of all solutions to the non-central Hermitian Yang--Mills equation \eqref{Eq:DeformedHYMeqGeneral} is a symplectic reduction (via the Atiyah--Bott--Donaldson moment map \eqref{Eq:ABDmomentmap}) at the orbit of the non-central element $c_{\xi}$.
\end{cor}

Corollary \ref{Cor:SymplecticReductionAtNonCentral} and Proposition \ref{Prop:SymplecticInterpncHYM} give, in particular, one possible symplectic interpretation to the non-central Hermitian Yang--Mills equations \eqref{Eq:BadOmegaMomentMapEquationExtensions} for extensions, a question that was left open in \cite{SteveOscar}.

As stated above, solutions compatible with $\xi$ may not exhaust all solutions to the non-central Hermitian Yang--Mills equation \eqref{Eq:DeformedHYMeqGeneral}.

\begin{ejem}\em
    In the case the non-central Hermitian Yang--Mills equation \eqref{Eq:BadOmegaMomentMapEquationExtensions}, solutions induced by a parabolic subgroup $P$ of $GL_r(\C)$  correspond to extensions
    \begin{equation*}
    0\longrightarrow\pazocal{E}_1\longrightarrow\pazocal{E}\longrightarrow\pazocal{E}_2\longrightarrow0,
    \end{equation*}
    while solutions induced by an opposite parabolic subgroup $P^-$ correspond to extensions in the other direction, i.e.
    \begin{equation*}
    0\longrightarrow\pazocal{E}'_2\longrightarrow\pazocal{E}\longrightarrow\pazocal{E}'_1\longrightarrow0.
    \end{equation*}
\end{ejem}

Even in the case where the structure group is a parabolic subgroup $P$ of $G$, the moduli space \eqref{Eq:SymplecticRedNoncentralOrbit} of general solutions to the non-central Hermitian Yang--Mills equation may include solutions which are neither induced by a reduction to $P$ of $E_G$ nor by a reduction to any other parabolic subgroup opposite to it. The existence of such ``exotic'' solutions to \eqref{Eq:DeformedHYMeqGeneral} will be investigated in future work.

\section{Hermitian Yang--Mills--Higgs pairs}\label{Section:HermitianYangMillsHiggs}

The second gauge equation that we consider is another generalization of the usual Hermitian Yang--Mills equation, obtained by generalizing instead equation \eqref{Eq:NEWDefHEintermsofprojections} for extensions. A crucial point in this generalization, as we will see, is that the equations that we consider now appear as a particular instance of a very general Hermitian Yang--Mills--Higgs equation introduced and studied by Mundet i Riera in \cite{MundetiRiera}.

We let $P\leq G$ be a parabolic subgroup of a connected complex reductive group $G$, $L$ a Levi subgroup of $P$ and $K\subset G$ and $Q=P\cap K=L\cap K$ be maximal compact subgroups of $G$ and $L$ respectively; moreover, we let $E_G\xrightarrow{}X$ be a holomorphic $G$-bundle over a compact complex $n$-dimensional manifold $X$, with a $P$-reduction of structure group $\xi\in \Gamma(E_G/P)$ and a smooth reductions $h_K:E_K\subset E_G$. We again assume for definiteness that $X$ is a Kähler manifold with Kähler form $\omega$ (see Remark \ref{Rmk:NonKahlerSettingHYMH}).

\subsection{Kähler structures on the flag manifold $G/P$}\label{SubsectionKahlerStructuresFlagManifold}

In Mundet i Riera's Yang--Mills--Higgs equation, a key feature is the appearance of a Kähler manifold $F$ endowed with a Hamiltonian $K$-action. The Kähler form in $F$ and the corresponding moment map for the $K$-action play a prominent role in the equation. In our context, $F$ is the flag manifold $G/P$.

We first note that, since $P$ is a parabolic subgroup of $G$, there is a natural diffeomorphism $K/Q\cong G/P$ (see e.g. \cite[Section III.3]{Alekseevski}, \cite[Chapter 7.9]{Arvanitoyeorgos}). Under this diffeomorphism $K/Q$ inherits a natural complex structure --- induced by the complex structure in $G/P$ ---, hence $K/Q$ is a compact complex manifold with a transitive $K$-action. By construction, the $K$-action respects this complex structure.

We assume that we have fixed a Cartan subalgebra in $\mathfrak{g}^s$ (the semisimple part of $\mathfrak{g}$) a set of simple roots $\Delta$ and a subset $A\subseteq \Delta$ defining the parabolic subalgebra $\mathfrak{p}$ as in Section \ref{Appendix}, as well as an invariant inner product $\langle\cdot,\cdot\rangle$ on $\mathfrak{k}$ such that $\langle\cdot,\cdot\rangle|_{\mathfrak{g}^s\cap \mathfrak{k}}=-\kappa(\cdot,\cdot)$ --- i.e., the inner product restricts to the negative of the Killing form $\kappa$ in $\mathfrak{g}^s\cap \mathfrak{k}$.

The set of Kähler structures in $K/Q$ is characterized by the following lemma.

\begin{lema}\label{Lemma:KahlerformsonG/P}
    There is a bijection between the set of $K$-invariant Kähler forms on $K/Q$ compatible with its natural complex structure and elements 
    \begin{equation}\label{Eq:StandardParameter}
        i\lambda_{\eta}^{\vee}:=\sum_{\alpha\in A}\tau_{\alpha}i\lambda_{\alpha}^{\vee}
    \end{equation}
    in $\mathfrak{c}(\mathfrak{q})=\bigoplus_{\alpha\in A}\R i\lambda_{\alpha}^{\vee}\subseteq \mathfrak{z}(\mathfrak{q})$ such that $\tau_{\alpha}<0$ for all $\alpha\in A$ --- where the $\{\lambda_{\alpha}^{\vee}\}_{\alpha\in A}\in\mathfrak{h}$ are the fundamental coweights associated to the simple roots in $A$. 
    
    Moreover, the Kähler form $\omega_{\eta}$ in $K/Q$ corresponding to $i\lambda_{\eta}^{\vee}$ is given --- under the identification $\mathfrak{k}\cong \mathfrak{k}^*$ given by invariant inner product $\langle\cdot,\cdot\rangle$ --- by the Kirillov--Kostant--Soriau symplectic form in the coadjoint orbit of the dual of $i\lambda_{\eta}^{\vee}$.
\end{lema}

\begin{proof}
    This is a standard result, which the reader may find in \cite[Proposition 8.83]{Besse}; or alternatively as a consequence of the general theory of flag manifolds as developed, for instance, in \cite[Section IV]{Alekseevski} and \cite[Chapter 7]{Arvanitoyeorgos} and refences therein. Nevertheless, for reference and completeness we sketch a proof following our notation.
    
    With respect to the $K$-invariant inner product $\langle\cdot,\cdot\rangle$ in $\mathfrak{k}$ fixed above, we have a decomposition $\mathfrak{k}=\mathfrak{q}\oplus\mathfrak{m}$ (where $\mathfrak{m}:=\mathfrak{q}^{\perp}$). Note that $T_Q(K/Q)\cong \mathfrak{k}/\mathfrak{q}\cong \mathfrak{m}$, and since we are concerned with $K$-invariant $2$-forms in $K/Q$ it is enough to determine the value of the forms at the unit coset $Q\in K/Q$. It is known (see e.g. \cite[Section IV.3]{Alekseevski}) that all $K$-invariant symplectic structures $\omega_{\eta}$ on $K/Q$ correspond to elements $i\lambda_{\eta}^{\vee}:=\sum_{\alpha\in A}\tau_{\alpha}i\lambda_{\alpha}^{\vee}\in\mathfrak{c}(\mathfrak{q})$ with $\tau_{\alpha}\neq 0$ for all $\alpha\in A$ via 
    \begin{equation}\label{Eq:KKSformOnm}
        (\omega_{\eta})_{\mathfrak{m}}(X,Y)=\langle i\lambda_{\eta}^{\vee},[X,Y]\rangle
    \end{equation}
    for all $X,Y\in\mathfrak{m}$. Furthermore, the stabilizer of any such $i\lambda_{\eta}^{\vee}$ under the adjoint action is precisely $Q$, hence there is an isomorphism between $K/Q$ and the adjoint orbit $\Ad_{K}(i\lambda_{\eta})$. The isomorphism $\mathfrak{k}\cong \mathfrak{k}^*$ is $K$-equivariant with respect to the adjoint and coadjoint actions respectively (since $\langle\cdot,\cdot\rangle$ is $K$-invariant for the adjoint action), hence $K/Q$ is also isomorphic to the coadjoint orbit of the element $\langle i\lambda_{\eta}^{\vee},\cdot\rangle\in \mathfrak{k}^*$. Under this isomorphism, the symplectic form defined by \eqref{Eq:KKSformOnm} is precisely the Kirillov--Kostant--Soriau symplectic form on the coadjoint orbit of $\langle i\lambda_{\eta}^{\vee},\cdot\rangle$.

    We have established that $K$-invariant symplectic forms $\omega_{\eta}$ on $K/Q$ are in one-to-one correspondence with elements $i\lambda_{\eta}^{\vee}=\sum_{\alpha\in A}\tau_{\alpha} i \lambda_{\alpha}^{\vee}\in\mathfrak{c}(\mathfrak{q})$ such that $\tau_{\alpha}\neq 0$ for all $\alpha\in A$. To complete the proof, we need to identify which of these symplectic structures $\omega_{\eta}$ is Kähler with respect to the complex structure in $K/Q$ induced by the diffeomorphism with $G/P$. By invariance it is enough to show that the bilinear form in $\mathfrak{m}$
    \begin{equation*}
        (g_{\eta})_{\mathfrak{m}}(X,Y):=(\omega_{\eta})_{\mathfrak{m}}(X,J_{\mathfrak{m}}Y)
    \end{equation*}
    is positive definite, symmetric and $J_{\mathfrak{m}}$-invariant, where $J_{\mathfrak{m}}$ is the $K$-invariant complex structure on $\mathfrak{m}$ induced by the complex structure in $K/Q$.

    To characterize $J_{\mathfrak{m}}$, recall that we have isomorphisms
    \begin{equation*}
        \mathfrak{m}\cong \faktor{\mathfrak{k}}{\mathfrak{q}}\cong \faktor{\mathfrak{g}}{\mathfrak{p}}\cong\mathfrak{u}^-,
    \end{equation*}
    so $\mathfrak{m}\cong \mathfrak{u}^-$ with the $\R$-linear isomorphism induced by the inclusion $\mathfrak{k}\subset \mathfrak{g}$. Assuming that we have fixed a Weyl--Chevalley basis for $\mathfrak{g}$ compatible with $\mathfrak{k}$ (i.e., such that \eqref{Eq:CompactFormFromWeylChevalley} holds), $\{E_{\beta}-E_{-\beta},i(E_{\beta}+E_{-\beta})\}_{\beta\in R_A\setminus R_A^0}$ is a basis for $\mathfrak{m}$. Under the isomorphism $\mathfrak{m}\cong \mathfrak{u}^-$, $E_{\beta}-E_{-\beta}$ is sent to $-E_{-\beta}$ and $i(E_{\beta}+E_{-\beta})$ is sent to $iE_{-\beta}$ for all $\beta\in R_A\setminus R_A^0$.
    
    The Lie algebra $\mathfrak{u}^-$ has a natural complex structure (given, as a subalgebra of $\mathfrak{g}$, by multiplication by $i$), and so $J_{\mathfrak{m}}$ is characterized as the complex structure on $\mathfrak{m}$ such that the previous isomorphism promotes to a $\C$-linear isomorphism $(\mathfrak{m},J_{\mathfrak{m}})\cong (\mathfrak{u}^-,i)$. The complex structure $J_{\mathfrak{m}}$ is thus determined by
    \begin{equation}\label{Eq:ComplexStructureOnm}
    \left\{\begin{array}{cc}
          J_{\mathfrak{m}}(E_{\beta}-E_{-\beta})=-i(E_{\beta}+E_{-\beta})
          \\ \\
          J_{\mathfrak{m}}i(E_{\beta}+E_{-\beta})=E_{\beta}-E_{-\beta}
    \end{array}\right.
    \end{equation}
    for all $\beta\in R_A\setminus R_A^0$. From this expression (together with the fact that the Cartan subalgebra is Killing-orthogonal to the root spaces), after a straightforward computation it follows that $(\omega_{\eta})_{\mathfrak{m}}(J_{\mathfrak{m}}X,J_{\mathfrak{m}}Y)=(\omega_{\eta})_{\mathfrak{m}}(X,Y)$ for all $X,Y\in\mathfrak{m}$. This implies immediately that $(g_{\eta})_{\mathfrak{m}}$ is symmetric and $J_{\mathfrak{m}}$-invariant.

    It only remains to impose the condition of positive definiteness on $(g_{\eta})_{\mathfrak{m}}$. A necessary condition for $(g_{\eta})_{\mathfrak{m}}$ to be positive definite is $(g_{\eta})_{\mathfrak{m}}(E_{\alpha}-E_{-\alpha},E_{\alpha}-E_{-\alpha})>0$ for all $\alpha\in A$. This means
    \begin{equation*}
        (\omega_{\eta})_{\mathfrak{m}}(E_{\alpha}-E_{-\alpha},J_{\mathfrak{m}}(E_{\alpha}-E_{-\alpha}))=-\kappa(i\lambda_{\eta}^{\vee},-2iH_{\alpha})=\frac{-4}{\kappa(\alpha,\alpha)}\tau_{\alpha}>0,
    \end{equation*}
    hence $\tau_{\alpha}<0$ for all $\alpha\in A$. A lengthier (but also straightforward) computation shows that this conditions is also sufficient for $(g_{\eta})_{\mathfrak{m}}$ to be positive definite, and thus for $\omega_{\eta}$ to be Kähler. This finishes the proof.
\end{proof}

It is a well-known fact that if we equip the $K$-coadjoint orbit of an element in $\mathfrak{k}^*$ with the corresponding Kirillov--Kostant--Soriau symplectic form, the natural $K$-action on the coadjoint orbit is Hamiltonian, with a moment map given by the inclusion of the coadjoint orbit in $\mathfrak{k}^*$ (see for instance \cite[Example 5.24]{McDuffSalamon}).

As a consequence of this and Lemma \ref{Lemma:KahlerformsonG/P}, the natural $K$-action on $(K/Q,\omega_{\eta})$ is Hamiltonian, with a moment map given by
\begin{equation}\label{Eq:MomentMapG/P}
    \begin{aligned}
    \mu_{\eta}:\faktor{K}{Q} & \longrightarrow \mathfrak{k} \\
      kQ         & \longmapsto \Ad_{k}(i\lambda_{\eta}^{\vee}),
    \end{aligned}
\end{equation}
after identifying $\mathfrak{k}$ with its dual by the equivariant isomorphim given by $\langle\cdot,\cdot\rangle$ --- and with $i\lambda_{\eta}^{\vee}$ satisfying the conditions in Lemma \ref{Lemma:KahlerformsonG/P}.

\begin{obs}\label{Rmk:AmbiguityInMomentMap}\em
    By construction, the image of the moment map $\mu_{\eta}$ lies in $\mathfrak{g}^s\cap\mathfrak{k}=[\mathfrak{k},\mathfrak{k}]$, so by Remark \ref{Rmk:DirectSumofkincentre} $\im (\mu_{\eta})\cap\mathfrak{z}(\mathfrak{k})=\{0\}$. Adding an element in the centre $\mathfrak{z}(\mathfrak{k})$ to the moment map $\mu_{\eta}$ gives another moment map for the $K$-action on $(K/Q,\omega_{\eta})$. 
\end{obs} 

Under the diffeomorphism $K/Q\cong G/P$, $\mu_{\eta}$ is a moment map for the Hamiltonian $K$-action on $(G/P,\omega_{\eta})$ and --- since $(G/P,\omega_{\eta})$ is a Kähler manifold --- the action extends uniquely to a holomorphic $G$-action (see \cite[Theorem 4.4]{GuilleminSternberg}).

\subsection{The Hermitian Yang--Mills--Higgs equation}\label{Subsection:FormulationIgnasiHYMH}

Let us fix, for the remainder of this section, a Kähler form $\omega_{\eta}$ on $G/P$ as in Lemma \ref{Lemma:KahlerformsonG/P} --- i.e., the form associated to a certain $i\lambda_{\eta}^{\vee}=\sum_{\alpha\in A}\tau_{\alpha}i\lambda_{\alpha}^{\vee}\in\mathfrak{c}(\mathfrak{q})$ with $\tau_{\alpha}<0$ for all $\alpha\in A$ --- and an invariant inner product on $\mathfrak{k}$ as above.

The diffeomorphism $K/Q\cong G/P$ extends to a smooth bundle isomorphism $E_K/Q\cong E_G/P$, hence we endow $E_K/Q$ with the holomorphic structure corresponding to the one on $E_G/P$. By $K$-equivariance we can extend the moment map $\mu_{\eta}$ given in \eqref{Eq:MomentMapG/P} to 
\begin{equation}\label{Eq:FibrewiseExtensionOfMomentMap}
    \mu_{\eta}:E_K\times_K\left(\faktor{K}{Q}\right)\xrightarrow{}E_K(\mathfrak{k})
\end{equation}
(i.e., we extend the moment map fibrewise), and since $E_K\times_K(K/Q)\cong E_G/P$ (cf. \cite[Proposition I.5.5]{KobayashiNomizu}) for any smooth section $\gamma\in\Gamma(E_G/P)$ we have $\mu_{\eta}(\gamma)\in \Omega^0(X,E_K(\mathfrak{k}))$ --- where $E_K(\mathfrak{k}):=E_K\times_{\Ad}\mathfrak{k}$ once again.

The Hermitian Yang--Mills--Higgs equation that we consider in this section is
\begin{equation}\label{Eq:IgnasisEqGENERAL}
\Lambda F_B+\mu_{\eta}(\xi)=\hat{c},
\end{equation}
where $B$ is the $K$-unitary Chern--Singer connection associated to the holomorphic structure on $E_G\xrightarrow{}X$, $\xi\in\Gamma(E_G/P)$ is the \textit{holomorphic} reduction of structure group --- this is, we require $\overline{\partial}_B\xi=0$ --- and $\hat{c}\in\Omega^0(X,E_K(\mathfrak{k}))$ is a constant in $\mathfrak{z}(\mathfrak{k})$. 

\begin{definicion}\em\label{Def:DefinitionSolsYangMillsHiggs}
    A pair $(B,\xi)\in \mathcal{A}_K^{1,1}\times \Gamma(E_G/P)$ such that $\overline{\partial}_B\xi=$ is said to be a \textit{solution of the Hermitian Yang--Mills--Higgs equation} (or a \textit{Hermitian Yang--Mills--Higgs pair}) with constant $\hat{c}\in\mathfrak{z}(\mathfrak{k})$ if they satisfy \eqref{Eq:IgnasisEqGENERAL}. 
\end{definicion}

As in the case of the non-central Hermitian Yang--Mills equation \eqref{Eq:DeformedHYMeqGeneral}, if we make the requirements that $B$ be integrable and that $\xi$ be holomorphic explicit, we have the system
    \begin{equation}\label{Eq:IgnasisSystemGENERAL}
    \left\{\begin{array}{cc}
          \Lambda F_B+\mu_{\eta}(\xi)=\hat{c}
          \\ \\
          \overline{\partial}_B\xi=0
          \\ \\ 
          F^{0,2}_B=0.
    \end{array}\right.
\end{equation}

\begin{obs}\em
   One motivation to consider the system \eqref{Eq:IgnasisSystemGENERAL} is that it appears as the condition for a pair $(B,\xi)\in\mathcal{A}_K\times\Gamma(E_G/P)$ (with the restriction that $\xi$ must be homologous to a fixed $\xi_0\in \Gamma(E_G/P)$) to be a minimum of the generalized Yang--Mills--Higgs functional
   \begin{equation*}
       \text{YMH}_{\hat{c}}(B,\xi):=\norm{F_B}^2_{L^2}+\norm{d_B\xi}^2_{L^2}+\norm{\hat{c}-\mu_{\eta}(\xi)}^2_{L^2}
   \end{equation*} 
   --- see \cite[Theorem 7.4]{MundetiRiera}.
\end{obs}

In \cite{MundetiRiera}, Mundet i Riera studies the existence of solutions to a more general version of \eqref{Eq:IgnasisEqGENERAL}, where $G/P$ is replaced by a general Kähler manifold with a Hamiltonian $K$-action. In particular, he studies the following. 

\begin{question}\label{Question:ExistenceIgnasiHYMH}\em
    For which pairs $(B,\xi)\in \mathcal{A}_K^{1,1}\times \Gamma(E_G/P)$ such that $\overline{\partial}_B\xi=0$ is there a gauge transformation $g\in\mathcal{G}_G$ such that $(g\cdot B,g\cdot \xi)$ is a solution to \eqref{Eq:IgnasisEqGENERAL}?
\end{question}

 Note that, with the existence problem formulated as in Question \ref{Question:ExistenceIgnasiHYMH}, Mundet i Riera's Hermitian Yang--Mills--Higgs equation \eqref{Eq:IgnasisEqGENERAL} is an equation for pairs $(B,\xi)\in \mathcal{A}_K^{1,1}\times \Gamma(E_G/P)$. This is, the section $\xi\in \Gamma(E_G/P)$ is no longer a fixed datum of the problem, but rather an unknown in the equation.

 As in the case of the non-central Hermitian Yang--Mills equations, the conditions $F_B^{0,2}=0$ and $\overline{\partial}_B\xi$ are $\mathcal{G}_G$-invariant, hence if the pair $(B,\xi)$ satisfies them any other pair in their $\mathcal{G}_G$-orbit will satisfy them as well. By contrast, the Hermitian Yang--Mills--Higgs equation \eqref{Eq:IgnasisEqGENERAL} is only $\mathcal{G}_K$-invariant; consequently, if we find a solution $(B,\xi)$ to \eqref{Eq:IgnasisEqGENERAL}, any other pair in the $\mathcal{G}_K$-orbit of the solution $(B,\xi)$ will also be a solution of \eqref{Eq:IgnasisEqGENERAL}.

\begin{definicion}\label{Def:InvarianceandUniquenessOfHYMHPairs}\em
Given a pair $(B,\xi)$ satisfying $F_B^{0,2}=0$ and $\overline{\partial}_B\xi=0$, the existence problem in Question \ref{Question:ExistenceIgnasiHYMH} is said to admit a \textit{unique solution up to unitary gauge transformation for $(B,\xi)$} if for any two gauge transformations $g_1,g_2\in\mathcal{G}_G$ such that $(g_1\cdot B,g_1\cdot\xi)$ and $(g_2\cdot B,g_2\cdot \xi)$ are both solutions to \eqref{Eq:IgnasisEqGENERAL}, there exists a gauge transformation $k\in\mathcal{G}_K$ of $E_K$ such that $g_1=kg_2$.
\end{definicion}

As a further observation regarding Question \ref{Question:ExistenceIgnasiHYMH} --- or, more generally, the existence of solutions to \eqref{Eq:IgnasisEqGENERAL} ---, let us note that while a priori it may appear that the constant $\hat{c}\in\mathfrak{z}(\mathfrak{k})$ in \eqref{Eq:IgnasisEqGENERAL} is a free parameter, its value is fixed as a consequence of Chern--Weil theory.

\begin{prop}\label{Prop:HYMHrestrictionsonparameters}
    There is a unique value of $\hat{c}\in\mathfrak{z}(\mathfrak{k})$ for which the Hermitian Yang--Mills--Higgs equation \eqref{Eq:IgnasisEqGENERAL} admits solutions with constant $\hat{c}\in\mathfrak{z}(\mathfrak{k})$.
\end{prop}

\begin{proof}
    Let $\{s_1,\dots,s_l\}$ be a basis of $\mathfrak{z}(\mathfrak{k})$ --- where $l:=\dim\mathfrak{z}(\mathfrak{k})$ ---, and let $\{p_1,\dots,p_l\}\subset \mathfrak{z}(\mathfrak{k})^*$ be the corresponding dual basis. By Remark \ref{Eq:SplittingTheCentre}, this dual basis gives a basis of the space of degree one $K$-invariant polynomials in $\mathfrak{k}$. 

    Since $\hat{c}\in\mathfrak{z}(\mathfrak{k})$, $\hat{c}=\gamma_1s_1+\dots+\gamma_ls_l$
    \begin{equation*}
        \hat{c}=\gamma_1s_1+\dots+\gamma_ls_l
    \end{equation*}
    for some real parameters $\gamma_1,\dots,\gamma_l\in \R$. Note that, since the image of the moment map $\mu_{\eta}$ defined in \eqref{Eq:MomentMapG/P} lies inside $\Ad(K)\cdot\mathfrak{c}(\mathfrak{q})\subseteq [\mathfrak{k},\mathfrak{k}]$ (because $\mathfrak{c}(\mathfrak{q})\subseteq [\mathfrak{k},\mathfrak{k}]$ and $K$ acts on $[\mathfrak{k},\mathfrak{k}]$ by the adjoint action) and $\mathfrak{z}(\mathfrak{k})\cap [\mathfrak{k},\mathfrak{k}]=0$ (Remark \ref{Rmk:DirectSumofkincentre}), we have 
    \begin{equation*}
        p_i(\mu_{\eta}(\xi))=0
    \end{equation*}
    for all $i=1,\dots,l$.
    
    Acting on both sides of \eqref{Eq:IgnasisEqGENERAL} with $p_i$ and arguing as in the proof of Proposition \ref{Prop:ncHYMrestrictionsonparameters}, we see that
    \begin{equation*}
        \gamma_i=\frac{1}{\mathrm{vol}_{\omega}(X)}\langle[p_i(\pi_{\mathfrak{z}(\mathfrak{k})}F_B)]\smile[\omega^{[n-1]}],[X]\rangle
    \end{equation*}
    for all $i=1,\dots,l$. The right-hand-side depends only on the topology of $E_G$ and $[\omega^{[n-1]}]$ by Chern--Weil theory, and since $\hat{c}=\gamma_1s_1+\dots+\gamma_ls_l$ the result follows.
\end{proof}

\begin{obs}\em
    When comparing Proposition \ref{Prop:HYMHrestrictionsonparameters} --- and in fact the Hermitian Yang--Mills--Higgs equation \eqref{Eq:IgnasisEqGENERAL} itself --- with other sources one must be cautious with the definition of the moment map $\mu_{\eta}$. The choice of moment map $\mu_{\eta}$ for extensions and filtrations considered in \cite{DUWExtensions,MundetiRiera} differs from our convention by the addition of a constant central element (cf. Remark \ref{Rmk:AmbiguityInMomentMap}), whereas in \cite{LubkeTeleman} the constant $\hat{c}$ is absorbed into the moment map altogether. This different conventions account for the fact that, for example, in \eqref{Eq:NEWDefHEintermsofprojections} the right-hand side depends explicitly on the parameter $\alpha$ --- which corresponds to the coefficients $\tau_{\alpha}$ in Lemma \ref{Lemma:KahlerformsonG/P}.
\end{obs}

The main result in Mundet i Riera's paper, \cite[Theorem 2.19]{MundetiRiera}, establishes (under certain simplicity assumptions) that there exists a positive answer to Question \ref{Question:ExistenceIgnasiHYMH} for pairs satisfying a certain stability condition. We will discuss the appropriate stability conditions and the existence of a positive answer to Question \ref{Question:ExistenceIgnasiHYMH} in Sections \ref{SubsectionStabilityConditions} and \ref{SubsectionHitchinKobayashiCorrespondences}.

\subsection{Moment map interpretation}\label{sectionIgnasiMomentMap}

Mundet i Riera \cite{MundetiRiera} also provides a symplectic interpretation of the Hermitian Yang--Mills--Higgs equation \eqref{Eq:IgnasisEqGENERAL}, under the assumption that $(X,\omega)$ is Kähler. We summarize his results here, and refer to \cite{MundetiRiera,MundetiRieraThesis} for further details.

As discussed in Section \ref{SubsectionMomentMapncHYM}, the space $\mathcal{A}_{K}^{1,1}$ is an infinite-dimensional Kähler manifold. The space of (smooth) sections $\Gamma(E_G/P)$ also has a symplectic structure (by integrating the symplectic structure of $G/P$ over $X$) as well as an integrable complex structure (which is the fibrewise extension of the complex structure on $G/P$). These define a Kähler structure on $\Gamma(E_G/P)$ (see \cite{MundetiRieraThesis}). Moreover, the action of $\mathcal{G}_K$ on $\Gamma(E_G/P)$ is symplectic and has a moment map $\mu_{\Gamma}$ which is fibrewise equal to the moment map $\mu_{\eta}$ defined in \eqref{Eq:MomentMapG/P}. Since both $\mathcal{A}_{K}^{1,1}$ and $\Gamma(E_G/P)$ are Kähler manifolds, so is the product $\mathcal{A}_{E_K}^{1,1}\times \Gamma(E_G/P)$ --- with Kähler form given by the addition of the (pullbacks of the) Kähler forms in $\mathcal{A}_{K}^{1,1}$ and $\Gamma(E_G/P)$. The action of $\mathcal{G}_K$ on $\mathcal{A}_{K}^{1,1}\times \Gamma(E_G/P)$ has a moment map
\begin{equation}\label{Eq:IgnasisMomentMap}
    \begin{aligned}
    \mu_{\mathcal{A}\times \Gamma}:\mathcal{A}^{1,1}_{K}\times \Gamma(E_G/P) & \longrightarrow \Omega^0(X,E_K(\mathfrak{k})) \\
      B         & \longmapsto \Lambda F_B+\mu_{\eta}(\xi).
    \end{aligned}
\end{equation}

As a consequence, we can formally identify the moduli space of solutions to the Hermitian Yang--Mills--Higgs equations \eqref{Eq:IgnasisEqGENERAL} with constant $\hat{c}$ with the symplectic quotient
\begin{equation}\label{Eq:IgnasiSymplecticReduction}
\faktor{(\mu_{\mathcal{A}\times \Gamma})^{-1}(\hat{c})}{\mathcal{G}_K}.
\end{equation}

\subsection{Equivalence with the non-central Hermitian Yang--Mills equation}

It is apparent from our discussion in this section and the previous one that the non-central Hermitian Yang--Mills equation \eqref{Eq:DefHYMsystem} and the Hermitian Yang--Mills--Higgs equation \eqref{Eq:IgnasisEqGENERAL} share many features. In fact, as we will prove in this section, under the conditions in which we have formulated the Hermitian Yang--Mills--Higgs equations in Section \ref{Subsection:FormulationIgnasiHYMH}, both equations turn out to be equivalent.

Assume as above that we have fixed a Cartan subalgebra in $\mathfrak{g}^s$, a set of simple roots $\Delta\subset R$ --- where $R$ denotes the associated root system ---, a subset $A\subseteq \Delta$ defining the parabolic subalgebra $\mathfrak{p}$ and an invariant inner product $\langle\cdot,\cdot\rangle$ on $\mathfrak{k}$ which restricts to the negative of the Killing form $\kappa$ in $\mathfrak{g}^s\cap \mathfrak{k}$. 

\begin{prop}\label{Prop:ExtendedConstants}
    For any $c\in\mathfrak{z}(\mathfrak{q})$, let 
    \begin{equation*}
        c=\hat{c}-i\lambda_{\eta}^{\vee}
    \end{equation*}
    be its expression according to the direct sum decomposition $\mathfrak{z}(\mathfrak{q})=\mathfrak{z}(\mathfrak{k})\oplus \mathfrak{c}(\mathfrak{q})$ (see Corollary \ref{Cor:SplittingTheCentre}). Consider the embedding $\mathfrak{z}(\mathfrak{q})\subset \Omega^0(X,E_K(\mathfrak{k}))$ which maps $c$ to $c_{\xi}$. Then
    \begin{enumerate}
        \item the constant $\hat{c}\in\mathfrak{z}(\mathfrak{k})$ maps to a constant central element (which we denote by the same symbol) $\hat{c}\in\Omega^0(X,E_K(\mathfrak{k}))$ which is independent of $\xi$, and
        \item if $i\lambda_{\eta}^{\vee}=\sum_{\alpha\in A}\tau_{\alpha}i\lambda_{\alpha}^{\vee}$ with $\tau_{\alpha}<0$ for all $\alpha\in A$, then the image of $i\lambda_{\eta}^{\vee}$ is given by $\mu_{\eta}(\xi)$ --- where $\mu_{\eta}(\xi)$ denotes the fibrewise extension of the moment map \eqref{Eq:MomentMapG/P}.
    \end{enumerate}

    Consequently, 
    \begin{equation}\label{Eq:ExtendedConstants}
        c_{\xi}=\hat{c}-\mu_{\eta}(\xi).
    \end{equation}
\end{prop}

\begin{proof}
If $\hat{c}\in\mathfrak{z}(\mathfrak{k})$, then we can interpret it as a constant map $X\xrightarrow{}\mathfrak{z}(\mathfrak{k})$. Since the adjoint action of $K$ on its Lie algebra is trivial on the centre $\mathfrak{z}(\mathfrak{k})$, we can consider $\hat{c}$ as a map $E_K\xrightarrow{}\mathfrak{z}(\mathfrak{k})$ --- hence an element in $\Omega^0(X,E_K(\mathfrak{k}))$ --- and this extension is clearly independent of the section $\xi\in \Gamma(E_K/Q)$. This proves (1).

To establish (2), let $\Tilde{c}_{\xi}\in\Omega^0(X,E_K(\mathfrak{k}))$ be the extension of $i\lambda_{\eta}^{\vee}\in\mathfrak{c}(\mathfrak{q})\subset \Omega^0(X,E_Q(\mathfrak{q}))$ to $\Omega^0(X,E_K(\mathfrak{k}))$. Explicitly, $\Tilde{c}_{\xi}$ is the map closing the diagram
\begin{center}
\begin{tikzcd}
X\times\mathfrak{c}(\mathfrak{q})\arrow{r}{}
&E_K(\mathfrak{k})\\
X\arrow{u}{\id\times i\lambda_{\eta}^{\vee}}\arrow{ur}{\Tilde{c}_{\xi}}
&{},
\end{tikzcd}
\end{center}
where the horizontal arrow is induced --- after taking quotients by the diagonal actions of $Q$ and $K$ respectively --- by the inclusion $\sigma_{\xi}\times \id:E_Q\times\mathfrak{c}(\mathfrak{q})\xhookrightarrow{} E_K\times \mathfrak{k}$. Similarly, recall that $\mu_{\eta}(\xi)\in \Omega^0(X,E_K(\mathfrak{k}))$ is the map closing the diagram
\begin{center}
\begin{tikzcd}
\faktor{E_K}{Q}\cong E_K\times_K\left(\faktor{K}{Q}\right)\arrow{r}{\mu_{\eta}}
&E_K(\mathfrak{k})\\
X\arrow{u}{\xi}\arrow{ur}{\mu_{\eta}(\xi)}
&{},
\end{tikzcd}
\end{center}
where the horizontal map is the fibrewise extension of $\mu_{\eta}$ defined in \eqref{Eq:FibrewiseExtensionOfMomentMap}.

Given any $x\in X$, we let $\xi(x)=[e,kQ]$ --- where $e\in (E_K)_x$, $k\in K$ and the brackets denote the $K$-equivalence class of the pair $(e,kQ)$. Note that
\begin{equation}\label{Eq:MomentMapTermEvalAtx}
    \mu_{\eta}(\xi)(x)=[e,\mu_{\eta}(kQ)]=[e,\Ad_{k}(i\lambda_{\eta}^{\vee})].
\end{equation}
Observe that 
\begin{equation*}
    \xi(x)=[e,kQ]=[ek^{-1},Q]=p(ek^{-1}),
\end{equation*}
where $p:E_K\xrightarrow{}E_K/Q\cong E_K\times_K(K/Q)$ is the quotient map. Identifying $E_Q$ with its image inside $E_K$ under $\sigma_{\xi}$, $E_Q=p^{-1}(\xi(X))$, thus $ek^{-1}\in (E_Q)_x$.

We now compute the image of $x\in X$ under $\Tilde{c}_{\xi}$. Using the identification $X\times\mathfrak{c}(\mathfrak{q})\cong (E_Q\times\mathfrak{c}(\mathfrak{q}))/Q$, we have $\Tilde{c}_{\xi}(x)=[\Tilde{e},i\lambda_{\eta}^{\vee}]$, where $\Tilde{e}$ is any element in $(E_Q)_x$. As established above, $ek^{-1}\in (E_Q)_x$, thus
\begin{equation}\label{Eq:ExtensionEvalAtx}
    \Tilde{c}_{\xi}(x)=[ek^{-1},i\lambda_{\eta}^{\vee}]=[e,\Ad_k(i\lambda_{\eta}^{\vee})].
\end{equation}

Comparing \eqref{Eq:MomentMapTermEvalAtx} and \eqref{Eq:ExtensionEvalAtx}, it follows that $\Tilde{c}_{\xi}=\mu_{\eta}(\xi)$, which proves (2). Equation \eqref{Eq:ExtendedConstants} follows immediately as a consequence of (1) and (2).
\end{proof}

\begin{definicion}\em\label{Def:PositivityForc}
    An element $c\in\mathfrak{z}(\mathfrak{q})$ is said to be \textit{$\mathfrak{c}(\mathfrak{q})$-positive} (with respect to a given Weyl--Chevalley basis of the semisimple part of $\mathfrak{g}$) if it splits, according to the direct sum decomposition in Corollary \ref{Cor:SplittingTheCentre}, as
    \begin{equation*}
        c=\hat{c}-i\lambda_{\eta}^{\vee}
    \end{equation*}
    with $i\lambda_{\eta}^{\vee}:=\sum_{\alpha\in A}\tau_{\alpha}i\lambda_{\alpha}^{\vee}\in\mathfrak{c}(\mathfrak{q})$ satisfying $\tau_{\alpha}<0$ for all $\alpha\in A$.
\end{definicion}

From Proposition \ref{Prop:ExtendedConstants}, and in particular \eqref{Eq:ExtendedConstants}, we deduce the following straightforward consequence.

\begin{cor}\label{Cor:EquivalenceOfSolutions}
    Let $c=\hat{c}-i\lambda_{\eta}^{\vee}$ be $\mathfrak{c}(\mathfrak{q})$-positive, where $\hat{c}$ and $-i\lambda_{\eta}^{\vee}$ are the projections onto $\mathfrak{\mathfrak{z}}(\mathfrak{k})$ and $\mathfrak{c}(\mathfrak{q})$ given by Corollary \ref{Cor:SplittingTheCentre}. Then $B\in\mathcal{A}_K^{1,1}(\xi)$ is a solution to the non-central Hermitian Yang--Mills equation \eqref{Eq:DeformedHYMeqGeneral} with constant $c\in\mathfrak{z}(\mathfrak{q})$ if and only if the pair $(B,\xi)\in\mathcal{A}_K^{1,1}\times \Gamma(E_G/P)$ is a solution to the Hermitian Yang--Mills--Higgs equations with constant $\hat{c}\in\mathfrak{z}(\mathfrak{k})$.
\end{cor}

The existence problems for both equations, as stated in Question \ref{Question:HKquestiononDefHYM} and Question \ref{Question:ExistenceIgnasiHYMH}, are also equivalent.

\begin{prop}\label{Props:EquivalenceExistenceQuestionNCHYMandHYMH}
    Let $B\in\mathcal{A}_K^{1,1}(\xi)$. Under the same assumptions of Corollary \ref{Cor:EquivalenceOfSolutions}, the following are equivalent.
    \begin{enumerate}
        \item There exists a gauge transformation $g'\in\mathcal{G}_P$ such that $g'\cdot B$ is a solution to the non-central Hermitian Yang--Mills equation \eqref{Eq:DeformedHYMeqGeneral} with constant $c\in\mathfrak{z}(\mathfrak{q})$.

        \item There exists a gauge transformation $g\in\mathcal{G}_G$ such that the pair $(g\cdot B,g\cdot \xi)$ is a solution to the Hermitian Yang--Mills--Higgs equations \eqref{Eq:IgnasisEqGENERAL} with constant $\hat{c}\in\mathfrak{z}(\mathfrak{k})$.
    \end{enumerate}

    Moreover, (1) admits a unique solution up to unitary gauge transformation for $B$ (in the sense of Definition \ref{Def:InvarianceandUniquenessOfDefHYMconnection}) if and only if (2) admits a unique solution up to unitary gauge transformation for $(B,\xi)$ (in the sense of Definition \ref{Def:InvarianceandUniquenessOfHYMHPairs}).
\end{prop}

\begin{proof}
Note, first of all, that the equations $\overline{\partial}_B\xi=0$ and $F_B^{0,2}=0$ are $\mathcal{G}_G$-invariant, it suffices to consider only the equations involving the curvature of $B$.

Suppose that $(1)$ is satisfied. Lemma \ref{Lemma:StabilizarAndGaugeSubgroup} proves that $g'\cdot\xi=\xi$, hence from this and Corollary \ref{Cor:EquivalenceOfSolutions} it follows that $(g'\cdot B,g'\cdot \xi)$ is a solution to the Hermitian Yang--Mills--Higgs equation \ref{Eq:IgnasisEqGENERAL}.

Conversely, let us assume $(2)$. Note that the image of the subbundle $E_K$ under $g$ is isomorphic to $E_K$, hence there exists a gauge transformation $k\in\mathcal{G}_K$ making the diagram

\begin{center}
\begin{tikzcd}
E_K\arrow[r,hook,"h_K"]\arrow{d}{k}
&E_G\arrow[r,two heads]\arrow{d}{g}
&E_G/P\arrow{d}{[g]}\\
E_K\arrow[r,hook,"g\cdot h_K"]
&E_G\arrow[r,two heads]
&E_G/P
\end{tikzcd}
\end{center}
commute --- where $[g]$ is the automorphism of $E_G/P$ induced by $g$, as in Lemma \ref{Lemma:StabilizarAndGaugeSubgroup}. From the commutativity of the diagram, it follows that (interpreting $k$ as an element in $\mathcal{G}_G$ under the inclusion $\mathcal{G}_K\subset \mathcal{G}_G$) $[k]=[g]$; this is, both induce the same automorphism of $E_G/P\cong E_K/Q$ . As a consequence, 
\begin{equation*}
    k^{-1}\cdot(g\cdot\xi)=(k^{-1}g)\cdot \xi=\xi,
\end{equation*}
hence $g':=k^{-1}g\in\mathcal{G}_P$ (again by Lemma \ref{Lemma:StabilizarAndGaugeSubgroup}). Since the Hermitian Yang--Mills--Higgs equation \ref{Eq:IgnasisEqGENERAL} is $\mathcal{G}_K$-invariant, acting on it by $k^{-1}\in\mathcal{G}_K$ we deduce that $(g'\cdot B,\xi)$ is again a solution, and by Corollary \ref{Cor:EquivalenceOfSolutions} this means that $g'\cdot B$ is a solution of the non-central Hermitian Yang--Mills equation \eqref{Eq:DeformedHYMeqGeneral}.

To establish the equivalence of the uniqueness conditions, assume that $(1)$ is satisfied with uniqueness (in the sense above), and let $g_1,g_2\in\mathcal{G}_G$ such that both $(g_1\cdot B,g_1\cdot\xi)$ and $(g_2\cdot B,g_2\cdot\xi)$ are solutions of the Hermitian Yang--Mills--Higgs equation \eqref{Eq:IgnasisEqGENERAL}. Let $k_1,k_2\in\mathcal{G}_K$ be the gauge transformations in $E_K$ constructed as above, so that $g_1':=k_1^{-1}g_1$ and $g_2':=k_2^{-1}g_2$ are gauge transformations in $\mathcal{G}_P$. Then $g_1'\cdot B$ and $g_2'\cdot B$ are both solutions to the non-central Hermitian Yang--Mills equation \eqref{Eq:DeformedHYMeqGeneral}, hence by uniqueness there exists $q\in \mathcal{G}_Q$ such that $g_1'=qg_2'$. Thus $g_1=(k_1qk_2^{-1})g_2$ --- where obviously $(k_1qk_2^{-1})\in\mathcal{G}_K$ ---, which proves uniqueness in $(2)$. Conversely, assume that $2$ is satisfied with uniqueness, and let $g_1',g_2'\in\mathcal{G}_P$ such that both $g_1'\cdot B$ and $g_2'\cdot B$ are solutions to the non-central Hermitian Yang--Mills equation \ref{Eq:DeformedHYMeqGeneral}. Thus --- by Corollary \ref{Cor:EquivalenceOfSolutions} --- $(g_1'\cdot B,\xi)$ and $(g_2'\cdot B,\xi)$ are both solutions to the Hermitian Yang--Mills--Higgs equation \eqref{Eq:IgnasisEqGENERAL}, hence by uniqueness there exists $q\in\mathcal{G}_K$ such that $g_1'=qg_2'$. Observe that the previous equality implies $q\in\mathcal{G}_P$, and since $\mathcal{G}_Q=\mathcal{G}_P\cap\mathcal{G}_K$ --- as a consequence of $Q=P\cap K$ --- this means $q\in\mathcal{G}_Q$. This proves uniqueness in $(1)$. 

\end{proof}

\begin{obs}\em\label{Rmk:NonKahlerSettingHYMH}

With the exception of Proposition \ref{Prop:HYMHrestrictionsonparameters} and Section \ref{sectionIgnasiMomentMap}, the discussion up to this point makes no use of the fact that the metric on $X$ is Kähler, hence it remains valid when the metric on $X$ is arbitrary. For Proposition \ref{Prop:HYMHrestrictionsonparameters} to be true it is enough for $(X,\omega)$ to be balanced. 
\end{obs}

\section{Coupled Hermitian Yang--Mills--Hodge pairs}\label{Section:CoupledHYMHodge}

The final generalization of the Hermitian Yang--Mills equation that we consider is the general version (valid for any holomorphic bundle with structure group $P$) of the system \eqref{Eq:GoodOmegaMomentMapEquations}. When the unipotent radical of $P$ is abelian, this system gives a natural coupling of the usual Hermitian Yang--Mills equation with the harmonicity condition coming from Hodge theory, hence we shall refer to this system (even when the unipotent radical is not abelian) as the \textit{coupled Hermitian Yang--Mills--Hodge equations}.

We let $H$ be a possibly non-reductive group which is an algebraic subgroup of a connected complex reductive group $G$ with unipotent radical $U$ and a fixed Levi subgroup $L$, $E_H\xrightarrow{}X$ a holomorphic (or smooth) $H$-bundle over a compact complex $n$-dimensional manifold $X$ and $\sigma_L:E_L\subseteq E_H$ a smooth $L$-reduction of $E_H$. As usual, for some results we require $H$ to be a parabolic subgroup of $G$, in which case we denote it by $P$. Moreover, we fix $Q\subseteq L$ a maximal compact subgroup of $L$ (hence of $H$ as well) and $K$ a maximal compact subgroup of $G$ such that $Q=L\cap K$, together with a smooth $Q$-reduction $h_Q:E_Q\subset E_L$. Finally, we let $\tau$ be the $\C$-antilinear involution in $\mathfrak{g}$ corresponding to the compact real form $\mathfrak{k}$ --- i.e., such that $\mathfrak{g}^{\tau}=\mathfrak{k}$.

For simplicity, we suppose that $X$ is a Kähler manifold with Kähler form $\omega$ --- we will see later on how the equations must be modified if $\omega$ is not Kähler.

\subsection{The coupled Hermitian Yang--Mills--Hodge equations}

Recall that $\mathcal{A}_Q^{1,1}Z$ denotes the space of integrable Chern--Singer pairs (Definition \ref{Def:ChernSingerPairs}).

\begin{definicion}\label{Def:HYMHequations}\em
    We say that the pair $(A,\Phi)\in\mathcal{A}_Q^{1,1}Z$ is a solution of the \textit{coupled Hermitian Yang--Mills--Hodge equations} (with constant $c\in\mathfrak{z}(\mathfrak{q})$) if 
    \begin{equation}\label{Eq:CoupledHYMHequations}
        \left\{\begin{array}{ll}
          \Lambda\left(F_A+\pi_{\mathfrak{l}}[\Phi,\tau(\Phi)]\right)=c
          \\ \\
          \overline{\partial}^*_A\Phi+i\Lambda\pi_{\mathfrak{u}}[\Phi,\tau(\Phi)]=0,
    \end{array}\right.
    \end{equation}
    where $\pi_{\mathfrak{l}}:\mathfrak{h}\xrightarrow{}\mathfrak{l}$ and $\pi_{\mathfrak{u}}:\mathfrak{h}\xrightarrow{}\mathfrak{u}$ are the natural projections, $\tau$ is the antilinear involution such that $\mathfrak{g}^{\tau}=\mathfrak{k}$ and $c$ denotes --- abusing notation --- the constant element in $\Omega^0(X,E_Q(\mathfrak{q}))$ induced by $c\in\mathfrak{z}(\mathfrak{q})$.
\end{definicion}

If we explicitly include as part of the system the integrability conditions \eqref{Eq:IntegrabilityChernSingerPair} for the Chern--Singer pair $(A,\Phi)$, the coupled Hermitian Yang--Mills--Hodge equations are written as
    \begin{equation}\label{Eq:FULLCoupledHYMHequations}
        \left\{\begin{array}{rr}
          \Lambda\left(F_A+\pi_{\mathfrak{l}}[\Phi,\tau(\Phi)]\right)=c
          \\ \\
          \overline{\partial}^*_A\Phi+i\Lambda\pi_{\mathfrak{u}}[\Phi,\tau(\Phi)]=0
          \\ \\
          F_A^{0,2}=0
          \\ \\
        \overline{\partial}_A\Phi-\dfrac{1}{2}[\Phi,\Phi]=0
    \end{array}\right.
    \end{equation}
for a given constant $c\in\mathfrak{z}(\mathfrak{q})$. 

The equations are simplified when $P:=H$ is a parabolic subgroup whose unipotent radical $U\trianglelefteq P$ is abelian\footnote{See \cite{RichardsonPaura} for a classification of these parabolic subgroups, also known as \textit{parabolic subgroups with aura}.}. The simplification is a consequence of the following lemma, which works for arbitrary $U\trianglelefteq P$ (not necessarily abelian).

\begin{lema}\label{Lemma:BracketDoesntTouchCentre}
    Let $\mathfrak{z}(\mathfrak{u})$ be the centre of $\mathfrak{u}$. Then
    \begin{equation*}
        \pi_{\mathfrak{z}(\mathfrak{u})}[\mathfrak{u},\tau(\mathfrak{u})]=\{0\},
    \end{equation*}
    where $\pi_{\mathfrak{z}(\mathfrak{u})}:\mathfrak{g}\xrightarrow{}\mathfrak{z}(\mathfrak{u})$ is the projection onto $\mathfrak{z}(\mathfrak{u})$.
\end{lema}

\begin{proof}
    Choose a Cartan subalgebra $\mathfrak{h}$ of $\mathfrak{g}^s$, with associated set of roots $R$, as well as a set of simple roots $\Delta$ and the subset $A\subseteq \Delta$ which determines (up to conjugation) the parabolic subalgebra $\mathfrak{p}$ as in \eqref{Eq:StandardParabolicSubalgebra}. For convenience, assume also that we have fixed a Weyl--Chevalley basis for $\mathfrak{g}^s$ as in Proposition \ref{Prop:WeylChevalleyBasis} and that the compact real form $\mathfrak{k}\subset\mathfrak{g}$ is given by the fixed points of the standard involution \eqref{Eq:StandardInvolution}. Given any $v\in\mathfrak{u}$, from \eqref{Eq:LeviAndUnipotentSubalgebra} we see 
    \begin{equation}\label{Eq:ModelvinLieAlgebra}
        v=\sum_{\delta\in R_A\setminus R_A^0}\mu_{\delta}E_{\delta},
    \end{equation}
    for all $v\in \mathfrak{u}$ --- where $\mu_{\delta}\in\C$ for all $\delta\in R_A\setminus R_A^0$. Let $v,\Tilde{v}\in\mathfrak{u}$, with coefficients given by $\mu_{\delta}$ and $\Tilde{\mu}_{\delta}$ for all $\delta\in R_A\setminus R_A^0$ as in \eqref{Eq:ModelvinLieAlgebra}. Since $[E_{\delta},E_{\rho}]=N_{\delta,\rho}E_{\delta+\rho}$ for any pair of roots $\delta,\rho\in R$, we have
    \begin{equation}\label{Eq:BracketInu}
        [v,\Tilde{v}]=\sum_{\delta,\rho\in R_A\setminus R_A^0}\mu_{\delta}\Tilde{\mu}_{\rho}N_{\delta,\rho}E_{\delta+\rho}.
    \end{equation}

    Let 
    \begin{equation*}
        \left(R_A\setminus R_A^0\right)^{\uparrow}:=\left\{\delta\in R_A\setminus R_A^0 \text{ }: \text{ } \text{for any }\rho\in R_A\setminus R_A^0, \delta+\rho\notin R_A\setminus R_A^0\right\}\subseteq R_A\setminus R_A^0,
    \end{equation*}
    and note that from \eqref{Eq:BracketInu} we can deduce that
    \begin{equation}\label{Eq:CentreOfUnipotent}
        \mathfrak{z}(\mathfrak{u})=\sum_{\delta\in \left(R_A\setminus R_A^0\right)^{\uparrow}}\C E_{\delta}.
    \end{equation}

    Recall that $\tau(E_{\delta})=-E_{-\delta}$, hence for $v\in\mathfrak{u}$ written as in \eqref{Eq:ModelvinLieAlgebra} it follows that
    \begin{equation}\label{Eq:Bracketvtauv}
        [v,\tau(v)]=-\sum_{\delta,\rho\in R_A\setminus R_A^0}\mu_{\delta}\overline{\mu_{\rho}}N_{\delta,-\rho}E_{\delta-\rho}.
    \end{equation}
    
    Given that for any pair $\delta,\rho\in R_A\setminus R_A^0$, $\delta-\rho\notin (R_A\setminus R_A^0)^{\uparrow}$, the previous equation and \eqref{Eq:CentreOfUnipotent} imply that
    \begin{equation*}
        \pi_{\mathfrak{z}(\mathfrak{u})}[v,\tau(v)]=\{0\}, 
    \end{equation*}
    and since $v\in\mathfrak{u}$ was arbitrary the result follows.
\end{proof}

\begin{cor}\label{Cor:ReductionToHarmonicityIfUabelian}
    Under the conditions of Definition \ref{Def:HYMHequations}, assume further that $U$ is abelian. Then $\pi_{\mathfrak{u}}[\Phi,\tau(\Phi)]=0$ and the coupled Hermitian Yang--Mills--Hodge equations with constant $c\in\mathfrak{z}(\mathfrak{q})$ are 
    \begin{equation}\label{Eq:AbelianCoupledHYMHequations}
        \left\{\begin{array}{rr}
          \Lambda\left(F_A+[\Phi,\tau(\Phi)]\right)=c
          \\ \\
          \overline{\partial}^*_A\Phi=0.
    \end{array}\right.
    \end{equation}
\end{cor}

\begin{proof}
    From Lemma \ref{Lemma:BracketDoesntTouchCentre}, $\pi_{\mathfrak{u}}[\mathfrak{u},\tau(\mathfrak{u})]=\{0\}$, hence $\pi_{\mathfrak{u}}[\Phi,\tau(\Phi)]=0$. The roles of $\mathfrak{u}$ and $\tau(\mathfrak{u})$ in Lemma \ref{Lemma:BracketDoesntTouchCentre} are interchangeable (once we replace $\mathfrak{p}$ with the opposite parabolic subalgebra $\mathfrak{p}^-:=\mathfrak{l}\oplus\tau(\mathfrak{u})$), thus $\pi_{\tau(\mathfrak{u})}[\Phi,\tau(\Phi)]=0$. Since $\mathfrak{g}=\mathfrak{l}\oplus\mathfrak{u}\oplus\tau(\mathfrak{u})$, it follows that $\pi_{\mathfrak{l}}[\Phi,\tau(\Phi)]=[\Phi,\tau(\Phi)]$ and \eqref{Eq:CoupledHYMHequations} reduce to \eqref{Eq:AbelianCoupledHYMHequations}.
\end{proof}

We now turn to the existence problem for solutions to \eqref{Eq:CoupledHYMHequations}. Recall that, by the isomorphism in Proposition \ref{Prop:GaugeGroupIsASemidirectProduct}, gauge transformations $g\in\mathcal{G}_H$ correspond to pairs $(\hat{g},f)\in\mathcal{G}_L\ltimes \Gamma(E_L(U))$, and the corresponding induced action of $\mathcal{G}_L\ltimes \Gamma(E_L(U))$ on Chern--Singer pairs $(A,\Phi)$ is given by Proposition \ref{Prop:InducedActions} (see also Remark \ref{Rmk:SemidirectProdAction}) --- up to composing with the bijection in Theorem \ref{Thm:ChernSingerCorr}.

\begin{question}\label{Question:ExistenceProblemcHYMH}\em
    For which pairs $(A,\Phi)\in\mathcal{A}_Q^{1,1}Z$ is there a gauge transformation $\hat{g}\in\mathcal{G}_L$ and a map $f\in \Gamma(E_L(U))$ such that $(\hat{g}\cdot A,\hat{g}\cdot (f\cdot \Phi))$ is a solution to \eqref{Eq:CoupledHYMHequations}?
\end{question}

The integrability conditions $F_A^{0,2}=0$ and $\overline{\partial}_A\Phi-\frac{1}{2}[\Phi,\Phi]=0$ --- as well as the condition that $\Phi$ is of type $(0,1)$ with respect to the holomorphic structure determined by $A$ --- are invariant under the action of $\mathcal{G}_L\ltimes \Gamma(E_L(U))$, hence once a pair $(A,\Phi)$ satisfy them every other pair in its $\mathcal{G}_L\ltimes \Gamma(E_L(U))$ orbit satisfies them as well. Note, furthermore, that the coupled Hermitian Yang--Mills--Hodge equations \eqref{Eq:CoupledHYMHequations} are invariant under the action of the gauge group $\mathcal{G}_Q$; hence if we find a solution to \eqref{Eq:CoupledHYMHequations} in the $\mathcal{G}_L\ltimes \Gamma(E_L(U))$-orbit of a given pair $(A,\Phi)$, the pair $(q\cdot A,q\cdot \Phi)$ will also be a solution to \eqref{Eq:CoupledHYMHequations} for any $q\in\mathcal{G}_Q$. 

\begin{definicion}\label{Def:UniquenesCoupledHYMH}\em
    Given Chern--Singer pair $(A,\Phi)\in\mathcal{A}_Q^{1,1}Z$, the existence problem in Question \ref{Question:ExistenceProblemcHYMH} is said to admit a \textit{unique solution up to unitary gauge transformation for $(A,\Phi)$} if for all $\hat{g}_1,\hat{g}_2\in\mathcal{G}_L$ and $f_1,f_2\in \Gamma(E_L(U))$ such that both $(\hat{g}_1\cdot A,\hat{g}_1\cdot (f_1\cdot \Phi))$ and $(\hat{g}_2\cdot A,\hat{g}_2\cdot (f_2\cdot \Phi))$ are solutions to \eqref{Eq:CoupledHYMHequations}, $f_1=f_2$ and there exists a gauge transformation $q\in\mathcal{G}_Q$ such that $\hat{g}_1=q\hat{g}_2$.
\end{definicion}

Let $P:=H$ be again a parabolic subgroup of $G$. As in the case of the previous equations, the existence of solutions to the coupled Hermitian Yang--Mills--Hodge \eqref{Eq:CoupledHYMHequations} imposes, as a consequence of Chern--Weil theory, restrictions on the values of the constant $c\in\mathfrak{z}(\mathfrak{q})$. We will need the following technical lemma.

\begin{lema}\label{Lemma:EstimateOnBracket}
    Let $\lambda_{\alpha}$ be the fundamental weight of $\mathfrak{p}$ associated to the simple root $\alpha\in A$, with respect to a given Cartan subalgebra of $\mathfrak{g}^s$, choice of simple roots $\Delta$ and subset $A\subseteq \Delta$ defining the parabolic subalgebra $\mathfrak{p}$ as in \eqref{Eq:StandardParabolicSubalgebra}. Then
    \begin{equation}\label{Eq:EstimateSignBracket}
        \int_X i\lambda_{\alpha}\circ\pi_{\mathfrak{z}(\mathfrak{q})}\left(\Lambda \pi_{\mathfrak{l}}[\Phi,\tau(\Phi)]\right)\omega^{[n]}\geq 0.
    \end{equation}
\end{lema}

\begin{proof}
Choose a local unitary frame field of $(1,0)$ forms $\theta_1,\dots,\theta_n$ of the holomorphic cotangent bundle of $X$ such that $\omega=i\sum_{k=1}^n\theta_k\wedge\overline{\theta}_k$ locally (cf. \cite[Section 3.2]{KobVectBund} and \cite[Section VI.5.2]{Demailly}). We can check that $\Lambda(\theta_k\wedge\overline{\theta}_l)=-i\delta_{kl}$ (see the formula in the proof of \cite[Proposition VI.5.8]{Demailly}) for all indices $k,l\in\{1,\dots,n\}$ --- where $\delta_{kl}$ stands for the Kronecker delta. In this local frame field we can write $\Phi=\sum_{k=1}^n\phi_k\overline{\theta}_k$ for some $\mathfrak{u}$-valued functions $\{\phi_k\}_{k=1,\dots,n}$ defined locally. Hence $\tau(\Phi)=\sum_{k=1}^n\tau(\phi_k)\theta_k$ and
\begin{equation}\label{Eq:LocalFrameComputationBracketPhi}
    i\lambda_{\alpha}\circ\pi_{\mathfrak{z}(\mathfrak{q})}\left(\Lambda\pi_{\mathfrak{l}}[\Phi,\tau(\Phi)]\right)=i\lambda_{\alpha}\circ\pi_{\mathfrak{z}(\mathfrak{q})}\left(i\sum_{k=1}^n\pi_{\mathfrak{l}}[\phi_k,\tau(\phi_k)]\right)
\end{equation}
in this local frame field. 

Given a function $f\in C^{\infty}(X,\R)$, since $\omega^{[n]}$ is a volume form, if $f\geq 0$ then $\int_Xf\omega^{[n]}\geq 0$. Hence, by \eqref{Eq:LocalFrameComputationBracketPhi}, it suffices to prove that $i\lambda_{\alpha}\circ\pi_{\mathfrak{z}(\mathfrak{q})}\left(i\pi_{\mathfrak{l}}[v,\tau(v)]\right)\geq 0$ for all $v\in\mathfrak{u}$ to establish \eqref{Eq:EstimateSignBracket}. Choosing a Weyl--Chevalley basis for $\mathfrak{g}^s$ (Proposition \ref{Prop:WeylChevalleyBasis}) and using \eqref{Eq:Bracketvtauv} we obtain
\begin{equation*}
    \pi_{\mathfrak{z}(\mathfrak{q})}\left(i\pi_{\mathfrak{l}}[v,\tau(v)]\right)=-i\sum_{\beta\in A}\abs{\mu_{\beta}}^2H_{\beta},
\end{equation*}
for some (possibly zero) $\mu_{\alpha}\in\C$ for all $\alpha\in A$. Thus, from the definition of fundamental weights and the equation above we see that $i\lambda_{\alpha}\circ\pi_{\mathfrak{z}(\mathfrak{q})}\left(i\pi_{\mathfrak{l}}[v,\tau(v)]\right)=\abs{\mu_{\alpha}}^2\geq 0$, as we wanted to prove.

\end{proof}

\begin{prop}\label{Prop:ConstantscHYMHformConvexSet}
    The possible values of the constant $c\in\mathfrak{z}(\mathfrak{q})$ for which the coupled Hermitian Yang--Mills--Hodge equations \eqref{Eq:CoupledHYMHequations} admit solutions define a convex subset of a real vector space of dimension $\dim(\mathfrak{z}(\mathfrak{q}))-\dim(\mathfrak{z}(\mathfrak{k}))$.
\end{prop}

\begin{proof}
    Let us choose a Cartan subalgebra of $\mathfrak{g}^s$, a set of simple roots $\Delta$ and subset $A\subseteq \Delta$ defining the parabolic subalgebra $\mathfrak{p}$ as in \eqref{Eq:StandardParabolicSubalgebra}. Recall that $\mathfrak{z}(\mathfrak{k})\subseteq \mathfrak{z}(\mathfrak{q})$ and $[\mathfrak{u},\tau(\mathfrak{u})]\subseteq \mathfrak{c}(\mathfrak{q})$ (see Corollary \ref{Cor:SplittingTheCentre}). Let $\{s_1,\dots,s_l\}$ be a basis for $\mathfrak{z}(\mathfrak{k})$ (where we have taken $l:=\dim(\mathfrak{z}(\mathfrak{k}))$). Taking $\{iH_{\alpha}\}_{\alpha\in A}$ as the basis for $\mathfrak{c}(\mathfrak{q})$, we can write
    \begin{equation}\label{Eq:MeoCoordinatesForc}       c=\gamma_1s_1+\dots+\gamma_{l}s_l+\sum_{\alpha\in A}\mu_{\alpha}iH_{\alpha}
    \end{equation}
    for some real parameters $\gamma_1,\dots,\gamma_l\in \R$ and $\mu_{\alpha}\in \R$ for all $\alpha\in A$. Let $\{p_1,\dots,p_l\}\subset \mathfrak{z}(\mathfrak{k})^*$ be the dual basis to $\{s_1,\dots,s_l\}$. The same computation as in the proof of Proposition \ref{Prop:ncHYMrestrictionsonparameters} applied to the first equation in \eqref{Eq:CoupledHYMHequations} shows that
    \begin{equation}\label{Eq:NeoFixingValuesOfCoordinates}
        \gamma_i=\frac{1}{\mathrm{vol}_{\omega}(X)}\langle[p_i(\pi_{\mathfrak{z}(\mathfrak{q})}F_A)]\smile [\omega^{[n-1]}],[X]\rangle
        \quad \text{for all $i=1,\dots,l$.}
    \end{equation}

    Note that the dual basis to $\{iH_{\alpha}\}_{\alpha\in A}$ is given by $\{-i\lambda_{\alpha}\}_{\alpha\in A}\subset \mathfrak{c}(\mathfrak{q})^*$ --- where $\lambda_{\alpha}$ denotes the fundamental weight associated to $\alpha\in A$. Acting on the first equation of \eqref{Eq:CoupledHYMHequations} with $-i\lambda_{\beta}\circ\pi_{\mathfrak{z}(\mathfrak{q})}$, integrating over $X$ (using the volume form $\omega^{[n]}$) and using Lemma \ref{Lemma:EstimateOnBracket}, we have
    \begin{equation}\label{Eq:EstimateValuesConstants}
        \mu_{\beta}\leq \frac{1}{\mathrm{vol}_{\omega}(X)}\langle[-i\lambda_{\beta}\circ\pi_{\mathfrak{z}(\mathfrak{q})}(F_A)]\smile [\omega^{[n-1]}],[X]\rangle
        \quad \text{for all }\beta\in A.
    \end{equation}

    Once again by Chern--Weil theory, the right-hand side of \eqref{Eq:NeoFixingValuesOfCoordinates} and \eqref{Eq:EstimateValuesConstants} is independent of $A$. From these two equations, together with $\dim(\mathfrak{c}(\mathfrak{q}))=\dim(\mathfrak{z}(\mathfrak{q}))-\dim(\mathfrak{z}(\mathfrak{k}))$, the result follows.

\end{proof}

\subsection{Equivalence with the non-central Hermitian Yang--Mills equation}

Let $P:=H$ be once again a parabolic subgroup of $G$. Given the holomorphic $P$-bundle $E_P\xrightarrow{}X$ over $X$ as above, we consider its canonical $G$-extension $\sigma_{\xi}:E_P\subseteq E_G$, with associated section $\xi\in\Gamma(E_G/P)$, as well as the rest of data fixed at the beginning of this section.

\begin{prop}\label{Prop:EquivalencencHYMandcHYMH}
    A connection $B\in\mathcal{A}_K^{1,1}(\xi)$ is a solution to the non-central Hermitian Yang--Mills equation \eqref{Eq:DeformedHYMeqGeneral} with constant $c\in\mathfrak{z}(\mathfrak{q})$ if and only if the corresponding integrable Chern--Singer pair $(A,\Phi)\in \mathcal{A}_Q^{1,1}Z$ (given by Proposition \ref{Prop:RelationBetweenConnections}) is a solution to the coupled Hermitian Yang--Mills--Hodge equations \eqref{Eq:CoupledHYMHequations} with the same constant. 
\end{prop}

\begin{proof}
    Let $\iota:=\sigma_{\xi}\circ\sigma_L:E_L\subseteq E_{G}$ as in the statement of Proposition \ref{Prop:RelationBetweenConnections}. Taking the pullback of a form by a map commutes with the wedge product, hence $\Lambda(\iota^*F_B)=\iota^*\Lambda F_B$. Moreover, if $c_{\xi}\in\Omega^0(X,E_K(\mathfrak{k}))$ is the element induced by a constant $c\in\mathfrak{z}(\mathfrak{q})$, we have $\iota^*c_{\xi}=c$. Thus, if $B$ is a solution to the non-central Hermitian Yang--Mills equation \eqref{Eq:DeformedHYMeqGeneral} with constant $c\in\mathfrak{z}(\mathfrak{q})$, it follows that
    \begin{equation}\label{Eq:HalfwaydHYMandHYMH}
        \Lambda (\iota^* F_B)=\iota^*\Lambda F_B=c.
    \end{equation}

    Note that $\iota^*F_{B}=d(\iota^*B)+\frac{1}{2}[\iota^*B,\iota^*B]$. Replacing $\iota^*B$ for its expression in terms of $A$ and $\Phi$ in Corollary \ref{Cor:RelationBAPhi}, 
    \begin{align*}
        \iota^*F_{B}&=F_A-d_A(\tau(\Phi)+\Phi)+\frac{1}{2}[\tau(\Phi)+\Phi,\tau(\Phi)+\Phi]\\
        &=F_A+\pi_{\mathfrak{l}}[\Phi,\tau(\Phi)]\\
        &\textcolor{white}{=}-\partial_A\Phi+\pi_{\mathfrak{u}}[\Phi,\tau(\Phi)]\\
        &\textcolor{white}{=} -\overline{\partial}_A(\tau(\Phi))+\pi_{\tau(\mathfrak{u})}[\Phi,\tau(\Phi)]
    \end{align*}
    --- where we have used the integrability conditions of the pair $(A,\Phi)$ to simplify the last expression.

    Now, apply the operator $\Lambda$ on both sides of the previous equation, and substitute the left hand side using \eqref{Eq:HalfwaydHYMandHYMH}. The first line in the last equality takes values in $\mathfrak{l}$, the second in $\mathfrak{u}$ and the third in $\tau(\mathfrak{u})$. Observe, moreover, that the last term is just the image of the second one under $\tau$. Since $\mathfrak{g}=\mathfrak{l}\oplus\mathfrak{u}\oplus\tau(\mathfrak{u})$, we deduce that \eqref{Eq:HalfwaydHYMandHYMH} is equivalent to
    \begin{equation}\label{Eq:AlmostCHYMHequations}
        \left\{\begin{array}{ll}
          \Lambda\left(F_A+\pi_{\mathfrak{l}}[\Phi,\tau(\Phi)]\right)=c
          \\ \\
          \Lambda\left(\partial_A\Phi-\pi_{\mathfrak{u}}[\Phi,\tau(\Phi)]\right)=0,
        \end{array}\right.
    \end{equation}
    which, after multiplying the second equality by $-i$ and using the Kähler identity $\overline{\partial}_A^*=-i\Lambda\partial_A$ (see \cite[Remark (7.1.2)]{LubkeTelemanBook}), are the coupled Hermitian Yang--Mills--Hodge equations \eqref{Eq:CoupledHYMHequations}. Hence the Chern--Singer pair $(A,\Phi)$ associated to a solution of \eqref{Eq:DeformedHYMeqGeneral} is a solution to \eqref{Eq:CoupledHYMHequations}.
    
    To finish the proof, it is enough to show that if $B\in\mathcal{A}_K^{1,1}(\xi)$ is a solution to \eqref{Eq:HalfwaydHYMandHYMH}, then it is also a solution to the non-central Hermitian Yang--Mills equation \eqref{Eq:DeformedHYMeqGeneral}. This follows from the fact that, by equivariance, there is a single possible extension of $\Lambda(\iota^*F_B)$ and $c$ to $\Omega^0(X,E_G(\mathfrak{g}))$ (or $\Omega^0(X,E_K(\mathfrak{k}))$); hence this extension is given by $\Lambda F_B$ and $c_{\xi}$ respectively. Assuming that $\Lambda(\iota^*F_B)=c$, uniqueness implies that $\Lambda F_B=c_{\xi}$, as we wanted to prove.
\end{proof}

\begin{obs}\em\label{Rmk:SolToncHYMimpliesSoltocHYMHalways}
    Note that to prove that the connection $B\in\mathcal{A}_K^{1,1}(\xi)$ corresponding to a solution $(A,\Phi)$ to the coupled Hermitian Yang--Mills--Hodge equation \eqref{Eq:CoupledHYMHequations} is a solution to the non-central Hermitian Yang--Mills equation \eqref{Eq:DeformedHYMeqGeneral} we use in a crucial manner that because $P$ is a parabolic subgroup of $G$ the Lie algebras satisfy $\mathfrak{g}=\mathfrak{p}\oplus\tau(\mathfrak{u})$ --- in fact, if we replace $P$ by a general non-reductive group $H$, $B\in\mathcal{A}_K^{1,1}(\xi)$ need not be a solution to \eqref{Eq:DeformedHYMeqGeneral}, see Remark \ref{Rmk:CoupledHYMHforAdditiveGroup}. However, the proof that the Chern--Singer pair $(A,\Phi)\in\mathcal{A}_Q^{1,1}Z$ corresponding to a solution $B\in\mathcal{A}_K^{1,1}(\xi)$ to \eqref{Eq:DeformedHYMeqGeneral} is a solution to \eqref{Eq:CoupledHYMHequations} does not use the fact that $P$ is a parabolic subgroup, hence it is still valid if we replace $P$ for a general connected complex linear algebraic group $H$.
\end{obs}

\begin{cor}\label{Cor:EquivalenceOfQuestionsncHYMcHYMH}
    Let $B\in\mathcal{A}_K^{1,1}(\xi)$ and let $(A,\Phi)$ be the corresponding Chern--Singer pair given by Proposition \ref{Prop:RelationBetweenConnections}. The following statements are equivalent:
    \begin{enumerate}
        \item There exists a gauge transformation $g\in\mathcal{G}_P$ such that $g\cdot B$ is a solution to the non-central Hermitian Yang--Mills equation \eqref{Eq:DeformedHYMeqGeneral} with constant $c\in\mathfrak{z}(\mathfrak{q})$.

        \item There exists a gauge transformation $\hat{g}\in\mathcal{G}_L$ and a map $f\in \Gamma(E_L(U))$ such that the pair $(\hat{g}\cdot A,\hat{g}\cdot (f\cdot \Phi))$ is a solution to the coupled Hermitian Yang--Mills--Hodge with constant $c\in\mathfrak{z}(\mathfrak{q})$.
    \end{enumerate}

    Moreover, (1) admits a unique solution up to unitary gauge transformation for $B$ if and only if (2) admits a unique solution up to unitary gauge transformation for $(A,\Phi)$.
\end{cor}

\begin{proof}
    This is a straightforward consequence of Proposition \ref{Prop:EquivalencencHYMandcHYMH} and Proposition \ref{Prop:InducedActions}, together with the generalizations of the Chern--Singer correspondence given in Proposition \ref{Prop:FirstGenChernSinger} and Corollary \ref{Cor:ChernSingerNonReductive} --- see also Remark \ref{Rmk:SemidirectProdAction}.
\end{proof}

From the previous discussion, we conclude that not only does the existence of a solution to the non-central Hermitian Yang--Mills equation \eqref{Eq:DeformedHYMeqGeneral} induce a solution to the coupled Hermitian Yang--Mills--Hodge equations \eqref{Eq:CoupledHYMHequations} and viceversa, but, in addition, Questions \ref{Question:HKquestiononDefHYM} and \ref{Question:ExistenceProblemcHYMH} are equivalent. If $c\in\mathfrak{z}(\mathfrak{q})$ is $\mathfrak{c}(\mathfrak{q})$-positive (as in Definition \ref{Def:PositivityForc}), the analogous statements are true also for solutions of the Hermitian Yang--Mills--Higgs \eqref{Eq:IgnasisEqGENERAL} and the coupled Hermitian Yang--Mills--Hodge equations \ref{Eq:CoupledHYMHequations} --- it is enough to use the results above in conjunction with Corollary \ref{Cor:EquivalenceOfSolutions} and Proposition \ref{Props:EquivalenceExistenceQuestionNCHYMandHYMH}.

\begin{obs}\em
    If $(X,\omega)$ is a general Hermitian manifold which is not necessarily Kähler, then the existence of solutions to the non-central Hermitian Yang--Mills equation \eqref{Eq:DeformedHYMeqGeneral} is equivalent to the existence of solutions to 
    \begin{equation}\label{Eq:NonKahlerCoupledHYMHequations}
        \left\{\begin{array}{ll}
          \Lambda\left(F_A+\pi_{\mathfrak{l}}[\Phi,\tau(\Phi)]\right)=c
          \\ \\
          \overline{\partial}^*_A\Phi+\dfrac{i}{(n-1)!}*\left(\partial(\omega^{n-1})\wedge\Phi\right)+i\Lambda\pi_{\mathfrak{u}}[\Phi,\tau(\Phi)]=0,
    \end{array}\right.
    \end{equation}
    where $n=\dim_{\C}X$ and $*$ denotes the Hodge star operator --- this follow by using \cite[Lemma (7.1.1)]{LubkeTelemanBook} (which works for arbitrary Hermitian metrics on $X$) instead of the Kähler identities to simplify \eqref{Eq:AlmostCHYMHequations} during the proof of Proposition \ref{Prop:EquivalencencHYMandcHYMH}.

    This suggests that the appropriate generalization of the coupled Hermitian Yang--Mills--Hodge equations when $\omega$ is not Kähler (e.g., Gauduchon) is given by \eqref{Eq:NonKahlerCoupledHYMHequations}. Replacing the original equations \eqref{Eq:CoupledHYMHequations} by \eqref{Eq:NonKahlerCoupledHYMHequations} all the results in the previous sections with the exception of Proposition \ref{Prop:ConstantscHYMHformConvexSet} are, \textit{mutatis mutandis}, still valid when $\omega$ is not Kähler\footnote{Once again, Proposition \ref{Prop:ConstantscHYMHformConvexSet} is still true if we assume that $\omega$ is balanced.} --- thus also, crucially, the equivalence with the non-central Hermitian Yang--Mills and the Hermitian Yang--Mills--Higgs equations.
\end{obs}

\subsection{$\Omega$-moment map interpretation of the equations}\label{Section:OmegaMomentMapInterpretation}

Due to the second equation in \eqref{Eq:CoupledHYMHequations}, it appears that the coupled Hermitian Yang--Mills--Hodge equations cannot be interpreted as moment map equations in the usual sense. We can, nevertheless, use the theory of $\Omega$-moment maps introduced in \cite{BercziKirwan} to provide an alternative interpretation of \eqref{Eq:CoupledHYMHequations} as an \textit{infinite-dimensional $\Omega$-moment map}.

We first introduce the notion of $\Omega$-moment maps in the finite-dimensional setting, as introduced in \cite{BercziKirwan}, to which we refer for further details.

Let $G$ be connected complex reductive group and $K$ a maximal compact subgroup.

\begin{obs}\em
    The dual of the Lie algebra of $K$, $\mathfrak{k}^*=\Hom_{\R}(\mathfrak{k},\R)$, embeds inside $\mathfrak{g}^*=\Hom_{\C}(\mathfrak{g},\C)$ as
    \begin{equation}\label{Eq:InclusionDualsLieAlgebras}
        \mathfrak{k}^*\cong\{\xi\in\Hom_{\C}(\mathfrak{g},\C):\xi(\mathfrak{k})\subseteq \R\}\subseteq \Hom_{\C}(\mathfrak{g},\C)=\mathfrak{g}^*
    \end{equation}
    --- i.e., we identify a map in $\Hom_{\R}(\mathfrak{k},\R)$ with its complexifications inside $\Hom_{\C}(\mathfrak{g},\C)$.
\end{obs}

Consider $Y$ a Kähler manifold endowed with a holomorphic $G$-action. If we choose a maximal compact subgroup $K$ of $G$ and a Kähler form $\omega$ in $Y$ which is invariant under $K$ (which can always be achieved by averaging over $K$ any Kähler form using the Haar measure in $K$), then the induced $K$ action in $(Y,\omega)$ is symplectic and it makes sense to ask whether a moment map $\mu_{(K,\omega)}:X\xrightarrow{}\mathfrak{k}^*$ for this action exists. Suppose that such a choice of maximal compact subgroup $K$ and Kähler form $\omega$ in $Y$ has been made, and that the resulting action is Hamiltonian with moment map $\mu_{(K,\omega)}$. Any other connected maximal compact subgroup $K'$ of $G$ is related to $K$ by conjugation, i.e. there exists an element $g\in G$ such that $K'=gKg^{-1}=\Ad_g(K)$. A straightforward argument shows that the form $\omega':=g^*\omega$ in $Y$ is a $K'$-invariant Kähler form on $Y$ and the map $\mu_{(K',\omega')}=\Ad^*_{g^{-1}}\circ\mu_{(K,\omega)}\circ g$ is a moment map for the action of $K'$ on $(Y,\omega')$. Hence, knowing a moment map for a given pair $(K,\omega)$ amounts to knowing a moment map for any other pair $(K',\omega')$ in its $G$-orbit.

We can rephrase the previous observations as follows. Let $\Omega$ be a $G$-orbit inside the space of pairs
\begin{equation}\label{Eq:SetofPairsKmaxcompcatomegaKahlerform}
    \{(K,\omega): K\in \pazocal{K}_G\text{  and  $\omega$ is a $K$-invariant Kähler form in $Y$}\},
\end{equation}
where $\pazocal{K}_G$ denotes the space of maximal compact subgroups of $G$. The set $\Omega$ can be given the structure of a smooth manifold by identifying it with the quotient of $G$ by the stabilizer of the $G$-action on $(K,\omega)$, for a given $(K,\omega)\in\Omega$.

\begin{definicion}\em\label{Def:GeqKahlerStructureonY}
    We call a $G$-orbit $\Omega$ inside the set of pairs defined in \eqref{Eq:SetofPairsKmaxcompcatomegaKahlerform} --- with the smooth structure defined above --- a \textit{$G$-equivariant Kähler structure} on $Y$.
\end{definicion}

We have seen above that if we have a moment map $\mu_{(K,\omega)}$ for a given choice $(K,\omega)$ inside a $G$-equivariant Kähler structure $\Omega$ on $Y$, then we automatically have a moment map for any other pair in $\Omega$. This motivates the following.

\begin{definicion}\label{Def:FirstDefOmegaMomentMap}\em
    Let $G$ be a connected complex reductive group, $Y$ a Kähler manifold with a holomorphic $G$-action and $\Omega$ a $G$-equivariant Kähler structure on $Y$. An \textit{$\Omega$-moment map} for the holomorphic $G$-action on $Y$ is a smooth $G$-equivariant map
    \begin{equation}\label{Eq:OmegaMomentMap}
        \mathfrak{m}:\Omega\times Y\xrightarrow{}\mathfrak{g}^*
    \end{equation}
    such that for any pair $(K,\omega)\in \Omega$, the map
    \begin{equation*}
        \mathfrak{m}(K,\omega,\cdot):Y\xrightarrow{}\mathfrak{g}^*
    \end{equation*}
    is the composition of a moment map $\mu_{(K,\omega)}:X\xrightarrow{}\mathfrak{k}^*$ for the $K$ action on $(Y,\omega)$ with the embedding of $\mathfrak{k}^*$ in $\mathfrak{g}^*$ defined on \eqref{Eq:InclusionDualsLieAlgebras}. If there exists an $\Omega$-moment map for the holomorphic action of $G$ on $Y$, this holomorphic action is said to be \textit{Hamiltonian}.
\end{definicion}

Note that, once we fix an element $(K,\omega)\in\Omega$ --- where $\Omega$ denotes a $G$-equivariant Kähler structure on $Y$ --- by $G$-equivariance the $\Omega$-moment map is determined by its restriction to $\{(K,\omega)\}\times Y$. Hence, the existence and choice of an $\Omega$-moment map for the holomorphic $G$-action on $Y$ is equivalent to the existence and choice of a moment map (in the usual sense) for the symplectic action of $K$ on $(Y,\omega)$. 

Let $a\in\mathfrak{g}$. Fix an element $(K,\omega)\in\Omega$, and let $\tau$ be the $\C$-antilinear involution on $\mathfrak{g}$ associated to the real form $\mathfrak{k}$. Given an $\Omega$-moment map $\mathfrak{m}$ as above, we define the map
\begin{equation*}
    \mathfrak{m}_a(K,\omega,\cdot):=\langle \mathfrak{m}(K,\omega,\cdot),a\rangle:\Omega\times Y\xrightarrow{}\C.
\end{equation*}

A straightforward computation using the definition of $\mathfrak{m}$ and the properties of usual moment maps shows that 
\begin{equation}\label{Eq:OmegaMomentMapDifferentialEq}
    (\mathfrak{m}_a)_{*,(K,\omega,x)}(0,\xi)=\frac{1}{2i}\left(\eta_{\omega,x}(\xi,\rho(\tau(a))_x)-\eta_{\omega,x}(\rho(a)_x,\xi)\right),
\end{equation}
where $\eta_{\omega}$ is the Hermitian metric in $Y$ such that $\omega=-\text{Im}(\eta_{\omega})$ (we take the convention that $\eta_{\omega}$ is $\C$-antilinear in its second variable) and $\rho$ denotes the infinitesimal action of $G$ on $Y$.

We refer to equation \eqref{Eq:OmegaMomentMapDifferentialEq} as the \textit{$\Omega$-moment map differential equation}. Observe, furthermore, that if $a\in \mathfrak{k}$ (i.e. $\tau(a)=a$) the right-hand-side of \eqref{Eq:OmegaMomentMapDifferentialEq} is just $\omega_x(\rho(a)_x,\eta)$. The previous discussion shows that a smooth $G$-equivariant map $\mathfrak{m}:\Omega\times Y\xrightarrow{}\mathfrak{g}^*$ is an $\Omega$-moment map for the holomorphic $G$-action on $Y$ --- with respect to a $G$-equivariant Kähler structure $\Omega$ on $Y$ --- if and only if it satisfies the $\Omega$-moment map differential equation \eqref{Eq:OmegaMomentMapDifferentialEq} (\cite[Lemma 5.5]{BercziKirwan}).

For our purposes, the main advantage of the $\Omega$-moment map point of view --- in contrast to the classical one coming from symplectic geometry --- is that it admits a natural generalization to the situation where the group which is acting holomorphically is no longer assumed to be reductive. 

\begin{definicion}\em\label{Def:HeqKahlerstructureinX}
    Let $X$ be a Kähler manifold and let $H$ be a connected complex linear algebraic group\footnote{In \cite{BercziKirwan}, it is assumed throughout the discussion that the group $H$ has an internally graded unipotent radical. This assumption is not needed in either Definition \ref{Def:HeqKahlerstructureinX} or Definition \ref{Def:MostGenOmegaMomentMap}, hence we choose instead to give the definitions in greater generality.} which acts holomorphically on $X$. An \textit{$H$-equivariant Kähler structure on $X$} is an $H$-orbit $\Omega$ in the space of pairs
    \begin{equation}\label{Eq:SetofPairsNonReductive}
    \{(K,\omega)\in\Omega_{G,Y}: K\cap H\in\pazocal{K}_H\},
    \end{equation}
    where $Y$ is a Kähler manifold with a holomorphic action of a connected complex reductive linear algebraic group $G$ and $\Omega_{G,Y}$ is a $G$-equivariant Kähler structure on $Y$ (in the sense of Definition \ref{Def:GeqKahlerStructureonY}) such that $H$ is a linear algebraic subgroup of $G$, $X$ is a complex submanifold of $Y$, and the action of $H$ on $X$ is the restriction of the action of $G$ on $Y$. 
\end{definicion}

\begin{obs}\em
    If $H$ is reductive, it suffices to take $G=H$ and $Y=X$ in the previous definition to show that it is equivalent to Definition \ref{Def:GeqKahlerStructureonY}.
\end{obs}

Using Definition \ref{Def:HeqKahlerstructureinX} and the characterization that a smooth $G$-equivariant map $\mathfrak{m}:\Omega\times Y\xrightarrow{}\mathfrak{g}^*$ is an $\Omega$-moment map if and only if it satisfies \eqref{Eq:OmegaMomentMapDifferentialEq}, we can extend the definition of an $\Omega$-moment map as follows.

\begin{definicion}\em\label{Def:MostGenOmegaMomentMap}
    Let $X$ be a Kähler manifold, $H$ be a connected complex linear algebraic group which acting holomorphically on $X$ and $\Omega$ be an $H$-equivariant Kähler structure on $X$ (in the sense of Definition \ref{Def:HeqKahlerstructureinX}). An \textit{$\Omega$-moment map} for the $H$-action on $X$ is a smooth $H$-equivariant map
    \begin{equation}\label{Eq:GeneralOmegaMomentMap}
        \mathfrak{m}:\Omega\times X\xrightarrow{}\mathfrak{h}^*
    \end{equation}
    that satisfies the \textit{$\Omega$-moment map differential equation}. This is, for every $a\in \mathfrak{h}$, $x\in X$ and $\xi\in T_xX$,
    \begin{equation*}
        (\mathfrak{m}_a)_{*,(K,\omega,x)}(0,\xi)=\frac{1}{2i}\left(\eta_{\omega,x}(\xi,\rho(\tau(a))_x)-\eta_{\omega,x}(\rho(a)_x,\xi)\right);
    \end{equation*}
    where $\eta_{\omega}$ is the Hermitian metric in $Y$ such that $\omega=-\text{Im}(\eta_{\omega})$, $\tau$ is the $\C$-antilinear involution in $\mathfrak{g}$ associated to the compact real form $\mathfrak{k}$ and $\rho$ denotes the infinitesimal action of $G$ on $Y$.
\end{definicion}

If there exists an $H$-equivariant Kähler structure on $X$ and a corresponding $\Omega$-moment map, we say that the holomorphic action of $H$ on $X$ is \textit{Hamiltonian}.

As a straightforward consequence of the definitions we have the following sufficient condition for an $H$-action to be Hamiltonian.

\begin{lema}\label{Lemma:RestrictionOfMomentMaps}
    Under the hypotheses of Definition \ref{Def:HeqKahlerstructureinX}, if $\mathfrak{m}_{G,Y}:\Omega_{G,Y}\times Y\xrightarrow{}\mathfrak{g}^*$ is an $\Omega_{G,Y}$-moment map for the holomorphic action of $G$ on $Y$, then the $H$-equivariant map $\mathfrak{m}:\Omega\times X\xrightarrow{}\mathfrak{h}^*$ obtained by restricting the domain of $\mathfrak{m}_{G,Y}$ to $\Omega\times X$ and composing with the natural projection $\mathfrak{g}^*\xrightarrow{}\mathfrak{h}^*$ is an $\Omega$-moment map for the holomorphic $H$-action on $X$.
\end{lema}

We now go back to the setting introduced at the beginning of Section \ref{Section:CoupledHYMHodge} with $H$ a complex connected possibly non-reductive linear algebraic group. We have an action of the infinite-dimensional gauge group $\mathcal{G}_H$ on $\mathcal{A}_Q^{1,1}Z$ inherited from the action of $\mathcal{G}_H$ on $\mathcal{C}_H^{\text{int}}$. 

Let $(X,\omega)$ be a compact Kähler manifold. In the infinite-dimensional setting --- see Section \ref{SubsectionMomentMapncHYM} --- the role of the reductive group above is played by the gauge group $\mathcal{G}_G$, while the analogue of the maximal compact subgroup is $\mathcal{G}_K$ (note that $\mathcal{G}_G$ is the complexification of $\mathcal{G}_K$). For a principal $H$-bundle $E_H\xrightarrow{}X$ (with a given Levi subgroup $L$ and smooth $L$-reduction), by Proposition \ref{Prop:GaugeGroupIsASemidirectProduct} we have $\mathcal{G}_H=\mathcal{G}_L\ltimes \Gamma(E_L(U))$. Hence the gauge group $\mathcal{G}_H$ plays the role of the non-reductive group in the infinite-dimensional setting. After extending the structure group of $E_H$ to $G$ we have $\mathcal{G}_H\leq\mathcal{G}_G$ (Corollary \ref{Cor:GPisstabilizerofxi}), and the finite-dimensional theory of $\Omega$-moment maps above extends formally to our infinite dimensional setting with the previous identifications.

Via the bijection between $\mathcal{A}_K^{1,1}(\xi)$ and $\mathcal{A}_Q^{1,1}Z$ (see Propositions \ref{Prop:FirstGenChernSinger}, \ref{Prop:RelationBetweenConnections} and Corollary \ref{Cor:ChernSingerNonReductive}) the Kähler structure in $\mathcal{A}_K^{1,1}(\xi)$ induces a Kähler structure in the set of integrable Chern--Singer pairs $\mathcal{A}_Q^{1,1}Z$; in fact, given that $\mathcal{A}_K^{1,1}(\xi)$ is a Kähler submanifold of $\mathcal{A}_K^{1,1}$, this allows us to consider $\mathcal{A}_Q^{1,1}Z$ as a Kähler submanifold of $\mathcal{A}_K^{1,1}$. As a consequence of this identification, the holomorphic action of $\mathcal{G}_L\ltimes \Gamma(E_L(U))$ on $\mathcal{A}_Q^{1,1}Z$ can be understood as the restriction of the usual holomorphic action of $\mathcal{G}_G$ on $\mathcal{A}_K^{1,1}$. The holomorphic action of $\mathcal{G}_G$ on $\mathcal{A}_K^{1,1}$ is Hamiltonian in the sense of Definition \ref{Def:FirstDefOmegaMomentMap}, since the corresponding action of $\mathcal{G}_K$ on $\mathcal{A}_K^{1,1}$ is Hamiltonian in the usual sense by \eqref{Eq:ABDmomentmap}. Let $\Omega_{\mathcal{G}_G}$ be the $\mathcal{G}_G$-equivariant Kähler structure in $\mathcal{A}_K^{1,1}$ given by the $\mathcal{G}_G$-orbit of $(\mathcal{G}_K,\omega_{\mathcal{A}})$ --- with $\omega_{\mathcal{A}}$ as in \eqref{Eq:SymplecticStructureKconnections}. Then there is an $\Omega_{\mathcal{G}_G}$-moment map 
\begin{equation}\label{Eq:UpstairsOmegaMomentMap}
    \mathfrak{m}_{\mathcal{G}_G}:\Omega_{\mathcal{G}_G}\times \mathcal{A}_{K}^{1,1}\xrightarrow{}\text{Lie}(\mathcal{G}_G)
\end{equation}
for the holomorphic action of $\mathcal{G}_G$ on $\mathcal{A}^{1,1}_{K}$, given by the assignment 
\begin{equation*}
    \mathfrak{m}_{\mathcal{G}_G}(\mathcal{G}_K,\omega_{\mathcal{A}},B)=\Lambda F_B.
\end{equation*}

Let $\Omega$ be the $\mathcal{G}_H$-equivariant Kähler structure on $\mathcal{A}_{Q}^{1,1}Z$ defined by $\Omega_{\mathcal{G}_G}$ --- as in Definition \ref{Def:HeqKahlerstructureinX}. We have the following.

\begin{teorema}\label{Theorem:CHYMHareOmegaMomentMap}
    The holomorphic action of $\mathcal{G}_H$ on $\mathcal{A}_{Q}^{1,1}Z$ is Hamiltonian with respect to the $\mathcal{G}_H$-equivariant Kähler structure $\Omega$, with an $\Omega$-moment map given by
    \begin{equation}\label{Eq:OmegaMomentMapForNonRed}
    \begin{aligned}
    \mathfrak{m}:\Omega\times\mathcal{A}_{Q}^{1,1}Z & \longrightarrow \text{\emph{Lie}}(\mathcal{G}_L)\oplus \text{\emph{Lie}}(\Gamma(E_L(U))) \\
      (\mathcal{G}_K,\omega_{\mathcal{A}},A,\Phi)         & \longmapsto (\Lambda\left(F_A+\pi_{\mathfrak{l}}[\Phi,\tau(\Phi)]\right),\overline{\partial}^*_A\Phi+i\Lambda\pi_{\mathfrak{u}}[\Phi,\tau(\Phi)]).
    \end{aligned}
    \end{equation}
\end{teorema}

\begin{proof}
    The fact that the $\mathcal{G}_H$-action on $\mathcal{A}_{Q}^{1,1}Z$ is Hamiltonian with respect to $\Omega$ is a consequence of Lemma \ref{Lemma:RestrictionOfMomentMaps} (its proof relies only on formal manipulations of the definitions, hence it is still valid in the infinite-dimensional setting). The corresponding $\Omega$-moment map $\mathfrak{m}$ is obtained from the moment map $\mathfrak{m}_{\mathcal{G}_G}$ in \eqref{Eq:UpstairsOmegaMomentMap} by restricting its domain and composing with the projection 
    \begin{equation*}
        \text{Lie}(\mathcal{G}_G)^*\xrightarrow{}\text{Lie}(\mathcal{G}_H)^*=\text{Lie}(\mathcal{G}_L)^*\oplus\text{Lie}(\Gamma(E_L(U)))^*
    \end{equation*}
    --- and later considering the embedding of the Lie algebras into their duals, as usual. 

    The computation of the restriction and projection of $\mathfrak{m}_{\mathcal{G}_G}(\mathcal{G}_K,\omega_{\mathcal{A}},B)=\Lambda F_B$ was done during the course of the proof of Proposition \ref{Prop:EquivalencencHYMandcHYMH} (see also Remark \ref{Rmk:SolToncHYMimpliesSoltocHYMHalways}), and this establishes that the the $\Omega$-moment map $\mathfrak{m}$ is explicitly given by \eqref{Eq:OmegaMomentMapForNonRed}.
\end{proof}

As a consequence of Theorem \ref{Theorem:CHYMHareOmegaMomentMap}, the coupled Hermitian Yang--Mills--Hodge equations can be interpreted as an infinite-dimensional $\Omega$-moment map. This should be understood as a natural non-reductive analogue of the Atiyah--Bott--Donaldson moment map \eqref{Eq:ABDmomentmap}.

\begin{ejem}\em
    Theorem \ref{Theorem:CHYMHareOmegaMomentMap} applies, in particular, to the coupled system of equations \eqref{Eq:GoodOmegaMomentMapEquations} for extensions of vector bundles. In this context, it provides an answer to a question left open in \cite[Section 2.5]{SteveOscar} (alternative to the one we give in Section \ref{Section:GeneralnoncentralHYM}), where it is noted that it does not seem possible to realize the full system as a moment map in the traditional sense.
\end{ejem}

\section{Stability conditions and Hitchin--Kobayashi correspondences}\label{Section:StabilityAndHKcorrespondence}

Let $P$ be a parabolic subgroup of a connected complex reductive Lie group $G$, with unipotent radical $U$. In this final section, we introduce various stability conditions for a holomorphic $P$-bundle over a compact complex manifold $X$, or alternatively for a holomorphic $G$ bundle over $X$ and a holomorphic $P$-reduction of its structure group. Moreover, we show that these stability conditions and the gauge equations \eqref{Eq:DeformedHYMeqGeneral}, \eqref{Eq:IgnasisEqGENERAL} and \eqref{Eq:CoupledHYMHequations} --- more properly, Questions \ref{Question:HKquestiononDefHYM}, \ref{Question:ExistenceIgnasiHYMH} and \ref{Question:ExistenceProblemcHYMH} --- are related by Hitchin--Kobayashi correspondences.

Throughout the section, we let $L$ be a Levi subgroup of $P$, $X$ be a compact connected complex $n$-dimensional manifold, $E_P\xrightarrow{}X$ be a holomorphic $P$-bundle and $E_G\xrightarrow{}X$ be its canonical $G$-extension with its natural holomorphic structure --- where the extension is given by the holomorphic section $\xi\in H^0(X,E_G/P)$. At some points we will assume that we have chosen maximal compact subgroups $Q\subseteq P$ and $K\subseteq G$ such that $Q=K\cap P=K\cap L$, as well as smooth reductions of structure group to $L$, $Q$ or $K$ of the appropriate holomorphic bundles. As in Section \ref{Section:HermitianYangMillsHiggs}, we also fix an invariant inner product $\langle\cdot,\cdot\rangle:\mathfrak{k}\times\mathfrak{k}\xrightarrow{}\R$ on $\mathfrak{k}$ which restricts to $-\kappa(\cdot,\cdot)$ --- where $\kappa$ is the Killing form --- on its semisimple part.

We assume that $X$ is a Kähler manifold with Kähler form $\omega$, although (as we will discuss later on) most of the results in this section are valid when $\omega$ is Gauduchon --- that is, $\partial\overline{\partial}(\omega^{n-1})=0$.

\subsection{Meromorphic reductions, degree and maximal weight}\label{Section:MermorphicRedandMaxWeight}

 To introduce appropriate stability conditions, we first introduce the concepts of meromorphic reduction of structure group (following \cite[Definition 3.2.8]{LubkeTeleman}) and degree of a principal bundle with respect to a reduction and an antidominant character.

\begin{definicion}\em
    A \textit{meromorphic $P$-reduction of structure group of $E_G\xrightarrow{}X$} is a meromorphic section $\sigma$ of the bundle $E_G/P\xrightarrow{}X$.
\end{definicion}

Given a meromorphic $P$-reduction of structure group $\sigma$, there exists a maximal open subset $X_{\sigma}\subseteq X$ --- given by the complement of a closed subset $X\setminus X_{\sigma}$ such that $\text{codim}_{\C}(X\setminus X_{\sigma})\geq 2$ --- such that $\sigma$ defines a holomorphic section over $X_{\sigma}$, and so a $P$-reduction of $E_G$,  $E_P^{\sigma}\subseteq E_G|_{X_{\sigma}}$, over $X_{\sigma}$. We say that $X_{\sigma}$ is the \textit{domain} of the meromorphic $P$-reduction $\sigma$, and denote by $H^0(X_{\sigma},E_G/P)$ the set of meromorphic $P$-reduction of structure group of $E_G\xrightarrow{}X$ with domain $X_{\sigma}\subseteq X$. The $P$-reduction induced by $\sigma$ of the restriction $E_G|_{X_{\sigma}}$. We will consider that a reduction of structure group is a particular instance of a meromorphic reduction of structure group, by taking $X_{\sigma}=X$ (formally, $\text{codim}_{\C}(X\setminus X)=\infty$).

Let $G$ be a connected complex reductive group as above and $P\subseteq G$ be a parabolic subgroup. Given an antidominant character $\chi$ of the Lie algebra $\mathfrak{p}$, by \cite[Lemma 2.4]{GarciaPradaGothenMundetiRiera} there exists a positive integer $n$ such that $n\chi$ exponentiates to a character $\Tilde{\chi}_n:P\xrightarrow{}\C^{\times}$ of $P$.

\begin{definicion}\label{Def:DegreePrincipalBundles}\em
    Let $E_G\xrightarrow{}X$ be a holomorphic $G$-bundle over $X$ and let $P$ be a parabolic subgroup of $G$. The \textit{degree} of $E_G$ with respect to a meromorphic $P$-reduction $\sigma\in H^0(X_{\sigma},E_G/P)$ and the antidominant character $\chi$ of $\mathfrak{p}$ is 
    \begin{equation*}
        \deg(E_G)(\sigma,\chi):=\frac{1}{n}\deg(E_P^{\sigma}\times_{\Tilde{\chi}_n} \C),
    \end{equation*}
    where $n$ is the smallest positive integer for which the character $n\chi$ exponentiates to a character $\Tilde{\chi}_n$ in $P$ and $E_P^{\sigma}\times_{\Tilde{\chi}_n} \C$ is the associated line bundle over $X_{\sigma}$. 
\end{definicion}

Recall that if $L\xrightarrow{}X_0$ is a line bundle over an open set $X_0\subset X$ such that $\text{codim}_{\C}(X\setminus X_{0})\geq 2$, then $L$ defines a rank $1$ torsion-free coherent sheaf over $X$ with singularity set $X\setminus X_0$. The degree of $L$ is then by definition the degree of its determinant line bundle $\det(L):=L^{**}$, which is a line bundle over $X$ (see for example \cite[Section 5.6]{KobVectBund}).

It is convenient for computations to introduce an equivalent definition of degree in terms of the curvature of a certain Chern--Singer connection, as the principal bundle analogue of \eqref{Eq:DegreeForVectorBundles} --- see \cite[Proposition 3.2.10]{LubkeTeleman} and \cite[Section 2.6]{GarciaPradaGothenMundetiRiera} for further discussions and proofs.

\begin{lema}\label{Lemma:ChernWeilFormulaDegree}
    For any given parabolic subgroup $P\subseteq G$, meromorphic $P$-reduction $\sigma\in H^0(X_{\sigma},E_G/P)$ with domain $X_{\sigma}$ and antidominant character $\chi$ in $\mathfrak{p}$, we have
    \begin{equation}\label{Eq:ChernWeilDegreePrincipalBundle}
        \deg(E_G)(\sigma,\chi)=\frac{i}{2\pi}\int_{X_{\sigma}}\chi\circ\pi_{\mathfrak{z}(\mathfrak{q})}(\Lambda F_{A_{\sigma}})\omega^{[n]},
    \end{equation}
    where $Q\subseteq P$ is a maximal compact subgroup of $P$, $E_Q^{\sigma}\subset E_P^{\sigma}$ is a $Q$-reduction of the $P$-bundle $E_P^{\sigma}\xrightarrow{}X_{\sigma}$ and $A_{\sigma}$ is the associated Chern--Singer connection. 
\end{lema}

We can also define a degree function for a principal $P$-bundle $E_P\xrightarrow{}X$, where $P$ is a parabolic subgroup of a certain connected complex reductive group $G$.

\begin{definicion}\label{Def:DegreePrincipalBundlesWithPSubgroup}\em
    Let $E_P\xrightarrow{}X$ be a holomorphic $P$-bundle over $X$ as above and $P'$ a parabolic subgroup of $G$ contained in $P$. The \textit{degree} of $E_P$ with respect to a meromorphic $P'$-reduction $\sigma\in H^0(X_{\sigma},E_P/P')$ and the antidominant character $\chi$ of $\mathfrak{p}'$ is 
    \begin{equation*}
        \deg(E_P)(\sigma,\chi):=\frac{1}{n}\deg(E_{P'}^{\sigma}\times_{\Tilde{\chi}_n} \C),
    \end{equation*}
    where $n$ is the smallest positive integer for which the character $n\chi$ exponentiates to a character $\Tilde{\chi}_n$ in $P'$ and $E_{P'}^{\sigma}\times_{\Tilde{\chi}_n} \C$ is the associated line bundle over $X_{\sigma}$. 
\end{definicion}

Note that if we take $P=G$ the notions of degree given in Definition \ref{Def:DegreePrincipalBundles} and Definition \ref{Def:DegreePrincipalBundlesWithPSubgroup} agree. 

\begin{cor}\label{Cor:DegreeParabolicIsDegreeAbove}
    Let $E_P\xrightarrow{}X$ be a holomorphic $P$-bundle over $X$, and $P'$ a parabolic subgroup of $G$ contained in $P$. For every meromorphic $P'$-reduction $\sigma\in H^0(X_{\sigma},E_P/P')$ and antidominant character $\chi$ of $\mathfrak{p}'$
    \begin{equation*}
        \deg(E_P)(\sigma,\chi)=\deg(E_G)(\sigma_G,\chi),
    \end{equation*}
    where $E_G$ is any $G$-bundle obtained by extending the structure group of $E_P$ to $G$ and $\sigma_G\in H^0(X_{\sigma},E_G/P')$ is the meromorphic $P'$-reduction of $E_G$ obtained by combining the extension $E_P\subseteq E_G$ and $\sigma\in H^0(X_{\sigma},E_P/P')$.
\end{cor}

\begin{proof}
    This follows from a straightforward comparison of Definitions \ref{Def:DegreePrincipalBundles} and \ref{Def:DegreePrincipalBundlesWithPSubgroup}.
\end{proof}

\begin{definicion}\em\label{Def:CompatibleRedsForSubparabolics}
    Let $E_G\xrightarrow{}X$ be a holomorphic $G$-bundle over $X$, $P\leq G$ a parabolic subgroup of $G$, $\sigma\in H^0(X_{\sigma},E_G/P)$ a meromorphic $P$-reduction and $P'\subseteq P$ be a parabolic subgroup of $G$ contained in $P$. A meromorphic $P'$-reduction $\sigma'\in H^0(X_{\sigma'},E_G/P')$ of $E_G$ is \textit{compatible with $\sigma$} if the reduction given by $\sigma'$, $E_{P'}^{\sigma'}\subseteq E_G|_{X_{\sigma'}}$, is the composition of $E_P^{\sigma}\subseteq E_G|_{X_{\sigma}}$ and the meromorphic reduction $E_{P'}^{\sigma'}\subseteq E_P^{\sigma}|_{X_{\sigma'}}$ of $E_P^{\sigma}$.
\end{definicion}

\begin{cor}\label{Cor:DegreeOfFurtherReduction}
    Let $E_G\xrightarrow{}X$ be a holomorphic $G$-bundle, $P\leq G$ a parabolic subgroup, $\sigma\in H^0(X_{\sigma},E_G/P)$ a meromorphic reduction and $\chi$ an antidominant character of $\mathfrak{p}$. Let $P'\leq G$ be another parabolic subgroup such that $P'\subseteq P$ and $\sigma'\in H^0(X_{\sigma'},E_G/P')$ a meromorphic $P'$-reduction compatible with $\sigma$. Then
    \begin{equation*}
        \deg(E_G)(\sigma,\chi)=\deg(E_G)(\sigma',\chi).
    \end{equation*}
\end{cor}

\begin{proof}
    Let $L$ and $L'$ be Levi subgroups of $P$ and $P'$ respectively, and let $E^{\sigma}_{L}$ and $E^{\sigma'}_{L'}$ be smooth reductions of $\sigma$ and $\sigma'$ such that there is an equivariant embedding $\iota_{\sigma',\sigma}:E^{\sigma'}_{L'}\subseteq E^{\sigma}_L|_{X_{\sigma'}}$. After choosing maximal compact subgroups of both reductions and compatible reductions of structure groups, it is readily checked that the induced Chern--Singer connection is the pushforward via $\iota_{\sigma',\sigma}$ of the Chern--Singer connection on $E^{\sigma'}_{L'}$. The result now follows from Lemma \ref{Lemma:ChernWeilFormulaDegree}.
\end{proof}

\begin{obs}\em
    The previous definitions of degree can be extended to the case where $\omega$ is Gauduchon --- see \cite[Chapter 3]{LubkeTeleman}.
\end{obs}

We now introduce the notion of \textit{maximal weight} of the $G$-action on $G/P$ with respect to an underlying Hamiltonian action, since it plays a role in the formulation of the stability conditions --- see \cite{MundetiRiera,TelemanAnalyticSymplectic,LubkeTeleman} for proofs and further details.

Recall that the action of the connected complex reductive group $G$ on the flag manifold $G/P$ (where $P$ is a parabolic subgroup of $G$) is holomorphic. Moreover, if we fix a maximal compact subgroup $K$ of $G$, as well as a $K$-invariant Kähler form $\omega_{\eta}$ and a moment map $\mu_{\eta}$ --- associated to an element $i\lambda_{\eta}^{\vee}\in\mathfrak{c}(\mathfrak{q})$, as defined in Section \ref{SubsectionKahlerStructuresFlagManifold} --- the restricted action of $K$ on the Kähler manifold $(G/P,\omega_{\eta})$ is Hamiltonian with moment map $\mu_{\eta}$. Following \cite{LubkeTeleman}, we refer to $\tau_{\eta}:=(K,\omega_{\eta},\mu_{\eta})$ as a \textit{Hamiltonian triple} for the holomorphic action of $G$ on $G/P$.

\begin{definicion}\em
    Let $gP\in G/P$, $s\in i\mathfrak{k}$ and
    \begin{equation*}
        \lambda^s(gP,t):=\langle \mu_{\eta}(e^{ts}gP),-is\rangle
    \end{equation*}
    for $t\in\R_{\geq 0}$. The \textit{maximal weight $\lambda^s(gP)$ of $gP$ in the direction $s$} (with respect to the Hamiltonian triple $\tau_{\eta}$) is by definition
    \begin{equation*}
        \lambda^s(gP):=\lim_{t\to+\infty}\lambda^s(gP,t)\in\R\cup\{+\infty\}.
    \end{equation*}
\end{definicion}

The map $\lambda^s(gP,t)$ is increasing with respect to $t$ (see \cite[Lemma 2.2]{MundetiRiera}, \cite[Section 1.2]{TelemanAnalyticSymplectic}), hence the maximal weight $\lambda^s(gP)$ is well-defined. The maximal weight function $\lambda^s(gP)$ has good equivariance and homogeneity properties, which are proved and explained in the references above.

\begin{obs}\em
    We have omitted some key technical points present in \cite{TelemanAnalyticSymplectic,LubkeTeleman}, in particular
    \begin{itemize}
        \item the Hamiltonian triple $\tau_{\eta}$ must satisfy a certain energy completeness condition (see \cite[Definition 2.1.8.]{LubkeTeleman}), and 
        \item the maximal weight function is defined for all $s\in H(G)=\cup_{}i\mathfrak{k}'$ --- where the inclusion runs over all maximal compact subgroups $K'$ of $G$.
    \end{itemize}
    
    Since $G/P$ is compact, the energy completeness conditions is vacuous in our situation. Furthermore, by \cite[Proposition 2.1.2 and Proposition 2.1.9]{LubkeTeleman} it suffices to define the maximal weight function for elements in $i\mathfrak{k}$ for it to be defined on all of $H(G)$. Note, moreover, that the maximal weight function depends only on the conjugacy class of the Hamiltonian triple $\tau_{\eta}$ --- under the natural action defined in Section \ref{Section:OmegaMomentMapInterpretation}.
\end{obs}

To each $s\in i\mathfrak{k}$, we can associate the pair of subgroups of $G$
\begin{equation*}
    P_s:=\{g\in G: e^{ts}ge^{-ts}\text{ is bounded as }t\to+\infty\}\quad \text{and}\quad L_s:=\{g\in G:\Ad_g(s)=s\},
\end{equation*}
whose Lie algebras are given by
\begin{equation*}
    \mathfrak{p}_s:=\{x\in \mathfrak{g}: \Ad_{e^{ts}}(x)\text{ is bounded as }t\to+\infty\}\quad \text{and}\quad \mathfrak{l}_s:=\{x\in \mathfrak{g}:[x,s]=0\}
\end{equation*}
respectively. It is a standard fact (see for instance \cite[Lemma 2.5]{GarciaPradaGothenMundetiRiera}) that $P_s$ is a parabolic subgroup of $G$ and $L_s$ is a Levi subgroup of $P_s$.

For the Hamiltonian triple $\tau_{\eta}=(K,\omega_{\eta},\mu_{\eta})$ given in Section \ref{SubsectionKahlerStructuresFlagManifold}, we have
\begin{equation}\label{Eq:OurMaximalWeight}
    \lambda^s(kQ,t)=i\chi_s(\Ad_{e^{ts}k}(i\lambda_{\eta}^{\vee})),
\end{equation}
where $\chi_s:\mathfrak{p}_s\xrightarrow{}\C$ is the character defined by 
\begin{equation*}
    \chi_s(x):=-\langle s,x\rangle
\end{equation*}
for all $X\in\mathfrak{p}_s$ --- where $\langle\cdot,\cdot\rangle:\mathfrak{g}\times \mathfrak{g}\xrightarrow{}\C$ is the non-degenerate invariant $\C$-bilinear form obtained by extending the invariant inner product $\langle\cdot,\cdot\rangle$ in $\mathfrak{k}$. Note that (again by \cite[Lemma 2.5]{GarciaPradaGothenMundetiRiera}) $\chi_s$ is a strictly antidominant character of $\mathfrak{p}_s$.

\begin{lema}\label{Lemma:MaximalWeightIsConstant}
    Let $s\in i\mathfrak{k}$ and $k\in K$. The real function $t\mapsto \lambda^s(kQ,t)$ defined for $t\in\R_{\geq 0}$ --- with $\lambda^s(kQ,t)$ given by \eqref{Eq:OurMaximalWeight} --- is constant. In particular,
    \begin{equation*}
        \lambda^s(kQ)=i\chi_s(\emph{\Ad}_{k}(i\lambda_{\eta}^{\vee})).
    \end{equation*}
\end{lema}

\begin{proof}
    The second statement is a straightforward consequence of the first. To prove the first statement, note that the function $t\mapsto \lambda^s(kQ,t)$ is a real-valued function whose domain is the interval $[0,+\infty)$ and which is $C^{\infty}$-differentiable in $(0,+\infty)$. Thus, to prove that the function is constant it suffices to check that its derivative is constantly zero.

    Using the definition of the adjoint representation, 
    \begin{align*}
        \frac{d}{dt}\left(i\chi_s(\Ad_{e^{ts}k}(i\lambda_{\eta}^{\vee}))\right)&=i\chi_s\left([s,\Ad_{e^{ts}k}(i\lambda_{\eta}^{\vee})]\right)\\
        &=-i\langle s,[s,\Ad_{e^{ts}k}(i\lambda_{\eta}^{\vee})]\rangle=-i\langle [s,s],\Ad_{e^{ts}k}(i\lambda_{\eta}^{\vee})\rangle=0,
    \end{align*}
    where we have used the fact that the bracket is associative with respect to the bilinear form $\langle\cdot,\cdot\rangle$ --- a consequence of the invariance with respect to the adjoint action.
    
\end{proof}

\subsection{Stability, semistability and polystability conditions}\label{SubsectionStabilityConditions}

Let $E_P\xrightarrow{}X$ be a holomorphic $P$-bundle over $X$, and let $E_G\xrightarrow{}X$ and $\xi\in \Gamma(E_G/P)$ be the holomorphic $G$-extension and holomorphic section associated to $E_P$ by Proposition \ref{Prop:HoloStrOnCanonicalGextension}. Following the notation in Section \ref{SectionConnectionsHoloStrs}, we denote by $J$ the holomorphic structure on $E_P$ and by $\check{J}$ the holomorphic structure on the $G$-extension of structure group $E_G$. To ease notation, we assume from now on that $\text{vol}_{\omega}(X):=\int_X\omega^{[n]}=2\pi$. This can always be achieved by rescaling the Kähler form $\omega$.

We are going to introduce several stability conditions for $\check{J}$, the pair $(\check{J},\xi)$ and the holomorphic structure $J$ itself. The first stability condition that we consider is a deformation of the usual stability condition for $E_G$ (cf. \cite{Ramanathan,RamanathanSubramanian}), which accounts for the existence of a $P$-reduction.

\begin{definicion}\label{Def:cStabilityForPairs}\em
    Let $c\in\mathfrak{z}(\mathfrak{q})$ and $\xi\in H^0(X,E_G/P)$ be the holomorphic $P$-reduction of $E_G$. We say that the holomorphic bundle $E_G$ (with holomorphic structure $\check{J}$) is 
    \begin{itemize}
        \item \textit{$(\xi,c)$-stable} (respectively, \textit{$(\xi,c)$-semistable}) if for every parabolic subgroup $\Tilde{P}\leq G$ such that $\Tilde{P}\subseteq P$, every meromorphic reduction $\sigma\in H^0(X_{\sigma},E_G/\Tilde{P})$ compatible with $\xi$ and every antidominant character $\chi$ of $\Tilde{\mathfrak{p}}$ 
        \begin{equation*}
            \deg(E_G)(\sigma,\chi)-i\chi(c)>0
        \end{equation*}
        (respectively, $\deg(E_G)(\sigma,\chi_s)-i\chi_s(c) \geq 0$).

        \item \textit{$(\xi,c)$-polystable} if it is semistable and for all parabolic subgroups $\Tilde{P}\leq G$ such that $\Tilde{P}\subseteq P$, all $\Tilde{P}$-meromorphic reductions $\sigma\in H^0(X_{\sigma},E_G/\Tilde{P})$ compatible with $\xi$ and all strictly antidominant characters $\chi$ of $\Tilde{\mathfrak{p}}$ such that
        \begin{equation*}
            \deg(E_G)(\sigma,\chi_s)-i\chi_s(c) =0,
        \end{equation*}
        the meromorphic $\Tilde{P}$-reduction is induced by a holomorphic reduction of structure group $E_{\Tilde{L}}\subseteq E_G$ to the Levi subgroup $\Tilde{L}$ of $\Tilde{P}$ over all of $X$.
    \end{itemize}
\end{definicion}

When $P=G$ the stability conditions above are equivalent to the usual stability conditions for principal bundles with a reductive structure group. 

\begin{obs}\em
    Note that if the bundle $E_G$ is $(\xi,c)$-stable, then it is trivially $(\xi,c)$-polystable. The bundle $E_G$ is said to be \textit{strictly $(\xi,c)$-polystable} if it is $(\xi,c)$-polystable but not $(\xi,c)$-stable.
\end{obs}

The notions of $(\xi,c)$-stability, semistability and polystability introduced above appear naturally as necessary conditions for the existence of solutions to the non-central Hermitian Yang--Mills equation \eqref{Eq:DeformedHYMeqGeneral}, as the following result shows.

\begin{prop}\label{Prop:SimpleHKforncHYM}
    Let $E_G$ be the canonical $G$-extension obtained from a holomorphic $P$-bundle $E_P\xrightarrow{}X$ and $\xi$ the corresponding holomorphic section of $E_G/P$. If there exists a $K$-reduction $E_K\subseteq E_G$ such that the corresponding Chern--Singer connection $B\in\mathcal{A}^{1,1}(\xi)$ is a solution of the non-central Hermitian Yang--Mills equation \eqref{Eq:DeformedHYMeqGeneral} with constant $c\in\mathfrak{z}(\mathfrak{q})$, the bundle $E_G$ is $(\xi,c)$-polystable. 
\end{prop}

To prove Proposition \ref{Prop:SimpleHKforncHYM}, we will need the following auxiliary result, which is a consequence of Lemma \ref{Lemma:EstimateOnBracket} and its proof.

\begin{cor}\label{Cor:IntegralOfAntidominantCharacter}
Let $E_P\xrightarrow{}X_0$ be a holomorphic principal $P$-bundle, where $X_0$ is an open subset in a compact complex $n$-dimensional manifold $X$ with $\emph{\text{codim}}_{\C}(X\setminus X_0)\geq 2$ and $P$ is a parabolic subgroup of a connected complex reductive group $G$ with a maximal compact subgroup $Q\subseteq P$. Then, for any antidominant character $\chi$ of $\mathfrak{p}$, 
    \begin{equation}\label{Eq:EstimateSignBracket2}
        \int_{X_0} i\chi\circ\pi_{\mathfrak{z}(\mathfrak{q})}\left(\Lambda \pi_{\mathfrak{l}}[\Theta,\tau(\Theta)]\right)\omega^{[n]}\leq 0,
    \end{equation}
where $\Theta\in\Omega^{0,1}(E_L,\mathfrak{u})$, $L$ is a Levi subgroup of $P$ and $U$ is its unipotent radical. Moreover, if $\chi$ is strictly antidominant \eqref{Eq:EstimateSignBracket2} is satisfied with equality if and only if $\Theta=0$.
\end{cor}

\noindent\textit{Proof of Proposition \ref{Prop:SimpleHKforncHYM}.} Let $\Tilde{P}\leq G$ be a parabolic subgroup such that $\Tilde{P}\subseteq P$, $\sigma\in H^0(X_{\sigma},E_G/\Tilde{P})$ be a $\Tilde{P}$-meromorphic reduction of the structure group of $E_G$ compatible with $\xi$ with domain $X_{\sigma}$ and $\chi$ be an antidominant character of $\Tilde{\mathfrak{p}}$; and let $E_{\Tilde{P}}^{\sigma}\subseteq E_G|_{X_{\sigma}}$ be the reduced $\Tilde{P}$-bundle over $X_{\sigma}$. Furthermore, choose a smooth $\Tilde{L}$-reduction $\iota_{\sigma}:E_{\Tilde{L}}^{\sigma}\subseteq E_G|_{X_{\sigma}}$ compatible with $\sigma$.

Let $\Tilde{Q}:=\Tilde{L}\cap K$ be the maximal compact subgroup of $\Tilde{L}$ compatible with $K$ and consider a smooth $\Tilde{Q}$-reduction of $E_{\Tilde{L}}^{\sigma}\xrightarrow{}X_{\sigma}$, and let $(A_{\sigma},\varphi_{\sigma})$ be the Chern-Singer pair associated to the holomorphic structure on $E_{\Tilde{P}}^{\sigma}$ by Corollary \ref{Cor:ChernSingerNonReductive}. Taking the pullback by $\iota_{\sigma}$ in the equality $\Lambda F_B=c_{\xi}$ and projecting the result onto the Lie algebra $\Tilde{\mathfrak{l}}$ (see the proof of Proposition \ref{Prop:EquivalencencHYMandcHYMH}) we obtain
\begin{equation}\label{Eq:ReducedEquationMiddleOfHKcorr}
    \Lambda \left(F_{A_{\sigma}}+\pi_{\Tilde{\mathfrak{l}}}[\varphi_{\sigma},\tau(\varphi_{\sigma})]\right)=c.
\end{equation}

Applying $\frac{i}{2\pi}\int_{X_{\sigma}}\chi\circ\pi_{\mathfrak{z}(\Tilde{\mathfrak{q}})}(\cdot)\omega^{[n]}$ to both sides of \eqref{Eq:ReducedEquationMiddleOfHKcorr} and using Lemma \ref{Lemma:ChernWeilFormulaDegree}, 
\begin{equation*}
    \deg(E_G)(\sigma,\chi)+\frac{i}{2\pi}\int_{X_{\sigma}}\chi\circ\pi_{\mathfrak{z}(\Tilde{\mathfrak{q}})}\left(\Lambda \pi_{\Tilde{\mathfrak{l}}}[\varphi_{\sigma},\tau(\varphi_{\sigma})]\right)\omega^{[n]}=\frac{\text{vol}_{\omega}(X_{\sigma})}{2\pi}i\chi(c).
\end{equation*}

Note that $\text{vol}_{\omega}(X_{\sigma})=\text{vol}_{\omega}(X)=2\pi$. Hence
\begin{equation}\label{Eq:PairIscSemistable}
    \deg(E_G)(\sigma,\chi)-i\chi(c)=-\frac{i}{2\pi}\int_{X_{\sigma}}\chi\circ\pi_{\mathfrak{z}(\Tilde{\mathfrak{q}})}\left(\Lambda \pi_{\Tilde{\mathfrak{l}}}[\varphi_{\sigma},\tau(\varphi_{\sigma})]\right)\omega^{[n]}\geq 0,
\end{equation}
where we have used Corollary \ref{Cor:IntegralOfAntidominantCharacter}. This proves that $(E_G,\xi)$ is $(\xi,c)$-semistable. 

By Corollary \ref{Cor:IntegralOfAntidominantCharacter}, if $\chi$ is strictly antidominant \eqref{Eq:PairIscSemistable} is satisfied with equality if and only if $\varphi_{\sigma}=0$. This means that the smooth reduction $E_{\Tilde{L}}^{\sigma}\subseteq E_G|_{X_{\sigma}}$ is actually a holomorphic reduction of structure group. If $\dim_{\C}(X)=1$, then the condition $\text{codim}_{\C}(X\setminus X_{\sigma})\geq 2$ forces $X=X_{\sigma}$, hence the reduction is a holomorphic reduction over all of $X$. To prove that the meromorphic reduction also extends to $X$ if $n=\dim_{\C}(X)\geq 2$, take a locally finite open covering $\{U_i\}_{i}$ of $X$ by open sets homeomorphic to open sets in $\C^n$. By Matsushima's criterion \cite[Theorem A]{Richardson} (see also \cite{Matsushima}), the quotient $G/\Tilde{L}$ is an affine algebraic variety, hence it admits a closed embedding $G/\Tilde{L}\xhookrightarrow{}\C^N$ for some positive integer $N$ by identifying $G/\Tilde{L}$ with the vanishing locus of finitely many polynomials. The problem of extending (uniquely) the section $\sigma$ is thus reduced to extending (uniquely) a family of holomorphic functions $f_i:U_i\setminus V_i\xrightarrow{}G/\Tilde{L}\subseteq\C^N$ defined on open sets $U_i\setminus V_i$, where $U_i\subseteq \C^n$ is open, $V_i$ is analytic in $U$ and $\text{codim}_{\C}(V)\geq 2$. A variant of Hartogs' extension theorem (see for instance \cite[Theorem 5B]{Whitney}) asserts that a holomorphic extension $\bar{f}_i:U_i\xrightarrow{}\C^N$ exists and is unique, and since $G/\Tilde{L}$ is the vanishing locus of finitely many polynomials we have $\bar{f}_i(U_i)\subseteq G/\Tilde{L}$. By uniqueness, the maps $\{\bar{f}_i\}_i$ can be glued to define a global section, and consequently the holomorphic section of $E_G/\Tilde{L}$ defined over $X_{\sigma}$ that corresponds to the reduction $\sigma$ extends uniquely to a holomorphic section over all of $X$. Hence, there exists a holomorphic $\Tilde{L}$-reduction $E_{\Tilde{L}}\subseteq E_G$ such that $E_{\Tilde{L}}|_{X_{\sigma}}=E_{\Tilde{L}}^{\sigma}$. 
\hfill$\square$

For future reference, we will need the following technical results.

\begin{prop}[{\cite[Proposition 4.4]{BorelTits}}]\label{Prop:BorelTitsParabolics}
    Let $P$ be a parabolic subgroup of a connected complex reductive group $G$, and let $U$ be its unipotent and $L$ a Levi subgroup.
    \begin{enumerate}
        \item If $P'$ is another parabolic subgroup of $G$, then $(P\cap P')\cdot U$ is a parabolic subgroup of $G$, which is equal to $P$ if and only if $P'$ contains a Levi subgroup of $P$.

        \item If $P'$ is a parabolic subgroup of $G$ contained in $P$, then $P'=P_L'\cdot U$, where $P_L'$ is a parabolic subgroup of $L$.
    \end{enumerate}
\end{prop}

Let $q_L:P\xrightarrow{}L$ be the natural projection. Then one can show that, for (1) in Proposition \ref{Prop:BorelTitsParabolics}, $(P\cap P')\cdot U=q_{L}^{-1}\left(q_L(P\cap P')\right)$. An analogous statement also holds for the corresponding Lie algebras.

\begin{lema}\label{Lemma:LreductionIsPolystable}
    Let $E_G$ be a holomorphic $G$-bundle over $X$, $c\in\mathfrak{z}(\mathfrak{q})$ and $\xi\in H^0(X,E_G/P)$ a holomorphic $P$-reduction of $E_G$. Assume that $E_G$ is strictly $(\xi,c)$-polystable and that it admits a global holomorphic $\Tilde{L}$-reduction $E_{\Tilde{L}}\subseteq E_G$, where $\Tilde{L}$ is the Levi subgroup of a parabolic subgroup of $G$ contained in $P$. Then the holomorphic $\Tilde{L}$-reduction $E_{\Tilde{L}}$ is a polystable $\Tilde{L}$-bundle.
\end{lema}

\begin{proof}
    Let $P_{\Tilde{L}}\leq \Tilde{L}$ be a parabolic subgroup of $\Tilde{L}$ and consider $\sigma_{\Tilde{L}}\in H^0(X_{\sigma_{\Tilde{L}}},E_{\Tilde{L}}/P_{\Tilde{L}})$ a meromorphic $P_{\Tilde{L}}$-reduction of $E_{\Tilde{L}}$ and an antidominant character $\chi'$ of $\mathfrak{p}_{\Tilde{L}}$.

    As a consequence of Proposition \ref{Prop:BorelTitsParabolics}, the subgroup $P':=P_{\Tilde{L}}\cdot U\subseteq P$ is a parabolic subgroup of $G$ contained in $P$. Combining the reductions $\sigma$ and $\sigma_{\Tilde{L}}$, we obtain a further meromorphic $P'$-reduction $\sigma'\in H^0(X_{\sigma_{\Tilde{L}}},E_G/P')$ of $E_G$. Note that $U$ is a connected normal unipotent subgroup of $P'$, hence by maximality it is contained in the unipotent radical of $P'$. Thus, the Levi subgroup $L'$ of $P_{\Tilde{L}}$ is a Levi subgroup of both $P_{\Tilde{L}}$ and $P'$, and so
    \begin{equation*}
        \deg(E_{\Tilde{L}})(\sigma_{\Tilde{L}},\chi')=\frac{i}{2\pi}\int_{X_{\sigma_{\Tilde{L}}}}\chi'\circ\pi_{\mathfrak{z}(\mathfrak{q}')}\left(\Lambda F_{A_{\sigma_{\Tilde{L}}}}\right)\omega^{[n]}=\deg(E_G)(\sigma',\chi')
    \end{equation*}
    by Lemma \ref{Lemma:ChernWeilFormulaDegree} --- note that $Q':=K\cap L'\subset L'$ is the usual choice of maximal compact subgroup in $L'$. The same character $\chi'$ is an antidominant character of both $\mathfrak{p}_{\Tilde{L}}$ and $\mathfrak{p}'$. In summary, we have proved \begin{equation}\label{Eq:DegreesAgreeForPolystableReduction}
        \deg(E_{\Tilde{L}})(\sigma_{\Tilde{L}},\chi')-i\chi'(c)=\deg(E_G)(\sigma',\chi')-i\chi'(c)\geq 0.
    \end{equation}
    This implies that $E_{\Tilde{L}}$ is semistable.
    
    To establish polystability, assume further that $P_{\Tilde{L}}$, $\sigma_{\Tilde{L}}$ and $\chi'$ are chosen so that
    \begin{equation*}
        \deg(E_{\Tilde{L}})(\sigma_{\Tilde{L}},\chi')-i\chi'(c)=0=\deg(E_G)(\sigma',\chi')-i\chi'(c)
    \end{equation*}
    and $\chi'$ is strictly antidominant. By the $(\xi,c)$-polystability of $E_G$, we conclude that the meromorphic $P'$-reduction $\sigma'$ is induced by a holomorphic $L'$-reduction $E_{L'}\subseteq E_G$. But since $L'$ is also the Levi subgroup of $P_{\Tilde{L}}$ and $\sigma'$ is defined by extending $\sigma_{\Tilde{L}}$, it follows that the meromorphic $P_{\Tilde{L}}$-reduction $\sigma_{\Tilde{L}}$ is also induced by $E_{L'}$, which is a holomorphic $L'$-reduction of $E_{\Tilde{L}}$. This proves that $E_{\Tilde{L}}$ is polystable as a principal $\Tilde{L}$-bundle. 
\end{proof}

\begin{cor}\label{Cor:StrictlyPolystablesReduce}
    Let $E_G$ be strictly $(\xi,c)$-polystable. Then the $P$-reduction $\xi$ is induced by a holomorphic $L$-reduction, $E_L\subseteq E_G$. Moreover, $E_L$ is polystable.
\end{cor}

\begin{proof}
    Since $E_G$ is strictly polystable, there exists a choice of parabolic subgroup $\Tilde{P}\leq G$ such that $\Tilde{P}\subseteq P$, meromorphic reduction $\sigma\in H^0(X_{\sigma},E_G/\Tilde{P})$ compatible with $\xi$ and strictly antidominant character $\chi$ of $\Tilde{\mathfrak{p}}$ such that 
    \begin{equation*}
        \deg(E_G)(\sigma,\chi)-i\chi(c) =0, 
    \end{equation*}
    hence $\sigma$ is induced by a holomorphic $\Tilde{L}$-reduction $E_{\Tilde{L}}\subseteq E_G$. Given that $\sigma$ is compatible with $\xi$ and $\Tilde{L}\subseteq L$, extending the structure group of $E_{\Tilde{L}}$ we obtain an $L$-bundle $E_L$ which is an $L$-reduction of $E_G$ compatible with $\xi$.

    To prove that $E_L$ is polystable, note first that $E_{\Tilde{L}}$ is polystable as a consequence of Lemma \ref{Lemma:LreductionIsPolystable}. Thus, as a consequence of the usual Hitchin--Kobayashi correspondence for principal bundles, there is a $\Tilde{Q}$-unitary connection $A_{\sigma}$ in the $\mathcal{G}_{\Tilde{L}}$-orbit of the Chern--Singer connection of $E_{\Tilde{L}}$ such that
    \begin{equation*}
        \Lambda F_{A_{\sigma}}=c
    \end{equation*}
    --- note that, by a combination of Proposition \ref{Prop:BorelTitsParabolics} and Corollary \ref{Cor:SplittingTheCentre}, $c\in\mathfrak{\mathfrak{z}(\Tilde{\mathfrak{q}})}$. The pushforward connection of $A_{\sigma}$ under the embedding $E_{\Tilde{L}}\subseteq E_L$ is a $Q$-unitary connection $A$ that lies in the $\mathcal{G}_L$-orbit of the Chern--Singer connection of $E_L$ and satisfies
    \begin{equation*}
        \Lambda F_{A}=c.
    \end{equation*}
    As a consequence, again by the Hitchin--Kobayashi correspondence for principal bundles, $E_L$ is polystable.
\end{proof}

We now introduce another set of stability conditions for the pair $(\check{J},\xi)$. The notions of stability, semistability and polystability that we introduce below for the pair $(\check{J},\xi)$ are a particular instance of some very general stability conditions for pairs introduced in \cite{MundetiRiera} (for simple pairs) and later extended in \cite{LubkeTeleman}.

\begin{obs}\em
    We assume for the remainder of this section that we have chosen a Cartan subalgebra $\mathfrak{h}$ in the semisimple part of $\mathfrak{g}$ and simple roots $\Delta$, and that $P$ is the standard parabolic subgroup associated to the choice of simple roots $A\subseteq \Delta$. We will also assume that we have fixed a Weyl--Chevalley basis (cf. Proposition \ref{Prop:WeylChevalleyBasis}) of $\mathfrak{g}^s:=[\mathfrak{g},\mathfrak{g}]$.
\end{obs}

Fix a Hamiltonian triple $\tau_{\eta}=(K,\omega_{\eta},\mu_{\eta})$ for the holomorphic action of $G$ on $G/P$ as in Section \ref{Section:MermorphicRedandMaxWeight}. Let $s\in i \mathfrak{k}$ and $P_s$ be the induced parabolic subgroup of $G$ (not necessarily contained in $P$), $\sigma\in H^0(X_{\sigma},E_G/P_s)$ a meromorphic $P_s$-reduction of $E_G$ and $Q_s=P_s\cap K$ a maximal compact subgroup of $P_s$. 

Given $x\in X_{\sigma}$ and $e_{\sigma}\in (E_{Q_s}^{\sigma})_x\subseteq (E_K)_x$ --- where $E_{Q_s}^{\sigma}$ denotes the smooth $Q_s$-reduction of $E_K$ given by $\sigma$ ---, we have a diffeomorphism
\begin{equation*}
    \varphi_{e_{\sigma}}:\left(\faktor{E_K}{Q}\right)_x\cong \left(E_K\times_K\left(\faktor{K}{Q}\right)\right)_x\xrightarrow{}\faktor{K}{Q}
\end{equation*}
defined by sending $[e_{\sigma},kQ]$ to $kQ$. Since $\chi_s\circ\Ad_{q_s}=\chi_s$ for all $q_s\in Q_s$, it follows from the formula in Lemma \ref{Lemma:MaximalWeightIsConstant} that
\begin{equation*}
    \lambda^s(\varphi_{e_{\sigma}}(\xi(x)))\in \R
\end{equation*}
does not depend on the choice of $e_{\sigma}$ in $(E_{Q_s}^{\sigma})_x$.

\begin{definicion}\label{Def:MaximalWeightFunction}\em
    Let $s\in i\mathfrak{k}$ and $\sigma$ as above. The \textit{maximal weight function of $s$ and $\sigma$ acting on $\xi$} is the map $\lambda^{s}(\xi,\sigma):X_{\sigma}\xrightarrow{}\R$ given by
    \begin{equation*}
        \lambda^{s}(\xi,\sigma)(x)=\lambda^s(\varphi_{e_{\sigma}}(\xi(x)))
    \end{equation*}
    for all $x\in X_{\sigma}$ and any choice of $e_{\sigma}\in (E_{Q_s}^{\sigma})_x$.
\end{definicion}

\begin{obs}\em
    Although we will not use this explicitly, the maximal weight function of $s$ and $\sigma$ acting on $\xi$ admits the global expression
    \begin{equation}\label{Eq:ExplicitExpressionMaxWeightFun}
        \lambda^{s}(\xi,\sigma)=i\chi_s\circ\pi_{\mathfrak{q}_s}\left(\iota_{\sigma}^*\mu_{\eta}(\xi)\right),
    \end{equation}
    where $Q_s=P_s\cap K$ is a maximal compact subgroup of $P_s$, $\iota_{\sigma}:E_{Q_s}^{\sigma}\subset E_K|_{X_{\sigma}}$ is the smooth $Q_s$-reduction of $E_K$ over $X_{\sigma}$ induced by $\sigma$ and $\chi_s$ above denotes (abusing notation) the fibrewise extension of the character $\chi_s$. The proof of \eqref{Eq:ExplicitExpressionMaxWeightFun} is analogous to the proof of Proposition \ref{Prop:ExtendedConstants}.
\end{obs}

Let $s\in i\mathfrak{k}$ and $\sigma\in H^0(X_{\sigma},E_G/P_s)$ a meromorphic reduction associated to the parabolic $P_s$ as above --- not necessarily compatible with $\xi$. By Lemma \ref{Lemma:ParabolicCharactersAndSplitTheCentre} and Definition \ref{Def:AntiDomCharacters}, $s\in \mathfrak{z}(\mathfrak{l}_s)$. Consider a smooth $L_s$-reduction $E_{L_s}^{\sigma}\subseteq E_G|_{X_{\sigma}}$ compatible with $\sigma$ (hence unique up to homotopy), and note that $E_{L_s}^{\sigma}(\mathfrak{z}(\mathfrak{l_s}))\cong X_{\sigma}\times\mathfrak{z}(\mathfrak{l}_s)$. Let 
\begin{equation*}
    s_{\sigma}(x):=(x,s)\in X_{\sigma}\times \mathfrak{z}(\mathfrak{l}_s)
\end{equation*}
for all $x\in X_{\sigma}$. After composing with the previous isomorphism, $s_{\sigma}$ defines a fibrewise extension of $s$; and further composing with $E_{L_s}^{\sigma}(\mathfrak{z}(\mathfrak{l_s}))\subset E_{L_s}^{\sigma}(\mathfrak{l_s})\subseteq E_G(\mathfrak{g})|_{X_{\sigma}}$ we have $s_{\sigma}\in \Omega^0(X_{\sigma},E_G(\mathfrak{g}))$.

Following \cite[Definition 3.2.15]{LubkeTeleman}, we introduce an enhanced notion of reductivity for finite-dimensional subalgebras of $\Omega^0(X,E_G(\mathfrak{g}))$.

\begin{definicion}\em\label{Def:ReductiveSubalgebraInduced}
    Let $\mathfrak{s}\subseteq \Omega^0(X,E_G(\mathfrak{g}))$ be a finite-dimensional Lie subalgebra. The Lie algebra $\mathfrak{s}$ is said to be a \textit{reductive subalgebra induced by a reductive subalgebra of $\mathfrak{g}$} if there exist a reductive subalgebra $\mathfrak{m}\subseteq \mathfrak{g}$ and a smooth $Z_{G}(\mathfrak{m})$-reduction of $E_G$, $E_{Z_G(\mathfrak{m})}\subseteq E_G$ such that $\mathfrak{s}$ is the image of $\mathfrak{m}$ under the natural map
    \begin{equation*}
        \mathfrak{m}\xhookrightarrow{}\Omega^0(X,\mathfrak{m})\subseteq \Omega^0(X,E_{Z_G(\mathfrak{m})}\times_{\Ad}\mathfrak{g})=\Omega^0(X,E_G(\mathfrak{g})).
    \end{equation*}
\end{definicion}

The subgroup $Z_{G}(\mathfrak{m})\leq G$ above is the centralizer of the Levi subalgebra $\mathfrak{m}\subseteq \mathfrak{g}$ in $G$. Furthermore, the inclusion in Definition \ref{Def:ReductiveSubalgebraInduced} induces an isomorphism between $\mathfrak{m}\cong\mathfrak{s}$; hence $\mathfrak{s}$ is a reductive Lie algebra in the usual sense.

The stability conditions for the pair $(\check{J},\xi)$ read as follows.

\begin{definicion}[{\cite[Definitions 3.2.12 and 3.2.17]{LubkeTeleman}}]\label{Def:LubkeTelemanStabilityForPairs}\em
    Let $\hat{c}\in\mathfrak{z}(\mathfrak{k})$ and $\tau_{\eta}=(K,\omega_{\eta},\mu_{\eta})$ be a Hamiltonian triple for the holomorphic action of $G$ on $G/P$. We say that the pair $(\check{J},\xi)$ is 
    \begin{itemize}
        \item \textit{$(\tau_{\eta},\hat{c})$-stable} (respectively, $(\tau_{\eta},\hat{c})$-semistable) if for every $s\in i\mathfrak{k}$ and every meromorphic reduction $\sigma\in H^0(X_{\sigma},E_G/P_s)$ we have
        \begin{equation*}
            \deg(E_G)(\sigma,\chi_s)+\frac{1}{2\pi}\int_{X_{\sigma}}\lambda^{s}(\xi,\sigma)\omega^{[n]}-i\chi_s(\hat{c})>0
        \end{equation*}
        (respectively, $\deg(E_G)(\sigma,\chi_s)+\frac{1}{2\pi}\int_{X_{\sigma}}\lambda^{s}(\xi,\sigma)\omega^{[n]}-i\chi_s(\hat{c}) \geq 0$).

        \item \textit{$(\tau_{\eta},\hat{c})$-polystable} if it is semistable, $\Lie(\text{Stab}_{\mathcal{G}_G}(\check{J},\xi))$ is a reductive subalgebra of $\Omega^0(X,E_G(\mathfrak{g}))$ induced by a reductive subalgebra of $\mathfrak{g}$ and for every $s\in i\mathfrak{k}$ and $P_s$-meromorphic reduction $\sigma\in H^0(X_{\sigma},E_G/P_s)$ the equality
        \begin{equation*}
            \deg(E_G)(\sigma,\chi_s)+\frac{1}{2\pi}\int_{X_{\sigma}}\lambda^{s}(\xi,\sigma)\omega^{[n]}-i\chi_s(\hat{c}) =0
        \end{equation*}
        is achieved if and only if the meromorphic $P_s$-reduction is induced by a holomorphic reduction of structure group $E_{L_s}\subseteq E_G$ to the Levi subgroup $L_s$ of $P_s$ over all of $X$ and 
        \begin{equation*}
            s_{\sigma}\in \Lie(\text{Stab}_{\mathcal{G}_G}(\check{J},\xi)).
        \end{equation*}
    \end{itemize}
\end{definicion}

\begin{obs}\em\label{Rmk:AnyStrictAntidomWillDo}
    If we replace the character $\chi_s$ for any strictly antidominant character $\chi$ on $\mathfrak{p}_s$ in Definition \ref{Def:LubkeTelemanStabilityForPairs}, the resulting stability conditions are equivalent to the $(\tau_{\eta},c)$-stability conditions as formulated above.
\end{obs}

\begin{ejem}\em
    The $\alpha$-stability condition for extensions of vector bundles introduced in Definitions \ref{Defs:AlphaStability} is a particular case of the $(\tau_{\eta},\xi)$-stability introduced above --- see \cite[Section 9.6]{MundetiRiera}.
\end{ejem}

As our final set of stability conditions, we introduce some stability conditions directly for the holomorphic $P$-bundle $E_P\xrightarrow{}X$ --- or, equivalently, for the holomorphic structure $J$ in $E_P$. 

\begin{definicion}\label{Def:NonReductiveStability}\em
    Let $c\in\mathfrak{z}(\mathfrak{q})$. We say that the holomorphic bundle $E_P$ is 
    \begin{itemize}
        \item \textit{$c$-stable} (respectively, \textit{$c$-semistable}) if for every parabolic subgroup $\Tilde{P}\leq G$ such that $\Tilde{P}\subseteq P$, every meromorphic $\Tilde{P}$-reduction $\sigma\in H^0(X_{\sigma},E_P/\Tilde{P})$ of $E_P$ and every antidominant character $\chi$ of $\Tilde{\mathfrak{p}}$
        \begin{equation*}
            \deg(E_P)(\sigma,\chi)-i\chi(c)>0
        \end{equation*}
        (respectively, $\deg(E_P)(\sigma,\chi)-i\chi(c) \geq 0$).

        \item \textit{$c$-polystable} if it is $c$-semistable and for all parabolic subgroups $\Tilde{P}\leq G$ such that $\Tilde{P}\subseteq P$, all $\Tilde{P}$-meromorphic reductions $\sigma\in H^0(X_{\sigma},E_P/\Tilde{P})$ and all strictly antidominant characters $\chi$ of $\Tilde{\mathfrak{p}}$ such that
        \begin{equation*}
            \deg(E_P)(\sigma,\chi)-i\chi(c) =0,
        \end{equation*}
        the meromorphic $\Tilde{P}$-reduction is induced by a holomorphic reduction of structure group $E_{\Tilde{L}}\subseteq E_P$ to the Levi subgroup $\Tilde{L}$ of $\Tilde{P}$ over all of $X$.
    \end{itemize}
\end{definicion}

\subsection{Equivalence between the stability conditions}

We discuss in the sequel some technical results with the aim of comparing the stability conditions in Definitions \ref{Def:cStabilityForPairs}, \ref{Def:LubkeTelemanStabilityForPairs} and \ref{Def:NonReductiveStability}.

Given two parabolic subgroups $P$ and $P'$ of $G$, by Proposition \ref{Prop:BorelTitsParabolics} there exists a third parabolic subgroup $\Tilde{P}:=(P\cap P')\cdot U$ of $G$ --- where $U$ is the unipotent radical of $P$ --- which satisfies $\Tilde{P}\subseteq P$. A similar statement holds at the level of reductions of structure groups.

\begin{lema}\label{Lemma:CommonParabolicReduction}
    Let $G$ be a complex connected reductive linear algebraic group, $P,P'\leq G$ two parabolic subgroups as above and $X$ a complex connected manifold. Let $E_G\xrightarrow{}X$ be a holomorphic principal $G$-bundle together with two holomorphic reductions of structure group $E_P\subseteq E_G$ and $E_{P'}\subseteq E_G$ to $P$ and $P'$ respectively. Then, up to conjugating $P'$, if $\Tilde{P}\subseteq P$ is the parabolic subgroup defined above there exists a meromorphic $\Tilde{P}$-reduction of $E_G$ compatible with $E_P$. 
\end{lema}

\begin{proof}
    Recall that, if $q_L:P\xrightarrow{}L$ denotes the natural projection, then 
    \begin{equation*}
        \Tilde{P}=q_L^{-1}(q_L(P\cap P'))\subseteq P.
    \end{equation*}
    Similarly, if $q_{\mathfrak{l}}:\mathfrak{p}\xrightarrow{}\mathfrak{l}$ denotes the analogous projection at the level of Lie algebras, $\Tilde{\mathfrak{p}}=q_{\mathfrak{l}}^{-1}(q_{\mathfrak{l}}(\mathfrak{p}\cap\mathfrak{p}'))\subseteq \mathfrak{p}$. The existence of the desired reduction follows by ``globalising'' the previous observation, using \cite[Lemma 2.16]{GarciaPradaGothenMundetiRiera} to identify holomorphic reductions of $E_G$ to $\Tilde{P}$ with holomorphic subbundles of $E_G(\mathfrak{g})$ of Lie subalgebras with fibre $\Tilde{\mathfrak{p}}$.

    Let $E_P(\mathfrak{p})$ and $E_{P'}(\mathfrak{p}')$ be the associated holomorphic bundles via the adjoint action, which are naturally holomorphic subbundles of $E_G(\mathfrak{g})$. Since coherent sheaves over $X$ form an abelian category, the intersection $E_P(\mathfrak{p})\cap E_{P'}(\mathfrak{p}')$ is a torsion-free coherent sheaf over $X$. Let $\overline{E_P(\mathfrak{p})\cap E_{P'}(\mathfrak{p}')}$ be the saturation of $E_P(\mathfrak{p})\cap E_{P'}(\mathfrak{p}')$ in $E_G(\mathfrak{g})$; this is, the largest subsheaf of $E_{G}(\mathfrak{g})$ containing $E_P(\mathfrak{p})\cap E_{P'}(\mathfrak{p}')$ such that $E_G(\mathfrak{g})\big{/}\overline{E_P(\mathfrak{p})\cap E_{P'}(\mathfrak{p}')}$ is torsion-free. Then over an open set $X_0\subseteq X$ such that $\text{codim}(X\setminus X_0)\geq 2$ the saturation $\overline{E_P(\mathfrak{p})\cap E_{P'}(\mathfrak{p}')}$ is a holomorphic vector subbundle of $E_G(\mathfrak{g})|_{X_0}$. Moreover, for $x\in X_0$
    \begin{equation*}
        (E_P(\mathfrak{p}))_x\cap (E_{P'}(\mathfrak{p}'))_x=\left(\overline{E_P(\mathfrak{p})\cap E_{P'}(\mathfrak{p}')}\right)_x,
    \end{equation*}
    so generically the fibre of $\overline{E_P(\mathfrak{p})\cap E_{P'}(\mathfrak{p}')}$ is the intersection of two parabolic subalgebras of $\mathfrak{g}$ conjugate to $\mathfrak{p}$ and $\mathfrak{p}'$.

    Let $q:E_P(\mathfrak{p})\xrightarrow{}E_L(\mathfrak{l})$ be the fibrewise extension of the projection $q_{\mathfrak{l}}$ --- defined as the map induced naturally by $(q_L,q_{\mathfrak{l}}):E_P\times\mathfrak{p}\xrightarrow{}E_L\times\mathfrak{l}$. Then 
    \begin{equation*}
        F:=q^{-1}\left(q\left(\overline{E_P(\mathfrak{p})\cap E_{P'}(\mathfrak{p}')}\right)\right)\subseteq E_P(\mathfrak{p})|_{X_0}
    \end{equation*}
    is a holomorphic subbundle of $E_G(\mathfrak{g})|_{X_0}$ with fibre $\Tilde{\mathfrak{p}}$. As a consequence of \cite[Lemma 2.16]{GarciaPradaGothenMundetiRiera}, this implies that there exists a meromorphic $\Tilde{P}$-reduction of $E_G$ with domain $X_0$. Furthermore, since $N_{P}(\Tilde{\mathfrak{p}})=\Tilde{P}$, $F$ defines a meromorphic reduction of $E_P$, so the meromorphic $\Tilde{P}$-reduction of $E_G$ above is compatible with $E_P$.

\end{proof}

To simplify the stability conditions in Definition \ref{Def:LubkeTelemanStabilityForPairs}, we recall the notion of \textit{relative position} of two reductions to parabolic subgroups.

Let $E_G\xrightarrow{}X$ be a holomorphic principal $G$-bundle over a complex manifold $X$, and let $P_1,P_2\leq G$ be two parabolic subgroups of $G$. Assume that $E_G$ has two (holomorphic) reductions to $P_1$ and $P_2$, respectively $\sigma_1$ and $\sigma_2$. For every $x\in X$ and $e\in (E_G)_x$, since the $G$-action on $E_G$ is fibrewise transitive, there exist $g_1$ and $g_2$ in $G$ such that 
\begin{equation*}
    (E_{P_1}^{\sigma_1})_x=eg_1P_1\quad \text{and}\quad (E_{P_2}^{\sigma_2})_x=eg_2P_2.
\end{equation*}

\begin{definicion}\em\label{Def:RelativePosition}
    In the conditions above, \textit{the relative position of $\sigma_1$ and $\sigma_2$ at $x\in X$} is
    \begin{equation*}
        \relpos_{\sigma_1,\sigma_2}(x):=P_1g_1^{-1}g_2P_2\in P_1 \backslash{}G/P_2.
    \end{equation*}
\end{definicion}

It is clear that the definition of the relative position does not depend on the choice of $e\in (E_G)_x$ once $x\in X$ is fixed. 

Note that given $x\in X$, $\relpos_{\sigma_1,\sigma_2}(x)=[1]$ if and only if $(E_{P_1}^{\sigma_1})_x\cap (E_{P_2}^{\sigma_2})_x\neq \varnothing$. The geometric interpretation of the relative position map in general is given by the following proposition.

\begin{prop}\label{Prop:GeoInterpRelativePos}
    Let $E_G\xrightarrow{}X$ be a holomorphic $G$-bundle over a complex manifold $X$, and let $\sigma_1$ and $\sigma_2$ be holomorphic reductions to the parabolic subgroups $P_1$ and $P_2$ respectively. Then for all $x\in X$, $\emph{\relpos}_{\sigma_1,\sigma_2}(x)=[g]$ if and only if for all $\Tilde{g}\in G$ with $\Tilde{g}\in [g]$ we have
    \begin{equation}\label{Eq:IntersectionNonTrivial}
        (E_{P_1}^{\sigma_1})_x\cap (E_{P_2}^{\sigma_2}\cdot\Tilde{g}^{-1})_x\neq\varnothing.
    \end{equation}
\end{prop}

\begin{proof}
    Let $x\in X$ and choose $e\in (E_{P_1}^{\sigma_1})_x\subseteq (E_G)_x$. Since $\relpos_{\sigma_1,\sigma_2}(x)=[g]$, there exists some $\Tilde{g}\in G$ with $\Tilde{g}\in [g]$ such that 
    \begin{equation*}
        (E_{P_1}^{\sigma_1})_x=eP_1\quad \text{and}\quad (E_{P_2}^{\sigma_2})_x=e\Tilde{g}P_2.
    \end{equation*}

    Consider the $\Tilde{g}^{-1}$-translate of $E_{P_2}^{\sigma_2}$, $E_{P_2}^{\sigma_2}\cdot \Tilde{g}^{-1}$. The bundle $E_{P_2}^{\sigma_2}\cdot \Tilde{g}^{-1}$ is a holomorphic principal $\Tilde{g}P_2\Tilde{g}^{-1}$-bundle and defines a reduction of structure group $\sigma_2^{\Tilde{g}}$ of $E_G$ to $\Tilde{g}P_2\Tilde{g}^{-1}$. Note that
    \begin{equation*}
        (E_{P_1}^{\sigma_1})_x=eP_1\quad \text{and}\quad (E_{P_2}^{\sigma_2}\cdot \Tilde{g}^{-1})_x=e(\Tilde{g}P_2\Tilde{g}^{-1}),
    \end{equation*}
    hence $\relpos_{\sigma_1,\sigma_2^{\Tilde{g}}}(x)=[1]$ and $(E_{P_1}^{\sigma_1})_x\cap (E_{P_2}^{\sigma_2}\cdot\Tilde{g}^{-1})_x\neq\varnothing$. 
    
    If we take $\Tilde{g}'\in [g]$ different than $\Tilde{g}$, then the previous argument remains valid up to changing $e\in (E_{P_1}^{\sigma_1})_x$ for $ep_1\in (E_{P_1}^{\sigma_1})_x$, with $p_1\in P_1$ defined by the condition 
    \begin{equation*}
        \Tilde{g}P_2=p_1\Tilde{g}'P_2.
    \end{equation*}
    Hence the result does not depend on the chosen representative of the relative position at $x$.

    The converse is proved similarly.
\end{proof}

To see that the map $\relpos_{\sigma_1,\sigma_2}:X\xrightarrow{}P_1 \backslash{}G/P_2$ is continuous (in fact smooth) we can use the following alternative definition.

Recall that $E_{G}/P_1\cong E_G\times_G(G/P_1)$ and $E_{G}/P_2\cong E_G\times_G(G/P_2)$. Consider the map
\begin{equation*}
    \sigma_1\times_X\sigma_2:X\xrightarrow{}E_G\times_{G}\left(\faktor{G}{P_1}\times \faktor{G}{P_2}\right),
\end{equation*}
where the target is the associated bundle by the diagonal action of $G$ on $G/P_1\times G/P_2$, defined so that for all $x\in X$ and $e\in (E_G)_x$ such that $\sigma_1(x)=[e,g_1P_1]$ and $\sigma_{2}(x)=[e,g_2P_2]$, 
\begin{equation*}
    (\sigma_1\times_X\sigma_2)(x)=[e,(g_1P_1,g_2P_2)].
\end{equation*}
Moreover, we have another map
\begin{equation*}
    E_G\times_{G}\left(\faktor{G}{P_1}\times \faktor{G}{P_2}\right)\xrightarrow{} X\times\left(\faktor{G}{P_1}\times \faktor{G}{P_2}\right)
\end{equation*}
defined as the fibrewise extension of the map $G/P_1\times G/P_2\xrightarrow{}P_1 \backslash{}G/P_2$ sending $(g_1P_1,g_2P_2)$ to $P_1g_1^{-1}g_2P_2$. The composition of the two maps above is seen to be given by $x\mapsto (x,\relpos_{\sigma_1,\sigma_2}(x))$, hence $\relpos_{\sigma_1,\sigma_2}$ is a smooth map.

\begin{obs}\em\label{Rmk:TopologyOfDoubleQuotient}
    It is a standard fact that the double quotient $P_1 \backslash{}G/P_2$ is finite. One way to prove this is that, after a suitable choice of root data, the Bruhat decomposition implies that
    \begin{equation*}
        P_1 \backslash{}G/P_2\cong W_1 \backslash{}W/W_2,
    \end{equation*}
    where $W$ is the Weyl group of $\mathfrak{g}$ and $W_1$ and $W_2$ are the Weyl groups of the Levi subalgebras of $\mathfrak{p}_1$ and $\mathfrak{p}_2$ (see e.g. \cite[Section 4.1]{Schieder}). Moreover, the quotient topology in $P_1 \backslash{}G/P_2$ is the discrete topology --- note, e.g., that if $K$ is a maximal compact subgroup of $G$ and $Q_1:=P_1\cap K$ and $Q_2:=P_2\cap K$, then $P_1 \backslash{}G/P_2\cong Q_1 \backslash{}K/Q_2$.
\end{obs}

From the previous discussion and Remark \ref{Rmk:TopologyOfDoubleQuotient}, we have the following straightforward consequence.

\begin{cor}\em\label{Cor:RelativePositionWellDef}
    Let $E_G\xrightarrow{}X$ be a holomorphic $G$-bundle over a complex manifold and $\sigma_1$ and $\sigma_2$ be holomorphic reductions of $E_G$ to the parabolic subgroups $P_1$ and $P_2$ respectively. The map $\relpos_{\sigma_1,\sigma_2}:X\xrightarrow{}P_1 \backslash{}G/P_2$ is locally constant. In particular, if $X$ is connected $\relpos_{\sigma_1,\sigma_2}$ is constant.
\end{cor}

If the map $\relpos_{\sigma_1,\sigma_2}$ has the constant value $[g]\in P_1 \backslash{}G/P_2$, we say that \textit{$\sigma_1$ and $\sigma_2$ are in relative position $[g]$}. If $\relpos_{\sigma_1,\sigma_2}$ is only constant in an open subset $X_0\subset X$ --- or if $\relpos_{\sigma_1,\sigma_2}$ constant but only defined in an open subset $X_0$ ---, we say that \textit{$\sigma_1$ and $\sigma_2$ are generically in relative position $[g]$}.

Suppose now that, in the hypotheses of Corollary \ref{Cor:RelativePositionWellDef}, $P_1\subseteq P_2$ and $\sigma_1$ were compatible with $\sigma_2$ in the sense of Definition \ref{Def:CompatibleRedsForSubparabolics}. Then it is clear that $\relpos_{\sigma_1,\sigma_2}(x)=[1]$ for all $x\in X$. The converse also holds, as shown by the following.

\begin{lema}\label{Lemma:RelPosOfCompatibleReduction}
    Let $E_G\xrightarrow{}X$ be a holomorphic $G$-bundle over a complex manifold and $\sigma_1$ and $\sigma_2$ be holomorphic reductions of $E_G$ to the parabolic subgroups $P_1$ and $P_2$ of $G$ respectively, with the condition that $P_1\subseteq P_2$ and $\emph{\relpos}_{\sigma_1,\sigma_2}(x)=[1]$ for all $x\in X$. Then $\sigma_1$ is compatible with $\sigma_2$ in the sense of Definition \ref{Def:CompatibleRedsForSubparabolics}.
\end{lema}

\begin{proof}
    Given any $x\in X$, since $\relpos_{\sigma_1,\sigma_2}(x)=[1]$, by Proposition \ref{Prop:GeoInterpRelativePos} there exists some $e\in (E_{P_1}^{\sigma_1})_x\cap (E_{P_2}^{\sigma_2})_x\subseteq (E_G)_x$, hence 
    \begin{equation*}
        (E_{P_1}^{\sigma_1})_x=eP_1\quad \text{and}\quad (E_{P_2}^{\sigma_2})_x=eP_2.
    \end{equation*}
    
    From $P_1\subseteq P_2$, it follows that $(E_{P_1}^{\sigma_1})_x\subseteq (E_{P_2}^{\sigma_2})_x$ for all $x\in X$. Thus, $E^{\sigma_1}_{P_1}$ is a holomorphic $P_1$-reduction of $E^{\sigma_2}_{P_2}$, which means that $\sigma_1$ is compatible with $\sigma_2$ in the sense of Definition \ref{Def:CompatibleRedsForSubparabolics}.    
\end{proof}

We go back to the setting of Definition \ref{Def:LubkeTelemanStabilityForPairs}. As a consequence of the previous discussion, we have the following simplification (compare with \cite[Proposition 2.7.3]{MundetiRieraThesis}).

\begin{lema}\label{Lemma:ValueOfIntegralOfMaxWeight}
    Let $s\in i\mathfrak{k}$ and $\sigma\in H^0(X_{\sigma},E_G/P_s)$ a meromorphic $P_s$-reduction of $E_G$. Then
    \begin{equation}\label{Eq:MaximalWeightAndRelPos}
        \lambda^{s}(\xi,\sigma)(x)=i\chi_s(\emph{\Ad}_{k^{-1}}(i\lambda_{\eta}^{\vee}))
    \end{equation}
    for all $x\in X_{\sigma}$, where $k\in K$ is a representative in $Q \backslash{}K/Q_s\cong P \backslash{}G/P_s$ of the generic relative position of $\xi$ and $\sigma$. In particular,
    \begin{equation}\label{Eq:EstimateOnIntegralMaxWeight}
        \frac{1}{2\pi}\int_{X_{\sigma}}\lambda^{s}(\xi,\sigma)\omega^{[n]}= i\chi_s(\emph{\Ad}_{k^{-1}}(i\lambda_{\eta}^{\vee})).
    \end{equation}
\end{lema}

\begin{proof}
    First, note that (once $s\in i\mathfrak{k}$ and $i\lambda_{\eta}^{\vee}$ are fixed) the map
    \begin{equation*}
        K\ni k\mapsto i\chi_s(\Ad_{k^{-1}}(i\lambda_{\eta}^{\vee}))\in \R
    \end{equation*}
    is constant in each class of $Q \backslash{}K/Q_s$. Hence the right-hand side of both \eqref{Eq:MaximalWeightAndRelPos} and \eqref{Eq:EstimateOnIntegralMaxWeight} is well-defined. Furthermore, since $X$ is assumed to be connected (see the beginning of Section \ref{Section:StabilityAndHKcorrespondence}) and $\text{codim}_{\C}(X\setminus X_{\sigma})\geq 2$, then $X_{\sigma}$ is also connected. Thus by Corollary \ref{Cor:RelativePositionWellDef} the (generic) relative position $\relpos_{\xi,\sigma}$ is constant in its domain $X_{\sigma}$.

    Choose $k\in K$ such that $\relpos_{\xi,\sigma}=[k]$. Given $x\in X_{\sigma}$, by Proposition \ref{Prop:GeoInterpRelativePos} we can choose $e_{\sigma}\in (E_{Q_s})_x$ so that $e_{\sigma}\cdot k^{-1}\in (E_Q)_x$. Let $k'\in K$ such that $\xi(x)=[e_{\sigma},k_1Q]$. Then
    \begin{equation*}
        \xi(x)=[e_{\sigma},k'Q]=[e_{\sigma}k^{-1},kk'Q]=p(e_{\sigma}k^{-1}\cdot(kk')^{-1}),
    \end{equation*}
    so $e_{\sigma}k^{-1}\cdot(kk')^{-1}\in (E_Q)_x$ ($p:E_K\xrightarrow{}E_K/Q$ is once again the projection onto the quotient). Since $e_{\sigma}k^{-1}\in (E_{Q_s})_x$, this means that $kk'\in Q$, therefore
    \begin{equation*}
        \xi(x)=[e_{\sigma},k^{-1}Q]
    \end{equation*}
    for all $x\in X_{\sigma}$. Using Definition \ref{Def:MaximalWeightFunction}, this means that $\lambda^{s}(\xi,\sigma)(x)=i\chi_s(\Ad_{k^{-1}}(i\lambda_{\eta}^{\vee}))$ for all $x\in X_{\sigma}$.

    Equation \eqref{Eq:EstimateOnIntegralMaxWeight} is an immediate consequence of the first part of the lemma and the convention $\text{vol}_{\omega}(X)=\int_X\omega^{[n]}=2\pi$.
   
\end{proof}

We now turn to the comparison of the stability conditions in Definitions \ref{Def:cStabilityForPairs}, \ref{Def:LubkeTelemanStabilityForPairs} and \ref{Def:cStabilityForPairs}.

\begin{prop}\label{Prop:FirstEquivalenceStabilityConditions}
    Let $c\in\mathfrak{z}(\mathfrak{q})$ be $\mathfrak{c}(\mathfrak{q})$-positive (see Definition \ref{Def:PositivityForc}), with $c=\hat{c}-i\lambda_{\eta}^{\vee}$ being its expression according to the direct sum decomposition in Corollary \ref{Cor:SplittingTheCentre}. Then, under the conditions of Definitions \ref{Def:cStabilityForPairs} and \ref{Def:LubkeTelemanStabilityForPairs}, $\check{J}$ is $(\xi,c)$-stable, $(\xi,c)$-semistable or $(\xi,c)$-polystable if and only if $(\check{J},\xi)$ is $(\tau_{\eta},\hat{c})$-stable, $(\tau_{\eta},\hat{c})$-semistable or $(\tau_{\eta},\hat{c})$-polystable respectively.
\end{prop}

\begin{proof}
    Assume that the pair $(\check{J},\xi)$ is $(\tau_{\eta},c)$-semistable, and let $\Tilde{P}\leq G$ be a parabolic subgroup such that $\Tilde{P}\subseteq P$, $\sigma\in H^0(X_{\sigma},E_G/\Tilde{P})$ a meromorphic reduction of $E_G$ compatible with $\xi$ and $\chi$ an antidominant character of $\Tilde{\mathfrak{p}}$. To prove that $\check{J}$ is $(\xi,c)$-semistable, we need to show that 
    \begin{equation}\label{Eq:TestingSemistability}
            \deg(E_G)(\sigma,\chi)-i\chi(c)\geq0.
    \end{equation}

    If $\chi$ is strictly antidominant, then \eqref{Eq:TestingSemistability} follows immediately from the condition of $(\tau_{\eta},c)$-semistability using Lemmas \ref{Lemma:RelPosOfCompatibleReduction} and \ref{Lemma:ValueOfIntegralOfMaxWeight} (see also Remark \ref{Rmk:AnyStrictAntidomWillDo}). If $\chi$ is not a strictly antidominant character of $\Tilde{\mathfrak{p}}$, then there exists a parabolic subgroup $P'\leq G$ (not necessarily contained in $P$) with $\Tilde{P}\subseteq P'$ such that $\chi$ is a character of $\Tilde{\mathfrak{p}}$ which is furthermore strictly antidominant --- as a character of $\mathfrak{p}'$. Let $\sigma'\in H^0(X_{\sigma},E_G/P')$ be the meromorphic $P'$-reduction obtained by extending the structure group of the $\Tilde{P}$-reduction $\sigma$. Then, by Corollary \ref{Cor:DegreeOfFurtherReduction}, 
    \begin{equation*}
            \deg(E_G)(\sigma,\chi)-i\chi(c)=\deg(E_G)(\sigma',\chi)-i\chi(c)\geq 0,
    \end{equation*}
    again as a consequence of Lemmas \ref{Lemma:RelPosOfCompatibleReduction} and \ref{Lemma:ValueOfIntegralOfMaxWeight} --- and Remark \ref{Rmk:AnyStrictAntidomWillDo}. This proves that the $(\tau_{\eta},c)$-semistability of $(\check{J},\xi)$ implies the $(\xi,c)$-semistability of $\check{J}$, and the same proof shows that if $(\check{J},\xi)$ is $(\tau_{\eta},c)$-stable then $\check{J}$ is $(\xi,c)$-stable. The proof that $(\tau_{\eta},c)$-polystability for $(\check{J},\xi)$ implies $(\xi,c)$-polystability for $\check{J}$ is straightforward. 

    Conversely, assume that $\check{J}$ be $(\xi,c)$-semistable. Given $s\in i\mathfrak{k}$ and $\sigma\in H^0(X_{\sigma}, E_G/P_s)$ a meromorphic $P_s$-reduction, we need to establish that 
    \begin{equation*}
            \deg(E_G)(\sigma,\chi_s)+\frac{1}{2\pi}\int_{X_{\sigma}}\lambda^{s}(\xi,\sigma)\omega^{[n]}-i\chi_s(\hat{c})\geq 0.
    \end{equation*}

    By Proposition \ref{Prop:GeoInterpRelativePos} there exists some $k\in K$ such that $\relpos_{\xi,\sigma}=[k]$ and such that the $k^{-1}$-translate of $\sigma$, $\sigma^{k}$ satisfies \eqref{Eq:IntersectionNonTrivial}. Using the translation map $R_{k^{-1}}:E_{P_s}^{\sigma}\xrightarrow{}E_{P_s}^{\sigma}\cdot k^{-1}$ and \cite[Proposition II.6.1]{KobayashiNomizu}, we have $R_{k^{-1}}^*(\Lambda F_{A_{\sigma^k}})=\Ad_k(\Lambda F_{A_{\sigma}})$; hence
    \begin{align*}
        \deg(E_G)(\sigma,\chi_s)&=\frac{i}{2\pi}\int_{X_{\sigma}}\chi_s\circ\pi_{\mathfrak{z}(\mathfrak{q}_s)}(\Lambda F_{A_{\sigma}})\omega^{[n]}=\frac{i}{2\pi}\int_{X_{\sigma}}\chi_s\circ\pi_{\mathfrak{z}(\mathfrak{q}_s)}\left(\Ad_{k^{-1}}(\Lambda F_{A_{\sigma^k}})\right)\omega^{[n]}\\
        & =\frac{i}{2\pi}\int_{X_{\sigma}}\chi_{\Ad_{k}(s)}\circ\pi_{\mathfrak{z}(\mathfrak{q}_{\Ad_{k}(s)})}(\Lambda F_{A_{\sigma^k}})\omega^{[n]}=\deg(E_G)(\sigma^k,\chi_{\Ad_{k}(s)}),
    \end{align*}
    where we have used the fact that $\chi_s\circ\Ad_{k^{-1}}=\chi_{\Ad_{k}(s)}$. Moreover, from Lemma \ref{Lemma:ValueOfIntegralOfMaxWeight}
    \begin{equation*}
         \frac{1}{2\pi}\int_{X_{\sigma}}\lambda^{s}(\xi,\sigma)\omega^{[n]}=i\chi_s(\Ad_{k^{-1}}(i\lambda_{\eta}^{\vee}))=i\chi_{\Ad_k(s)}(i\lambda_{\eta}^{\vee})
    \end{equation*}
    and also $\chi_{\Ad_k(s)}(\hat{c})=\chi_s(\hat{c})$ (since $\hat{c}\in \mathfrak{z}(\mathfrak{k})$). Given $\xi$ and $\sigma^k$, Lemma \ref{Lemma:CommonParabolicReduction} shows that there exist reductions $\sigma^k_1$ and $\sigma^k_2$ to the parabolic subgroups 
    \begin{equation*}
        P_1':=(P\cap P_{\Ad_k(s)})\cdot U\quad \text{and}\quad P_2':=(P\cap P_{\Ad_k(s)})\cdot U_s
    \end{equation*}
    compatible with $\xi$ and $\sigma^k$ respectively. Both parabolic subgroups share a common Levi $L'$ and induce the same Chern--Singer connection on the bundle $E_{L'}:=E_{P_1'}^{\sigma^k_1}/U_1'\cong E_{P_2'}^{\sigma^k_2}/U_2'$, hence by Lemma \ref{Lemma:ChernWeilFormulaDegree} and Corollary \ref{Cor:DegreeOfFurtherReduction}
    \begin{align*}
        \deg(E_G)(\sigma^k_1,\chi_{\Ad_{k}(s)})-i\chi_{\Ad_k(s)}(c)&=\deg(E_G)(\sigma^k_2,\chi_{\Ad_{k}(s)})-i\chi_{\Ad_k(s)}(c)\\
        &=\deg(E_G)(\sigma^k,\chi_{\Ad_{k}(s)})-i\chi_{\Ad_k(s)}(c).
    \end{align*}
    
    Gathering all of the above, 
    \begin{equation*}
            \deg(E_G)(\sigma,\chi_s)+\frac{1}{2\pi}\int_{X_{\sigma}}\lambda^{s}(\xi,\sigma)\omega^{[n]}-i\chi_s(\hat{c})=\deg(E_G)(\sigma^k_1,\chi_{\Ad_{k}(s)})-i\chi_{\Ad_k(s)}(c)\geq 0,
    \end{equation*}
    where the inequality now follows by $(\xi,c)$-semistability. The same proof shows that if $\check{J}$ is $(\xi,c)$-stable then $(\check{J},\xi)$ is $(\tau_{\eta},\hat{c})$-stable.

    Finally, assume that $\check{J}$ is strictly $(\xi,c)$-polystable. Then, in particular, the pair $(\check{J},\xi)$ is $(\tau_{\eta},c)$-semistable. By Corollary \ref{Cor:StrictlyPolystablesReduce}, the bundle $E_G$ is induced by a global $L$-reduction $E_L$; using this and arguing as in the proof of \cite[Theorem 4.2.1]{LubkeTeleman} it follows that $H^0(X,E_P(\mathfrak{p}))$ (which is the infinitesimal stabilizer of $\check{J}$ by the action of $\mathcal{G}_P$) is a reductive subalgebra of $\Omega^0(X, E_G(\mathfrak{g}))$ induced by a reductive subalgebra of $\mathfrak{g}$ --- in the sense of Definition \ref{Def:ReductiveSubalgebraInduced}. But
    \begin{equation*}
        \text{Lie}(\text{Stab}_{\mathcal{G}_G}(\check{J},\xi))\cong H^0(X,E_P(\mathfrak{p})),
    \end{equation*}
    hence $\text{Lie}(\text{Stab}_{\mathcal{G}_G}(\check{J},\xi))$ is also a reductive subalgebra of $\Omega^0(X,E_G(\mathfrak{g}))$ induced by a reductive subalgebra of $\mathfrak{g}$.

    The only thing left to prove is that the equality
    \begin{equation}\label{Eq:TotalWeightZero}
            \deg(E_G)(\sigma,\chi_s)+\frac{1}{2\pi}\int_{X_{\sigma}}\lambda^{s}(\xi,\sigma)\omega^{[n]}-i\chi_s(\hat{c})= 0
    \end{equation}
    is achieved if and only if the corresponding meromorphic $P_s$-reduction is induced by a global $L_s$-reduction and $s_{\sigma}\in H^0(X,E_P(\mathfrak{p}))$.
    
    Choose $s\in i\mathfrak{k}$ and $\sigma\in H^0(X_{\sigma}, E_G/P_s)$ such that \eqref{Eq:TotalWeightZero} holds. Then 
    \begin{equation*}
       \deg(E_G)(\sigma^k_1,\chi_{\Ad_{k}(s)})-i\chi_{\Ad_k(s)}(c)= 0, 
    \end{equation*}
    and by $(\xi,c)$-polystability this means that the $\Tilde{P}_1$-reduction is induced by a global holomorphic reduction $E_{L'}\subseteq E_G$ to the Levi $L'$. Extending the structure group of $E_{L'}$ to $L_s$, we see that the reduction $E_{P_s}^{\sigma}$ is induced by the global $L_s$-reduction $E_{L_s}$. Additionally, since $s\in \mathfrak{z}(\mathfrak{l}_s)\subseteq \mathfrak{z}(\mathfrak{l}')$, $s\in H^0(X, E_{L'}(\mathfrak{l}'))$.

    Reciprocally, assume that $s\in i\mathfrak{k}$ and $\sigma\in H^0(X_{\sigma}, E_G/P_s)$ are such that $E_{P_s}^{\sigma}$ is induced by a global $L_s$-reduction $E_{L_s}$ and that $s_{\sigma}\in H^0(X, E_P(\mathfrak{p}))$. Since $s\in\mathfrak{z}(\mathfrak{l}_s)$, the second condition is only possible if either $E_{L_s}$ is compatible with $\xi$ or there is a further reduction of $E_{L_s}$ to a Levi subgroup $L'$ (of some parabolic subgroup of $L_s$) such that the reduced $L'$-bundle $E_{L'}$ is compatible with $\xi$. By Lemma \ref{Lemma:ChernWeilFormulaDegree},
    \begin{equation*}
        \deg(E_G)(\sigma^k,\chi_{\Ad_{k}(s)})=\frac{i}{2\pi}\int_{X_{\sigma}}\chi_{\Ad_{k}(s)}\circ\pi_{\mathfrak{z}(\mathfrak{q}_{\Ad_{k}(s)})}(\Lambda F_{A_{\sigma^k}})\omega^{[n]}=\deg(E_{L'})(\id,\chi_{\Ad_{k}(s)}).
    \end{equation*}
    Lemma \ref{Lemma:LreductionIsPolystable} implies that $E_{L'}$ is polystable. Hence, $\deg(E_{L'})(\id,\chi_{\Ad_{k}(s)})-i\chi_{\Ad_{k}(s)}(c)=0$, the proof of which is standard: since $E_{L'}$ is semistable, $\deg(E_{L'})(\id,\chi_{\Ad_{k}(s)})-i\chi_{\Ad_{k}(s)}(c)\geq 0$. Considering $n<0$ any negative real number and taking the scaled character $n\chi_{\Ad_{k}(s)}$, we see that
    \begin{equation*}
        n\left(\deg(E_{L'})(\id,\chi_{\Ad_{k}(s)})-i\chi_{\Ad_{k}(s)}(c)\right)=\deg(E_{L'})(\id,n\chi_{\Ad_{k}(s)})-in\chi_{\Ad_{k}(s)}(c)\geq 0
    \end{equation*}
    again by semistability of $E_{L'}$. But this is only possible if $\deg(E_{L'})(\id,\chi_{\Ad_{k}(s)})-i\chi_{\Ad_{k}(s)}(c)=0$, as we wanted to prove. Putting all of the above together, 
    \begin{align*}
        \deg(E_G)(\sigma,\chi_s)+\frac{1}{2\pi}\int_{X_{\sigma}}\lambda^{s}(\xi,\sigma)\omega^{[n]}-i\chi_s(\hat{c})&=\deg(E_G)(\sigma^k_1,\chi_{\Ad_{k}(s)})-i\chi_{\Ad_k(s)}(c)\\
        &=\deg(E_{L'})(\id,\chi_{\Ad_{k}(s)})-i\chi_{\Ad_{k}(s)}(c)=0,
    \end{align*}
    as we wanted to prove.

\end{proof}

\begin{prop}\label{Prop:SecondEquivalenceStabilityConditions}
    Let $c\in\mathfrak{z}(\mathfrak{q})$. Under the conditions of Definitions \ref{Def:cStabilityForPairs} and \ref{Def:NonReductiveStability}, $\check{J}$ is $(\xi,c)$-stable, $(\xi,c)$-semistable or $(\xi,c)$-polystable if and only if $E_P$ is $c$-stable, $c$-semistable or $c$-polystable respectively.
\end{prop}

\begin{proof}
    This is a straightforward consequence of the definitions and Corollary \ref{Cor:DegreeParabolicIsDegreeAbove}.
\end{proof}

\subsection{Hitchin--Kobayashi correspondences}\label{SubsectionHitchinKobayashiCorrespondences}

The stability conditions introduced above give necessary and sufficient conditions for the existence of solutions to the gauge equations introduced and studied throughout the paper.

We first consider the Hermitian Yang--Mills--Higgs equations \eqref{Eq:IgnasisEqGENERAL}. 

\begin{teorema}[Hitchin--Kobayashi correspondence for \eqref{Eq:IgnasisEqGENERAL}]\label{Thm:HitchinKobayashiHermitianYangMillsHiggs}
    Let $(B,\xi)\in \mathcal{A}_K^{1,1}\times \Gamma(E_G/P)$ such that $\overline{\partial}_B\xi=0$ and $\hat{c}\in \mathfrak{z}(\mathfrak{k})$. There exists a gauge transformation $g\in\mathcal{G}_G$ such that $(g\cdot B,g\cdot \xi)$ is a solution to the Hermitian Yang--Mills--Higgs equation \eqref{Eq:IgnasisEqGENERAL} with constant $\hat{c}$ if and only if the corresponding pair $(\check{J},\xi)$ is $(\tau_{\eta},\hat{c})$-polystable in the sense of Definition \ref{Def:LubkeTelemanStabilityForPairs}. Furthermore, the solution is unique up to unitary gauge transformation.
\end{teorema}

\begin{proof}
    The existence of a solution in each $\mathcal{G}_G$-orbit follows from \cite[Theorem 4.2.1 and Theorem 5.0.4]{LubkeTeleman} (see also \cite[Theorem 2.19]{MundetiRiera}).

    Uniqueness of solutions up to unitary gauge transformation for stable pairs follows from \cite{MundetiRiera}. If the pair $(\check{J},\xi)$ is strictly $(\tau_{\eta},\hat{c})$-polystable, then by definition the pair reduces to a pair for a principal bundle with a Levi subgroup as structure group, which is again polystable in the same sense --- the proof is analogous to the proof of Lemma \ref{Lemma:LreductionIsPolystable}. After finitely many holomorphic reductions, we reach a strictly stable pair, for which we know that solutions to the corresponding Hermitian Yang--Mills--Higgs equation are unique up to unitary gauge transformation. Since these solutions arise as pullback of solutions to \eqref{Eq:IgnasisEqGENERAL} corresponding to the original pair $(\check{J},\xi)$, then solutions of the Hermitian Yang--Mills--Higgs equation \eqref{Eq:IgnasisEqGENERAL} corresponding to a strictly polystable pair $(\check{J},\xi)$ are also unique up to unitary gauge transformation.

\end{proof}

From Proposition \ref{Props:EquivalenceExistenceQuestionNCHYMandHYMH}, Theorem \ref{Thm:HitchinKobayashiHermitianYangMillsHiggs} and Proposition \ref{Prop:FirstEquivalenceStabilityConditions} we deduce the following.

\begin{teorema}[Hitchin--Kobayashi correspondence for \eqref{Eq:DeformedHYMeqGeneral}]\label{Thm:HitchinKobayashincHermitianYangMills}
    Let $B\in \mathcal{A}_K^{1,1}(\xi)$ and $c\in\mathfrak{z}(\mathfrak{q})$, and assume that $c$ is $\mathfrak{c}(\mathfrak{q})$-positive. There exists a gauge transformation $g\in\mathcal{G}_P$ such that $g\cdot B$ is a solution to the non-central Hermitian Yang--Mills equation \eqref{Eq:DeformedHYMeqGeneral} with constant $c$ if and only if the corresponding holomorphic structure $\check{J}$ is $(\xi,c)$-polystable in the sense of Definition \ref{Def:NonReductiveStability}. Furthermore, the solution is unique up to unitary gauge transformation.
\end{teorema}

Finally, Corollary \ref{Cor:EquivalenceOfQuestionsncHYMcHYMH}, Theorem \ref{Thm:HitchinKobayashincHermitianYangMills} and Proposition \ref{Prop:SecondEquivalenceStabilityConditions} imply the following solution to Question \ref{Question:ExistenceProblemcHYMH} --- recall that $\mathcal{A}_Q^{1,1}Z$ denotes the space of Chern--Singer pairs defined in Corollary \ref{Cor:ChernSingerNonReductive}.

\begin{teorema}[Hitchin--Kobayashi correspondence for \eqref{Eq:CoupledHYMHequations}]\label{Thm:HitchinKobayashiCoupledHermitianYangMillsHodge}
    Let $(A,\Phi)\in\mathcal{A}_Q^{1,1}Z$ and $c\in\mathfrak{z}(\mathfrak{q})$, and assume that $c$ is $\mathfrak{c}(\mathfrak{q})$-positive. There exists a gauge transformation $\hat{g}\in\mathcal{G}_L$ and a map $f\in \Gamma(E_L(U))$ such that $(\hat{g}\cdot A,\hat{g}\cdot (f\cdot \Phi))$ is a solution to \eqref{Eq:CoupledHYMHequations} with constant $c$ if and only if the corresponding holomorphic structure $J\in\mathcal{C}_P^{\text{int}}$ is $c$-polystable in the sense of Definition \ref{Def:cStabilityForPairs}. Furthermore, the solution is unique up to unitary gauge transformation.
\end{teorema}

The correspondences between the existence of solutions to \eqref{Eq:IgnasisEqGENERAL}, \eqref{Eq:DeformedHYMeqGeneral} and \eqref{Eq:CoupledHYMHequations} and the corresponding polystability conditions are valid when $(X,\omega)$ is Gauduchon and non-Kähler --- after changing the coupled Hermitian Yang--Mills--Hodge equations \eqref{Eq:CoupledHYMHequations} in Theorem \ref{Thm:HitchinKobayashiCoupledHermitianYangMillsHodge} by equations \eqref{Eq:NonKahlerCoupledHYMHequations}.

\section{Appendix: Background in parabolic subgroups and Lie theory}\label{Appendix}

To fix notation and for convenience, in this appendix we collect several definitions and basic results concerning parabolic subgroups of a given complex reductive group $G$ and the associated Lie theory, to which we refer throughout the main text.

\subsection{Parabolic subalgebras and subgroups.}

Let $G$ be a connected complex and reductive Lie group, and let $\mathfrak{g}:=\Lie(G)$ be its Lie algebra. We have a decomposition $\mathfrak{g}=\mathfrak{z}(\mathfrak{g})\oplus\mathfrak{g}^s$, where $\mathfrak{z}(\mathfrak{g})$ is the centre of $\mathfrak{g}$ and $\mathfrak{g}^s:=[\mathfrak{g},\mathfrak{g}]$ its semisimple part. We denote by $R$ the set of roots associated to a Cartan subalgebra $\mathfrak{h}$ of $\mathfrak{g}^s$, which we fix from now on, and we furthermore fix a choice of simple roots $\Delta\subseteq R$. 

The Lie algebra $\mathfrak{g}$ admits the root space decomposition
\begin{equation}\label{Eq:RootSpaceDecomp}
    \mathfrak{g}=\mathfrak{z}(\mathfrak{g})\oplus\mathfrak{h}\oplus\bigoplus_{\alpha\in R}\mathfrak{g}_{\alpha}.
\end{equation}

\begin{obs}\em\label{Rmk:DualsOfCoroots}
    The Killing form $\kappa$ of $\mathfrak{g}^s$ is non-degenerate in $\mathfrak{h}$. Thus, for any root $\alpha\in R$ there exists a unique $t_{\alpha}\in \mathfrak{h}$ such that $\alpha=\kappa(t_{\alpha},\cdot)$. We define $H_{\alpha}:=2t_{\alpha}/\alpha(t_{\alpha})\in\mathfrak{h}$, and we refer to $H_{\alpha}$ (abusing notation) as the \textit{coroot associated to $\alpha$}. Note that the set of simple coroots $\{H_{\alpha}\}_{\alpha\in \Delta}$ is a basis for $\mathfrak{h}$.
\end{obs}

Let $A\subseteq \Delta$ a subset of simple roots, and consider
\begin{equation*}
    R_A:=\left\{\alpha\in R : \alpha=\sum_{\beta\in\Delta}m_{\beta}\beta \text{   with }m_{\beta}\geq 0\text{ for all }\beta\in A\right\}\subseteq R
\end{equation*}
--- i.e., the union of the positive roots and the roots spanned by $\Delta\setminus A$.

\begin{definicion}\label{Def:ParabolicSubgroup}\em

The \textit{standard parabolic subalgebra} $\mathfrak{p}_A$ associated to the subset of simple roots $A\subset \Delta$ is
    \begin{equation}\label{Eq:StandardParabolicSubalgebra}
        \mathfrak{p}_A:=\mathfrak{z}(\mathfrak{g})\oplus \mathfrak{h}\oplus\bigoplus_{\alpha\in R_A}\mathfrak{g}_{\alpha}.
    \end{equation}

The \textit{standard parabolic subgroup} $P_A$ associated to the subset of simple roots $A\subset \Delta$ is is the connected subgroup of $G$ whose Lie algebra is $\mathfrak{p}_A$. A \textit{parabolic subgroup} of $G$ is a subgroup which is conjugate to a standard parabolic subgroup.
\end{definicion}

If we choose $A=\varnothing$, then $R_A=R$ and the corresponding standard parabolic subgroup $P_A$ is $G$ itself. Hence we can consider that $G$ is a parabolic subgroup of itself.

\begin{obs}\em
Equivalently, a closed linear algebraic subgroup $P\subseteq G$ is a parabolic subgroup if and only if the homogeneous space $G/P$ is a projective variety (see \cite[IV.11.2]{BorelLinearAlgebraicGroups}).
\end{obs}

Define 
\begin{equation*}
    R_A^0:=\left\{\alpha\in R : \alpha=\sum_{\beta\in\Delta}m_{\beta}\beta \text{   with }m_{\beta}= 0\text{ for all }\beta\in A\right\}\subseteq R_A
\end{equation*}
(i.e., the set of roots spanned by $\Delta\setminus A$) and consider the Lie subalgebras of $\mathfrak{p}_A$
\begin{equation}\label{Eq:LeviAndUnipotentSubalgebra}
    \mathfrak{l}_A:=\mathfrak{z}(\mathfrak{g})\oplus \mathfrak{h}\oplus\bigoplus_{\alpha\in R_A^0}\mathfrak{g}_{\alpha}\quad \text{and}\quad \mathfrak{u}_A:=\bigoplus_{\alpha\in R_A\setminus R_A^0}\mathfrak{g}_{\alpha}
\end{equation}
--- in fact, $\mathfrak{u}_A$ is an ideal. We thus have a decomposition $\mathfrak{p}_A=\mathfrak{l}_A\oplus \mathfrak{u}_A$.

Let $L_A$ and $U_A$ be the connected subgroups of $P_A$ with Lie algebras $\mathfrak{l}_A$ and $\mathfrak{u}_A$ respectively. The subgroup $U_A\trianglelefteq P_A$ is the maximal connected unipotent normal subgroup of $P_A$ (i.e., the \textit{unipotent radical} of $P_A$) and $L_A$ is a maximal reductive subgroup of $P_A$ and is naturally isomorphic to $P_A/U_A$ (we refer to any such subgroups as \textit{Levi subgroups} of a given parabolic subgroup). As a consequence, 
\begin{equation}\label{Eq:ParabolicAsSemidirectProduct}
    P_A=L_A\ltimes U_A
\end{equation}
with the usual adjoint action of $L_A$ on $U_A$, or simply $P_A=L_AU_A$.

\begin{obs}\em\label{Rmk:OppositeParabolicSubalgebra}
    It is useful to define as well
    \begin{equation}\label{Eq:OppositeUnipotentRadical}
        \mathfrak{u}^-_A:=\bigoplus_{\alpha\in R_A\setminus R_A^0}\mathfrak{g}_{-\alpha},
    \end{equation}
    which is a Lie subalgebra of $\mathfrak{g}$ with the property that $\mathfrak{g}=\mathfrak{p}_A\oplus \mathfrak{u}^-_A$. The Lie subalgebra $\mathfrak{p}_A^-:=\mathfrak{l}_A\oplus \mathfrak{u}^-_A$ is also a parabolic subalgebra of $\mathfrak{g}$; in fact, $\mathfrak{p}_A$ and $\mathfrak{p}_A^-$ are \textit{opposite parabolic subalgebras} --- by which we mean that their intersection is a Levi subalgebra of both (cf. \cite[IV.14.20]{BorelLinearAlgebraicGroups}).
\end{obs}

To perform certain computations, it is sometimes convenient to introduce a basis for $\mathfrak{g}^s$ which is adapted to the root space decomposition \eqref{Eq:RootSpaceDecomp}. 

\begin{prop}\em\label{Prop:WeylChevalleyBasis}
    Let $\{H_{\delta}\}_{\delta\in \Delta}\subset \mathfrak{h}$ be the basis of $\mathfrak{h}$ given by simple coroots --- as defined in Remark \ref{Rmk:DualsOfCoroots}. Then, we can find generators\footnote{Note that each of the root spaces $\mathfrak{g}_{\alpha}$ are $1$-dimensional and that $[\mathfrak{g}_{\alpha},\mathfrak{g}_{\beta}]\subseteq \mathfrak{g}_{\alpha+\beta}$ for all $\alpha,\beta\in R$ such that $\alpha+\beta\in R$ --- if $\alpha,\beta\in R$ but $\alpha+\beta\notin R$, then $[\mathfrak{g}_{\alpha},\mathfrak{g}_{\beta}]=0$.} $E_{\alpha}$ of $\mathfrak{g}_{\alpha}$ for all $\alpha\in R$ satisfying
    \begin{itemize}
        \item $[E_{\alpha},E_{-\alpha}]=H_{\alpha}$ for all $\alpha\in R$.
        \item $N_{\alpha,\beta}=-N_{-\alpha,-\beta}\in\Z$ --- where the $N_{\alpha,\beta}$ are defined by the condition $[E_{\alpha},E_{\beta}]=N_{\alpha,\beta}E_{\alpha+\beta}$ --- for all $\alpha,\beta\in R$.
    \end{itemize}

    The set $\{H_{\delta}\}_{\delta\in\Delta}\cup\{E_{\beta}\}_{\beta\in R}$ is a basis for $\mathfrak{g}^s$, called a \textit{Weyl--Chevalley basis}.
\end{prop}

\subsection{Compact real forms}

Throughout the main text, a key piece of data is a choice of a maximal compact subgroup $K$ of $G$ --- which, since $G$ is reductive, is also a real form of $G$. 

\begin{definicion}\em
    A \textit{real form} of a complex Lie algebra $\mathfrak{g}$ is a real Lie algebra $\mathfrak{k}$ such that $\mathfrak{g}\cong \mathfrak{k}\otimes_{\R}\C$; or, alternatively,
    \begin{equation*}
        \mathfrak{g}=\mathfrak{k}\oplus i\mathfrak{k}
    \end{equation*}
    --- where in the equality above we are considering $\mathfrak{g}$ as a real Lie algebra. 
\end{definicion}

If $G$ is a connected complex Lie group, a (closed) real Lie subgroup $K$ is said to be a \textit{real form} if and only if the Lie algebra $\mathfrak{k}:=\text{Lie}(K)$ is a real form of the Lie algebra $\mathfrak{g}:=\text{Lie}(G)$.

\begin{obs}\em\label{Rmk:CompactRealFormsAndInvolutions}
    There is a one-to-one correspondence between real forms in a complex Lie algebra $\mathfrak{g}$ and complex antilinear involutions (or \textit{conjugations}) in $\mathfrak{g}$. Given a antilinear involution $\tau:\mathfrak{g}\xrightarrow{}\mathfrak{g}$, the set of fixed points
    \begin{equation*}
        \mathfrak{g}^{\tau}:=\{z\in\mathfrak{g}:\tau(z)=z\}
    \end{equation*}
    is a real form of $\mathfrak{g}$. Conversely, given a real form $\mathfrak{k}$ of $\mathfrak{g}$ --- not necessarily compact --- we can write $z=x+iy$ for all $z\in\mathfrak{g}$ using the direct sum decomposition $\mathfrak{g}=\mathfrak{k}+i\mathfrak{k}$. Hence, we define the antilinear involution 
    \begin{equation*}
        \tau(z)=\tau(x+iy)=x-iy
    \end{equation*}
    for all $z\in\mathfrak{g}$. This one-to-one correspondence induces a bijection between real forms in connected complex Lie groups and antiholomorphic involutions.
\end{obs}

Associated to the root space decomposition \eqref{Eq:RootSpaceDecomp} of $\mathfrak{g}$ and a choice of Weyl--Chevalley basis as in Proposition \ref{Prop:WeylChevalleyBasis}, we can define an antilinear involution of its semisimple part $\tau:\mathfrak{g}^s\xrightarrow{}\mathfrak{g}^s$ by
\begin{equation}\label{Eq:StandardInvolution}
    \tau|_{\mathfrak{h}_{\R}}=-\id\quad \text{and}\quad \tau(E_{\alpha})=-E_{-\alpha}\text{   for all  }\alpha\in R,
\end{equation}
where $\mathfrak{h}_{\R}:=\sum_{\alpha\in R}\R H_{\alpha}$ --- the real span of the root vectors $\{H_{\alpha}\}_{\alpha\in R}$.

We can find a maximal compact subgroup $K\subset G$ --- with Lie algebra $\mathfrak{k}$ --- with the condition that $\mathfrak{z}(\mathfrak{g})\oplus\mathfrak{h}$ be the complexification of the Lie algebra $\mathfrak{t}$ of a maximal torus $T\subset K$. It is a standard fact that there exists a Weyl--Chevalley basis of $\mathfrak{g}^s$ such that the conjugation that corresponds to $\mathfrak{k}$ is given, after restriction to the semisimple part, by \eqref{Eq:StandardInvolution}. As a consequence,
\begin{equation}\label{Eq:CompactFormFromWeylChevalley}
    \mathfrak{g}^s\cap\mathfrak{k}= i\mathfrak{h}_{\R}\oplus\bigoplus_{\alpha\in R^+}\R(E_{\alpha}-E_{-\alpha})\oplus\bigoplus_{\alpha\in R^+}\R i(E_{\alpha}+E_{-\alpha}).
\end{equation}

Using the definitions and \eqref{Eq:CompactFormFromWeylChevalley}, it is checked that 
    \begin{equation}\label{Eq:QrealformL}
        \mathfrak{q}_A:=\mathfrak{p}_A\cap \mathfrak{k}=\mathfrak{l}_A\cap\mathfrak{k}
    \end{equation}
    is a compact real form of $\mathfrak{l}_A$. At the Lie group level, this means that $Q:=P\cap K$ is a maximal compact subgroup (and a real form) of some Levi subgroup $L$ of $P$ --- and, consequently, $Q$ is also a maximal compact subgroup of $P$ (but not a real form, since $P$ is generally non-reductive).

\begin{obs}\label{Rmks:CompactRealFormsAndOppositeUnipotent}\em
From the definition of the standard involution $\tau$ in \eqref{Eq:StandardInvolution} and \eqref{Eq:CompactFormFromWeylChevalley}, it follows that for any standard parabolic subalgebra $\mathfrak{p}_A$ of $\mathfrak{g}$, we have
    \begin{equation}
        \tau(\mathfrak{l}_A)=\mathfrak{l}_A \quad\text{and}\quad \tau(\mathfrak{u}_A)=\mathfrak{u}_A^-
    \end{equation}
 --- hence also $\tau(\mathfrak{u}_A^-)=\mathfrak{u}_A$.
\end{obs}

\subsection{Characters of parabolic subalgebras}

A \textit{character of a complex Lie algebra} $\mathfrak{g}$ is a $\C$-linear map $\mathfrak{g}\xrightarrow{}\C$ which factors through the quotient map $\mathfrak{g}\xrightarrow{}\mathfrak{g}/[\mathfrak{g},\mathfrak{g}]$. The set of characters of the Lie algebra $\mathfrak{g}$ can thus be identified with $(\mathfrak{g}/[\mathfrak{g},\mathfrak{g}])^*$. A \textit{character of a complex Lie group} $G$ is a Lie group morphism $\chi:G\xrightarrow{}\C^{\times }$. Every character of $G$ induces a character of the Lie algebra $\mathfrak{g}$, but not every character of $\mathfrak{g}$ is induced by a character of $G$ --- if this does hold, however, the character of $\mathfrak{g}$ is said to \textit{lift} or \textit{exponentiate} to a character of $G$.

\begin{definicion}\label{Def:FundamentalWeight}\em
    The \textit{fundamental weights} $\{\lambda_{\alpha}\}_{\alpha\in\Delta}\subset \mathfrak{h}^*$ of $\mathfrak{g}^s$  --- with respect to the choice of Cartan subalgebra $\mathfrak{h}$ and set of simple roots $\Delta$ --- are the dual basis to the basis of simple coroots in $\mathfrak{h}$ (as in Remark \ref{Rmk:DualsOfCoroots}). Similarly, the \textit{fundamental coweights} $\{\lambda_{\alpha}^{\vee}\}_{\alpha\in\Delta}\subset \mathfrak{h}$ are the dual basis to the basis of simple roots in $\mathfrak{h}$.
\end{definicion}

Thus, the fundamental weights (respectively, coweights) are uniquely defined by the condition $\lambda_{\beta}(H_{\alpha})=\delta_{\alpha\beta}$ (respectively, $\beta(\lambda_{\alpha}^{\vee})=\delta_{\alpha\beta}$) for all $\alpha,\beta\in\Delta$, where $\delta_{\alpha\beta}$ denotes the Kronecker delta symbol. Extending by zero on $\mathfrak{z}(\mathfrak{g})$, we can consider the fundamental weights to be defined in $\mathfrak{z}(\mathfrak{g})^*\oplus\mathfrak{h}^*$. 

Characters of parabolic subalgebras play a prominent role throughout the main text. These are characterized by the following result.

\begin{lema}\label{Lemma:ParabolicCharactersAndSplitTheCentre}
    Let $\mathfrak{p}_A$ be the standard parabolic subalgebra of $\mathfrak{g}$ associated to the choice of simple roots $A\subseteq \Delta$, $\mathfrak{l}_A$ the associated Levi subalgebra and $\mathfrak{z}(\mathfrak{l}_A)$ its centre.
    \begin{enumerate}
        \item
        $(\mathfrak{p}_A/[\mathfrak{p}_A,\mathfrak{p}_A])^*\cong \mathfrak{z}(\mathfrak{l}_A)^*$. This is, all the characters in $\mathfrak{p}_A$ come from elements in the dual of the centre of $\mathfrak{l}_A$.

        \item $\mathfrak{z}(\mathfrak{l}_A)=\mathfrak{z}(\mathfrak{g})\oplus \mathfrak{c}(\mathfrak{l}_A)$, where $\mathfrak{c}(\mathfrak{l}_A):=\mathfrak{z}(\mathfrak{l}_A)\cap\mathfrak{h}=\bigoplus_{\alpha\in A}\C \lambda_{\alpha}^{\vee}$.
    \end{enumerate}
\end{lema}

\begin{proof}
    To prove (1), it suffices to note that $[\mathfrak{p}_A,\mathfrak{p}_A]=[\mathfrak{l}_A,\mathfrak{l}_A]\oplus\mathfrak{u}_A$ (by virtue of $\mathfrak{u}_A$ being an ideal in $\mathfrak{p}_A$) and that $\mathfrak{l}_A=\mathfrak{z}(\mathfrak{l}_A)\oplus [\mathfrak{l}_A,\mathfrak{l}_A]$ (because $\mathfrak{l}_A$ is reductive).

    To prove (2), note that by definition, $\mathfrak{z}(\mathfrak{g})\subseteq \mathfrak{z}(\mathfrak{l}_A)$. Fix a Weyl--Chevalley basis of $\mathfrak{g}^s$. Given $\beta\in R_A^0$, both $E_{\beta}$ and $E_{-\beta}$ belong to $\mathfrak{l}_A$, and since $[E_{\beta},E_{-\beta}]=H_{\beta}\neq 0$, $E_{\beta}\notin \mathfrak{z}(\mathfrak{l}_A)$ for all $\beta\in R_A^0$. Thus
    \begin{equation*}
        \mathfrak{z}(\mathfrak{l}_A)=\mathfrak{z}(\mathfrak{g})\oplus (\mathfrak{z}(\mathfrak{l}_A)\cap\mathfrak{h}).
    \end{equation*}

    The space $(\mathfrak{z}(\mathfrak{l}_A)\cap\mathfrak{h})$ can be characterized as the set of elements $H\in\mathfrak{h}$ such that $[H,E_{\beta}]=\beta(H)E_{\beta}=0$ for all $\beta\in R_A^0$. Recall that $R_A^0$ are the roots spanned by $\Delta\setminus A$, so $(\mathfrak{z}(\mathfrak{l}_A)\cap\mathfrak{h})$ consists of those $H\in \mathfrak{h}$ that satisfy $\beta(H)=0$ for all $\beta\in \Delta\setminus A$. It is now apparent that $\lambda_{\alpha}^{\vee}\in \mathfrak{z}(\mathfrak{l}_A)$ if and only if $\alpha\in A$. Since the fundamental coweights are a basis for $\mathfrak{h}$, this proves (2).
\end{proof}

\begin{cor}\label{Cor:SplittingTheCentre}
    Let $\mathfrak{q}_A=\mathfrak{p}_A\cap \mathfrak{k}=\mathfrak{l}_A\cap \mathfrak{k}$, where $\mathfrak{k}$ is a compact real form of $\mathfrak{g}$ as above. Then
    \begin{equation}\label{Eq:SplittingTheCentre}
        \mathfrak{z}(\mathfrak{q}_A)=\mathfrak{z}(\mathfrak{k})\oplus \mathfrak{c}(\mathfrak{q}_A),
    \end{equation}
    where $\mathfrak{c}(\mathfrak{q}_A)=\bigoplus_{\alpha\in A}\R i\lambda_{\alpha}^{\vee}$.
\end{cor}

\begin{proof}
    Using \eqref{Eq:CompactFormFromWeylChevalley}, it is clear that $\mathfrak{z}(\mathfrak{k})=\mathfrak{z}(\mathfrak{g})\cap \mathfrak{k}$, $\mathfrak{z}(\mathfrak{q}_A)=\mathfrak{z}(\mathfrak{l}_A)\cap\mathfrak{q}_A=\mathfrak{z}(\mathfrak{l}_A)\cap\mathfrak{k}$ and that $\mathfrak{c}(\mathfrak{q}_A)=\mathfrak{c}(\mathfrak{l}_A)\cap\mathfrak{k}$. Hence \eqref{Eq:SplittingTheCentre} follows from (2) in Lemma \ref{Lemma:ParabolicCharactersAndSplitTheCentre} by intersecting with $\mathfrak{k}$.
\end{proof}

\begin{obs}\em\label{Rmk:DirectSumofkincentre}
    From the fact that $\mathfrak{k}$ is a compact real form of $\mathfrak{g}$, we deduce that $[\mathfrak{k},\mathfrak{k}]=\mathfrak{g}^s\cap \mathfrak{k}$ --- so in particular $[\mathfrak{k},\mathfrak{k}]$ is a real form of $\mathfrak{g}^s$. Together with $\mathfrak{z}(\mathfrak{k})=\mathfrak{z}(\mathfrak{g})\cap\mathfrak{k}$, this proves that $\mathfrak{k}=\mathfrak{z}(\mathfrak{k})\oplus [\mathfrak{k},\mathfrak{k}]$.
\end{obs}

To formulate stability conditions on a principal bundle we need to consider a special kind of characters on a parabolic subalgebra.

\begin{definicion}\label{Def:AntiDomCharacters}\em
    An \textit{antidominant character} $\chi$ (respectively, \textit{dominant character}) of $\mathfrak{p}_A$ is a character of $\mathfrak{p}_A$ of the form
    \begin{equation*}
        \chi=z+\sum_{\beta\in A}m_{\beta}\lambda_{\beta},
    \end{equation*}
    where $z$ belongs to the dual of $i\mathfrak{z}(\mathfrak{k})$ and $m_{\beta}$ is a nonpositive real number for all $\beta\in A$ (respectively, $m_{\beta}$ is a nonnegative real number for all $\beta\in A$). If $m_{\beta}<0$ for all $\beta\in A$ (respectively, $m_{\beta}>0$), then $\chi$ is said to be \textit{strictly antidominant} (respectively, \textit{strictly dominant}).
\end{definicion}

One may check that the condition that a certain character of $\mathfrak{p}_A$ is antidominant (or dominant) is independent of the choice of Cartan subalgebra and set of simple roots.

\end{document}